\pdfoutput=1
\documentclass[11pt]{amsart}
\usepackage[T1]{fontenc}
\usepackage{lmodern}
\usepackage{times}
\usepackage[a4paper,margin=30mm]{geometry}
\usepackage{amssymb,mathtools}
\usepackage{microtype}
\usepackage{booktabs}\usepackage{array}
\usepackage{enumitem}
\usepackage{xcolor}
\usepackage{tikz}
\usetikzlibrary{arrows.meta,positioning,calc,fit,decorations.pathreplacing,shapes.geometric}
\usepackage[colorlinks=true,linkcolor=blue!50!black,citecolor=green!35!black,urlcolor=blue!50!black,bookmarksdepth=2,pdftitle={The Random k-SAT threshold}]{hyperref}
\usepackage[capitalise,nameinlink]{cleveref}

\numberwithin{equation}{section}
\theoremstyle{plain}
\newtheorem{theorem}{Theorem}[section]
\newtheorem{lemma}[theorem]{Lemma}
\newtheorem{proposition}[theorem]{Proposition}
\newtheorem{corollary}[theorem]{Corollary}
\theoremstyle{definition}
\newtheorem{definition}[theorem]{Definition}
\newtheorem{condition}[theorem]{Condition}
\newtheorem{example}[theorem]{Example}
\theoremstyle{remark}

\crefname{condition}{Condition}{Conditions}

\newcommand{\PHI}{\boldsymbol{\Phi}}
\newcommand{\E}{\mathbb E}
\newcommand{\Pp}{\mathbb P}
\newcommand{\Poi}{\operatorname{Poi}}
\newcommand{\Law}{\mathcal L}
\newcommand{\ind}{\mathbf 1}
\newcommand{\KL}{\mathrm{KL}}
\newcommand{\TV}{\mathrm{TV}}
\newcommand{\eps}{\varepsilon}
\newcommand{\la}{\lambda}
\newcommand{\dd}{\mathrm d}
\newcommand{\ii}{\mathrm i}
\newcommand{\Zv}{Z_{\mathrm v}}
\newcommand{\Zc}{Z_{\mathrm c}}
\newcommand{\Ze}{Z_{\mathrm e}}
\newcommand{\GE}{\Gamma_{\!\mathrm E}}
\newcommand{\asp}{\alpha_{\mathrm{SP}}}
\newcommand{\avar}{\alpha_{\mathrm{var}}}
\newcommand{\sW}{\mathsf W}
\newcommand{\sR}{\mathsf R}
\newcommand{\sN}{\mathsf N}
\newcommand{\cT}{\mathcal T}
\newcommand{\cF}{\mathcal F}
\newcommand{\cI}{\mathcal I}
\newcommand{\cJ}{\mathcal J}
\newcommand{\cU}{\mathcal U}
\newcommand{\cR}{\mathcal R}
\newcommand{\cS}{\mathcal S}
\newcommand{\cL}{\mathcal L}
\newcommand{\cB}{\mathcal B}
\newcommand{\trial}{\mathfrak T}
\newcommand{\pr}{\mathsf p}
\newcommand{\qa}{\mathsf q}
\newcommand{\dec}{\operatorname{dec}}
\newcommand{\binent}{H_{\mathrm b}}
\newcommand{\norm}[1]{\lVert #1\rVert}
\DeclareMathOperator{\supp}{supp}
\DeclareMathOperator{\Var}{Var}

\begin{document}
\raggedbottom

\title[The random $k$-SAT threshold]{The Random $k$-SAT threshold}
\author{Dimitris Achlioptas}
\address{University of Athens}
\author{Fedor Vorobyev}
\address{Independent researcher}
\date{}

\begin{abstract}
We determine the random $k$-SAT threshold for every $k\ge3$. For example, $\alpha_{\rm SAT}(3) = 4.266784294024443810$\textellipsis. In general, for every $k\ge3$, we compute the first $b$ digits of $\alpha_{\rm SAT}(k)$ in $O(b^5+k\log^2k)$ time. The threshold is exactly what statistical physics predicted. Using the cavity method, M\'ezard, Parisi and Zecchina placed it at the density where the complexity of survey propagation vanishes. For small $k$, in particular $k=3$, this prediction was not settled even within physics: the one-step replica symmetry breaking solution on which it rests is unstable over part of the satisfiable phase, and its validity at the threshold was supported only by a local stability check. We prove that the prediction is exact for every $k\ge3$, and that the full M\'ezard--Parisi hierarchy, with any number of levels, locates the same threshold. Our proof takes only one idea from physics, but it is the key: to count the fixed points of warning propagation. The survey propagation equations themselves, the notion of complexity, and the criterion that the complexity vanishes at the threshold all emerge as the exact optimality conditions of a variational formula that we develop for $\alpha_{\rm SAT}(k)$.
\end{abstract}

\maketitle
\enlargethispage{6pt}

\section{The question and the answer}\label{sec:intro}

\subsection{How many random constraints can we satisfy?}\label{sec:question}
Take $n$ Boolean variables. A \emph{literal} is a variable or its negation, a \emph{$k$-clause} is the disjunction of $k$ literals on distinct variables, and a \emph{$k$-CNF formula} is a conjunction of $k$-clauses. A formula is \emph{satisfiable} if some assignment $\sigma\in\{0,1\}^n$ makes all of its clauses true.

Fix $k\ge3$. The \emph{random $k$-CNF formula} $\PHI_k(n,m)$ consists of $m$ clauses chosen independently. Each clause picks $k$ distinct variables uniformly at random and gives each of them an independent fair sign. For instance, the $3$-clause $(x\vee\neg y\vee z)$ is violated by exactly one of the eight assignments of $(x,y,z)$, namely $x=0$, $y=1$, $z=0$. A single clause therefore rules out a fraction $2^{-k}$ of all assignments, and $\PHI_k(n,m)$ is a list of $m$ such small prohibitions imposed at random. The more clauses there are, the less likely it is that some assignment survives all of them. We take $m=\lfloor\alpha n\rfloor$ for a \emph{density} $\alpha>0$ and let $n\to\infty$. An event holds \emph{with high probability} if its probability tends to one as $n\to\infty$. The satisfiability threshold question is:

\begin{quote}\itshape
Is there a number $\alpha_{\rm SAT}(k)$ such that $\PHI_k(n,\lfloor\alpha n\rfloor)$ is satisfiable with high probability if $\alpha<\alpha_{\rm SAT}(k)$, and unsatisfiable with high probability if $\alpha>\alpha_{\rm SAT}(k)$?
\end{quote}

A first estimate is immediate. The expected number of satisfying assignments is $2^n(1-2^{-k})^m$, which tends to zero once $\alpha>\log2/(-\log(1-2^{-k}))$. So formulas of density above roughly $2^k\log2$ are unsatisfiable with high probability. For $k=3$ this crude bound is about $5.19$.

The truth is smaller, and finding it has a long history. For $k=2$ the threshold is one, as shown by Chv\'atal and Reed~\cite{CR} and by Goerdt~\cite{Goerdt}. For $k\ge3$, Friedgut~\cite{Friedgut} proved that the transition is sharp, but around a threshold sequence that might depend on $n$. Achlioptas and Peres~\cite{AP} showed that the threshold is $2^k\log2-O(k)$, and Coja-Oghlan and Panagiotou~\cite{COP} pinned it down up to an error tending to zero with $k$. Physicists, starting with M\'ezard, Parisi and Zecchina~\cite{MPZ} and M\'ezard and Zecchina~\cite{MZcavity}, and followed by Mertens, M\'ezard and Zecchina~\cite{MMZ}, predicted the exact value for every $k$ using the cavity method. For $k=3$ the prediction is about $4.2667$. Ding, Sly and Sun~\cite{DSS} proved the physics prediction for all sufficiently large $k$.

Very recently, Carenini~\cite{Carenini} proved that a limiting threshold $\alpha_{\rm SAT}(k)$ exists for every $k\ge3$, and OpenAI~\cite{OAIall} gave another proof. For $k=3$, OpenAI~\cite{OAI3} also proved that the threshold is a computable real. That work does not evaluate the constant or identify it with the physics prediction. To certify even the first digit, $4$, it requires more than $2^{10^{100}}$ operations. We give the details in \cref{sec:compute}. Following that, Panchenko~\cite{P} identified the threshold as the largest density at which the zero-temperature M\'ezard--Parisi formula vanishes, building on his proof~\cite{Panchenko-MP} of that formula and on the ground-state limit of Bayati, Gamarnik and Tetali~\cite{BGT}. Finally, in our previous paper~\cite{AV} we proved that for every $k\ge3$ the threshold is at most the survey propagation prediction.

This paper determines the threshold for every $k\ge3$.

\subsection{The answer}\label{sec:answer}
The threshold is the minimum value of an explicit function $R_k$. The input of $R_k$ is any probability distribution $\nu$ on the open interval $(0,1)$ with $\E_{p\sim\nu}[-\log(1-p)]<\infty$, together with any number $c>0$, and its output is a positive real number. The condition on $\nu$ excludes only distributions with too much weight near $1$. \Cref{thm:main} below says that minimizing $R_k$ over all inputs gives $\alpha_{\rm SAT}(k)$. We first define $R_k$. Its meaning is explained in \cref{sec:meaning}.

All logarithms are natural. Fix $k\ge3$ and put $d=k-1$ and $\gamma=k/d$.

\smallskip\noindent\textbf{Poisson lists.} The definition of $R_k$ uses random lists of numbers in $(0,1)$. A \emph{Poisson list with rate $c$ and distribution $\nu$} is generated in two steps. First draw its length $N$ from the Poisson distribution with mean $c$, so that $\Pp(N=j)=e^{-c}c^j/j!$ for $j=0,1,2,\dots$. Then draw $N$ numbers $p_1,\dots,p_N$ independently from $\nu$. The list is empty when $N=0$.

It is convenient to combine $c$ and $\nu$ into one object, the measure $\omega=c\,\nu$ on $(0,1)$, which we call the \emph{intensity} of the list. For an interval $I\subseteq(0,1)$, the number $\omega(I)=c\,\nu(I)$ is the expected number of entries of the list that fall in $I$. The intensity determines both the rate $c=\omega((0,1))$, which is its total mass, and the distribution $\nu=\omega/c$. So a nonzero finite measure $\omega$ on $(0,1)$ is the same thing as a pair $(c,\nu)$, and we write all functions below as functions of $\omega$.

\smallskip\noindent\textbf{The function $R_k$.} Draw two independent Poisson lists $p_1,\dots,p_N$ and $q_1,\dots,q_M$ with the same intensity $\omega$, and put
\begin{equation}\label{eq:AB}
 A=\prod_{i=1}^N(1-p_i),\qquad
 B=\prod_{i=1}^M(1-q_i),\qquad
 S(\omega)=-\E\log(A+B-AB),
\end{equation}
where an empty product equals one. Thus $A$ and $B$ are random numbers in $(0,1]$, and $S(\omega)$ is a number. Next, for $j\ge1$ let
\[
 \omega_j=\int p^j\,\dd\omega(p)=c\,\E_{p\sim\nu}[p^j]
\]
be the moments of $\omega$, and put
\begin{equation}\label{eq:quotient-intro}
 B_\gamma(\omega)=\sum_{j\ge1}\frac{\omega_j^{\gamma}}{j},\qquad
 R_k(\omega)=\Big[d\,\Big(\frac2k\Big)^{\gamma}\,\frac{B_\gamma(\omega)}{S(\omega)}\Big]^d .
\end{equation}
Both $S(\omega)$ and $B_\gamma(\omega)$ are finite and positive (\cref{lem:SB-finite}), so $R_k(\omega)$ is a positive real number. For $k=3$ the formula reads $R_3(\omega)=\frac{32}{27}\big(B_{3/2}(\omega)/S(\omega)\big)^2$.

For a formula $\varphi$, let $V(\varphi)$ be the least number of clauses of $\varphi$ that an assignment must violate. So $\varphi$ is satisfiable exactly when $V(\varphi)=0$. Write $V_n(\alpha)=V\big(\PHI_k(n,\lfloor\alpha n\rfloor)\big)$.

\begin{theorem}[The threshold]\label{thm:main}
Fix $k\ge3$. The infimum of $R_k$ over all intensities,
\begin{equation}\label{eq:threshold}
 \avar(k)=\inf_{\omega}R_k(\omega),
\end{equation}
is attained, and it is the satisfiability threshold. With high probability:
\begin{enumerate}[label=\textup{(\roman*)}]
\item if $\alpha<\avar(k)$, then $\PHI_k(n,\lfloor\alpha n\rfloor)$ is satisfiable;
\item if $\alpha>\avar(k)$, then $\PHI_k(n,\lfloor\alpha n\rfloor)$ is unsatisfiable, and in fact $V_n(\alpha)\ge\delta n$ for some $\delta=\delta(k,\alpha)>0$.
\end{enumerate}
At $\alpha=\avar(k)$ we have $V_n(\alpha)/n\to0$ in probability and in mean. The same conclusions hold if the clauses of $\PHI_k(n,\lfloor\alpha n\rfloor)$ are sampled without replacement. Finally,
\[
 \big|\avar(3)-4.26678429402444381061\big|<4\cdot10^{-21}.
\]
\end{theorem}

So the threshold exists and $\alpha_{\rm SAT}(k)=\avar(k)$: it is obtained by minimizing the explicit function $R_k$ over all probability distributions $\nu$ on $(0,1)$ and all rates $c>0$. The subscript of $\avar$ stands for \emph{variational}. We make no claim about the probability of satisfiability exactly at $\alpha=\alpha_{\rm SAT}(k)$. The proof does not need the minimizer to be unique, and we do not prove uniqueness.

\smallskip\noindent\textbf{Formal verification.} For every integer $k\ge3$, we have verified in Lean~4 that
\[
 \alpha_{\rm SAT}(k)=\avar(k)=\asp(k),
\]
where $\asp(k)$ is the survey propagation prediction of \cref{sec:physics-intro}. The verification covers the attainment of the infimum, the characterization of all minimizers in Proposition~\ref{prop:identify}, and all conclusions of \cref{thm:main}, including both sampling models and the numerical bound for $k=3$. The formal proofs establish the existence of the selected crossing (\cref{sec:selection}) and the numerical inequalities they use. The Lean sources, verification logs, and instructions for rebuilding and checking the proofs for all $k\ge3$ are available in the \href{https://doi.org/10.5281/zenodo.25277249}{Zenodo archive}~\cite{AVlean}.

For $k=3,4$, the main difficulty in the formalization was the information inequality in Condition~\ref{cond:info}. A clause combines $k-1$ independent inputs under the product reference, so a mixed moment $c_{nl}=\E X^nx^l$ enters the calculation as $c_{nl}^{k-1}$ (\cref{sec:spectral}). As $k$ decreases, this power suppresses small moments less strongly, requiring increasingly fine control of the joint distribution of $x$ and $X$. The Lean proofs use different finite estimates at this step. For $k=3$, for example, they cover the middle range $.021\le H\le.1981$ with $18$ intervals, while the proof in \cref{sec:conclusion} covers $.005\le H\le.19625$ with $19$. Lean checks the finite inequalities and proves that the resulting bound holds for every admissible law.

\subsection{Where the formula comes from}\label{sec:meaning}
The function $R_k$ comes from counting consistent systems of messages on a formula. We describe them informally here. \Cref{sec:wp,sec:count,sec:tree,sec:quotient} give the details.

\smallskip\noindent\textbf{Requests and warnings.} A clause is satisfied as long as at least one of its $k$ literals is true. Place two bits on every occurrence of a variable $v$ in a clause $c$, one for each direction.
\begin{itemize}[leftmargin=*]
\item The \emph{request} from $c$ to $v$ is on if all the other $d=k-1$ literals of $c$ have been declared false. Then only the literal of $v$ can still satisfy $c$, and $c$ asks $v$ to make that literal true.
\item The \emph{warning} from $v$ to $c$ is on if some other clause containing $v$ requests the opposite value of $v$. Then $v$ declares its literal in $c$ false.
\end{itemize}
So a clause sends a request to one of its variables exactly when it receives warnings from all of its other variables. A \emph{fixed point} is a setting of all these bits that obeys both rules everywhere and in which no variable is asked to take both values. \Cref{fig:wp} in \cref{sec:wp} shows an example. A fixed point suggests a partial assignment: every variable that receives requests takes the requested value, and the remaining variables are \emph{free}. Setting every bit to zero is always a fixed point, even for an unsatisfiable formula, so the existence of fixed points proves nothing. What matters is how many there are.

\smallskip\noindent\textbf{The price of consistency.} Look at one variable of a random formula, and split the clauses containing it by the sign with which it appears in them. Suppose that the clauses of the first sign send requests independently, with probabilities $p_1,\dots,p_N$, and those of the second sign with probabilities $q_1,\dots,q_M$. Then $A$ and $B$ in \eqref{eq:AB} are the probabilities that no request arrives on the first and on the second sign, and $A+B-AB=1-(1-A)(1-B)$ is the probability that the variable is not asked to take both values. In this picture the intensity $\omega$ describes the requests: on each sign, the number of clauses that can send a request is Poisson with mean $c$, and their request probabilities are drawn independently from $\nu$. So $S(\omega)$ is the price, on a logarithmic scale, that a variable pays for consistency.

\smallskip\noindent\textbf{The balance.} A clause can send a request only if all its other literals are warned, so the clauses pay a price too. In \cref{sec:quotient} we optimize over how often literals are warned. For a random formula of density $\alpha$, the expected number of fixed points whose requests are described by $\omega$ then behaves, heuristically, like $\exp(-n\,G_\alpha(\omega))$, where
\[
 G_\alpha(\omega)=S(\omega)-d\Big(\frac2k\Big)^{\gamma}\alpha^{-1/d}B_\gamma(\omega).
\]
The first term is the price paid by the variables, and the second is what the clauses contribute. As $\alpha$ grows, $G_\alpha(\omega)$ increases from $-\infty$ to $S(\omega)>0$, and $R_k(\omega)$ is the density at which it vanishes. In this language, \cref{thm:main} says that satisfiability is lost exactly at the smallest density at which some pattern of requests becomes too expensive.

\subsection{Survey propagation and the M\'ezard--Parisi hierarchy}\label{sec:physics-intro}
\Cref{thm:main} confirms the prediction of statistical physics, although the two are phrased differently. M\'ezard, Parisi and Zecchina~\cite{MPZ}, M\'ezard and Zecchina~\cite{MZcavity}, and Braunstein, M\'ezard and Zecchina~\cite{BMZ} introduced the \emph{survey propagation} (SP) equations, a fixed-point equation for a probability distribution on $[0,1]$. They predicted that the threshold is the density at which a quantity called the \emph{complexity} of the relevant solution vanishes. We write $\asp(k)$ for this density. \Cref{def:asp} gives a self-contained definition, using the solution selected in our earlier paper~\cite{AV}. The reader does not need to know the SP equations in advance. In \cref{sec:discover} they appear as the optimality conditions for the minimum in \eqref{eq:threshold}, and the vanishing of the complexity appears as the equation that fixes the optimal density. \Cref{prop:identify} shows that the minimum is attained at the intensity generated by the selected solution, so that
\[
 \alpha_{\rm SAT}(k)=\avar(k)=\asp(k).
\]

The physics prediction comes in a hierarchy. Its first level, \emph{one-step replica symmetry breaking} (1RSB), gives the SP prediction. For small $k$ this level was not settled within physics itself. For $k=3$, Montanari, Parisi and Ricci-Tersenghi~\cite{MPRT} found that the one-step solution is unstable at zero energy for densities below about $4.153$, and Mertens, M\'ezard and Zecchina~\cite{MMZ} supported its validity at the threshold by a local stability computation. The full M\'ezard--Parisi (MP) formula allows arbitrarily many levels. For $k$-SAT it is described by Mertens, M\'ezard and Zecchina~\cite{MMZ} and by Panchenko~\cite{P}. In \cref{sec:mp} we define these predictions for a mathematical reader and prove that extra levels cannot move the threshold. Let $\widehat\PHI_k(n,m)$ be the formula with $m$ clauses whose $km$ signed positions are independent and uniform, so that a variable may repeat within a clause. Write $e(\alpha)$ for the limit of $\E V(\widehat\PHI_k(n,N))/n$, where $N\sim\Poi(\alpha n)$ is independent of the clauses, and $M_k(\alpha)$, $M_k^{1}(\alpha)$ for the full and one-step zero-temperature MP formulas in the convention of Panchenko~\cite{P}.

\begin{theorem}[One level suffices to locate the threshold]\label{thm:mp}
For every $k\ge3$,
\begin{align*}
 -e(\alpha)&=M_k(\alpha)=M_k^1(\alpha)=0&&\text{for }0\le\alpha\le\asp(k),\\
 -e(\alpha)&\le M_k(\alpha)\le M^1_k(\alpha)<0&&\text{for }\alpha>\asp(k).
\end{align*}
\end{theorem}

Together with \cref{thm:main} this gives
\[
 \boxed{\ \alpha_{\mathrm{SAT}}(k)=\asp(k)=\alpha_{\mathrm{1RSB}}(k)=\alpha_{\mathrm{MP}}(k)\ }
\]
for every $k\ge3$. Here $\alpha_{\rm 1RSB}$ and $\alpha_{\rm MP}$ are the infima of the densities at which the respective MP energies are negative. The proof recovers the characterization of the threshold due to Panchenko~\cite{P} by a different route. It also answers the question of Panchenko~\cite[Section~3]{P} whether the one-step and full variational thresholds agree for every $k\ge3$. Above the threshold our derivation establishes neither the full energy formula $-e=M_k$ nor the equality $M_k=M_k^1$. \Cref{app:interp} gives an exact criterion for $-e=M_k$, and the identity itself is the zero-temperature MP theorem of Panchenko~\cite[Theorem~2.2]{P}, which we do not use.

\subsection{Computing the constant}\label{sec:compute}
\Cref{thm:main} gives $\alpha_{\rm SAT}(3)$ within the explicit error in the theorem. More generally, since $\alpha_{\rm SAT}(k)=\asp(k)$, the algorithm of our earlier paper~\cite[Theorem~4]{AV} computes the threshold for every $k$ to any precision. For all integers $k\ge3$ and $b\ge2$ it returns a rational $\ell$ with $\ell<\alpha_{\rm SAT}(k)<\ell+10^{-b}$ using $O\big(b^4[1+\log^2(2+b)/(k2^k)]+k\log^2k\big)$ bit operations, together with a certificate that can be checked in $O(b^3\log^2(2+b)+k\log^2k)$ bit operations. For every $k\ge3$ the running time is therefore $O(b^5+k\log^2k)$, with an absolute constant. The digits of $\alpha_{\rm SAT}(3)$ in the abstract come from \cref{thm:main}.

OpenAI~\cite[Theorem~1.1 and Lemma~2.1]{OAI3} proved that $\alpha_{\rm SAT}(3)$ is a computable real: a single algorithm, on input $r$, returns a rational number within $2^{-r}$ of it, by searching for certified lower and upper bounds until they are close enough. As noted in \cref{sec:question}, that work does not evaluate the constant or identify it with the physics prediction, and it gives no bound on the running time. We quantify the size of the instances required by its particular finite-size lower bound.

The lower bounds come from a relaxed model in which clauses arrive at rate one, with independent uniform variable indices and independent fair signs. Let $T_n$ be the first time at which the formula on $n$ variables is unsatisfiable, and put $f_n=\E\min\{T_n,20n\}$. OpenAI~\cite[Proposition~4.3 and Theorem~4.4]{OAI3} proved that
\[
 \alpha_{\rm SAT}(3)\ \ge\ \frac{f_n}n-2^{67}n^{-1/6},
\]
and the lower bounds that their algorithm~\cite[Proposition~4.5]{OAI3} produces are rational approximations of the right side. Since $f_n\le20n$, a lower bound above $4$ needs $2^{67}n^{-1/6}<16$, that is, $n>2^{378}$. The first-moment argument of \cref{sec:question} gives more. A fixed assignment survives each arrival with probability $7/8$, even when a variable is repeated in a clause, so the formula at time $t$ is satisfiable with probability at most $2^ne^{-t/8}$, and
\[
 f_n\le\int_0^\infty\min\{1,2^ne^{-t/8}\}\,\dd t=8n\log2+8 .
\]
For $n>2^{378}$ this gives $f_n/n<5.5452$. Using this estimate, even the lower bound $4$, which is needed to certify the first digit, requires $n>(2^{67}/1.5452)^6>7.5\cdot10^{119}$, and a certified lower bound of $4.25$ requires
\[
 n>\Big(\frac{2^{67}}{5.5452-4.25}\Big)^6>2.18\cdot10^{120}.
\]
Making the correction $2^{67}n^{-1/6}$ smaller than $\eps$ requires $n>2^{402}\eps^{-6}\approx1.03\cdot10^{121}\eps^{-6}$, so each further decimal digit multiplies the size by $10^6$. This calculation concerns the explicit correction alone. It gives no rate for the convergence of $f_n/n$ and no lower bound for other algorithms. To evaluate $f_n$, that algorithm enumerates the $(8n^3)^m$ ordered clause lists and the $2^n$ assignments for every clause count $m$ kept in a truncated Poisson sum. So certifying the first digit takes more than $2^{7.5\cdot10^{119}}>2^{10^{100}}$ operations. The upper bounds come from finite hierarchical trials, whose existence OpenAI~\cite[Theorem~8.4]{OAI3} proved by compactness, with no bound on their size.

For the precision claimed in \cref{thm:main} we use a finite certificate consisting of a trial law with $64$ atoms, $19$ intervals of a one-dimensional information coordinate, and the associated quadratures (\cref{app:three-law,app:three-ends,app:three-middle}). Given the stored trial law, the checks in \texttt{three/verify.py} ran in $184$ seconds on one Apple silicon computer in the recorded run. This time excludes constructing the trial and proving the analytic reductions.

\subsection{The plan}\label{sec:plan}
The paper follows the order in which one would discover the answer.

\begin{itemize}[leftmargin=*,itemsep=2pt]
\item \textbf{The problem.} This section, and a proof outline in \cref{sec:sketch}.
\item \textbf{Warning propagation} (\cref{sec:wp}). We define the requests and warnings of \cref{sec:meaning} precisely, and explain how a fixed point can lead to an assignment that satisfies almost all clauses.
\item \textbf{Counting fixed points} (\cref{sec:count,sec:tree,sec:quotient}). We count message assignments in the configuration model with elementary entropy calculations, evaluate the count on a tree, and optimize. The optimum produces the quotient $R_k$.
\item \textbf{Discovering survey propagation} (\cref{sec:discover}). Every minimizing intensity is generated by a solution of the SP equations with zero complexity. The analysis of the SP iteration in our earlier paper~\cite{AV} selects the relevant solution and gives the density $\asp$.
\item \textbf{Proving the prediction} (\cref{sec:criterion,sec:tree-messages,sec:entropy,sec:plant,sec:onebit,sec:fixed,sec:spectral,sec:verify}). We construct a random formula together with its messages, show that the variables left free can satisfy almost all remaining clauses, and show that hiding the messages yields a law close enough to the uniform one. This is the heart of the proof. Its output is a single estimate: along a sequence with $m/n\to\asp$, a uniformly random formula with independent positions is nearly satisfiable with probability at least $e^{-o(n)}$.
\item \textbf{Establishing the threshold} (\cref{sec:crossing,sec:below,sec:above,sec:proof-main}). From that estimate we deduce sublinear violations at $\asp$, exact satisfiability below $\asp$ and linear violations above it.
\item \textbf{M\'ezard--Parisi} (\cref{sec:mp}). Only here do we introduce general hierarchies of random fields, and deduce \cref{thm:mp}. \Cref{app:interp} proves the interpolation inequality for arbitrary hierarchies directly, with an exact remainder.
\end{itemize}

Three results are logically distinct, and \cref{sec:proof-main} combines them.
\begin{enumerate}[label=(\roman*),leftmargin=*]
\item Every admissible nonzero intensity $\omega$ gives $e(\alpha)>0$ for every $\alpha>R_k(\omega)$, by a one-level interpolation (\cref{sec:above}). This uses neither attainment nor the selected solution.
\item The selected solution is a witness: $R_k(\Omega_{\asp}(\mu))=\asp$, so $\avar\le\asp$.
\item The planted matching and the two local conditions give $e(\asp)=0$ (\cref{thm:central,prop:zero-energy}). By (i), no quotient is smaller than $\asp$. This proves attainment and $\avar=\asp$ without uniqueness.
\end{enumerate}
The deletion argument of \cref{sec:below} is needed only for exact satisfiability below the crossing. The general argument can therefore be checked independently of the numerical certificate for $k=3$.

\begin{figure}[t]
\centering
\begin{tikzpicture}[
  box/.style={draw,rounded corners=2pt,align=center,font=\small,inner sep=4pt,text width=#1},
  box/.default=4.6cm,
  side/.style={draw,dashed,rounded corners=2pt,align=center,font=\footnotesize,inner sep=3pt,text width=3.1cm},
  arr/.style={-{Stealth[length=2mm]},thick},
  darr/.style={-{Stealth[length=2mm]},dashed}]
\node[box] (wp) {\textbf{\S\ref{sec:wp}} Warning propagation:\\ messages and consistency};
\node[box,below=4mm of wp] (count) {\textbf{\S\S\ref{sec:count}--\ref{sec:quotient}} Count fixed points\\ Relax the constraints\\ Obtain the quotient $R_k$};
\node[box,below=4mm of count] (sp) {\textbf{\S\ref{sec:discover}} At a minimum\\ SP equations and\\ zero complexity};
\node[box,below=4mm of sp] (heart) {\textbf{\S\S\ref{sec:criterion}--\ref{sec:verify}} Independent positions\\ For some sequence\\ \mbox{$m/n\to\asp$, $\eps_n\downarrow0$}\\ \mbox{$V(\widehat\PHI_k(n,m))\le\eps_n n$}\\ \mbox{with probability $\ge e^{-o(n)}$}};
\node[box,below=4mm of heart] (thr) {\textbf{\S\S\ref{sec:crossing}--\ref{sec:proof-main}} Proper clauses\\ With high probability\\ \mbox{$V_n(\alpha)=0$ below $\asp$}\\ \mbox{$V_n(\alpha)=o(n)$ at $\asp$}\\ \mbox{$V_n(\alpha)\ge\delta n$ above $\asp$}};
\node[box,below=4mm of thr] (mp) {\textbf{\S\ref{sec:mp}} M\'ezard--Parisi:\\ one level locates the threshold};
\node[side,left=6mm of sp] (av) {Our earlier paper~\cite{AV}:\\ SP iteration,\\ selected solution,\\ moment bounds};
\node[side,right=6mm of heart] (num) {Appendices C--H\\ Two local\\ inequalities checked by computer};
\node[side,right=6mm of thr] (int) {One-level\\ interpolation bound\\ (\cref{sec:above})};
\draw[arr] (wp) -- (count);
\draw[arr] (count) -- (sp);
\draw[arr] (sp) -- (heart);
\draw[arr] (heart) -- (thr);
\draw[arr] (thr) -- (mp);
\draw[darr] (av) -- (sp);
\draw[darr] (av.south) |- (heart.west);
\draw[darr] (num) -- (heart);
\draw[darr] (int) -- (thr);
\draw[darr] (int.south) |- (mp.east);
\end{tikzpicture}
\caption{The logical structure of the paper. Solid arrows follow the narrative. The dashed arrows show where we use the results of our earlier paper~\cite{AV} on the SP iteration, the computer-assisted inequalities, and the interpolation bound of \cref{sec:above}, which \cref{app:interp} extends to general hierarchies.}
\label{fig:roadmap}
\end{figure}
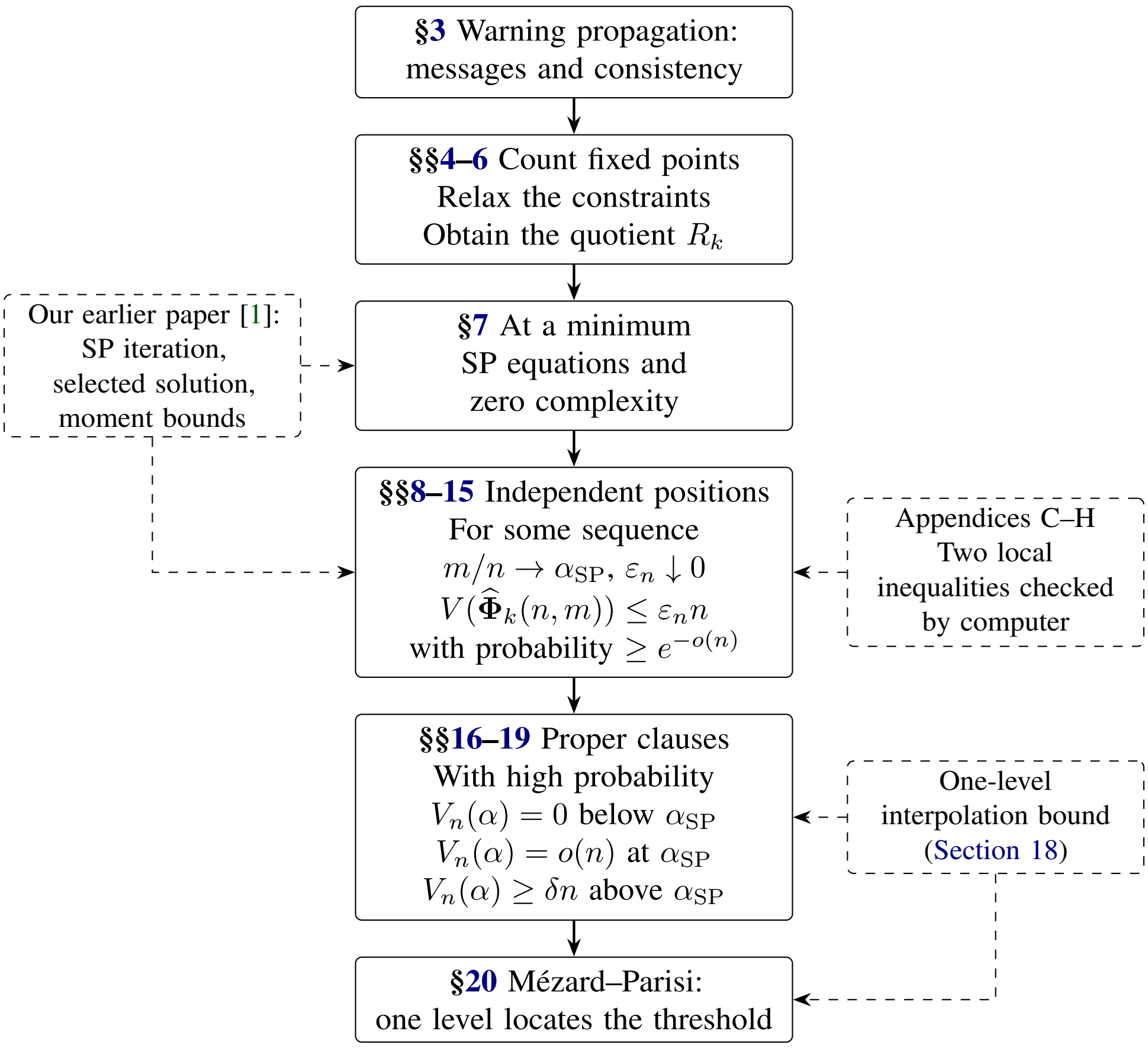

\Cref{fig:roadmap} shows how the sections depend on each other. The inequalities that the computer verifies are isolated in \cref{sec:verify} and proved in the appendices.

\subsection{What we use from other papers}\label{sec:external}
From our earlier paper~\cite{AV} we use the convergence of the survey propagation iteration and the location of its zero, which is Theorem~2 there, together with quantitative bounds on the selected solution near the threshold (\cref{sec:selection,sec:verify}). We also use the convexity calculation of Lemmas~7 and~8 there, which we reprove in the generality we need. We do \emph{not} use the upper bound on the threshold proved there as Theorem~1. It follows here from a short interpolation argument in the tradition of Franz and Leone~\cite{FL} and Panchenko and Talagrand~\cite{PT}, applied to a randomly thinned survey (\cref{sec:above}).

We do not use any threshold theorem. Exact satisfiability below $\asp$ follows from a deletion argument (\cref{sec:below}). We give a short version of the proof of Panchenko~\cite[Sections~5--6]{P}. It combines the replacement of short clauses by full ones developed by Carenini~\cite[Theorem~4.3 and Lemma~6.1]{Carenini145}, in the partial-assignment form given by Panchenko~\cite[Lemma~6.3]{P}, with the split of the incident clauses by sign from the proof of the deletion estimate of OpenAI~\cite[Lemma~4.1]{OAI3} for $3$-SAT. Compare also the Poisson interpolation of Carenini~\cite[Lemma~2.1 and equation~(2.9)]{Carenini}. From Panchenko~\cite{P} we also take the definition of the MP functional in \cref{sec:mp}.

The argument does not need a correspondence between message assignments and clusters of solutions, and it gives no formula for the number of clusters of each size.

\subsection{Conventions}\label{sec:conventions}
Entropy $H$, mutual information $I$ and relative entropy $\KL$ are in nats. Total variation distance is half the $L^1$ distance. We write $L(t)=-\log(1-t)$ and $\Lambda(t)=t\log t$ with $\Lambda(0)=0$. An intensity $\omega$ is a finite measure on $(0,1)$ with $\int L\,\dd\omega<\infty$. It is nonzero whenever a quotient is formed. The density is always $\alpha$. At a variable the expected number of clauses of each sign is $\la=k\alpha/2$. \Cref{tab:notation} collects the symbols used throughout.

\begin{table}[ht]
\centering\small
\renewcommand{\arraystretch}{1.12}
\begin{tabular}{@{}l p{9.6cm}@{}}
\toprule
Symbol & Meaning\\ \midrule
$k,\ d=k-1,\ \gamma=k/d$ & clause length, number of \emph{other} literals in a clause, exponent in $B_\gamma$\\
$\alpha,\ \la=k\alpha/2$ & clause density; mean number of clauses of one sign at a variable\\
$\sW,\ \sR,\ \sN$ & states of an occurrence: \textbf{w}arning (variable to clause), \textbf{r}equest (clause to variable), \textbf{n}either (\cref{sec:wp})\\
$x,\ p$ & survey of a literal (probability it is forced false); request probability $p=\prod_{j\le d}x_j$ of a clause\\
$A,B;\ \Zv,\Zc,\Ze$ & no-request probabilities on the two signs; consistency probabilities at a variable, clause, edge\\
$(u,w,F)$ & probabilities that a variable is forced false, forced true, free\\
$\omega,\ S,\ B_\gamma,\ R_k$ & intensity, site cost, clause sum and quotient of \eqref{eq:quotient-intro}\\
$T_\alpha,\ \Gamma_\alpha,\ \Sigma_\alpha$ & SP update, trial score, complexity (\cref{sec:discover})\\
$\mu,\ b_i$ & selected survey law at $\asp$; its moments $b_i=\E x^i$\\
$X,\ Q,\ \cF$ & posterior survey, calibrated law of $(x,X)$, information functional (\cref{sec:criterion})\\
$\cT$ & posterior update (\cref{sec:fixed})\\
$V(\varphi)$ & least number of clauses of a formula $\varphi$ violated by an assignment\\
$\PHI_k(n,m),\ \widehat\PHI_k(n,m)$ & $m$ independent clauses: proper, or with $km$ independent signed positions\\
$e_n(\alpha),\ e(\alpha)$ & $\E V(\widehat\PHI_k(n,N))/n$ with $N\sim\Poi(\alpha n)$, and its limit\\
\bottomrule
\end{tabular}
\caption{Frequently used notation.}\label{tab:notation}
\end{table}
\section{Outline of the proof}\label{sec:sketch}
This section is a heuristic tour of the argument. Nothing here is used later.

\smallskip\noindent\textbf{Messages.} Put two bits on every occurrence of a variable in a clause. The variable's bit says that another occurrence requests the opposite sign. The clause's bit says that all its \emph{other} literals are forced false, so the clause requests this one to be true. A fixed point of warning propagation is a choice of bits that reproduces itself under these two rules, with no variable receiving requests of both signs. Setting every bit to zero is always a fixed point, even for an unsatisfiable formula. So the mere existence of fixed points says nothing about satisfiability.

\smallskip\noindent\textbf{Counting.} Instead we \emph{count} fixed points with prescribed local statistics in the configuration model. The exponential growth rate of the expected count is a difference of entropies. On a tree we can parametrize the statistics by the probability $x$ that a literal sends a warning, called a \emph{survey}. A clause requests its last literal with probability $p=x_1\cdots x_d$. The growth rate becomes the expectation of a few logarithms of consistency probabilities such as $A+B-AB$. We then let the request probabilities vary freely and optimize the rest exactly. The resulting candidate for the rate is $\alpha^{-1/d}$ times an explicit expression minus $S(\omega)$, and it changes sign at the density $R_k(\omega)$ of \eqref{eq:quotient-intro}.

\smallskip\noindent\textbf{Discovering survey propagation.} At a minimizer of $R_k$ the request intensity reproduces itself under one step of the tree recursion. These are the SP equations. The optimal growth rate there is zero, which is the physicists' zero-complexity condition. In our earlier paper~\cite{AV} we identified one solution, obtained by iterating from fair coins, and its zero defines $\asp$.

\smallskip\noindent\textbf{The heart of the proof.} Along a sequence with $m/n\to\asp$ we sample a matching with messages whose finite neighbourhood statistics approach the predicted ones. The variables that receive no request are free. A pure-literal procedure on the remaining clauses satisfies all but $o(n)$ of them. It remains to forget the messages. To illustrate the comparison, take a complete matching with one fixed profile. Let $P$ and $U$ be the planted and uniform laws of this matching. Counting and planting then give
\[
 \KL(P\Vert U)=\E_P\log N-\log\E_U N ,
\]
where $N$ counts compatible assignments with that profile. The identity concerns the matching before any additional data are forgotten. The proof uses partial matchings, a smoothed distribution of profiles and an independent completion. If $\KL(P\Vert U)=o(n)$, every event of probability close to one under $P$ has probability at least $e^{-o(n)}$ under $U$. We bound the relative entropy by adding one vertex or one edge at a time. Each addition costs the information that the rest of the graph reveals about the new messages. After many reductions the comparison becomes one inequality, $\cF(Q)\le0$, between the cost of revealing information at a variable and at a clause. Here $Q$ ranges over all joint laws of a survey $x$ and a posterior $X$ with $\E[X\mid x]=x$. At the crossing both extremes, revealing nothing ($X=x$) and revealing everything ($X\in\{0,1\}$), give exactly zero. A full posterior update strictly increases $\cF$ unless $Q$ is stationary, so only stationary laws must be checked. The appendices combine analytic estimates with finite checks to bound the score at every such law.

\smallskip\noindent\textbf{The threshold.} Along the sequence with $m/n\to\asp$ a uniformly random formula with independent positions is nearly satisfiable with probability at least $e^{-o(n)}$. Concentration and subadditivity upgrade this to $o(n)$ expected violations at $\asp$, for all $n$ and not only along the sequence, and hence at every smaller density. A deletion argument turns a vanishing fraction of violations into exact satisfiability at every strictly smaller density. Above $\asp$, an interpolation bound applied to a randomly thinned copy of the selected survey gives a linear number of violations.

\smallskip\noindent\textbf{M\'ezard--Parisi.} The same interpolation works for arbitrary hierarchies of random fields, with an exact nonnegative remainder. Every negative MP trial therefore forces linear violations, so none exists up to $\asp$, while the thinned survey is a negative one-level trial above $\asp$.

\section{Warnings, requests and their fixed points}\label{sec:wp}
\subsection{Two bits per occurrence}
An \emph{occurrence} is a signed position in a clause. We attach two bits to every occurrence of a variable $v$ in a clause $c$. If a variable occurs more than once, all exclusions in the rules below refer to the individual position.

\begin{itemize}[leftmargin=*]
\item The \emph{warning} $v\to c$ equals one if some other occurrence of $v$ requests the opposite literal to be true. In that case the literal of $v$ in $c$ is \emph{forced false} by the incoming requests.
\item The \emph{request} $c\to v$ equals one if every other literal of $c$ is forced false, that is, if all $d=k-1$ other warnings into $c$ equal one. The request asks this literal to satisfy $c$.
\end{itemize}

Here \emph{forced} describes the current messages. For example, take $(a\vee\neg b\vee\neg c)$ and its two cyclic shifts. Requests at the positive positions and warnings at the negative positions, with all other bits zero, obey the rules. They request all three variables to be true, although both $000$ and $111$ satisfy the formula.

A \emph{fixed point of warning propagation} is an assignment of both bits on every occurrence that satisfies these two rules simultaneously. We count only fixed points \emph{without conflicts}: no variable receives requests of both signs. Two features deserve emphasis.

First, setting every bit to zero is always a fixed point. It is consistent with any formula, satisfiable or not. Existence of fixed points therefore proves nothing, and the useful object will be the \emph{number} of fixed points with given statistics.

Second, on an occurrence the two bits are never both one in a conflict-free fixed point. If $v\to c$ and $c\to v$ both equal one, then $v$ receives a request for the literal in $c$ and, at another occurrence, a request for its negation.

\subsection{Three states}
Since at most one bit is on, each occurrence is in one of three \emph{states}:
\begin{center}
$\sW$: the variable \textbf{w}arns the clause;\qquad
$\sR$: the clause \textbf{r}equests the literal;\qquad
$\sN$: \textbf{n}either bit is on.
\end{center}
The two rules become constraints on the tuple of states around each vertex.

\begin{description}[leftmargin=2em,font=\normalfont\itshape]
\item[At a clause.] Either exactly $d$ occurrences are $\sW$ and the remaining one is $\sR$, or at most $d-1$ occurrences are $\sW$ and all others are $\sN$. (All $k$ occurrences in state $\sW$ would mean a violated clause together with a conflict.)
\item[At a variable.] Either all occurrences are $\sN$, or there is a nonempty set of $\sR$'s, all of one sign, every occurrence of the opposite sign is $\sW$, and the remaining occurrences are $\sN$.
\end{description}

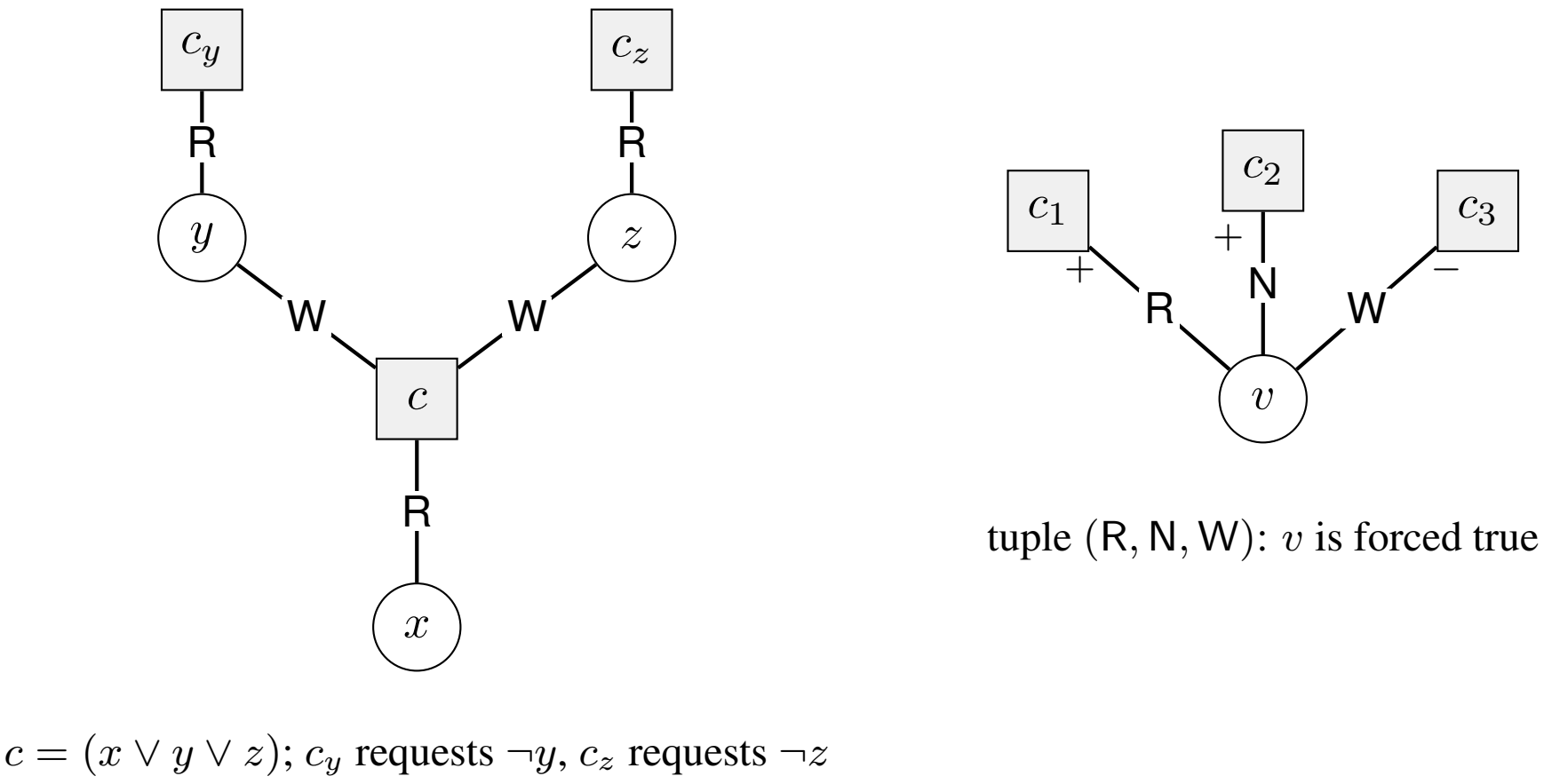
\begin{figure}[t]
\centering
\begin{tikzpicture}[
  var/.style={circle,draw,minimum size=6.5mm,inner sep=0pt,font=\small},
  cl/.style={rectangle,draw,minimum size=6mm,inner sep=0pt,font=\small,fill=black!6},
  lab/.style={font=\footnotesize\sffamily,fill=white,inner sep=1pt},
  every edge/.style={draw,thick}]
% left panel: a clause asking for help
\node[cl] (c) at (0,0) {$c$};
\node[var] (x) at (0,-1.7) {$x$};
\node[var] (y) at (-1.6,1.2) {$y$};
\node[var] (z) at (1.6,1.2) {$z$};
\node[cl] (cy) at (-1.6,2.6) {$c_y$};
\node[cl] (cz) at (1.6,2.6) {$c_z$};
\draw[thick] (c) -- node[lab]{R} (x);
\draw[thick] (c) -- node[lab]{W} (y);
\draw[thick] (c) -- node[lab]{W} (z);
\draw[thick] (y) -- node[lab]{R} (cy);
\draw[thick] (z) -- node[lab]{R} (cz);
\node[font=\footnotesize,align=center] at (0,-2.65) {$c=(x\vee y\vee z)$; $c_y$ requests $\neg y$, $c_z$ requests $\neg z$};
% right panel: a variable
\begin{scope}[xshift=6.3cm]
\node[var] (v) at (0,0) {$v$};
\node[cl] (a1) at (-1.6,1.4) {$c_1$};
\node[cl] (a2) at (0,1.7) {$c_2$};
\node[cl] (a3) at (1.6,1.4) {$c_3$};
\draw[thick] (v) -- node[lab]{R} node[pos=.82,left,font=\scriptsize]{$+$} (a1);
\draw[thick] (v) -- node[lab]{N} node[pos=.82,left,font=\scriptsize]{$+$} (a2);
\draw[thick] (v) -- node[lab]{W} node[pos=.82,right,font=\scriptsize]{$-$} (a3);
\node[font=\footnotesize,align=center] at (0,-1.05) {tuple $(\sR,\sN,\sW)$: $v$ is forced true};
\end{scope}
\end{tikzpicture}
\caption{Left: the other literals of $c$ are forced false, so $c$ requests $x$ (state $\sR$), while $y$ and $z$ warn $c$ (state $\sW$). Right: one positive request forces $v$ to be true. The other positive occurrence carries no message, and the negative occurrence is warned.}
\label{fig:wp}
\end{figure}

A variable is \emph{free} when all its occurrences are in state $\sN$. A single $\sN$ does not make a variable free. For example, a variable with two positive and one negative occurrence may carry the tuple $(\sR,\sN,\sW)$. The first clause then requests the true value, and it warns the clause containing its negative occurrence. \Cref{fig:wp} shows a small example.

\subsection{From messages to a near-satisfying assignment}\label{sec:residual-intro}
Messages are not an assignment, but they suggest one. Give every nonfree variable the value requested by its $\sR$'s. Every clause containing an $\sR$ is then satisfied, and so is every clause in which a nonfree variable has state $\sN$. Indeed, the occurrences of a nonfree variable that are not $\sW$ all have the requested sign, so their literals are true. Consequently,
\begin{quote}
\itshape a clause that is not yet satisfied contains at least two occurrences of free variables.
\end{quote}
It has at most $d-1$ warnings, and every other occurrence belongs to a free variable. The \emph{residual formula} on the free variables therefore consists of clauses of length at least two. Under the stability hypothesis for the selected tree, \cref{sec:residual} shows that repeated pure-literal elimination leaves a vanishing fraction of clauses at risk. We transfer this conclusion to the planted model in \cref{sec:plant}.

So control of the residual formula can turn a fixed point into a certificate of near satisfiability. We first count fixed points with prescribed local statistics.

\section{Counting message assignments in the configuration model}\label{sec:count}
We now count warning propagation fixed points. The count will be an expectation over a random formula, computed exactly by elementary combinatorics, and its exponential growth rate will be a difference of entropies.

\subsection{Public types and hidden states}
It is convenient to build formulas by matching. Give each variable one \emph{socket} per occurrence and each clause $k$ sockets, one per literal. A formula is a perfect matching between variable sockets and clause sockets, together with the signs at the variable sockets. Choosing the matching uniformly at random gives the \emph{configuration model}.

We allow ourselves to prescribe local information in advance. Fix finitely many \emph{classes} $a$ of variables and of clauses. A class specifies the ordered list of \emph{socket types} $i$ of its members and, at a variable, the signs. A matching must pair sockets of the same type. Types and classes are \emph{public}: they will remain visible after the messages are hidden. They may encode neighbourhood information on both sides of an edge, a freedom we exploit in \cref{sec:plant}.

The messages are \emph{hidden}. A message assignment gives every socket one of the three states $\sW,\sR,\sN$ of \cref{sec:wp}, and we prescribe their frequencies. In class $a$, a fraction $\beta_a(s)$ of the members carries the ordered tuple of states $s$, where $s$ ranges over the tuples allowed by the rules of \cref{sec:wp}. On every socket type $i$, both sides must then induce the same frequencies $\rho_i$ of the three states, since an edge has one state seen from both ends.

\begin{example}
Within the class of variables with $i$ positive and $j$ negative occurrences in a given order, we may prescribe the entire law of the tuple of states. This also fixes how many variables of the class are forced true, forced false or free.
\end{example}

\subsection{The first moment}
Take $n d_a$ vertices of class $a$, and $n e_i$ sockets of type $i$ on each side, and assume all these numbers and $n d_a\beta_a(s)$ are integers. Count the message assignments with the prescribed frequencies that are consistent with a matching.

\begin{lemma}\label{lem:first-moment}
In a uniform type-respecting matching, the expected number of message assignments with the prescribed frequencies is
\[
 \prod_a\frac{(n d_a)!}{\prod_s(n d_a\beta_a(s))!}\
 \prod_i\frac{\prod_{t\in\{\sW,\sR,\sN\}}(n e_i\rho_i(t))!}{(n e_i)!}.
\]
For fixed classes and convergent proportions, its logarithm divided by $n$ tends to
\begin{equation}\label{eq:countorigin}
 \sum_ad_aH(\beta_a)-\sum_ie_iH(\rho_i)
 =\E H(\beta_{\rm v})+\alpha\,\E H(\beta_{\rm c})-k\alpha\,\E H(\rho).
\end{equation}
\end{lemma}

The three expectations on the right sample a uniform variable, a uniform clause and a uniform occurrence. Their weights reflect that there are $\alpha$ clauses and $k\alpha$ occurrences per variable.

\begin{proof}
By linearity, the expectation is the number of ways to place the tuples on the vertices times the probability that a fixed placement is consistent with the random matching. The first product counts the placements: in class $a$ we choose which vertices carry which tuple, a multinomial coefficient. A placement colours the type-$i$ sockets on each side with the three states, in the same numbers $n e_i\rho_i(t)$ on both sides. A uniform bijection between the two sides of type $i$ respects the colours with probability $\prod_t(n e_i\rho_i(t))!/(n e_i)!$, because exactly that many of the $(n e_i)!$ bijections map each colour class onto its counterpart. Types are matched independently. After taking logarithms, Stirling's formula turns the multinomial coefficients into $n d_aH(\beta_a)+o(n)$ and the colour factor into $-n e_iH(\rho_i)+o(n)$.
\end{proof}

\subsection{Counting is planting}\label{sec:count-plant}
There is a second way to read the same calculation, which will be the starting point of the lower bound. For a matching $G$ let $N(G)$ be its number of admissible message assignments with the prescribed frequencies. Let $U$ be the uniform type-respecting matching. Let $P$ be the law of $G$ in the following \emph{planted} construction: first place the tuples uniformly at random on the vertices with the prescribed counts, then match sockets uniformly within each type \emph{and state}, and finally erase all messages.

\begin{lemma}\label{lem:sizebias}
For every matching $G$,
\begin{equation}\label{eq:sizebias}
 \frac{P(G)}{U(G)}=\frac{N(G)}{\E_UN(G)},\qquad\text{hence}\qquad
 \KL(P\Vert U)=\E_P\log N(G)-\log\E_UN(G).
\end{equation}
\end{lemma}

\begin{proof}
In the planted construction, every pair of a placement and a compatible matching has the same probability, since the placement is uniform and the matching is uniform given the placement among a number of choices that depends only on the counts. Hence $P(G)$ is a constant multiple of $N(G)$. The uniform law gives every matching the same probability, so $P(G)/U(G)$ is a constant multiple of $N(G)$. The constant is fixed by $\E_U[P/U]=1$. The formula for the relative entropy follows by taking $\E_P\log$.
\end{proof}

The first moment computes $\log\E_U N$ in \eqref{eq:sizebias}. The planted assignment itself is included in $N$. If $\E_P\log N=o(n)$, the relative entropy per variable equals the \emph{negative} of the first-moment exponent up to $o(1)$. In \cref{sec:entropy} we bound the relative entropy by revealing a few messages and removing one vertex or edge at a time.

\section{The count on a tree}\label{sec:tree}
Locally a sparse random formula looks like a tree. On a tree, message frequencies can be described by a few probabilities, and the entropy \eqref{eq:countorigin} becomes a sum of logarithms.

\subsection{Surveys}
\begin{figure}[t]
\centering
\begin{tikzpicture}[
  var/.style={circle,draw,minimum size=6.5mm,inner sep=0pt,font=\small},
  cl/.style={rectangle,draw,minimum size=5.5mm,inner sep=0pt,font=\small,fill=black!6}]
% the cut edge
\node[cl] (c) at (0,1.4) {$c$};
\node[var] (v) at (0,0) {$v$};
\draw[very thick] (c) -- (v);
\draw[red!70!black,thick,dashed] (-0.6,0.7) -- (0.6,0.7);
\node[font=\scriptsize,red!70!black,anchor=west] at (0.65,0.7) {cut};
% clause side: d other literals with subtrees above
\foreach \x/\lab/\nm in {-1.1/x_1/ta,1.1/x_d/tb} {
  \node[var] (\nm) at (\x,2.7) {};
  \draw (c) -- (\nm);
  \draw[dashed] ($(\nm)+(0,0.33)$) -- ++(-0.45,0.85) -- ++(0.9,0) -- cycle;
  \node[font=\scriptsize] at ($(\nm)+(0.55,-0.1)$) {$\lab$};
}
\node[font=\small] at (0,2.7) {$\cdots$};
% variable side: clauses of both signs with subtrees below
\foreach \x/\nm in {-2.0/ba,-1.0/bb,1.0/bc,2.0/bd} {
  \node[cl] (\nm) at (\x,-1.3) {};
  \draw (v) -- (\nm);
  \draw[dashed] ($(\nm)+(0,-0.3)$) -- ++(-0.4,-0.8) -- ++(0.8,0) -- cycle;
}
\draw[decorate,decoration={brace,amplitude=4pt,mirror}] (-2.45,-2.55) -- (-0.55,-2.55)
  node[midway,below=4pt,font=\scriptsize,align=center]{same sign as $c$\\ $A=\prod(1-p_i)$};
\draw[decorate,decoration={brace,amplitude=4pt,mirror}] (0.55,-2.55) -- (2.45,-2.55)
  node[midway,below=4pt,font=\scriptsize,align=center]{opposite sign\\ $B=\prod(1-p_i)$};
% annotations
\node[align=left,font=\small,anchor=west] at (3.0,2.2) {clause side: $(1-p,\ p,\ 1-p)$,\\ \quad $p=x_1\cdots x_d$};
\node[align=left,font=\small,anchor=west] at (3.0,0.7) {edge: $\dfrac{(x(1-p),\,(1-x)p,\,(1-x)(1-p))}{1-xp}$};
\node[align=left,font=\small,anchor=west] at (3.0,-0.8) {variable side: $(x,\ 1-x,\ 1-x)$,\\ \quad $x=A(1-B)/(A+B-AB)$};
\end{tikzpicture}
\caption{Cutting a tree at one occurrence. Each side sends one number: the clause side a request probability $p$, the variable side a survey $x$. The state of the cut edge, in the order $(\sW,\sR,\sN)$, has the displayed law. Its normalizer $1-xp$ excludes a simultaneous warning and request.}
\label{fig:tree}
\end{figure}
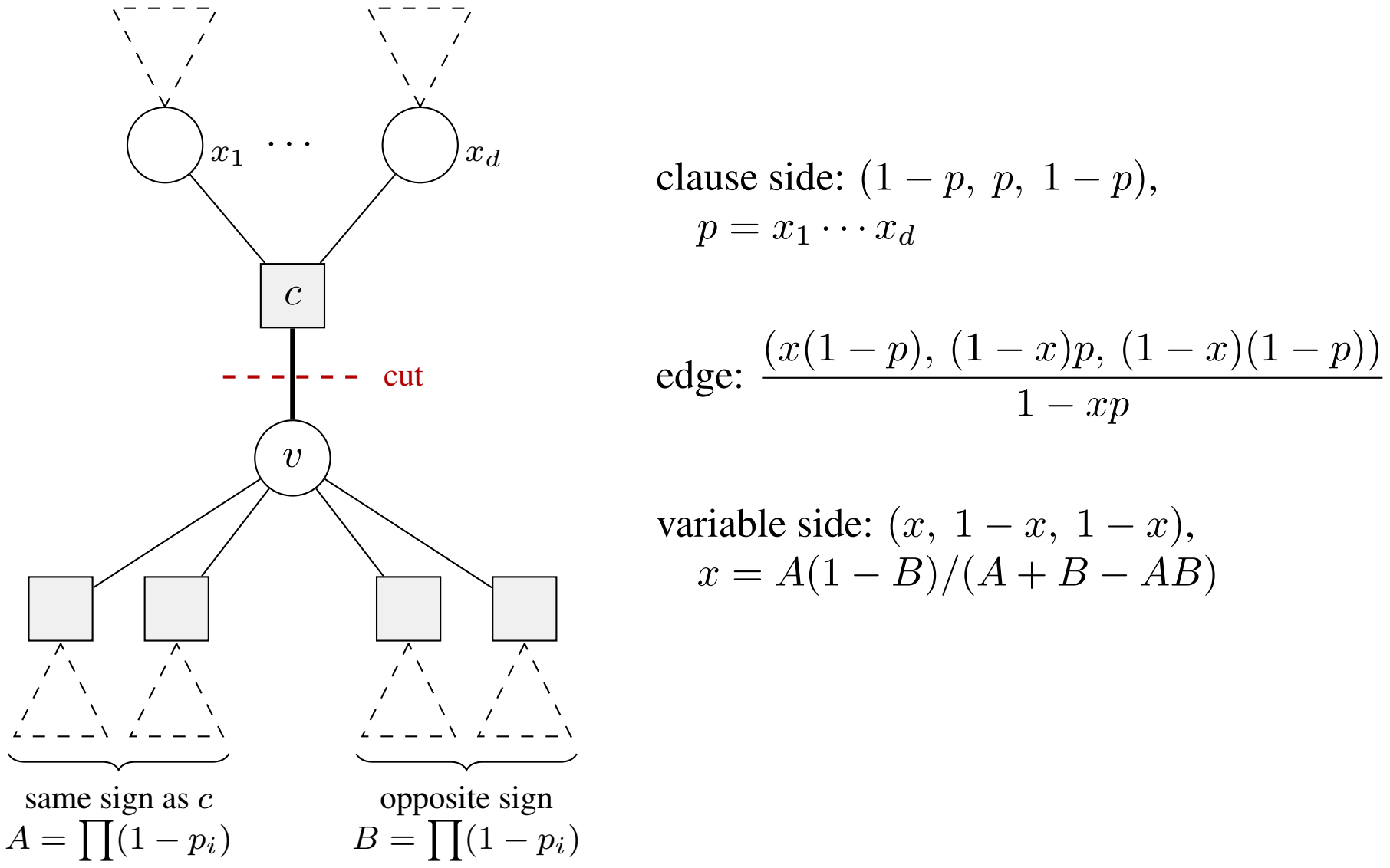

Cut a finite tree at one occurrence, separating a variable side from a clause side (\cref{fig:tree}). At every other exposed occurrence on the boundary, give the \emph{incoming} bit an independent Bernoulli weight with parameter in $[0,1)$, and leave the outgoing bit unweighted. Now sum the weights of all fixed points on each side, sorted by the state of the cut occurrence.

\begin{lemma}\label{lem:cut}
Up to a common positive factor on each side, the total weights from the variable side and from the clause side, in the state order $(\sW,\sR,\sN)$, are
\[
 (x,\,1-x,\,1-x)\qquad\text{and}\qquad(1-p,\,p,\,1-p)
\]
for some $x,p\in[0,1)$.
\end{lemma}

So the variable side cares only about its own outgoing warning, and the clause side only about its own outgoing request. The number $x$ is the probability of a warning when the parent clause is absent, and $p$ is the probability that the clause requests the literal. We call $x$ the \emph{survey} of the literal.

\begin{proof}
Induct from the boundary. No incoming bit is one with certainty, although some may be zero with certainty, for example at a leaf. By induction, at every variable the probabilities of no request on each sign are positive, so every survey is less than one, and every request probability is less than one. This suffices for gluing. Suppose the claim holds for all subtrees hanging below the cut vertex.

Clause side. Let the clause have other literals with surveys $x_1,\dots,x_d$ coming from its subtrees. By induction each subtree contributes $x_j$ or $1-x_j$ according to the warning it sends, whatever the clause sends back. The cut occurrence is in state $\sR$ exactly when all $d$ incoming warnings are on, with total weight $p=x_1\cdots x_d$. In state $\sW$ or $\sN$ the clause sends no request, and the incoming warnings must not all be on. Either way the weight is $1-p$, whether or not the cut variable warns.

Variable side. Let $A$ be the probability, under the incoming weights, that no clause below of the same sign as the cut literal sends a request, and $B$ the same for the opposite sign. By induction these subtree weights depend only on the requests they send. The cut occurrence is in state $\sW$ when some opposite clause requests and no same-sign clause does: weight $A(1-B)$. In states $\sR$ and $\sN$ the variable sends no warning, so no opposite request may arrive, while same-sign requests are allowed: weight $B$ in both cases. The weights $(A(1-B),B,B)$ are proportional to $(x,1-x,1-x)$ with
\[
 x=\frac{A(1-B)}{A+B-AB}.\qedhere
\]
\end{proof}

\subsection{The recursion}
The proof of \cref{lem:cut} is a recursion. At a clause the outgoing request probability is the product of the $d$ other surveys. At a variable, let $A$ and $B$ be the no-request probabilities on the first and second sign, the parent clause having the first sign. Then the probability of consistency, and the probabilities that the variable is forced false, forced true or free given consistency, are
\begin{equation}\label{eq:sp}
\begin{gathered}
 A=\prod_{i\text{ of first sign}}(1-p_i),\qquad B=\prod_{i\text{ of second sign}}(1-p_i),\qquad
 \Zv=A+B-AB,\\
 (u,w,F)=\frac{\big(A(1-B),\,(1-A)B,\,AB\big)}{\Zv},\qquad
 \Zc=1-\prod_{j=1}^kx_j,\qquad \Ze=1-xp .
\end{gathered}
\end{equation}
Here ``forced false'' refers to the literal of the first sign, so $u$ is the outgoing survey. The consistency probability $\Zv$ is the probability that requests do not arrive on both signs, $\Zc$ that the $k$ incoming warnings at a clause are not all on, and $\Ze$ that an edge does not carry a warning and a request at the same time. Empty products equal one, and we also write $\Zv$ when the incoming $p_i$ are given directly.

\subsection{Local laws and the entropy on a tree}
A consistent collection of local laws on the tree is obtained as follows. At a vertex, draw the incoming bits independently with probabilities $p_i$ (at a variable) or $x_j$ (at a clause), condition on an allowed tuple, and fill in the outgoing bits deterministically. The conditioning event has probability $\Zv$ or $\Zc$. At an edge, multiply the two vectors of \cref{lem:cut} componentwise and normalize. The state of an edge then has law
\begin{equation}\label{eq:edge}
 \nu(x,p)=\frac{\big(x(1-p),\,(1-x)p,\,(1-x)(1-p)\big)}{1-xp},
\end{equation}
in the order $(\sW,\sR,\sN)$. One can also see this directly: remove the edge, so that the warning and the request are independent with probabilities $x$ and $p$, and then rule out that both are on. The two vertex laws at the ends of an edge induce exactly this marginal.

\begin{lemma}\label{lem:bethe}
For any consistent collection of these local laws on the random tree with integrable log normalizers and matching incidence laws (the expected sum of the incident point masses at a random variable equals $k\alpha$ times the law at a uniform position of a random clause), the entropy \eqref{eq:countorigin} equals
\begin{equation}\label{eq:entropyorigin}
 \E\log\Zv+\alpha\,\E\log\Zc-k\alpha\,\E\log\Ze .
\end{equation}
\end{lemma}

\begin{proof}
The entropy of a local law equals its log normalizer minus the expected logarithm of the product of its incoming weights. For example, at a variable the law of the tuple is the product of the weights $p_i$ or $1-p_i$, divided by $\Zv$. At an edge, the weights are those of \cref{lem:cut}, divided by $\Ze$. Every incoming weight at a vertex reappears in the law of the corresponding edge with the same marginal. In \eqref{eq:countorigin} vertices enter with a plus sign and edges with a minus sign, and there are $k\alpha$ edges per variable and $k$ per clause. So the weight terms cancel and only the normalizers remain. Zero weights occur only on events of probability zero and are omitted. The cancellation is legitimate whenever the log normalizers are integrable, because a tuple of length $D$ has entropy at most $D\log3$. For tree-measurable probabilities the conditional entropies given increasing finite histories converge to the full-tree conditional entropies by martingale convergence and the degree bound. Apply the cancellation to the full-tree laws, using the assumed log integrability.
\end{proof}

Taking independent inputs on disjoint branches is a \emph{choice}. The count of \cref{lem:first-moment} allows arbitrary tuple laws, and we make no claim that every maximizer of \eqref{eq:countorigin} arises from such a tree. Next we go one step further and let the incoming request probabilities vary even before they agree across an edge.

\section{Optimizing the count}\label{sec:quotient}
\subsection{Relaxing the request probabilities}
Consider the random tree in which a variable has $\Poi(k\alpha)$ clauses with independent fair signs, so $\Poi(\la)$ of each sign with $\la=k\alpha/2$. The literals of clauses carry independent surveys with a common law $\xi$ on $[0,1)$. We call $\xi$ \emph{admissible} if $\E_\xi L(x)<\infty$, where $L(t)=-\log(1-t)$, and write
\[
 c_j=\E_\xi x^j,\qquad C(\xi)=\sum_{j\ge1}\frac{c_j^k}{j}.
\]
We work with the \emph{negative} of the entropy. Since $L(t)=\sum_jt^j/j$, the clause contribution to the negative of \eqref{eq:entropyorigin} is $-\alpha\E\log\Zc=\alpha\E L(x_1\cdots x_k)=\alpha C(\xi)$.

Now describe the requests arriving at a variable by a measure $\omega$ on $(0,1)$: on each sign, the request probabilities in $(0,1)$ form a Poisson list of intensity $\omega$. The variable contribution to the negative of \eqref{eq:entropyorigin} is then $-\E\log\Zv=S(\omega)$, as in \eqref{eq:AB}. The edge term pairs a survey with a request probability at a random occurrence, so $k\alpha\E L(xp)=2\int\E_\xi L(px)\,\dd\omega(p)=2\sum_j\omega_jc_j/j$. Altogether the negative of \eqref{eq:entropyorigin} becomes
\begin{equation}\label{eq:variationalfield}
 J_\alpha(\omega,c)=S(\omega)+\sum_{j\ge1}\frac{\alpha c_j^k-2\omega_jc_j}{j}.
\end{equation}
In a genuine tree, $\omega$ would be determined by $\xi$: requests are products of $d$ surveys. We now treat $\omega$ and the numbers $c_j$ as independent variables. Zero requests can fill any unused intensity, and we allow even $\norm\omega>\la$, in which case \eqref{eq:variationalfield} need not count anything. This analytic extension needs justification, which \cref{sec:discover} supplies.

\Cref{lem:first-moment} counts assignments with a fixed profile. With finitely many fixed types, summing over feasible profiles costs at most a polynomial factor over the largest expected count. Motivated by this observation, for fixed $\omega$ we maximize the putative exponent $-J_\alpha$, that is, we minimize $J_\alpha$ over all nonnegative numbers $c_j$, dropping even the requirement that they be the moments of a law. The minimization is separate in each $j$: the derivative of $\alpha c^k-2\omega_jc$ vanishes at
\[
 c=b_j:=\Big(\frac{2\omega_j}{k\alpha}\Big)^{1/d},
\]
where the minimum value is $-2\omega_jb_j\,d/k=-d(2/k)^{\gamma}\alpha^{-1/d}\omega_j^{\gamma}$, with $\gamma=k/d$. Hence
\begin{equation}\label{eq:relax}
 G_\alpha(\omega):=\min_{c\ge0}J_\alpha(\omega,c)=S(\omega)-d\Big(\frac2k\Big)^{\gamma}\alpha^{-1/d}B_\gamma(\omega).
\end{equation}
For an arbitrary nonnegative sequence, interpret $J_\alpha$ as this finite minimum plus the sum of the nonnegative coordinate excesses, allowing $+\infty$.

\subsection{The quotient}
\begin{lemma}\label{lem:SB-finite}
For a nonzero finite measure $\omega$ with $\int L\,\dd\omega<\infty$, the numbers $S(\omega)$ and $B_\gamma(\omega)$ are finite and positive. Moreover $S(\omega)$ and $\E L(u)$ are at most $\int L\,\dd\omega$, where $u$ is the survey in \eqref{eq:sp}.
\end{lemma}

\begin{proof}
Since $\Zv\ge B$, we have $-\log\Zv\le-\log B=\sum_{\text{list 2}}L(p_i)$, whose mean is $\int L\,\dd\omega$ by the Poisson formula. The same bound applies to $L(u)$ because $1-u=B/\Zv\ge B$. For the clause sum, $\omega_j\le\norm\omega$ gives $\omega_j^{\gamma}\le\norm\omega^{1/d}\omega_j$, and $\sum_j\omega_j/j=\int L\,\dd\omega$. Finally $S>0$ because with positive probability both lists are nonempty, and then $\Zv<1$.
\end{proof}

The function $\alpha\mapsto G_\alpha(\omega)$ is continuous and increasing, tends to $-\infty$ as $\alpha\downarrow0$ and to $S(\omega)>0$ as $\alpha\to\infty$. Its unique zero is
\begin{equation}\label{eq:quotient}
 R_k(\omega)=\Big[d\Big(\frac2k\Big)^{\gamma}\frac{B_\gamma(\omega)}{S(\omega)}\Big]^d,
 \qquad \avar(k)=\inf_{\omega\ne0}R_k(\omega).
\end{equation}
For $k=3$ the quotient simplifies to $R_3=\frac{32}{27}(B_{3/2}/S)^2$.

How should $R_k(\omega)$ be read? A pattern of requests described by $\omega$ costs the variables $S(\omega)$ on a logarithmic scale, the price of avoiding conflicts. The clauses can supply at most $d(2/k)^\gamma\alpha^{-1/d}B_\gamma(\omega)$ to offset it, and this capacity shrinks as the density grows. At $R_k(\omega)$ the two are equal. Above it the cost exceeds the capacity. We shall prove in \cref{sec:above} that this heuristic is a theorem in one direction: if $G_\alpha(\omega)>0$ for some $\omega$, then every assignment violates a linear number of clauses. So every $\omega$ certifies unsatisfiability above $R_k(\omega)$, and the best certificate is the infimum $\avar$. The lower bound (\cref{prop:identify}) shows that this best certificate is sharp.

\subsection{The cost of adding a request}
The key analytic property of $S$ is convexity, in the form of a tangent inequality. Write $u$ for the survey in \eqref{eq:sp} under intensity $\omega$, and $a_j=\E u^j$.

\begin{lemma}[Tangent inequality]\label{lem:tangent}
For nonzero measures $\omega,\omega'$ with finite $\int L$,
\begin{equation}\label{eq:arbtangent}
 S(\omega')\ \ge\ S(\omega)+2\sum_{j\ge1}\frac{a_j(\omega'_j-\omega_j)}{j},
\end{equation}
with strict inequality if $\omega'\ne\omega$. The linear term is the derivative of $S$ at $\omega$ in the direction $\omega'-\omega$.
\end{lemma}

This is the convexity calculation of our earlier paper~\cite[Lemmas~7 and~8]{AV}. We give a proof for arbitrary intensities.

\begin{proof}
\emph{The derivative.} Adding one entry $p$ to the first list multiplies $A$ by $1-p$, and
\[
 A(1-p)+B-A(1-p)B=\Zv-pA(1-B)=\Zv(1-pu).
\]
So the insertion raises $-\log\Zv$ by $L(pu)$, and an insertion on the second list has the same mean cost by symmetry. Along the segment $\omega_t=\omega+t(\omega'-\omega)$, differentiating the Poisson probabilities gives the derivative $2\int\E L(pu)\,\dd(\omega'-\omega)(p)=2\sum_ja_j(\omega'_j-\omega_j)/j$. The cost of an insertion is at most $L(p)$, which justifies the differentiation and the expansion of $L$.

\emph{Convexity.} It suffices to show that $S$ is convex along segments, strictly unless the segment is constant. Put $v=-\log A$ and $z=-\log B$. Then
\[
 -\log\Zv=\frac{v+z}{2}-\log\Big(2\cosh\frac{v-z}{2}\Big)+\sum_{n\ge1}\frac{(e^v+e^z)^{-n}}{n}.
\]
Indeed $A+B=e^{-(v+z)/2}\,2\cosh((v-z)/2)$ and $-\log(1-y)=\sum_ny^n/n$ with $y=AB/(A+B)=(e^v+e^z)^{-1}$.

The first term has mean $\int L\,\dd\omega$, which is linear in $\omega$. For $n\ge1$, the beta integral gives the Fourier transform of $(2\cosh(t/2))^{-n}$ at frequency $y$ as $|\GE(n/2+\ii y)|^2/\GE(n)>0$, where $\GE$ is Euler's gamma function. By Fourier inversion,
\[
 (e^v+e^z)^{-n}=e^{-n(v+z)/2}\big(2\cosh\tfrac{v-z}2\big)^{-n}
 =\frac1{2\pi}\int\frac{|\GE(n/2+\ii y)|^2}{\GE(n)}\,A^{n/2-\ii y}B^{n/2+\ii y}\,\dd y .
\]
Taking expectations over the two independent Poisson lists replaces $A^{n/2-\ii y}B^{n/2+\ii y}$ by
\[
 P_n(y)=\exp\Big(2\int\big(\Re(1-p)^{n/2+\ii y}-1\big)\,\dd\omega(p)\Big).
\]
For the middle term use $(\log\cosh(t/2))''=(2\cosh(t/2))^{-2}$ and integrate twice from zero. Up to a constant, the mean of $-\log(2\cosh\frac{v-z}2)$ is the integral of $P_0(y)-1$ against the positive Fourier density for $n=2$ divided by $y^2$. All these integrals converge absolutely after averaging, because $\log\cosh((v-z)/2)\le(v+z)/2$ and the terms with $n\ge1$ are bounded by $2^{-n}/n$.

Each $P_n(y)$ is the exponential of an affine function of $\omega$, hence convex along segments. So $S$ is convex. If $S$ were affine on a nonconstant segment, every exponent $\int(\Re(1-p)^{n/2+\ii y}-1)\,\dd\omega(p)$ would agree at the two ends, for all $n\ge1$ and all $y$, by continuity. Taking $y=0$ and $n=2j$ shows that $\int((1-p)^j-1)\,\dd\omega$ agree for all $j\ge1$. Expanding $(1-p)^j$ shows that all moments $\omega_j$, $j\ge1$, agree. These determine the finite measure $p\,\dd\omega(p)$, hence $\omega$, since $\omega$ has no atom at zero. This proves strict convexity and \eqref{eq:arbtangent}.
\end{proof}

\section{The optimality equations}\label{sec:discover}
We now ask what an optimal $\omega$ looks like. The answer is a fixed point of the tree recursion \eqref{eq:sp} with zero growth rate. These are the survey propagation equations and the zero-complexity condition of statistical physics, but here they arise as the first-order conditions of the optimization \eqref{eq:quotient}.

\subsection{Trials and scores}
Allow $\omega=0$ in the score comparison, with $S(0)=B_\gamma(0)=G_\alpha(0)=0$ and $a(0)=\delta_0$. The quotient still excludes zero. Two maps connect the two sides of \eqref{eq:variationalfield}. Given an admissible survey law $\xi$, let $\Omega_\alpha(\xi)$ denote $\la=k\alpha/2$ times the law of the product $x_1\cdots x_d$ of $d$ independent samples from $\xi$, restricted to $(0,1)$. This is the request intensity that $\xi$ generates on each sign. Conversely, given $\omega$, let $a(\omega)$ be the law of the outgoing survey $u$ in \eqref{eq:sp}, and write $a_j=\E u^j$. Put
\[
 T_\alpha\xi=a(\Omega_\alpha(\xi)),\qquad
 \Gamma_\alpha(\xi)=S(\Omega_\alpha(\xi))-d\alpha\,C(\xi).
\]
Adding an independent Poisson number of zero requests restores the full $\Poi(\la)$ counts on each sign without changing anything. So $T_\alpha$ is precisely one step of the recursion on the signed Poisson tree. The function $\Gamma_\alpha$ is the \emph{trial score} of our earlier paper~\cite{AV}.

\begin{proposition}[Exact optimization]\label{prop:var}
For every $\alpha>0$, allowing infinite suprema,
\begin{equation}\label{eq:varidentity}
 \sup_{\omega}G_\alpha(\omega)=\sup_{\xi}\Gamma_\alpha(\xi).
\end{equation}
If $\omega$ minimizes $R_k$ and $\alpha=R_k(\omega)$, then
\[
 \omega=\Omega_\alpha(a),\qquad T_\alpha a=a,\qquad \Gamma_\alpha(a)=0,\qquad a=a(\omega).
\]
The same conclusions hold at any local minimum of $R_k$ along all mixture segments, with $\alpha$ its own value.
\end{proposition}

In words: at an optimum the requests are generated by the surveys, the surveys are generated by the requests, and the score vanishes.

\begin{proof}
\emph{Trials give intensities.} At $\omega=\Omega_\alpha(\xi)$ we have $\omega_j=\la c_j^d$, so the minimizing coordinates in \eqref{eq:relax} are $b_j=c_j$, the moments of $\xi$. Hence
\[
 G_\alpha(\Omega_\alpha(\xi))=S(\Omega_\alpha(\xi))+\sum_j\frac{\alpha c_j^k-k\alpha c_j^k}{j}=\Gamma_\alpha(\xi).
\]

\emph{Intensities give better trials.} Take any $\omega$, put $a=a(\omega)$ and $\omega'=\Omega_\alpha(a)$. Using the moments of $a$ as the coordinates in \eqref{eq:variationalfield}, and then \eqref{eq:arbtangent},
\begin{equation}\label{eq:improve}
 G_\alpha(\omega)\ \le\ S(\omega)-2\sum_{j}\frac{\omega_ja_j}{j}+\alpha C(a)
 \ \le\ S(\omega')-2\sum_j\frac{\omega'_ja_j}{j}+\alpha C(a)=\Gamma_\alpha(a)=G_\alpha(\omega').
\end{equation}
The middle equality uses $2\omega'_j=k\alpha a_j^d$. The first inequality is an equality exactly when $a_j=b_j$ for all $j$, that is, $\omega_j=\la a_j^d=\omega'_j$ for all $j$, which forces $\omega=\omega'$. This proves \eqref{eq:varidentity}.

\emph{Global minimum.} If $\omega$ minimizes $R_k$ and $\alpha=R_k(\omega)$, then $G_\alpha(\omega)=0$. Since $G$ is increasing in the density, $G_\alpha(\omega')>0$ would give $R_k(\omega')<\alpha$. So $G_\alpha(\omega')\le0$, equality holds throughout \eqref{eq:improve}, and $\omega=\omega'=\Omega_\alpha(a)$. Then $T_\alpha a=a(\omega)=a$ and $\Gamma_\alpha(a)=G_\alpha(\omega)=0$.

\emph{Local minimum.} Keep $\alpha=R_k(\omega)$ fixed. A local minimum of the ratio along a segment is a local maximum of $G_\alpha$ with value zero. Along the segment from $\omega$ towards $\omega'$, the right derivative of $G_\alpha$ is
\[
 2\sum_j\frac{(a_j-b_j)(\omega'_j-\omega_j)}{j}
 =k\alpha\sum_j\frac{(a_j-b_j)(a_j^d-b_j^d)}{j}\ \ge\ 0 .
\]
Here the derivative of $S$ comes from \cref{lem:tangent}. The derivative of the clause term uses $\partial_{\omega_j}\big(d(2/k)^\gamma\alpha^{-1/d}\omega_j^\gamma\big)=2b_j$, and $\omega_j=\la b_j^d$. Termwise differentiation is justified by bounded moments and $\sum_j(\omega_j+\omega'_j)/j<\infty$. Each summand is nonnegative because $t\mapsto t^d$ is increasing. At a local maximum the derivative is at most zero, so every summand vanishes and $a_j=b_j$ for all $j$. This gives the product law, the fixed point and the zero score.
\end{proof}

This shows how the equations arise. The variable side supplies the derivative of the cost of consistency, namely the moments $a_j$ of the outgoing survey. Minimizing over the clause side turns each intensity moment into a power $b_j^d$. At an optimum these powers are the moments of a product of $d$ independent surveys. No initial survey and no numerical prediction enters the argument.

\subsection{Complexity}
When $\xi$ is a fixed point of $T_\alpha$, the probability $xp$ at a random occurrence has the law of a product of $k$ independent surveys. So $\E\log\Ze=\E\log\Zc$, and the last two terms of \eqref{eq:entropyorigin} combine:
\begin{equation}\label{eq:complexity}
 \Sigma_\alpha(\xi)=\E\log\Zv-(k-1)\alpha\,\E\log\Zc=-\Gamma_\alpha(\xi).
\end{equation}
This is the SP \emph{complexity} in the convention of Ding, Sly and Sun~\cite{DSS} and of our earlier paper~\cite{AV}: the predicted exponential growth rate of the number of fixed points with these statistics. The coefficient $k-1$ is the difference between $k$ occurrence terms and one clause term. At an optimum of \eqref{eq:quotient}, the moment equations give the SP fixed point and the defining equation of $R_k$ gives $\Sigma_\alpha=0$. So the physicists' criterion, ``the threshold is where the complexity vanishes'', is the stationarity condition of our optimization.

The trivial fixed point $\delta_0$, where no literal is ever forced, has $\Sigma_\alpha(\delta_0)=0$ at \emph{every} density. It corresponds to the all-zero message assignment of \cref{sec:wp} and carries no information. It must be excluded.

\subsection{The variational density as a first zero}
For $\omega\ne0$, $G_\alpha(\omega)\ge0$ exactly when $\alpha\ge R_k(\omega)$. With \cref{prop:var} this gives a description of $\avar$ through trials:
\begin{equation}\label{eq:firstzero}
 \avar(k)=\inf\{\alpha>0:\ \Gamma_\alpha(\xi)\ge0\ \text{for some admissible}\ \xi\ne\delta_0\}.
\end{equation}
Indeed, if $G_\alpha(\omega)\ge0$ then $\Gamma_\alpha(a(\omega))\ge0$ by \eqref{eq:improve}. The trial $a(\omega)$ is admissible by \cref{lem:SB-finite}, and nonzero because with positive probability the first list is empty and the second is not. Conversely, if $\Gamma_\alpha(\xi)\ge0$ for an admissible $\xi\ne\delta_0$, then $\Omega_\alpha(\xi)\ne0$ and $G_\alpha(\Omega_\alpha(\xi))=\Gamma_\alpha(\xi)\ge0$.

\begin{corollary}[An upper bound from any intensity]\label{cor:upper}
For every nonzero finite intensity $\omega$ with $\int L\,\dd\omega<\infty$ and every $\alpha>R_k(\omega)$ there is $c>0$ such that, with probability tending to one, every assignment violates at least $cn$ clauses.
\end{corollary}

This follows from the survey trial bound of our earlier paper~\cite[Theorem~1]{AV} via \eqref{eq:improve}. We give a short independent proof in \cref{sec:above}, once the interpolation bound is available.

Finite rational intensities on rational points suffice for the infimum in \eqref{eq:threshold}. Push $\omega$ forward by $p\mapsto 2^{-r}\lfloor 2^r p\rfloor$ and discard mass at zero. Coupling the Poisson lists gives increasing convergence of $S$ and $B_\gamma$. Then approximate the finitely many masses from below by rationals, using Poisson thinning. So the minimization has a countable, prediction-free search space.

\subsection{A numerical prediction from the quotient alone}\label{sec:unseeded}
Take $k=3$. A single atom already gives a good bound: mass $2.9553$ at $p=.3888$ gives $R_3<4.283153$. To do better, fix $t=.96$ and put masses $s_i$ at the points $1-t^i$. Starting from mass $3$ at $1-t^{13}$, we varied the masses numerically to decrease $R_3$. Only the quotient and its derivatives enter the search: no survey, recursion or physics prediction is used. The search ends at the eighteen nonzero masses in \cref{tab:lattice}, given as exact decimals. The bounds below use only these rounded masses.

\begin{table}[ht]
\centering\small
\begin{tabular}{rr@{\qquad}rr@{\qquad}rr}
\toprule
$i$&$s_i$&$i$&$s_i$&$i$&$s_i$\\\midrule
1 & 1.5285107295 & 18 & 0.3166917594 & 59 & 0.0086022641\\
2 & 0.7898329038 & 23 & 0.1380065971 & 69 & 0.0021631834\\
4 & 0.9863260298 & 29 & 0.1249260362 & 79 & 0.0011799622\\
7 & 0.8252793909 & 35 & 0.0492412061 & 91 & 0.0002061874\\
10 & 0.3321437221 & 43 & 0.0408477241 & 103 & 0.0001090459\\
13 & 0.3983393131 & 51 & 0.0100263658 & 129 & 0.0000085523\\
\bottomrule
\end{tabular}
\caption{An eighteen-atom intensity on the points $1-t^i$, $t=.96$, found without any physics input.}\label{tab:lattice}
\end{table}

On one sign, $A=t^N$ with $N=\sum_iiN_i$ and independent Poisson counts $N_i$ of means $s_i$. Differentiating the generating function $\E z^N=\exp(\sum_is_i(z^i-1))$ gives the recursion for $f_n=\Pp(N=n)$ and the formula for $S$:
\[
 f_0=e^{-\sum_is_i},\qquad nf_n=\sum_{i\le n}is_if_{n-i},\qquad
 S=-\sum_{n,m\ge0}f_nf_m\log\big(t^n+t^m-t^{n+m}\big).
\]
Truncating both indices below $1024$ loses at most $2(1-\sum_{n<1024}f_n)(-\log t)\sum_iis_i$, because the cost of a tail entry is bounded by the field on the other sign alone. For the clause sum, all atoms lie at or below $1-t^{129}$, so $\omega_j\le(1-t^{129})^{j-J}\omega_J$ for $j>J$. With $z=(1-t^{129})^{3/2}$ and $J=8192$, the omitted tail of $B_{3/2}$ is therefore at most $\sum_{j>J}\omega_J^{3/2}z^{j-J}/j\le\omega_J^{3/2}z/((J+1)(1-z))$. Interval arithmetic gives
\begin{gather*}
 .78970001653243<S<.78970001653245,\\
 1.49837108611361<B_{3/2}<1.49837108611362,
\end{gather*}
and, using the unrounded intervals,
\begin{equation}\label{eq:trialdiscovery}
 4.26678429403180167<R_3=\frac{32}{27}\Big(\frac{B_{3/2}}S\Big)^2<4.26678429403180169 .
\end{equation}
The program \texttt{variational/check\_lattice.py} of the companion archive verifies these sums. By \cref{cor:upper}, the threshold for $k=3$ is at most $4.266784294032$, before any survey is identified. The value in \cref{thm:main} is about $7.36\cdot10^{-12}$ below the unrounded trial quotient. It requires the selected solution, to which we turn now.

\subsection{The selected solution}\label{sec:selection}
\Cref{prop:var} says that any minimizing intensity is \emph{generated by} a nontrivial fixed law of $T_\alpha$ with zero score at the minimizing density. Which fixed point? Start the recursion from $\delta_{1/2}$, which corresponds to fair incoming bits at the boundary of a deep tree, and iterate $T_\alpha$. In our earlier paper~\cite[Theorem~2]{AV} we proved that this iteration converges weakly to an admissible fixed law $\eta_\alpha\ne\delta_0$ throughout the window
\[
 \mathcal W_3=[4.20,4.28],\qquad \mathcal W_k=[2^k\log2-2,\ 2^k\log2]\quad(k\ge4),
\]
and that the selected score $\alpha\mapsto\Gamma_\alpha(\eta_\alpha)=-\Sigma_\alpha(\eta_\alpha)$ is continuous and strictly increasing on $\mathcal W_k$, with a unique zero in its interior. For $k\ge4$ the window is that of Ding, Sly and Sun~\cite{DSS}, and for large $k$ the selected law agrees with theirs. In our earlier paper~\cite{AV} we called the zero the 1RSB prediction.

\begin{definition}\label{def:asp}
The \emph{survey propagation density} $\asp(k)$ is the unique zero of $\alpha\mapsto\Sigma_\alpha(\eta_\alpha)$ in $\mathcal W_k$, and $\mu=\eta_{\asp(k)}$ is the \emph{selected survey law}.
\end{definition}

The selected law at $\asp$ gives $G_{\asp}(\Omega_{\asp}(\mu))=\Gamma_{\asp}(\mu)=0$, so $R_k(\Omega_{\asp}(\mu))=\asp$ and $\avar\le\asp$. To prove the reverse inequality we will show that the limiting energy vanishes at $\asp$. This rules out any smaller quotient by the interpolation bound. A separate deletion argument yields exact satisfiability below $\asp$.

\begin{proposition}[Identifying the minimum]\label{prop:identify}
$\avar(k)=\asp(k)$, and $\Omega_{\asp}(\mu)$ attains the infimum in \eqref{eq:quotient}. Every minimizing intensity is generated by a nonzero fixed law with zero score at $\asp$, and conversely every such law generates a minimizing intensity.
\end{proposition}

From now on the survey law is fixed. In the lower bound we never use that $\mu$ minimizes anything. What varies is the \emph{information} that a formula reveals about a message whose prior law is $\mu$.

\section{Strategy: one estimate and two local conditions}\label{sec:criterion}
\Cref{sec:criterion,sec:tree-messages,sec:entropy,sec:plant,sec:onebit,sec:fixed,sec:spectral,sec:verify} prove a single estimate at the density $\asp$. Throughout we fix $k\ge3$, $d=k-1$, $\alpha=\asp(k)$, $\la=k\alpha/2$, and the selected survey law $\mu=\eta_{\asp}$.

\begin{theorem}[Near satisfiability at the crossing]\label{thm:central}
Let $\widehat\PHI_k(n,m)$ be the formula with $m$ clauses whose $km$ signed positions are independent and uniform. There are $n\to\infty$, $m=m(n)$ with $m/n\to\asp$, and $\eps_n\downarrow0$ such that
\begin{equation}\label{eq:subexp}
 \Pp\big(V(\widehat\PHI_k(n,m))\le\eps_nn\big)\ \ge\ \exp(-\eps_nn).
\end{equation}
\end{theorem}

The probability in \eqref{eq:subexp} may be tiny, as long as it is not exponentially small. \Cref{sec:crossing,sec:below,sec:above,sec:proof-main} upgrade it to statements that hold with high probability. The proof of \cref{thm:central} reduces it to two local conditions, \cref{cond:stability,cond:info} below. The reduction is common to all $k$ (\cref{thm:reduction}). The conditions themselves are verified, partly by computer, in \cref{sec:verify}.

\subsection{The selected tree}\label{sec:selected-tree}
We use \eqref{eq:sp} on the following random tree. Take two independent $\Poi(\la)$ lists of clauses, one per sign. In clause $i$ put $p_i=\prod_{j=1}^dx_{ij}$ with independent surveys $x_{ij}$ of law $\mu$. For $\Zc$ use a fresh clause with $k$ independent surveys. Since $\mu$ is a fixed point, the outgoing surveys $u$ and $w$ both have law $\mu$. The zero of the complexity and the inverse-moment bound proved below give
\begin{equation}\label{eq:spzero}
 \E\log\Zv(x)-d\alpha\,\E\log\Zc(x)=0,\qquad \E(1-x)^{-1}<\infty .
\end{equation}
The first identity is \eqref{eq:complexity}. For $k=3$ we use the quantitative bound $\E(1-x)^{-1}\le14/3$ of our earlier paper~\cite[Lemma~12]{AV}. Write $b_i=\E x^i$ and $b=b_1$. Since $u+w\le1$ and both have law $\mu$, sign symmetry gives $b\le1/2$.

Integrability holds in a much stronger form, for every fixed point.

\begin{lemma}\label{lem:inverse-moments}
Every fixed law of $T_\alpha$ on $[0,1)$ has finite inverse moments $\E(1-x)^{-c}$ of every order $c>0$.
\end{lemma}

\begin{proof}
Put $Y=-\log(1-x)$ and $q(t)=\Pp(Y>t)$. Since $1-u=B/\Zv\ge B$ and $p_i\le x_{ij}$ for each $j$, the variable $Y$ is stochastically dominated by $\sum_{i=1}^N\min_{j\le d}Y_{ij}$, where $N\sim\Poi(\la)$ and the $Y_{ij}$ are independent copies of $Y$. At cutoff $M$ the sum of the truncated summands stochastically dominates $\min(Y,M)$, since $\min(\sum_iZ_i,M)\le\sum_i\min(Z_i,M)$ for $Z_i\ge0$. For $a>0$, the Poisson formula therefore gives
\[
 m_M(a):=\E e^{a\min(Y,M)}\le\exp\Big(\la a\int_0^Me^{at}q(t)^d\,\dd t\Big),
\]
since $\E e^{a\min(Z,M)}-1=\int_0^Mae^{at}\Pp(Z>t)\,\dd t$ and $\Pp(\min_jY_{ij}>t)=q(t)^d$. Choose $t_0$ with $\la q(t_0)^{d-1}\le1/4$, then $a>0$ with $\la(e^{at_0}-1)\le1/4$. Split the integral at $t_0$. On $[0,t_0]$ bound $q^d\le1$. Beyond $t_0$ bound $q^d\le q(t_0)^{d-1}q$ and use $\int_0^Mae^{at}q(t)\,\dd t=m_M(a)-1$. Thus
\[
 m_M(a)\le\exp\big(\tfrac14+\tfrac14(m_M(a)-1)\big).
\]
If $m_M(a)$ were equal to $2$, this would read $2\le e^{1/2}$, which is false. Since $m_0(a)=1$ and $m_M(a)$ is continuous in $M$, it never reaches $2$, and $m_\infty(a)\le2$ by monotone convergence. Next, $d\min_jY_{ij}\le\sum_jY_{ij}$ gives $\E e^{da\min_jY_{ij}}\le m_\infty(a)^d$, hence $m_\infty(da)\le\exp(\la(m_\infty(a)^d-1))<\infty$. Iterating, all exponential moments of $Y$ are finite. The argument uses only that the fixed law lives on $[0,1)$. Admissibility, $\E L(x)<\infty$, is a logarithmic moment, and at a fixed point it is upgraded by the lemma.
\end{proof}

\subsection{Tree stability}
The first condition says that the influence of a single remote input decays along the tree, in a quantitative form. Changing the survey $t$ of one literal in a clause attached to a variable changes the variable's outgoing survey $u$ in one of two ways, according to the sign of the clause. Let $v=\prod_{j=1}^{d-1}x_j$ be the product of the other $d-1$ surveys in that clause, independent of $(u,w,F)$ from \eqref{eq:sp}, so the clause requests with probability $tv$. A request on the second sign raises $u$ and a request on the first sign lowers it:
\[
 f_+(t)=\frac{u+Ftv}{1-wtv},\qquad f_-(t)=\frac{u(1-tv)}{1-utv}.
\]
To check the first map, note that a new entry $p$ on the second list multiplies $B$ by $1-p$, so $\Zv$ becomes $\Zv(1-pw)$ and the numerator $A(1-B)$ becomes $A(1-B)+pAB=\Zv(u+pF)$. The second map is the analogous calculation for the first list.

\begin{condition}[Tree stability]\label{cond:stability}
Let $z_0=\exp(-\la b^d)$. We require $z_0\le.32$ and $(d-1)z_0\le b$. Moreover there must be $q<1$ and a positive function $h$ on $[0,1)$ with $c_1(1-t)^{-1}\le h(t)\le c_2(1-t)^{-1}$ for some constants $c_1,c_2>0$ (which may depend on $k$) such that, for $g(t)=(1-.4t)^{-1}$ and $0\le t<1$,
\begin{align}
 (\cI h)(t)&=d\la\,\E\big[f_+'(t)^2h(f_+(t))+f_-'(t)^2h(f_-(t))\big]\le q\,h(t),\label{eq:I}\\
 (\cJ g)(t)&=d\la\,\E\Big[\frac{vF}{1-wtv}\,g(f_+(t))\Big]\le q\,g(t).\label{eq:J}
\end{align}
\end{condition}

The factor $d\la$ is the expected number of clause positions of one sign through which a grandchild literal can influence a variable. The operator $\cI$ sums the squared sensitivities over these positions, weighted by $h$. Iterating it follows a single influence down a path (\cref{lem:path}), and \eqref{eq:I} says that the total squared influence of the inputs at distance $2j$ decays like $q^j$. The weight $h\approx(1-t)^{-1}$ is natural because small changes of a survey close to one matter most. The operator $\cJ$ is linear rather than quadratic. It governs the probability that a free variable is supported by a chain of free variables in the residual formula (\cref{lem:peel}), and also the distinction between two of the three message states (\cref{sec:eliminate}).

\subsection{Calibrated information}
The second condition concerns information. Imagine observing some data about the bit that says whether a literal is forced false. Write $x$ for its prior probability and $X$ for its posterior probability. Whatever the observation, the posterior is \emph{calibrated}: on average it returns the prior.

\begin{definition}\label{def:calibrated}
A \emph{calibrated law} $Q$ is a joint law of $(x,X)$ with $x\sim\mu$, $X\in[0,1]$ and $\E[X\mid x]=x$.
\end{definition}

Use independent pairs from $Q$ at all input literals of \eqref{eq:sp}. Write $\Zv(X)$, $\Zc(X)$ for the consistency probabilities computed from the posteriors, and $\Zv(x)$, $\Zc(x)$ for those computed from the priors. Recall $\Lambda(t)=t\log t$.

\begin{condition}[Information]\label{cond:info}
For every calibrated law $Q$,
\begin{equation}\label{eq:info}
 \cF(Q)=\E\Big[\frac{\Lambda(\Zv(X))}{\Zv(x)}-\log\Zv(x)\Big]
 -d\alpha\,\E\Big[\frac{\Lambda(\Zc(X))}{\Zc(x)}-\log\Zc(x)\Big]\ \le\ 0 .
\end{equation}
\end{condition}

We also write $\cF(X)$. Each bracket has a transparent meaning. The consistency probabilities are multiaffine in the independent inputs, so calibration gives $\E[Z(X)\mid\text{priors}]=Z(x)$ for $Z=\Zv,\Zc$. Hence the conditional expectation of a bracket is
\[
 \E\Big[\frac{Z(X)}{Z(x)}\log\frac{Z(X)}{Z(x)}\ \Big|\ \text{priors}\Big],
\]
the relative entropy paid for conditioning the observations on consistency. It lies between $0$, by convexity of $\Lambda$, and $-\log Z(x)$, because $\Lambda\le0$ on $[0,1]$.

\subsection{Why the crossing helps}\label{sec:why-crossing}
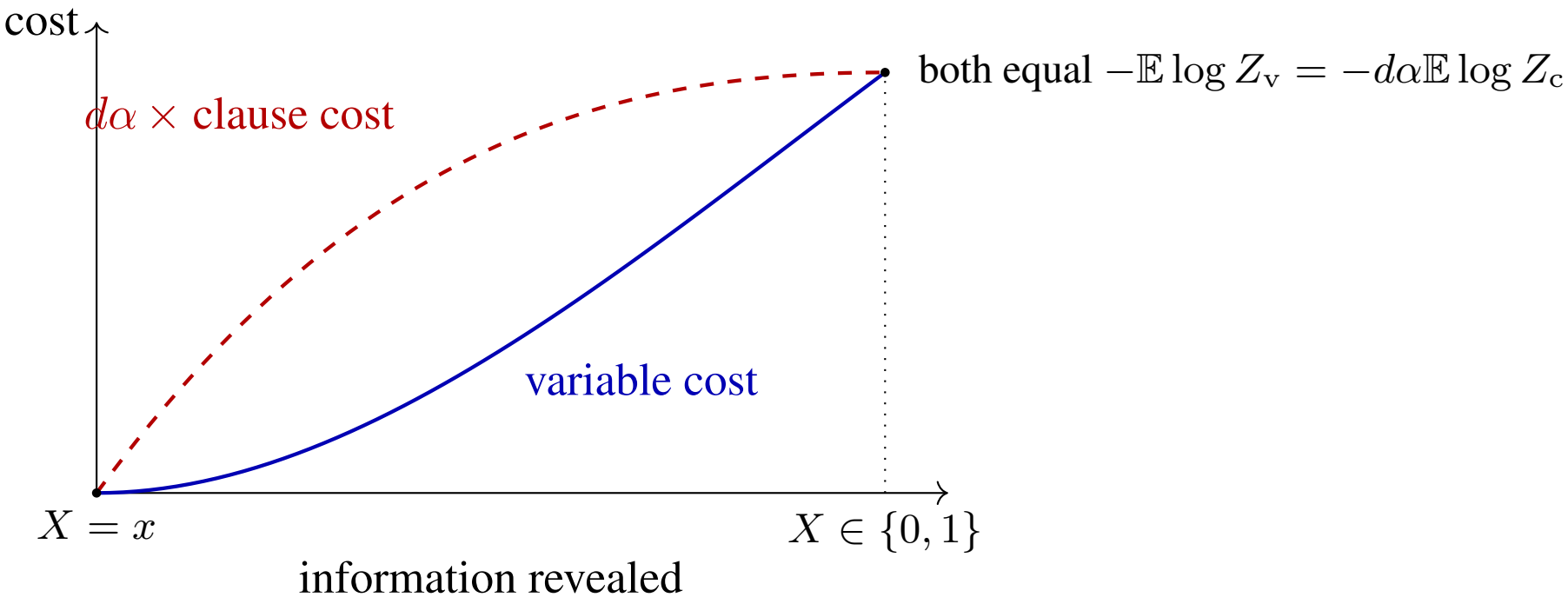
\begin{figure}[t]
\centering
\begin{tikzpicture}[x=6cm,y=3.2cm]
\draw[->] (0,0) -- (1.08,0);
\node[font=\small] at (0.5,-0.2) {information revealed};
\draw[->] (0,0) -- (0,1.12) node[left,font=\small]{cost};
\draw[thick,blue!70!black] plot[domain=0:1,samples=60] (\x,{\x*\x*(1.6-0.6*\x)});
\draw[thick,red!70!black,dashed] plot[domain=0:1,samples=60] (\x,{1-(1-\x)*(1-\x)*(1-\x)*0.55-0.45*(1-\x)*(1-\x)});
\node[blue!70!black,font=\small,anchor=west] at (0.52,0.27) {variable cost};
\node[red!70!black,font=\small,anchor=east] at (0.40,0.9) {$d\alpha\,\times$ clause cost};
\fill (0,0) circle (1pt) node[below,font=\footnotesize]{$X=x$};
\fill (1,1) circle (1pt);
\draw[dotted] (1,0) node[below,font=\footnotesize]{$X\in\{0,1\}$} -- (1,1);
\node[font=\footnotesize,anchor=west] at (1.02,1) {both equal $-\E\log\Zv=-d\alpha\E\log\Zc$};
\end{tikzpicture}
\caption{A schematic picture of \cref{cond:info}. The curves represent the mean of the first bracket and $d\alpha$ times the mean of the second in \eqref{eq:info}. They agree when nothing is revealed. At full revelation equality on the selected branch occurs only at the crossing. $\cF$ is their difference, and the condition asks that it is nonpositive in between. The horizontal axis is only suggestive: calibrated laws do not form a line.}
\label{fig:crossing}
\end{figure}

Two extreme observations are easy.
\begin{itemize}[leftmargin=*]
\item \emph{No information}, $X=x$: both brackets vanish, so $\cF=0$.
\item \emph{Complete information}, $X\in\{0,1\}$ with $\Pp(X=1\mid x)=x$: then $Z(X)\in\{0,1\}$ and $\Lambda(Z(X))=0$, so each bracket equals $-\log Z(x)$. By the zero-complexity identity \eqref{eq:spzero}, the variable and clause terms cancel, and again $\cF=0$.
\end{itemize}
Thus both extremes have score zero at the crossing. On the selected branch in the window of \cref{sec:selection}, this happens only there (\cref{fig:crossing}). The condition asks that \emph{partial} information cannot do better. Consequently we never need an upper bound on how much a distant part of the formula reveals about a message: revealing everything is allowed. This is what makes the crossing the right place to work.

Even the local comparison is delicate. A clause $(x\vee y\vee z)$ requests $x$ precisely when both $y$ and $z$ are forced false in its absence. Conditioning on consistency changes the joint law of these two events, and \eqref{eq:info} keeps the product $\prod_{j}X_j$ intact rather than treating the literals separately. In \cref{sec:fixed} we show that a maximizer of $\cF$ must reproduce its own law after one complete posterior update. So only stationary laws must be checked.

\subsection{The reduction}
\begin{theorem}[Common reduction]\label{thm:reduction}
If \cref{cond:stability,cond:info} hold at $\asp(k)$, then \cref{thm:central} holds.
\end{theorem}

The proof occupies \cref{sec:tree-messages,sec:entropy,sec:plant,sec:onebit}. Here is the route.
\begin{enumerate}[leftmargin=*]
\item \emph{Messages on the tree} (\cref{sec:tree-messages}). The selected surveys define a consistent law of message states on the infinite tree. \Cref{cond:stability} shows that the survey probabilities are measurable functions of the tree, and that pure-literal elimination satisfies the residual formula on the free variables except near a vanishing fraction of clauses.
\item \emph{The cost of planting} (\cref{sec:entropy}). For a matching planted with hidden colours, the relative entropy to the uniform matching is at most $N\sup\Delta(Q)+o(N)$. Here $\Delta(Q)$ compares the information revealed at vertices and at edges, and the supremum runs over self-consistent arrays of experiments.
\item \emph{From matchings to formulas} (\cref{sec:plant}). With public types recording finite neighbourhoods, the planted matching becomes a random formula whose relative entropy to the uniform formula is controlled by $\Delta$. Near satisfiability then transfers to the uniform formula with probability $e^{-o(n)}$.
\item \emph{One bit} (\cref{sec:onebit}). As the neighbourhoods grow, the three-state experiments in $\Delta$ collapse to calibrated observations of a single bit, and $\Delta$ is approximated by $\cF(Q)$ for a law $Q$ that can vary with the two depths.
\end{enumerate}

\emph{Which law is in force.} The argument changes measure several times, and each change is stated where it is made. In \cref{sec:entropy} the profile is drawn from a smoothed law and the matching is planted given the profile. Every posterior there is a conditional law given the public counts, the matching, the pins and $p$, and the law compared with the planted one is the uniform matching by type. Step~8 compares old and new posteriors against a single reference law $P_{\rm ref}$, specified in that step. In \cref{sec:plant} the planted formula is compared with the uniform formula with independent positions. In \cref{sec:onebit} the inputs at a star are independent under the \emph{product reference}. The \emph{edge law} conditions the two ends of an edge on consistency, and its likelihood ratio to the product reference is $(1-XY)/(1-xp)$. In \cref{sec:fixed} the inputs at a star are independent under $P_0$. The weighted star law is $\dd P_*=(Z'/Z)\,\dd P_0$, and applying the update to a star drawn from $P_*$ gives the output law. \Cref{sec:crossing,sec:below,sec:above,sec:proof-main} work first with a Poisson number of clauses with independent positions, then with a fixed number, and pass to proper clauses only at the end.

\Cref{sec:fixed,sec:spectral} explain why it suffices to check \cref{cond:info} on stationary laws, and \cref{sec:verify} verifies both conditions.

\begin{proof}[Proof of \cref{thm:reduction}]
By \cref{prop:reduction}, the quantity $\limsup_R\limsup_K\Delta_{R,K}$ is at most the supremum of $\cF$ over calibrated laws, which is at most zero by \cref{cond:info}. \Cref{prop:count} then gives \eqref{eq:subexp}.
\end{proof}
\section{Messages on the planted tree}\label{sec:tree-messages}
We first build the infinite tree that the planted formula will imitate locally, and study two of its properties: remote inputs do not matter, and the free variables can be handled.

\subsection{Sockets and two ways to root}
A \emph{socket} is a position for an occurrence, at a variable or at a clause. A variable has $\Poi(k\alpha)$ ordered sockets with independent fair signs, and a clause has $k$ ordered sockets. In the tree all descendant branches are independent. We root the tree in two ways.
\begin{itemize}[leftmargin=*]
\item \emph{Vertex-rooted}: start at a uniform variable or a uniform clause.
\item \emph{Edge-rooted}: start at a distinguished edge. At each end, bias the vertex by its degree and choose one of its sockets uniformly. A variable reached this way has $\Poi(k\alpha)$ \emph{other} sockets, since a size-biased Poisson variable minus one is again Poisson.
\end{itemize}
The two are linked by an \emph{incidence identity}. For any integrable statistic of an incidence, summing over the sockets of a variable and taking the vertex-rooted expectation gives $k\alpha$ times its edge-rooted expectation. Summing over the sockets of a clause gives the same answer after multiplying the clause expectation by $\alpha$, the number of clauses per variable. The identity persists when further marks are assigned by the consistent laws below.

Generate directed surveys on this tree by the recursion \eqref{eq:sp} from a variable to a clause and by the product rule $p=\prod_{j=1}^dx_j$ from a clause to a variable. To specify any finite neighbourhood, supply the surveys entering it independently with their stationary laws and propagate inwards. Because $\mu$ is a fixed point, these specifications are consistent as the neighbourhood grows. We show first that no extra randomness is needed at infinity.

\subsection{Sensitivity to a remote branch}\label{sec:path}
Fix an edge-rooted branch and a descendant edge at depth $j$, counting individual edges of the factor graph. Resample independently the part of the branch below that edge, including its entering messages. Sum, over all descendant edges at depth $j$, the squared change of the message at the root, and average over the original and resampled branches.

\begin{lemma}\label{lem:path}
Under \cref{cond:stability}, these sums decay exponentially in $j$, both for $L(t)=-\log(1-t)$ and for $\sqrt t$, where $t$ is either kind of message (a survey or a request probability). In particular the surveys are measurable functions of the corresponding one-sided infinite trees.
\end{lemma}

\begin{proof}
\emph{Path sums.} A two-edge step towards the root, from a literal through a clause to its variable, acts on a survey $t$ by $f_+$ or $f_-$, depending on the sign. Consider a path of $j$ such steps and let $f$ be the composition of the corresponding maps. We claim that the expected sum over all such paths of $f'(t)^2h(f(t))$ equals $(\cI^jh)(t)$, with independent backgrounds. For $j=1$ this is the definition \eqref{eq:I}. Distinguishing one Poisson child of a given sign and removing it leaves the remaining children independent with the same law (Mecke's formula), and the child clause has $d$ slots for the continuing path. This explains the factor $d\la$ per sign. For longer paths use the chain rule, $(f_1\circ g)'(t)^2h(f_1(g(t)))=g'(t)^2\big[f_1'(g(t))^2h(f_1(g(t)))\big]$, average over the first step given $g(t)$, and induct.

\emph{Derivative bounds.} A short calculation gives
\[
 \frac{|f_+'(t)|}{1-f_+(t)}=\frac{v(1-w)}{(1-wtv)(1-tv)},\qquad
 \frac{|f_-'(t)|}{1-f_-(t)}=\frac{uv}{1-utv}.
\]
For the first, $1-f_+=(w+F)(1-tv)/(1-wtv)$ and $f_+'=v(F+uw)/(1-wtv)^2$, with $F+uw=(1-w)(w+F)$ because $u+w+F=1$. For the second, $1-f_-=(1-u)/(1-utv)$ and $|f_-'|=uv(1-u)/(1-utv)^2$. Both ratios are at most $1/(1-tv)$, since $1-wtv\ge v(1-w)$ and $(1-utv)\ge uv(1-tv)$. Moreover $(1-tv)^2\ge(1-t)(1-v)$: with $a=1-t$, $c=1-v$ we have $1-tv=a+c-ac\ge\max(a,c)\ge\sqrt{ac}$. Put $h_2(t)=(1-t)^{-2}$. Then $f'(t)^2h_2(f(t))\le((1-t)(1-v))^{-1}$, and since $\E(1-v)^{-1}\le\E(1-x)^{-1}<\infty$ we get $\cI h_2\le Ch$.

\emph{Logarithms.} Measure changes in the $L^2$ norm over all paths and backgrounds. For two leaf values $t'<t$, write $L(f(t))-L(f(t'))=\int_{t'}^tf'(y)/(1-f(y))\,\dd y$ and apply Minkowski's inequality:
\[
 \norm{L(f(t))-L(f(t'))}_2\le\int_0^1\sqrt{(\cI^jh_2)(y)}\,\dd y
 \le\sqrt{Cq^{j-1}}\int_0^1\sqrt{h(y)}\,\dd y .
\]
Here we used $\cI^jh_2=\cI^{j-1}\cI h_2\le C\cI^{j-1}h\le Cq^{j-1}h$, positivity of $\cI$, and $\int_0^1\sqrt h<\infty$ because $h\le c_2(1-t)^{-1}$. The bound is uniform in the two leaf values, including values produced by one extra variable step at the leaf, whose expected number of choices is finite. Poisson deletion leaves the other backgrounds independent of this step. At the root, an extra product $p=tv$ is $1$-Lipschitz in $L$, because $\frac{\dd}{\dd t}L(tv)=v/(1-tv)\le1/(1-t)$, and there are $d$ choices.

\emph{Square roots.} Put $p=tv$. For the decreasing map, $\sqrt{f_-(t)}=\sqrt u\sqrt{(1-p)/(1-up)}$, and the derivative of $\frac12\log\frac{1-p}{1-up}$ with respect to $L(p)$ is $-\frac12+\frac{u(1-p)}{2(1-up)}\in[-\frac12,0]$. So $\sqrt{f_-}$ is $\frac12$-Lipschitz in $L(p)$. For the increasing map write
\[
 \sqrt{f_+(t)}=\frac{\sqrt{u+Fp}}{\sqrt{1-wp}} .
\]
Changing only the denominator, with the numerator at the smaller input, costs at most $\frac12|\Delta L(p)|$, by the same differentiation. Changing the numerator, divided by the denominator at the larger input, costs at most $\sqrt v\,|\Delta\sqrt t|$. Indeed $|\sqrt{u+Fp_1}-\sqrt{u+Fp_0}|\le\sqrt F\,|\sqrt{p_1}-\sqrt{p_0}|$ by concavity of the square root, and $F\le1-w\le1-wp$. If moreover $u\ge\delta>0$, the same numerator change is at most $C_\delta|\Delta L(t)|$.

Let $D_j$ and $E_j$ be the two-step path sums of squared square-root changes and squared logarithm changes. By the triangle inequality in $L^2$,
\[
 \sqrt{D_{j+1}}\le\sqrt{d\la\,b^{d-1}\,\Pp(u<\delta)}\,\sqrt{D_j}+C_\delta\sqrt{E_j}.
\]
The first coefficient counts the increasing steps, of mean number $d\la$, with weight $\E v=b^{d-1}$, on the event $u<\delta$. As $\delta\downarrow0$, $\Pp(u<\delta)\to\Pp(u=0)=1-z$, where $z=\Pp(u>0)$. Now $u>0$ exactly when some clause on the second sign has $p>0$, which happens for each clause with probability $z^d$ by stationarity. So $1-z=e^{-\la z^d}$. Since $z\ge b$, we get $1-z\le e^{-\la b^d}=z_0\le.32$, so $z\ge.68$. Using $ye^{-y}\le1/e$ with $y=\la z^d$, together with $b\le1/2$,
\[
 d\la b^{d-1}(1-z)=\frac dz\Big(\frac bz\Big)^{d-1}\,\la z^de^{-\la z^d}
 \le\frac{d}{.68\,e}\Big(\frac{.5}{.68}\Big)^{d-1}<1 .
\]
The last expression is largest at $d=3$, where it is about $.88$. A small fixed $\delta$ therefore makes the first coefficient less than one, and since $E_j$ decays exponentially so does $D_j$. Extra product steps multiply square-root differences by at most one, and an extra initial variable step has a bounded square-root difference.

\emph{Measurability.} Conditional on the shape of the tree up to a finite depth, the entering surveys are independent. Revealing them one at a time, the conditional variance of the outgoing survey is at most half the sum of the squared resampling differences (the Efron--Stein inequality). After averaging over the shape this bound tends to zero with the depth, since $|s-t|\le|L(s)-L(t)|$ on $[0,1)$. Martingale convergence proves the last assertion.
\end{proof}

\subsection{The joint law of the messages}\label{sec:joint}
Recall the three states $\sW,\sR,\sN$. A vertex together with its incident edges is a \emph{star}. At a star, draw the incoming bits independently with probabilities $x_i$ (at a clause) or $p_i$ (at a variable), condition on an allowed tuple, and fill in the outgoing bits deterministically. The conditioning event has probability $\Zc$ or $\Zv$, and the common marginal on an edge is $\nu(x,p)$ from \eqref{eq:edge}.

Given the tree, sample adjacent stars independently conditional on the state of their common edge, and continue outwards. The common marginal makes this consistent. The law inside a branch, given the state of its entering edge and the whole tree, depends only on the interior of the branch, because once the state is fixed the probability of the exterior bit is a constant factor.

\subsection{Satisfying the residual formula}\label{sec:residual}
Give each nonfree variable the value requested by its $\sR$'s. By \cref{sec:residual-intro}, every clause that is not yet satisfied contains at least two free variables. Now repeatedly set pure literals in the residual formula: in each round, every free variable that occurs with only one remaining sign is set to satisfy that sign, and the clauses so satisfied are removed. We consider any fixed number of parallel rounds, and then let the number of rounds grow.

\begin{lemma}\label{lem:peel}
Under \cref{cond:stability}, the probability that the root clause of the tree survives $\ell$ rounds tends to zero as $\ell\to\infty$.
\end{lemma}

\begin{proof}
\emph{Supports.} Consider a variable branch with its parent clause absent. A \emph{support of depth $0$} means that the variable is free. A \emph{support of depth $\ell+1$} means that the variable is free and has a residual clause of the sign opposite to the parent edge in which every other free variable has a support of depth $\ell$. By induction on the number of rounds, a clause can survive only if each of its free variables has a support of the corresponding depth. Otherwise one of them becomes a pure literal satisfying the clause.

Given the tree, let $s_\ell$ be the probability of a support of depth $\ell$ in the cavity law, that is, with the parent absent. Thus $s_0=F$, and
\begin{equation}\label{eq:peel}
 s_{\ell+1}=F\Big(1-\prod_{i\ \text{opposite}}\Big(1-\frac{\prod_{j=1}^d(x_{ij}+s_{\ell,ij})-p_i}{1-p_i}\Big)\Big).
\end{equation}
Indeed, given a free root, every clause attached to it is conditioned to send no request, an event of probability $1-p_i$. In an opposite clause, each other literal must be either forced false or free with a support, with at least one of the latter. This has probability $\prod_j(x_{ij}+s_{\ell,ij})-p_i$ before conditioning.

\emph{A generating function.} Write $\bar s=\E s_\ell$, $G_\ell=\E[g(x)s_\ell]$, $a=.4$, so that $g(t)=(1-at)^{-1}$, and $W=Fg(u)$. Mark the opposite clauses independently, given their branches, with the probabilities in the fractions of \eqref{eq:peel}, and let $N$ count the marks. Then $s_{\ell+1}=F\,\Pp(N\ge1\mid\cdot)$, and so $G_{\ell+1}=\E[W\ind_{N\ge1}]=M(1)-M(0)$ with $M(t)=\E[Wt^N]$.

Adding an opposite clause with request probability $p$ changes $(u,w,F)$ according to the map $f_+$ of \cref{cond:stability}, and $F$ becomes $F(1-p)/(1-pw)$. Hence $W$ becomes
\[
 \frac{(1-p)F}{1-au-(w+aF)p}\ \ge\ (1-p)W .
\]
By Mecke's formula, $M'(t)$ distinguishes one marked clause. Inserting a second marked clause and using this inequality gives $M''(t)\ge\kappa M'(t)$, where the mark intensity multiplied by $1-p$ integrates to
\[
 \kappa=\la\big[(b+\bar s)^d-b^d\big]=\la\,\E\Big[\prod_{j=1}^d(x_j+s_{\ell,j})-p\Big].
\]
Integrating $M'(t)\le e^{-(1-t)\kappa}M'(1)$ over $[0,1]$ gives
\[
 G_{\ell+1}\le\frac{1-e^{-\kappa}}{\kappa}\,\E[WN],
\]
with the continuous convention at $\kappa=0$.

\emph{The mean number of marks.} In $\E[WN]$, one insertion cancels the denominator $1-p$:
\[
 \E[WN]=\la\,\E\Big[\Big(\prod_{j=1}^d(x_j+s_{\ell,j})-p\Big)\frac{F}{1-au-(w+aF)p}\Big].
\]
Here $(s_\ell,x)$ is the joint pair on the same variable branch. Expand the product over subsets $S$ of $\{1,\dots,d\}$ of positions carrying a support. The $d$ terms with $|S|=1$ contribute exactly $\E[s_\ell\,(\cJ g)(x)]\le qG_\ell$. To see this, note that $g(f_+(t))/(1-wtv)=1/(1-au-(w+aF)tv)$. For $|S|\ge2$, consider the function
\[
 p\longmapsto\E\Big[\frac{F(1-ap)}{1-au-(w+aF)p}\Big].
\]
In the variable $y=p/(1-ap)$ the integrand is the reciprocal of a positive affine function of $y$, hence convex. So on $[0,1]$ the function is at most the larger of its endpoint values. At $p=0$ the integrand is $F/(1-au)\le F/(1-u)$. At $p=1$ it equals $F/(1-w)$, because $u+F=1-w$. Both $F/(1-u)$ and $F/(1-w)$ have mean $\E A=e^{-\la b^d}=z_0$. Indeed, $F/(1-u)=A$ since $1-u=B/\Zv$, and the second case follows by symmetry. Finally $g(p)\le g(x_j)$ for every factor $j\in S$, since $p\le x_j$. Choosing one support factor in $S$ to carry $g$ gives
\[
 \E[WN]\le qG_\ell+\la z_0G_\ell\sum_{j=2}^d\binom djb^{d-j}\bar s^{\,j-1}\le\Big(q+\frac\kappa2\Big)G_\ell .
\]
For the last inequality, compare the coefficient of $\bar s^{\,j-1}$ with the corresponding coefficient in $\kappa/2=\frac\la2\sum_{j\ge1}\binom djb^{d-j}\bar s^{\,j}$. We need $2z_0\binom dj\le b\binom d{j-1}$, that is $2z_0(d-j+1)\le jb$, for $j\ge2$. This follows from $(d-1)z_0\le b$.

\emph{Contraction.} Since $(1-e^{-\kappa})/\kappa\le(1+\kappa/2)^{-1}$ for $\kappa\ge0$, we obtain
\[
 G_{\ell+1}\le\frac{q+\kappa/2}{1+\kappa/2}\,G_\ell .
\]
At fixed $k$, $\kappa$ is bounded, so this is a uniform strict contraction. Since $g\ge1$, it follows that $\E s_\ell\to0$. Supports of depth $\ell+1$ are supports of depth $\ell$, so $s_\ell$ decreases, and its limit is zero almost surely. Given the branches, a surviving root clause needs a support on at least one branch. Conditioning on consistency at the clause gives the upper bound $\min\{1,\sum_i s_{\ell,i}/\Zc\}$, with $\Zc>0$ almost surely. Bounded convergence now applies.
\end{proof}
\section{The cost of planting a matching}\label{sec:entropy}
We now pair sockets of the same public type and the same hidden colour, and ask how far the resulting matching is from a uniform pairing by type alone. For complete matchings with a fixed profile, \eqref{eq:sizebias} expresses this distance through a count of compatible assignments. We will also use incomplete matchings. We bound the relative entropy directly, by restoring a deleted vertex or edge, in the spirit of the cavity argument of Aizenman, Sims and Starr~\cite{ASS}, and, like Coja-Oghlan et al.~\cite{CK}, we use random pinning to decorrelate. In this section the setting is abstract: there are finitely many classes and types, an arbitrary finite alphabet of hidden colours, and hard constraints are allowed. The observer always sees the matching. Accounting for the public types themselves is a separate step (\cref{sec:plant}).

\subsection{Finite data}
There are finitely many vertex classes $a$, on two sides. Class $a$ has a mass $d_a>0$, an ordered list of socket types $i(a,1),i(a,2),\dots$, and a law $\pi_a$ on tuples $s=(s_1,s_2,\dots)$ of \emph{colours} from a finite alphabet. We assume \emph{balance}: on either side, the mass of type-$i$ sockets of colour $c$ is the same number
\[
 e_{ic}=\sum_{a\ \text{on that side}}d_a\sum_{j:\,i(a,j)=i}\pi_a\{s_j=c\}.
\]
Put $e_i=\sum_ce_{ic}>0$ and $\nu_i(c)=e_{ic}/e_i$, omitting zero entries. A type together with a choice of side is an \emph{oriented type}.

\subsection{The planted matching}
A \emph{profile} $\theta=(n_{as},m_{ic})$ specifies the number of vertices of class $a$ carrying tuple $s$, and the number of matched pairs of type $i$ and colour $c$. We use only coordinates of positive limiting mass. Given $\theta$, permute the tuples uniformly among the labelled vertices of each class. Then, independently for each $(i,c)$, take a uniform matching of size $m_{ic}$ between the pools of type-$i$, colour-$c$ sockets on the two sides. Unmatched sockets are called \emph{open}. Let $P_\theta$ be the law of the resulting matching once the colours are forgotten. Given the public counts
\[
 C=\big((n_a)_a,(m_i)_i\big),\qquad n_a=\sum_sn_{as},\quad m_i=\sum_cm_{ic},
\]
let $U_C$ be the uniform law on matchings of these sizes that respect only the types, and let $L(C)$ be the logarithm of their number. Since $U_C$ is uniform on a set containing the support of $P_\theta$,
\[
 \KL(P_\theta\Vert U_C)=L(C)-H(P_\theta).
\]

\subsection{Experiments}
The answer is expressed through \emph{experiments}: noisy observations of a colour. For each oriented type $i$ take a law $Q$ on probability vectors $q$ over the colours, with mean $\nu_i$. Given colour $c$, let the observation have law $q(c)Q(\dd q)/\nu_i(c)$. Then $q$ is exactly the posterior of the colour under the prior $\nu_i$. Any observation kernel given the colour can be put in this canonical form, using its mixture under $\nu_i$ as the reference law. The posterior remains sufficient even if a later step changes the prior on the same support: relative to the reference, the density given $c$ is $q(c)/\nu_i(c)$, and a new prior merely reweights these coordinates.

At a vertex of class $a$, sample a tuple from $\pi_a$ and give its sockets independent observations, conditional on the tuple, drawn from the experiments of the opposite ends. Let $D_a$ be the relative entropy of the joint observation law to the product of the reference laws:
\begin{equation}\label{eq:Da}
 D_a(Q)=\int\Lambda\Big(\sum_s\pi_a(s)\prod_j\frac{q_j(s_j)}{\nu_{i(a,j)}(s_j)}\Big)\prod_jQ_j(\dd q_j).
\end{equation}
Define $D_i(Q)$ similarly for an edge of type $i$: one colour of law $\nu_i$ and one independent observation from each end.

The \emph{update} at an oriented type $i$ chooses a vertex class and a socket $(a,j)$ on that side with probability $d_a/e_i$ for each such socket. It samples a tuple from $\pi_a$ and observations at all other sockets of the vertex, and returns the posterior at socket $j$. Explicitly, its coordinate at colour $c$ is proportional to
\[
 \sum_{s:\,s_j=c}\pi_a(s)\prod_{l\ne j}\frac{q_l(s_l)}{\nu_{i(a,l)}(s_l)},
\]
and the normalizer is positive almost surely. An array of laws equal to its update is a \emph{fixed array}. Define
\begin{equation}\label{eq:Delta}
 \Delta(Q)=\sum_ad_aD_a(Q)-\sum_ie_iD_i(Q).
\end{equation}

\begin{lemma}[Cost of planting]\label{lem:entropy}
There are feasible deterministic profiles on scales $N\to\infty$ with $n_{as}/N\to d_a\pi_a(s)$ and $m_{ic}/N\to e_{ic}$ such that
\[
 \limsup_{N\to\infty}\frac1N\KL(P_\theta\Vert U_C)\le\sup_{Q\ \mathrm{fixed}}\Delta(Q).
\]
In particular only $o(N)$ sockets are left open.
\end{lemma}

\subsection{The idea}
Write the relative entropy as $L(C)-H(P_\theta)$ and differentiate in the scale $N$. Adding one vertex to a large planted matching costs, in relative entropy, what the rest of the matching reveals about the colours of the sockets the new vertex attaches to. If the colours at a few random open sockets were independent given the observed matching, with posterior law $Q$, this cost would be exactly $D_a(Q)$, and the cost of an edge would be $D_i(Q)$. Summing over the vertices and subtracting the edges gives $\Delta(Q)$ per unit of scale. Moreover a newly added vertex is itself a random member of the system, so the posterior law at its free sockets must reproduce the old one: the limiting array is fixed.

Three perturbations make this rigorous, and all of them disappear in the limit. We leave a fraction $\eps$ of each pool open, so that new vertices have somewhere to attach. We smooth the profile, so that deleting one vertex barely changes its law. And we reveal a few random tuples, the \emph{pins}, which make the colours at random open sockets approximately independent given the observations.

\subsection{A bound on the cost of planting}
\emph{Step 1: perturbations.} Fix $0<\eps<1/2$. Let $\varphi$ be a smooth probability density with compact support in a box of radius $\delta$ about the point
\[
 v_{as}=d_a\pi_a(s),\qquad v_{ic}=(1-\eps)e_{ic},
\]
with $\delta$ small enough that every profile in the box is strictly feasible. Let $\omega_N(\theta)\propto\varphi(\theta/N)$ on integer points. Take $p$ uniform on $[0,\eps]$, and reveal each vertex tuple independently with probability $p$. These revealed tuples, with their locations, are the pins. Write $G=(C,\mathcal M,\Pi)$, where $\mathcal M$ is the partial matching and $\Pi$ records the locations and values of the pins. The observer knows $p$ and the public counts $C$. The full profile $\theta$ remains hidden. Limits are taken in the order $N\to\infty$, $\delta\downarrow0$, $\eps\downarrow0$. We write $o_N(1)$ for errors that vanish in the first limit and $o(1)$ for errors that vanish in the successive limits.

\emph{Step 2: a functional of the profile law.} For a law $\omega$ of profiles put
\[
 \mathcal D(\omega)=\E L(C)-H(G\mid p)=\sum_\theta\omega(\theta)\chi(\theta)-I(\theta;G\mid p),\qquad
 \chi(\theta)=L(C)-H(G\mid p,\theta),
\]
where the last entropy is evaluated at the indicated profile. Three facts will be used.
\begin{itemize}[leftmargin=*]
\item On the box, $|\chi|=O(N\log N)$.
\item The pins cost little: $0\le\KL(P_\theta\Vert U_C)-\chi(\theta)\le O(N\eps\log(1/\eps))$. Indeed
\[
 H(G\mid p,\theta)=H(P_\theta)+H(\text{pins}\mid\text{matching},\theta,p),
\]
and each vertex contributes at most $\binent(p)+p\log(\#\text{tuples})$ to the last entropy.
\item If two profile laws differ by $O_{\eps,\delta}(1/N)$ in total variation, their mutual information terms differ by $o_N(1)$. The number of profiles is polynomial in $N$. Couple the two laws, use identical observations where they agree, and bound the entropy of the disagreement flag together with the profile entropy on disagreement. This applies both to $H(\theta)$ and to $H(\theta\mid G,p)$.
\end{itemize}

\emph{Step 3: deletion.} Size-bias $\omega_N$ by $b=n_a$ and delete a uniform vertex of class $a$, or size-bias by $b=m_i$ and delete a uniform matched pair of type $i$. Subscripts $1$ and $0$ refer to before and after the deletion. For a vertex let $W=(s,J)$ be its tuple together with the set $J$ of its matched sockets. For an edge let $W$ be its colour. The decrement $\dec(W)$ removes one tuple and its incident matches for a vertex, or one match for an edge.

Conditional on $\theta$ and $W$, the remaining configuration has the planted law at $\theta-\dec(W)$. Conversely, given the remaining configuration and $W$, the list $I$ of former partners is uniform, without replacement, among the open sockets of the prescribed types and colours. For an edge choose one at each end. Both statements follow from the symmetry of each uniform matching, since the number of choices of $I$ depends only on the remaining counts and on $W$. Close the gap in the vertex labels after the deletion. The removed rank within its class is uniform and independent of the relabelled remainder and the removed local data given the class size. The old pins are unchanged.

Write $P_\theta(W)$ for the deletion probabilities. For an edge, $bP_\theta(W)=m_{ic}$. For a vertex, let $t_{ic}$ be the socket counts on its side, $k_{ic}$ the counts on the vertex according to $s$, and $j_{ic}$ those in $J$. Then, with falling factorials,
\[
 bP_\theta(s,J)=n_{as}\prod_{i,c}\frac{(m_{ic})_{j_{ic}}\,(t_{ic}-m_{ic})_{k_{ic}-j_{ic}}}{(t_{ic})_{k_{ic}}},
\]
where the product after $n_{as}$ is the conditional probability of exactly the matched sockets $J$ given tuple $s$. Hence $bP_\theta(W)/N$ is a smooth function of $\theta/N$ with uniformly bounded first two derivatives, for fixed $\eps,\delta$. The profile laws $\omega_1,\omega_0$ before and after the deletion differ by $O_{\eps,\delta}(1/N)$ in total variation, because $\omega_0$ is obtained by shifting each summand $\omega_N(\theta)bP_\theta(W)/\E b$ by $-\dec(W)$. Since $\omega_0$ is the image of $\omega_1$, and the mutual information terms change by $o_N(1)$,
\begin{equation}\label{eq:increment}
 \frac{\E_{\omega_N}\big[b\,\E_\theta[\chi(\theta)-\chi(\theta-\dec(W))]\big]}{\E_{\omega_N}b}
 =\mathcal D(\omega_1)-\mathcal D(\omega_0)+o_N(1).
\end{equation}

\emph{Step 4: the exact increment.} For a vertex, let $Z$ record $J$ and the pin outcome at the deleted vertex, including its tuple only if it was pinned, and let $\kappa$ be the probability of the pattern $J$ at that vertex under $U_{C_1}$. For an edge take $Z$ empty and $\kappa=1$. Given $G_0$ and $Z$, let $U_I$ be uniform on lists of partners of the required types and sides. Then
\begin{equation}\label{eq:public}
 \mathcal D(\omega_1)-\mathcal D(\omega_0)
 =\E\,\KL\big(\Law(I\mid G_0,Z,p)\,\Vert\,U_I\big)-H(Z\mid G_0,p)-\E\log\kappa .
\end{equation}
For a vertex at a fixed rank, counting matchings with the pattern $J$ gives $L(C_1)-L(C_0)=\log|\supp U_I|-\log\kappa$. The public entropy difference is $H(Z,I\mid G_0,p)=H(Z\mid G_0,p)+H(I\mid G_0,Z,p)$, since the uniform rank contributes the same entropy on both sides. For an edge, distinguishing it contributes $\log m_i$ on the original side, both to the count and to the entropy. Subtracting, and using $\log|\supp U_I|-H(I\mid\cdot)=\KL(\Law(I\mid\cdot)\Vert U_I)$, gives \eqref{eq:public}.

\emph{Step 5: the boundary terms vanish.} The last two terms of \eqref{eq:public} are $o(1)$. In the successive limits the deleted vertex is unpinned and fully matched except with probability $O(\eps)$. Under $U_{C_1}$ the fully matched pattern has probability $1-O(\eps)$, and every other pattern has probability at least a constant times $\eps^{|a|}$, where $|a|$ is the degree, because the pools are sampled without replacement and their open proportions tend to $\eps$. So $H(Z\mid G_0,p)$ and $-\E\log\kappa$ are both $O(\eps\log(1/\eps))$.

\emph{Step 6: colours at open sockets are nearly independent.} Use the original law $\omega_N$. We claim that for any bounded list of uniformly sampled distinct open sockets of prescribed types and sides, the joint posterior of their colours differs in mean total variation by $o_N(1)$ from the product of its marginals.

Condition on the public counts and the matching before the pins. Let $X_j$ be the tuple at vertex $j$, let $U$ be a bounded list of vertices, and let $\Pi_{-j}$ omit the pin at $j$ from the pins $\Pi$. At fixed $p$, differentiating the product law of the pin flags gives
\[
 -\frac{\dd}{\dd p}H(X_U\mid\Pi)=\sum_jI(X_U;X_j\mid\Pi_{-j})\ \ge\ \sum_jI(X_U;X_j\mid\Pi).
\]
The term for $j$ is the entropy decrease when $X_j$ is revealed. With all pins included the mutual information is multiplied by $1-p$, since it vanishes when $j$ is pinned. Integrating over $p\in[0,\eps]$, the average over $p$ of the last sum is at most $\log|\mathrm{range}(X_U)|/\eps$. Now sample the sockets one at a time, independently of the pins. Each next socket hits any particular vertex with probability $O_{\eps,\delta}(1/N)$, since degrees are bounded and every open pool has linear size. By the chain rule, the expected relative entropy of the joint colour posterior to the product of marginals is the sum of the mutual informations between each colour and its predecessors given the pins. Each such term is at most the corresponding mutual information between tuples, hence $O_{\eps,\delta}(1/N)$ times the sum above after averaging the socket choices. Pinsker's inequality proves the claim.

Write $q$ for the posterior colour vector of an open socket given $(G,p)$, and $Q_i$ for the empirical law of these vectors in the oriented pool $i$. Their barycentres tend uniformly to $\nu_i$ in the successive limits, because they are conditional means of the open colour proportions. The open counts have size of order $\eps N$ in each positive-mass pool, so the perturbation of a proportion costs $O(\delta/\eps)$ in the box. This explains the order of the last two limits. By compactness we may extract a subsequential limit in law of this random array, which we denote by $Q$.

\emph{Step 7: the insertion likelihood.} For bounded local calculations we may use the old graph at law $\omega_N$, independently of $W$, with the limiting deletion probabilities. Indeed the joint law of the remaining profile and $W$ is within $o(1)$ in total variation of this product. Undo the bounded shifts of Step~3 and use that $bP_\theta(W)/N$ varies by $O_\eps(\delta)+o_N(1)$ on the box, while the size bias tends to a constant after normalization. The old graph, hidden colours included, is generated conditionally on its remaining profile alone.

Given the old colours and the requested colours, the density of $I$ with respect to $U_I$ is
\[
 \ind_{\{\text{requested colours agree}\}}\,
 \prod_i\frac{(o_i)_{l_i}}{\prod_c(o_{ic})_{l_{ic}}},
\]
where $o$ counts open sockets and $l$ counts requests, with the two orientations treated separately. The ratio of falling factorials is uniformly bounded and tends to $\prod_j\nu_{i_j}(s_j)^{-1}$ for the requested tuple $s$. After conditioning on the old public observations, the density is therefore, up to $o(1)$ in mean $L^1$,
\[
 \sum_s\pi_a(s)\prod_j\frac{q_j(s_j)}{\nu_{i_j}(s_j)},
\]
by the near-independence of Step 6. The bounded likelihoods also justify the change of joint law above: total variation approximation of a joint law implies approximation of its conditional laws in mean total variation, at the cost of a factor two, by the triangle inequality. This gives mean $L^1(U_I)$ approximation of the densities, and $\Lambda$ is uniformly continuous on their bounded range.

The exceptional pin and matching patterns therefore cost $o(1)$ in the relative entropy in \eqref{eq:public}. On the ordinary pattern the requested law is $\pi_a$ for a vertex, and two copies of the same colour of law $\nu_i$ for an edge. Averaging the density over this law, and sampling the $q_j$ independently from their empirical measures (a change of $o_N(1)$), gives exactly \eqref{eq:Da} or its edge version. Along the chosen subsequence the two kinds of increment in \eqref{eq:increment} thus converge to
\begin{equation}\label{eq:increments}
 \E D_a(Q)\qquad\text{and}\qquad \E D_i(Q),
\end{equation}
because the integrands are bounded and continuous.

\emph{Step 8: the limiting array is fixed.} Distinguish a uniform open socket of a specified oriented type, biasing by the public size of its pool, and delete its vertex. The preceding calculation applies with that socket left open. For each $(a,j)$ eligible to be distinguished, the weight before shifting is $\omega_Nn_aP_\theta(s,J)$ with $j\notin J$, divided by the expected pool size. After $N\to\infty$ and $\delta\downarrow0$ at fixed $\eps$, each socket is open with probability $\eps$ whatever its colour. So $(a,j)$ has limiting probability $d_a/e_i$, the tuple has law $\pi_a$, and all other sockets are matched and the vertex unpinned except with probability $O(\eps)$. The insertion likelihood, now keeping the distinguished colour in the joint law, gives precisely the posterior update of the old array at the distinguished socket. On the other hand, the distinguished socket is an ordinary open socket of the new graph, because the pool size and the uniform selection depend only on public data. So its posterior is a sample from the empirical array of the new graph.

That empirical array is unchanged in probability by the insertion. To see this, include one further uniform open socket in the product-posterior estimate of Step 6. The joint insertion density together with the event that this socket has colour $c$ is within $o(1)$ in mean $L^1$ of the insertion density times the socket's old $q(c)$. Indeed, let $L$ be the insertion density and $L_c$ its joint density with colour $c$ at that socket, against the same reference $P_{\rm ref}$ of old data and sampled partners. With $q'$ the new posterior we have $L_c=Lq'(c)$ and hence
\[
  \E_{\rm new}\|q'-q\|_1
    =\sum_c\int|L_c-Lq(c)|\,\dd P_{\rm ref}=o(1).
\]
For this identity retain the public deletion data, including the class, rank, distinguished index, matching pattern and pin outcome. Use their joint marginal with the old observations and $p$, followed by uniform eligible partners and a uniform untouched socket in the pool under comparison, as $P_{\rm ref}$. The new observations with the distinguished socket marked recover the old matching, the old pins and the partner choices by deleting the distinguished vertex. Both marks are drawn by rules that use only public information and, for the second mark, the first. Given the new public data and $p$, they therefore carry no further information about the hidden colours. Thus the conditional vector is indeed $q'$ wherever $L>0$, and both densities vanish on $\{L=0\}$. Step 7 permits replacing the old posterior by that for the original profile mixture in mean total variation. This comparison avoids division by a small likelihood. The probability of hitting an edited socket is $o_N(1)$.
Couple the empirical measures pool by pool, pairing sockets preserved by the edit. The unpaired fraction is $O_{\eps,\delta}(1/N)$ at fixed box size. On the other pairs the mean $\ell^1$ cost tends to zero by the preceding display. Markov's inequality gives the claimed convergence in probability for the bounded Lipschitz distance.

Consequently, writing $\mathsf U_i(Q)$ for the update at type $i$, the two descriptions of the distinguished posterior give, for all bounded continuous $f$ and $\psi$,
\[
 \E\Big[f(Q)\int\psi\,\dd Q_i\Big]=\E\Big[f(Q)\int\psi\,\dd\mathsf U_i(Q)\Big].
\]
The open-pool bias tends to a constant after normalization. Updates are weakly continuous, because posterior tests are weighted by their normalizing likelihood, so a zero denominator contributes zero. Put $\Theta_\psi(Q)=\int\psi\,\dd Q_i-\int\psi\,\dd\mathsf U_i(Q)$ and take $f=\Theta_\psi$. Then $\E[\Theta_\psi(Q)^2]=0$. Running over a countable dense family of $\psi$ shows that $Q$ is fixed almost surely.

This is why one extra open socket is needed. Testing only the distinguished socket would give $\E\Theta_\psi(Q)=0$, which is not enough, because the update is nonlinear.

\emph{Step 9: integration in scale.} Multiply the vertex increments by $\E n_a/N$, subtract the edge increments multiplied by $\E m_i/N$, and sum. Call the resulting sum $S_{N,\delta,\eps}$. By \eqref{eq:increments} and Step 8,
\[
 \limsup_{\eps\downarrow0}\limsup_{\delta\downarrow0}\limsup_{N\to\infty}
 S_{N,\delta,\eps}\le \sup_{Q\ \mathrm{fixed}}\Delta(Q).
\]
Indeed, choose a diagonal sequence realizing the iterated upper limit, taking $N$ large at each fixed box and $\delta$ small at each fixed $\eps$ so the preceding errors tend to zero. In particular $\delta/\eps\to0$ along the sequence, which controls the open-pool proportions. Pass to a convergent subsequence in law of the empirical arrays. Its limit is supported on fixed arrays, so the limiting mean is bounded by the supremum. No rate of convergence to fixed arrays is needed. At each fixed box the same sum equals
\[
 \frac{\dd}{\dd N}\sum_\theta\omega_N(\theta)\chi(\theta)+o_N(1).
\]
To see this, transfer each difference in \eqref{eq:increment} to the weight $\omega_N(\theta)bP_\theta(W)/N$ by shifting the summation index. In the linear Taylor term the aggregate decrement is $\theta$ itself: each vertex tuple is removed once, and each match twice by vertices and once, with a minus sign, by an edge. So the coefficient of $\chi(\theta)$ is $-N^{-1}\operatorname{div}_\theta(\theta\,\omega_N(\theta))$, up to an $\ell^1$ error $O_{\eps,\delta}(N^{-2})$ by the derivative bounds of Step 3. Extend the weights to real arguments by the same smooth formula. At fixed $\eps,\delta$ the coefficient equals $\partial_N\omega_N(\theta)$ up to the same error. Indeed $\partial_N\varphi(\theta/N)=-N^{-1}\theta\cdot\nabla_\theta[\varphi(\theta/N)]$, and with $m_0$ profile coordinates the normalizing sum $\sum_\theta\varphi(\theta/N)$ and its derivative are $N^{m_0}+O(N^{m_0-1})$ and $m_0N^{m_0-1}+O(N^{m_0-2})$, by Riemann sums. Multiplying the errors by $\sup|\chi|=O(N\log N)$ gives $o_N(1)$.

Integrate in the real scale $N$ from a fixed sufficiently large starting value and divide by $N$. The initial term vanishes and the upper limit of the resulting average is bounded by the upper limit of $S_{N,\delta,\eps}$ at the fixed box. At each scale choose a profile in the support with $\chi$ at most its average. By Step 2 the extra cost of removing the pins per unit of scale is $O(\eps\log(1/\eps))$. Take the upper limit as $N\to\infty$ at fixed $\eps,\delta$, then let $\delta\downarrow0$ and finally $\eps\downarrow0$. A diagonal sequence gives the lemma.\qed
\section{From a planted matching to a random formula}\label{sec:plant}
\Cref{lem:entropy} concerns matchings with finitely many public types. We now choose the types so that the planted matching becomes a random formula that looks locally like the planted tree of \cref{sec:tree-messages}, and we compare it with the uniform formula.

\subsection{Histories as public types}
A \emph{depth-$R$ branch type} records the first $R$ generations on one side of an edge. At each visited vertex it records the ordered sockets, their signs if the vertex is a variable, and the index of the parent socket. The type of depth zero is empty. The \emph{public type} of an edge is the pair of its two branch types. The \emph{public class} of a vertex records its local signed socket list and the depth-$R$ branch types entering it through its sockets. These determine all the depth-$R$ types leaving it. The hidden colours are the three states $\sW,\sR,\sN$. We use the vertex and edge statistics of the planted tree, with vertex masses $1$ and $\alpha$ for variables and clauses. Incidence counting gives exactly the balance required in \cref{lem:entropy}.

For example, the signed degree of a variable and the order of the signs of its occurrences are part of its public class. A single hidden tuple specifies all incoming and outgoing messages at these occurrences. So the counts also specify, in each class, how many variables are forced to either value and how many are free. The limiting frequencies refer to whole tuples. During the deletion argument their integer counts may vary in a shrinking neighbourhood, but the occurrences of a single variable are never sampled independently.

\subsection{A degree cutoff}
For fixed $R$ we first make the model finite. Split every variable of degree greater than $K$ into marked one-socket vertices, called \emph{terminals}, keeping their signs and states, and end a branch at every terminal. Equivalently, on the variable side keep the original mass of each degree at most $K$, and add mass $\E[D\ind_{D>K}]$ of terminals, where $D\sim\Poi(k\alpha)$. The total variable mass $d_K$ tends to one, and the socket mass is unchanged. Record the star and edge statistics by applying the same operation to the tree, and at a terminal sample a typical affected socket. This preserves balance, because a socket is counted once on each side. The underlying shape law is still a branching process with independent entering branches. A terminal need not obey a variable constraint, and we treat it as an error in the formula.

Let $H^0_K$ denote $d_K$ times the entropy of the local degree, terminal flag and sign list under the normalized variable law. With class masses $d_a$ and edge type masses $e_i$,
\begin{equation}\label{eq:shape}
 d_KH\big((d_a/d_K)_{\rm var}\big)+\alpha H\big((d_a/\alpha)_{\rm cl}\big)-k\alpha H\big((e_i/(k\alpha))_i\big)=H^0_K .
\end{equation}
Indeed, given its local data, each vertex has independent entering branches, one per socket, and the two branch types on a random edge are independent. By the incidence identity, the entropy of the entering branch types summed over vertices equals the entropy of the edge types, and the two cancel. Only the local data of the variables remain.

\subsection{Projecting to finite histories}\label{sec:proj}
For the moment use the original tree, without the cutoff. Consider a second process, the \emph{process with histories of length $R$}. Start with the law of the pair of histories and the state on an edge, or with the law of the class and tuple at a vertex. To explore past a socket, sample the next star (its class, the distinguished index and all its colours) from the tree law conditional only on the pair of histories and the state of that socket. Do this independently on distinct branches. Each such conditional law is given by the masses of the finite-data description, now with countably many types.

\begin{lemma}\label{lem:projection}
For a fixed number of generations of exploration, the joint law of all exposed histories and colours in this process is at vanishing total variation distance from their joint law on the original planted tree, as $R\to\infty$.
\end{lemma}

\begin{proof}
\emph{A counting identity.} Start with a random edge, enter one of its ends, and sum over all nonbacktracking paths of $l$ further edges. In the process with histories, the measure on these marked paths is the reversal of the one obtained by starting at the last edge and going backwards. In one step, the mass of a particular star of class $a$ and tuple $s$, together with an ordered pair of distinct indices in it, is $d_a\pi_a(s)/(k\alpha)$. This is symmetric in the two indices, even when their types differ. Multiplying the transitions proves the claim, since the intermediate edge masses cancel. For $l\le R$, all reversed choices of indices are visible in the history on that side of the final edge. So for a nonnegative function of the final pair of histories and the state, the expected path sum equals its edge expectation weighted by the number of such reverse paths. For fixed $l$ these weights have an integrable common distribution for all $R\ge l$. The same identity holds on the original tree by shifting the root, and a vertex start instead of an edge start amounts to the incidence identity.

\emph{A common approximation.} For one step from an edge let $U$ denote the full uncoloured tree, $T$ its pair of histories, $S$ the edge state and $\sigma$ the tuple at the next vertex, with the distinguished index understood. For $R\ge1$ the degree and index are known from $T$. Set
\[
 W(U)=\Law(S,\sigma\mid U),\qquad W_R(T)=\E[W(U)\mid T].
\]
Then $\E\norm{W-W_R}_{\TV}\to0$ by martingale convergence, after first truncating the degree. The public extension $M$ that supplies the next star of histories is a function of $U$. In the process with histories, the conditional step, averaged over $S$ given $T$, is the joint law of $(S,\sigma,M)$ given $T$. Replacing it by $W_R(T)\otimes\Law(M\mid T)$ costs at most $\E\norm{W-W_R}_{\TV}$ in mean total variation, by conditioning on $U$ before averaging. The $S$ marginal is unchanged. For the original tree, replace the true kernel of $\sigma$ given $(S,U)$ by the conditional kernel from $W_R$ given $S$. The mean error is at most twice the same bound, by adding and subtracting the joint law with the old marginal and the new kernel. Use an arbitrary common convention at zero denominators. At the initial edge or vertex, replace the true colour prior by its conditional mean given the public root data, again at vanishing cost.

\emph{Conclusion.} After these replacements the two processes agree. Given the public parent histories, the uncoloured extension supplies the next generation of the interior tree with the independent branching law. Histories pointing back towards the root along child edges are deterministic truncations of data already supplied. In particular the uncoloured extensions expose a single uncoloured tree, even when many histories overlap, and conditional on it both procedures use the same local kernels. By sequential coupling, the total cost is bounded by the sum of the mean conditional errors under the respective original processes. At each fixed distance the counting identity bounds this sum by a vanishing quantity, after truncating the reverse-path weight and using that errors are at most one. For the full-tree kernels use the same identity with the untruncated tree as a mark.
\end{proof}

The lemma compares a fixed number of generations. By itself it gives no approximation that is uniform through $R$ generations. The growing exploration needed in \cref{sec:onebit} is controlled separately, in the proof of \cref{lem:exterior}.

\subsection{Comparison with uniform formulas}
\begin{proposition}\label{prop:count}
Suppose \cref{cond:stability} holds, and write $\Delta_{R,K}$ for the supremum in \cref{lem:entropy} for the data above. If
\[
 \limsup_{R\to\infty}\limsup_{K\to\infty}\Delta_{R,K}\le0,
\]
then \eqref{eq:subexp} holds along a sequence with $m/n\to\asp$.
\end{proposition}

\begin{proof}
\emph{Entropy of the planted formula.} Use the profiles given by \cref{lem:entropy}, and permute the public classes uniformly among labelled vertices on each side. Write $M$ for the number of matched pairs, $m$ for the number of clauses, $n$ for the number of variables including terminals, and $N$ for the scale, so that $(n,m,M)/N\to(d_K,\alpha,k\alpha)$. Conditional on the classes, the log count $L(C)$ of type-respecting matchings is at least $\sum_i\log m_i!$, by first choosing the matched subsets. By Stirling's formula this lower bound is $\log M!-k\alpha NH((e_i/(k\alpha))_i)+o(N)$. \Cref{lem:entropy} bounds the entropy lost in planting the colours. Adding the two class permutation entropies and using \eqref{eq:shape}, the entropy of the public data is at least
\[
 \log M!+N\big(H^0_K-\Delta_{R,K}\big)-o(N).
\]

\emph{Completion.} Complete the matching to all $km$ clause sockets. If variable sockets are in excess, delete only unmatched ones. If they are in deficit, add sockets with fixed signs at distinct variables. Match the remaining sockets uniformly and independently. This adds $\log(km-M)!$ to the entropy, and $\log M!+\log(km-M)!$ differs from $\log(km)!$ by $o(N)$ because $km-M=o(N)$. Indeed, the difference is $\log\binom{km}{M}\le km\,\binent((km-M)/km)$. Here it matters that we use the entropy of a uniform completion: charging $\log N$ for each missing edge separately would be too large.

\emph{Forgetting the classes.} Erase the classes and keep only the ordered signed lists, the matching and, for now, the terminal flags. Given this object, the positions of all edited or unmatched sockets and their deleted data can be described with $o(N)$ nats. For $r=o(N)$ marked positions among at most $cN$ possibilities this costs at most $\log\binom{\lceil cN\rceil}{r}+O(r+\log N)=o(N)$ since the alphabet and the maximal degree are fixed and there are $o(N)$ exceptional positions. The old public classes can then be recovered, except within distance $R+1$ of an exceptional position. Indeed the incoming labels on a matched edge are exactly the outgoing labels computed on its other side, so unwinding the recursion to depth zero determines them, even if a vertex is visited repeatedly. Exceptional classes cost $o(N)$ by the bounded degree. Forgetting the terminal flags loses at most $O\big(d_K\binent(\E[D\ind_{D>K}]/d_K)\big)N+o(N)$, a coefficient that tends to zero with $K$.

\emph{The uniform model.} In the comparison model, choose the degrees from the multinomial law of $km$ independent uniform addresses, then fair signs and a uniform bijection of variable sockets to clause sockets. Each ordered signed graph with degrees $D_1,D_2,\dots$ then has probability $2^{-km}n^{-km}/\prod_iD_i!$. Under our completed law, the expected negative logarithm of this probability, less $\log(km)!$ and divided by $N$, tends as $N\to\infty$ to
\[
 k\alpha\big[1+\log2-\log(k\alpha/d_K)\big]+\E\big[\ind_{D\le K}\log D!\big].
\]
As $K\to\infty$ this tends to the entropy of a $\Poi(k\alpha)$ degree together with its fair signs, which is precisely $\lim_KH^0_K$. Indeed $-\log\Pp(D=j)=k\alpha-j\log(k\alpha)+\log j!$. Hence, in the successive limits, the relative entropy per unit scale of our completed law to the uniform model has upper limit at most the corresponding upper limit of $\Delta_{R,K}$, which is at most zero.

\emph{Local structure.} For any fixed depth, the limiting neighbourhood law in the completed construction is obtained by independently continuing from an edge conditional on its type and state. This follows by sampling the finitely many matched partners without replacement. Collisions and edits have vanishing probability for fixed $R,K$. Letting $K\to\infty$ gives the same description with the original depth-$R$ types. Indeed, the one-step probabilities on the countable set converge at every entry of positive mass, and the limiting laws have total mass one. One inducts on the depth, first restricting to a finite set of explored configurations of arbitrarily high probability. Finally \cref{lem:projection} compares with the planted tree.

\emph{Near satisfiability and transfer.} Assign the forced variables, and then apply a fixed number of pure-literal rounds. The limiting expected fraction of clauses still at risk is at most the corresponding probability on the tree. Count terminals and stars affected by completion or edits as malformed. Give arbitrary values at these stars and charge every nearby clause to the error. For any fixed radius the affected fraction tends to zero in the successive limits by local convergence and truncation of the exploration size. By \cref{lem:peel}, increasing the number of rounds gives a sequence along which the planted formula $\varphi$ has $\E V(\varphi)=o(n)$. This is a property of the formula alone. By Markov's inequality, $V(\varphi)=o(n)$ on events of planted probability $\pi\to1$. Finally, if the relative entropy to the reference law is $D$, the data processing inequality for the indicator of the event gives reference probability at least $\exp(-(D+\log2)/\pi)$. Since $D=o(n)$, diagonalizing in $R$, $K$ and the number of rounds gives \eqref{eq:subexp}.
\end{proof}

\section{Reducing the comparison to one bit}\label{sec:onebit}
The experiments in \cref{lem:entropy} can see both histories of a socket, and even at fixed histories they can distinguish three states. Here is the reduction we need.

\begin{proposition}\label{prop:reduction}
Under \cref{cond:stability},
\[
 \limsup_{R\to\infty}\limsup_{K\to\infty}\Delta_{R,K}\ \le\
 \sup\big\{\cF(Q):\ Q\ \text{calibrated}\big\}.
\]
\end{proposition}

Two uses of the fixed-array property drive the proof. Expanding the update through $R$ generations removes the opposite history from a signal (\cref{sec:opposite}). A further expansion shows that the difference between the states $\sR$ and $\sN$ on a variable branch dies out together with the pure-literal supports of \cref{sec:residual} (\cref{sec:eliminate}). After these two steps only one bit per occurrence remains, the warning, observed through a calibrated experiment (\cref{sec:after}).

\subsection{Information instead of likelihood}
First an identity that avoids likelihood ratios, and hence divisions by small prior probabilities, in the limiting arguments. At a star write $I_a$ for the mutual information between its tuple and the observations received at its sockets. At an edge write $I_i$ for the mutual information between its state and its two observations. Then
\begin{equation}\label{eq:MI}
 \Delta=\sum_ie_iI_i-\sum_ad_aI_a .
\end{equation}
Indeed, given the tuple, the observations at a star are independent. By the chain rule for relative entropy, $D_a+I_a$ is therefore the sum over the sockets of the relative entropies of the individual conditional observation laws to their reference laws, averaged over the tuple. The analogous edge sums $D_i+I_i$ contain the same terms, and by balance the two totals cancel. Mutual information with a hidden variable taking $L$ values is at most $\log L$. It changes by at most $2(\binent(\tau)+\tau\log L)$ when the joint law changes by $\tau$ in total variation, by the coupling argument of Step~2 in the proof of \cref{lem:entropy}.

\subsection{Removing the degree cutoff}
Fix $R$. As $K\to\infty$, extract subsequences of fixed arrays on every positive-mass type of the original countable model. Compactness of probability measures on the three-state simplex suffices. The limit is a fixed array for the countable model. Indeed, each finite positive-mass history, and each star of such histories, has its original limiting mass. Conditional on it, the observation laws converge weakly for each positive prior entry, by the formula $q(c)Q(\dd q)/\nu(c)$. Tuples of vanishing probability can be deleted at vanishing total variation cost. For the other tuples, the posterior update tested against a continuous function and multiplied by its normalizer is continuous, including at a zero normalizer. The sum over omitted incident stars is bounded by the mass of those stars for bounded tests. Finally \eqref{eq:MI} passes to the limit by continuity of finite-alphabet entropies of posteriors and uniform integrability of the degrees. It is therefore enough to bound $\Delta$ for any sequence of fixed arrays for the countable models with $R\to\infty$.

\subsection{The opposite history}\label{sec:opposite}
Call the tree on the sending side of a socket the \emph{interior} and the other tree the \emph{exterior}. Write $T=(T_{\rm in},T_{\rm out})$ for the pair of depth-$R$ types and $S$ for the edge state. In a fixed array the observation has a conditional kernel $K_{T,S}$, which may be specified arbitrarily for impossible states. The observation may take values in a larger alphabet than a probability simplex, and we use its posterior whenever the canonical experiment is needed.

\begin{lemma}\label{lem:exterior}
For either orientation there is a choice of equivalent observation kernels $K_{T,S}$, and there are kernels $K^*_{T_{\rm in},S}$ that do not depend on the exterior history, such that
\[
 \E\norm{K_{T,S}-K^*_{T_{\rm in},S}}_{\TV}=o_R(1)
\]
under the edge-rooted law, uniformly over the choice of fixed arrays.
\end{lemma}

The point is that the observation of a message is generated by the interior. The exterior history enters only through the prior, and its influence on the interior decays by \cref{lem:path}.

\begin{proof}
\emph{Expansion.} Expand the tree update through $R$ stars along every path. At each edge, given $T$ and $S$, draw the adjacent interior star, its states and its entering histories from the planted conditional law, and continue independently, using the given canonical observations at the boundary. This is exactly the process with histories of length $R$. By the fixed-array identity and Bayes' formula, the posterior computed at the root has the original law, also conditionally on the state. Indeed, if an observation gives a posterior $q$ of law $Q$, then the joint law of $q$ and the event $\{S=s\}$ is $q(s)Q(\dd q)$. So at each inner edge the entire observation can be replaced by $q$ for the purpose of the next update. This computation normally uses $T_{\rm out}$. We first prove the assertion for the \emph{raw} observation, consisting of the public data of the interior stars and the final boundary signals, with the states kept hidden.

\emph{Masking.} In this expansion the exterior history influences public types further down the tree only by deterministic copying. Mask the original exterior branch wherever it is copied, retaining the location of the cut. Equivalently, the public part of the output only needs to describe the interior tree through depth $2R$. Given $T$, this extension determines all interior classes and all copied histories. Conversely, every vertex of the extension is recorded by the observed classes, including on branches that end early. At a boundary edge $R$ steps from the initial edge, the history pointing back towards the root no longer contains any vertex of the original exterior. The raw experiment therefore uses one alphabet independent of the exterior and, for each fixed $T$, determines the same posterior as the original experiment.

Keeping the raw observation here is essential. For two different exterior histories, the same observation can give different posteriors, because Bayes' formula uses the prior for the particular history. The comparison below is between laws of the observation on its common alphabet.

\emph{The comparison process.} At every transition before the boundary, use as comparison the planted transition conditioned only on the masked pair of histories and the state. This comparison process depends only on the initial interior history and state, and the mask locations are determined by the ancestral path. For a given vertex, the random part of its step consists of the interior extensions (the entering histories on its child edges and its own socket data) and its tuple. The exterior labels passed to its children are then obtained deterministically, by truncating histories and adjoining the parent socket information. So the comparison process can be generated without knowing the deleted branch. At distance $R$ the boundary histories have lost all copies of the deleted branch, so the boundary kernels agree. We bound total variation by comparing the two processes with the generated states retained.

\emph{A sequential Hellinger bound.} For laws built step by step,
\begin{equation}\label{eq:seq}
 \norm{P-Q}_{\TV}^2\le4\sum_j\E_PH^2(P_j,Q_j),\qquad H^2(P,Q)=\int\big(\sqrt{\dd P}-\sqrt{\dd Q}\big)^2,
\end{equation}
where $P_j,Q_j$ are the laws of the next step given the same past. For a short proof, put $D(p,q)=(p-q)^2/(p+q)$ with $0/0=0$. If a prefix with masses $p,q$ is extended by conditional probabilities $a_i,b_i$, then
\[
 \sum_iD(pa_i,qb_i)-D(p,q)=\frac{4p^2q^2}{(p+q)^2}\sum_i\frac{(a_i-b_i)^2}{pa_i+qb_i}\le4p\sum_iD(a_i,b_i),
\]
and the increment is zero when $pq=0$. Telescope, and use $\sum_iD(a_i,b_i)\le2H^2(a,b)$ together with $\norm{P-Q}_{\TV}^2\le\frac12\sum D(P,Q)$, which follows from Cauchy--Schwarz. One may first truncate the number of visited vertices and pass to the limit. Trees through each fixed depth are finite almost surely, and all steps before the identical boundary kernels are countable.

\emph{Errors at distance $j$.} At distance $j<R$, compute the sum of the expected step errors by rooting at the current edge and summing over the reverse paths of length $j$ in its exterior, using the counting identity of \cref{lem:projection}. The step error depends only on the endpoint type, the state and the location of the cut. For each fixed string of indices of a reverse path, its existence is determined by the masked history, because the cut removes the branch \emph{after} the last choice of socket. This permits conditioning on the masked history without any extra bias on the removed branch.

For such a path, let $y$ be the actual exterior survey and $y'$ its value after independently resampling the original exterior branch, leaving all side trees unchanged. Let $x_0$ be the interior survey. Under the uncoloured shape law the two sides are independent. Given the full trees, the joint law of the state and the interior extension is obtained by first choosing the state by \eqref{eq:edge} and then using a kernel that depends only on the interior and the state. That kernel is the same under both completions. Consequently the expected squared conditional step error, summed over paths as above, is at most a universal constant times
\begin{equation}\label{eq:dist}
 \E\big[(L(y)-L(y'))^2+(\sqrt y-\sqrt{y'})^2\big].
\end{equation}
In detail, the joint law for the masked histories is the mixture obtained by resampling the deleted shape and averaging over the unrecorded completions. Joint convexity of $H^2$ permits the coupling just described, with the same interior and exterior side branches. To pass to the conditional transition, write the joint laws as $\alpha_sP_s$ and $\beta_sQ_s$, with $s$ the state. The triangle inequality and contraction under marginals give
\[
 \sum_s\alpha_sH^2(P_s,Q_s)\le2H^2(\alpha P,\beta Q)+2H^2(\alpha,\beta)\le4H^2(\alpha P,\beta Q).
\]
Finally, the three square roots in \eqref{eq:edge} vary by at most a constant times $|\Delta L(y)|+|\Delta\sqrt y|$, uniformly in $x_0$. For example, $\sqrt{(1-x_0)/(1-x_0y)}$ is bounded by one and $\frac12$-Lipschitz in $L(y)$, and the other two square roots contain the factor $\sqrt{(1-y)/(1-x_0y)}$, which has the same properties.

By \cref{lem:path}, the expected sum of the squared Hellinger errors at distance $j$ is at most $C\vartheta^j$ for some $\vartheta<1$. This alone gives no convergence for small $j$, so we use the interior history to obtain a second estimate.

\emph{A second estimate from the interior.} Write $T,\bar T$ for the current full and masked histories, $i$ for their common interior history, and $J$ for the existence of the chosen reverse path. The path was chosen by its socket indices, so $J$ is $\bar T$-measurable. In the notation of the joint laws above, $\beta_s(\bar T)=\E[\alpha_s(T)\mid\bar T]$ under the uncoloured shape law. Draw an independent completion of the interior conditional on $i$, and use its survey $x_0'$ in place of $x_0$, but \emph{only} in the probabilities of the state in \eqref{eq:edge}. Use the original interior to generate the step given that state, with a common convention at impossible states. The state marginals are unchanged. The two modified joint laws factor as $\alpha_sD_{s,i}$ and $\beta_sD_{s,i}$ with the same conditional kernel $D_{s,i}$, because the state now uses no information about the original unrecorded interior, and the uncoloured sides are independent.

By joint convexity and the square-root bound with the sides reversed, the squared Hellinger distance from each joint law to its own modified version is bounded on average by a constant times
\[
 \E\big[(L(x_0)-L(x_0'))^2+(\sqrt{x_0}-\sqrt{x_0'})^2\big]=O(\vartheta^R).
\]
Indeed, conditional on $i$, the mean squared change between two independent completions is twice the conditional variance. The Efron--Stein inequality over the independent boundary branches bounds this by the sum of the single-branch changes of \cref{lem:path}.

To use this second change with the weights of the first process, observe that
\[
 \E\Big[J\sum_s\alpha_sH^2(D_{s,i},Q_s)\Big]=\E\Big[J\sum_s\beta_sH^2(D_{s,i},Q_s)\Big],
\]
since all factors except $\alpha_s$ on the left are $\bar T$-measurable. The triangle inequality through $D_{s,i}$ gives the required conditional comparison. The reverse paths lie in the independent exterior, so summing the interior bound over them costs at most $B_0^{\,j}$ with $B_0=\max(k\alpha,k-1)$. Thus, for every fixed $m<R$, using the second estimate at distances $j<m$ and the first at $j\ge m$, the sum in \eqref{eq:seq} is at most
\[
 C\vartheta^R\sum_{j<m}B_0^{\,j}+C\frac{\vartheta^m}{1-\vartheta}.
\]
Letting $R\to\infty$ and then $m\to\infty$ proves the assertion for the raw observation, uniformly over the boundary experiments. The identical boundary kernels cannot increase the error.

\emph{Raw observation and posterior.} The kernels $K_{T,S}$ in the lemma are those of the raw observation. For each fixed $T$ it determines the same posterior as the original experiment, so the two experiments are equivalent, and the mutual informations in \eqref{eq:MI} are unchanged. The same argument does not compare the two posteriors directly, because the posterior depends on the exterior history through the prior.
\end{proof}

\subsection{A disagreement follows a pure-literal support}\label{sec:eliminate}
In \eqref{eq:MI}, expand every variable experiment by $2\ell+2$ steps and every clause experiment by $2\ell+3$ steps. The latter is a clause update with the $d$ expanded variable experiments as children. In both cases the last signals come from variable branches. For each fixed $\ell$ we can make the following two replacements at a cost $o_R(1)$ in \eqref{eq:MI}:
\begin{enumerate}[leftmargin=*]
\item use the full planted tree for the expansion, with independent signals $K^*$ of \cref{lem:exterior} at the boundary, given the states and the interior histories;
\item compute each mutual information conditionally on the full uncoloured tree.
\end{enumerate}
For the first, use the equivalent raw experiments at the boundary. \Cref{lem:projection} gives the change of tree in total variation, and replacing the boundary kernels by $K^*$ costs $o_R(1)$ more, by the counting identity at a fixed distance. The entropy continuity bound after \eqref{eq:MI} applies after truncating the initial degree. For the second, let $U$ be the uncoloured tree, $T$ the initial public data, $S$ the initial hidden data, $S_b$ the boundary states, $M$ the additional exposed histories and $O$ the boundary signals. Since $O$ depends only on $(S_b,M,T)$, and $T,M$ are functions of $U$,
\[
 I(S;U\mid T,M,O)\le I(S,S_b;U\mid T,M)\le I(S,S_b;U\mid T)=o_R(1).
\]
The last step is martingale convergence, since the list of states to a finite depth has finite entropy (encode also its shape, using the finite entropy of the Poisson law). Expanding $I(S;M,O,U\mid T)$ in both orders now gives $I(S;M,O\mid T)=I(S;O\mid U)+o_R(1)$.

Fix the full tree. Each expanded variable experiment depends only on the variable branch and on the state $S$ of its parent edge. Write $K_s$ for its observation law given $S=s$, using the interior transition even if the exterior makes $s$ impossible. With the support probabilities $s_\ell$ of \eqref{eq:peel}, we claim
\begin{equation}\label{eq:couple}
 \norm{K_{\sR}-K_{\sN}}_{\TV}\le\frac{s_\ell}{1-x}.
\end{equation}
Couple the two broadcasts as follows, using identical continuations whenever the states agree.
\begin{itemize}[leftmargin=*]
\item At a variable whose parent edge is in state $\sR$ in one copy and $\sN$ in the other, use identical incoming requests. In both copies they are conditioned on no opposite request. The outgoing states agree unless there is no other request at all. In that case the variable is free in the $\sN$ copy and forced in the $\sR$ copy, and its opposite sockets carry $\sN$ and $\sW$ respectively.
\item At a clause whose parent edge is in state $\sW$ in one copy and $\sN$ in the other, again use identical incoming warnings. In both copies the $d$ other variables are conditioned not to be all forced false. A disagreement continues only if exactly $d-1$ of them are forced false, and then the remaining one receives $\sR$ and $\sN$ respectively.
\end{itemize}
Hence any disagreement that reaches the boundary traces, in the $\sN$ copy, a chain of free variables joined by opposite-sign residual clauses whose other $k-2$ literals are all forced false. The last variable reached need not be free. Each preceding variable must have passed on the disagreement and is therefore free. The $2\ell+2$ steps give at least $\ell+1$ such variables, enough for a depth-$\ell$ support at the initial variable. If no disagreement reaches the boundary, the observations can be coupled identically. Given the parent state $\sN$, the variable branch is conditioned on the literal not being forced false, so the probability of a support is $s_\ell/(1-x)$. This proves \eqref{eq:couple}. The right side tends to zero in mean by \cref{lem:peel}, since $s_\ell\downarrow0$ almost surely and $s_\ell\le1-x$. We can therefore replace $K_{\sR}$ by $K_{\sN}$ in every expanded variable experiment at a cost $o_\ell(1)$, uniformly in $R$, using incidence counting and the same entropy continuity bound.

\subsection{Information after the identification}\label{sec:after}
After this identification, the conditional law of each directed observation depends on one binary state. The observation can be noisy.

On a variable branch, take the reference measure $xK_{\sW}+(1-x)K_{\sN}$. With respect to it, the three conditional densities of the observation, multiplied by $x,1-x,1-x$ respectively, are $(X,1-X,1-X)$, where $X$ is the posterior probability of the warning under this prior. In particular $\E[X\mid\text{interior tree}]=x$, so the observation is calibrated. At the outgoing clause, with $p=\prod_{i=1}^dx_i$, the three conditional densities multiplied by $1-p,p,1-p$ are
\[
 (1-Y,\,Y,\,1-Y),\qquad Y=\prod_{i=1}^dX_i,
\]
under the product reference. Indeed, for $\sR$ all $d$ children send $\sW$, and in the other two cases they are conditioned not to do so simultaneously. So on the variable side $\sR$ and $\sN$ now have the same observation law, and on the clause side $\sW$ and $\sN$ do. Terms with zero prior weight are interpreted as zero measures.

We now evaluate the right side of \eqref{eq:MI} with these kernels. At each star, the density of the joint observations relative to the product of the interior reference measures is $\Zv(X)/\Zv(x)$ or $\Zc(X)/\Zc(x)$, because the incoming bit weights multiply and the allowed weights sum to the consistency probability. At each edge the density is
\[
 \frac{X(1-Y)+(1-X)Y+(1-X)(1-Y)}{1-xp}=\frac{1-XY}{1-xp},
\]
summing over the three states. The two sides of the edge are independent under the reference law, so this factor is exactly the likelihood ratio for conditioning on consistency.

It matters that the clause factor keeps the product $Y=\prod_iX_i$ intact. Conditioning on consistency creates dependence between the literals of a clause, and multiplying separately conditioned marginals would lose it. For example, take three independent bits with probabilities $1/3,3/5,1/2$ and condition away the all-one tuple. The first two are then both one with probability $1/9$, while the product of their conditional marginals is $35/243$.

Under the product reference, $XY$ is a product of $k$ independent literal reports and $xp$ is the product of their priors. So the edge relative entropy coincides with the clause relative entropy. Their coefficients as relative entropies in \eqref{eq:Delta} are $-k\alpha$ and $\alpha$, giving the coefficient $-d\alpha$ in \eqref{eq:info}. The sums of conditional relative entropies of individual observations to their interior references cancel between stars and edges, exactly as in \eqref{eq:MI}. These quantities are integrable. For example, by \eqref{eq:edge} the variable-side terms are bounded by the averages of $-\log x$ and $-\log(1-x)$ weighted by the probabilities of $\sW$ and of its complement. The first is finite since $\nu(\sW)\le x$, and the second by \eqref{eq:spzero}. The clause side is similar. Hence
\[
 \Delta=\cF(X)+o_R(1)+o_\ell(1).
\]
All inputs at a star are independent under the product reference, by the interior dependence and the branching law. In particular, under the product reference and conditional on their surveys, the incoming reports are independent, with the respective conditional laws $Q(\dd X\mid x)$. The product reference is not the edge law. For example, if the two reports on an edge with priors $x,p\in(0,1)$ are fully revealing, then conditioning on consistency gives $\Pp(X=1)=x(1-p)/(1-xp)<x$ and $\Pp(X=Y=1)=0$.
For clarity, let $Q_{R,\ell}$ be the law obtained by first sampling one variable branch, then using its interior reference to sample the report. Interior dependence and the independent branch law give this same marginal at every incoming literal. The two errors above mean a term tending to zero for fixed $\ell$ as $R\to\infty$, and a term bounded uniformly in $R$ by a quantity tending to zero with $\ell$.

\begin{proof}[Proof of \cref{prop:reduction}]
Take the upper limit in $R$ with $\ell$ fixed in the formula for $\Delta$, and then let $\ell\to\infty$. The convergence of the conditional law of $X$ is never needed, because the bound $\cF(X)\le\sup_Q\cF(Q)$ is uniform in the calibrated law, which may change at each step.
\end{proof}

\subsection{The order of limits}\label{sec:limits}
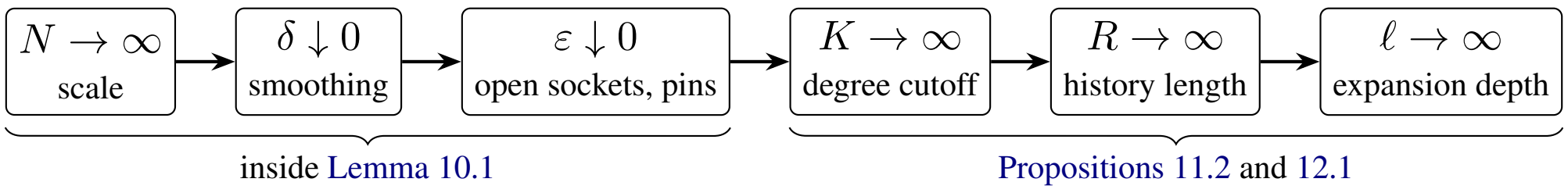
\begin{figure}[t]
\centering
\begin{tikzpicture}[
  st/.style={draw,rounded corners=2pt,font=\small,inner sep=3pt,align=center,minimum height=9mm},
  arr/.style={-{Stealth[length=2mm]},thick}]
\node[st] (n) {$N\to\infty$\\[-1pt]{\scriptsize scale}};
\node[st,right=5mm of n] (d) {$\delta\downarrow0$\\[-1pt]{\scriptsize smoothing}};
\node[st,right=5mm of d] (e) {$\eps\downarrow0$\\[-1pt]{\scriptsize open sockets, pins}};
\node[st,right=5mm of e] (K) {$K\to\infty$\\[-1pt]{\scriptsize degree cutoff}};
\node[st,right=5mm of K] (R) {$R\to\infty$\\[-1pt]{\scriptsize history length}};
\node[st,right=5mm of R] (l) {$\ell\to\infty$\\[-1pt]{\scriptsize expansion depth}};
\foreach \a/\b in {n/d,d/e,e/K,K/R,R/l} \draw[arr] (\a) -- (\b);
\draw[decorate,decoration={brace,amplitude=4pt,mirror}] ([yshift=-1mm]n.south west) -- ([yshift=-1mm]e.south east) node[midway,below=3pt,font=\scriptsize]{inside \cref{lem:entropy}};
\draw[decorate,decoration={brace,amplitude=4pt,mirror}] ([yshift=-1mm]K.south west) -- ([yshift=-1mm]l.south east) node[midway,below=3pt,font=\scriptsize]{\cref{prop:count,prop:reduction}};
\end{tikzpicture}
\caption{The limits in the reduction, from left to right. Each is taken with all parameters to its right held fixed.}
\label{fig:limits}
\end{figure}

Several parameters have been sent to their limits, and the order matters (\cref{fig:limits}). Inside \cref{lem:entropy}, at fixed exploration depth $\ell$, history length $R$ and degree cutoff $K$, the scale $N\to\infty$ first, then the smoothing radius $\delta\downarrow0$, and then the open fraction and pin probability $\eps\downarrow0$. Next $K\to\infty$ (\cref{prop:count} and the compactness step above), then $R\to\infty$ (\cref{lem:exterior}), and only then $\ell\to\infty$ (\cref{sec:eliminate}). All comparisons hold for every fixed array met along the way, and the final scalar bound is uniform in the calibrated law.

\section{Why only fixed points need to be checked}\label{sec:fixed}
\Cref{prop:reduction} ends with a supremum over \emph{all} calibrated laws. The following observation reduces it to a question about a single update. No interchange between iteration time and graph size is involved.

\subsection{The posterior update}
Given a calibrated law $Q$, compute \eqref{eq:sp} twice at a variable, with independent pairs $(x_i,X_i)$ from $Q$ at all input literals: once from the priors and once from the posteriors. Write $Z=\Zv(x)$ and $Z'=\Zv(X)$, let $A',B'$ be the products obtained by replacing every $x$ by $X$, and let $(u',w',F')$ be the resulting triple. Define $\cT Q$ to be the law of the pair $(u,u')$ \emph{under the weight $Z'/Z$}. Where $Z'=0$ the output may be defined arbitrarily, and likelihood-weighted quantities are taken by their zero limits.

Two laws are involved. Let $P_0$ be the product experiment given the tree inputs: the priors, and then the posteriors at the inputs drawn independently, each given only its own prior. The weighted star law is $\dd P_*=(Z'/Z)\,\dd P_0$. Applying the update to a star drawn from $P_*$ gives the output law. Input independence is a property of $P_0$. Under $P_*$ it fails in general, because the weight discards conflicting reports. For example, with one clause of each sign and fully revealing reports, two requests that occur together with probability $pq>0$ under $P_0$ never occur together under $P_*$.

Under $P_0$ the weight has conditional mean one given all the priors, and $\E_0[Z'u'\mid\text{priors}]=\E_0[A'(1-B')\mid\text{priors}]=A(1-B)=Zu$, because the products are multiaffine in independent inputs. So the weighting does not change the law of the priors, $\cT Q$ is again calibrated, and its first marginal is $T_\alpha\mu=\mu$, because $\mu$ is a fixed point of $T_\alpha$. The update $\cT$ acts on joint laws of a prior and a posterior. It is not the same as the update $T_\alpha$ of \cref{sec:discover}, which acts on the prior alone and keeps the original sampling law of the two lists.

\begin{lemma}[Improvement by a full update]\label{lem:max}
The maximum of $\cF$ over calibrated laws exists. For every calibrated $Q$,
\[
 \cF(\cT Q)>\cF(Q)\qquad\text{unless}\qquad \cT Q=Q .
\]
\end{lemma}

In particular every maximizer of $\cF$ is \emph{stationary}, $\cT Q=Q$. So \cref{cond:info} holds as soon as $\cF\le0$ for stationary calibrated laws. The lemma also holds away from the crossing, for any fixed point of $T_\alpha$ with $\E(1-x)^{-1}<\infty$.

\begin{proof}
\emph{Existence.} Testing the mean constraint against continuous functions of $x$ shows that the set of calibrated laws is weakly compact. Truncate the Poisson counts and cut off small prior denominators continuously. Apply the cutoffs to the priors alone. By the conditional bound following \eqref{eq:info}, the error is uniformly controlled, since the prior is fixed and $-\log Z$ is at most the sum of $-\log(1-p_i)$ over one sign. So $\cF$ is continuous and attains its maximum.

\emph{Improvement.} Write $c_{nl}=\E_QX^nx^l$ and $s_{nl}=\E_{\cT Q}X^nx^l$. Apply the identity of \cref{lem:spectral} below, with initial law $Q$ and final law $\cT Q$. Its integral term is nonnegative, and its polynomial term gives
\begin{equation}\label{eq:squares}
 \cF(\cT Q)-\cF(Q)\ \ge\ \alpha\sum_{n\ge2,\,l\ge0}\frac{s_{nl}^k-c_{nl}^k-k\,c_{nl}^{k-1}(s_{nl}-c_{nl})}{n(n-1)}.
\end{equation}
Every summand is nonnegative by convexity of $t\mapsto t^k$, and vanishes only if $s_{nl}=c_{nl}$. So equality of the scores forces all moments of order $n\ge2$ to agree. Orders $n=0$ and $n=1$ agree by calibration, since both laws have first marginal $\mu$ and $\E X x^l=b_{l+1}$. Polynomials determine measures on the square $[0,1]^2$, so $\cT Q=Q$.
\end{proof}

\subsection{One convexity principle, used twice}
In \eqref{eq:improve} we sampled two lists and improved a trial \emph{intensity} using their output. In \eqref{eq:squares} we keep the survey fixed and use the observations at a whole variable to improve the \emph{posterior law}. In both comparisons the powers come from the product of the other $k-1$ inputs at a clause, and the gain is a sum of convexity defects of $t\mapsto t^k$. For posteriors the second index $l$ keeps track of the dependence on the prior. Losing it would change the consistency weight $Z'/Z$.

\subsection{What stationarity supplies}
Use the weighted star to realize a stationary law. The priors are $(u,w,F)$. The posteriors $(u',w',F')$ have these conditional means. Exchanging the signs preserves their joint law. In particular $(u,u')\le(1-w,1-w')$ coordinatewise, and the two signs have the same marginal. Independent copies of this construction may be used at the next update. Thus every test of the two signs, or of the free probability, at a stationary variable applies to a maximizer. No independence between the two signs after weighting is assumed.

There are two distinct uses of a fixed point in the proof. \Cref{sec:entropy} established consistency of the whole array of three-state experiments, and \cref{sec:onebit} used this to remove the opposite history. The subsequent reduction to one bit may lose exact consistency. We may nevertheless enlarge the problem to all calibrated laws of one bit, because \eqref{eq:squares} recovers consistency at a maximum of the enlarged problem. This is why the computer only needs to check stationary laws.

\section{The spectral identity}\label{sec:spectral}
The identity used in \cref{lem:max} represents the change of $\cF$ between two calibrated laws as an integral of a convex remainder plus explicit polynomials in their moments. It is also the starting point of the numerical comparisons in the appendices. Throughout this section, $k\ge3$, $d=k-1$, $\alpha>0$ and $\la=k\alpha/2$ are arbitrary, and the survey law is any fixed law of $T_\alpha$ with $\E(1-x)^{-1}<\infty$.

\subsection{Moment arrays}
For a calibrated law $Q$ write, for $n\ge2$ and $l\ge0$,
\[
 c_{nl}=\E X^nx^l,\qquad c^\circ_{nl}=b_{n+l},\qquad c^\bullet_{nl}=b_{1+l},\qquad z_{nl}=c_{nl}^d,\qquad w_n=\frac1{n(n-1)}.
\]
The array $c^\circ$ belongs to the uninformative law $X=x$ and $c^\bullet$ to the fully informative law $X\in\{0,1\}$. Conditional Jensen gives $c^\circ\le c\le c^\bullet$. Pointwise powers of arrays are written as superscripts. Let $\langle\cdot,\cdot\rangle$ be the real inner product with weights $w_n$ and $\norm\cdot$ its norm. All these arrays have finite norm, because $\sum_ib_i<\infty$.

At a clause, write $p=\prod_{i=1}^dx_i$, $Y=\prod_{i=1}^dX_i$, $V=1-Y$ and $P=1-p$ for the other $d$ literals. Then $z_{nl}=\E Y^np^l$ and $\E[Y\mid x_1,\dots,x_d]=p$. Each incoming clause in the variable calculation supplies one pair $(p,Y)$. The exponent $n$ records the joint report of its other literals, and the exponent $l$ retains the dependence on their original surveys. For example, expanding the denominator $(1-xp)^{-1}$ introduces all powers $(xp)^l$. Keeping only the moments of $Y$ would lose information needed even to evaluate that denominator.

\subsection{Two Mellin variables}
We use one Mellin variable for the posterior product in the numerator and one for the prior product in the denominator. The modes $j,m\ge0$ are summed independently, and $s,t$ range over the real line. Put
\[
 \kappa=\tfrac{j+1}2+\ii s,\quad \dd\sigma=\frac{|\GE(\kappa-1)|^2}{j!}\frac{\dd s}{2\pi},\qquad
 \rho=\tfrac{m-1}2+\ii t,\quad \dd\tau=\frac{|\GE(\rho+1)|^2}{m!}\frac{\dd t}{2\pi}.
\]
The measure $\sigma$ has a pole at $j=1$, $s=0$, which the integrand will always cancel. Write $\beta_n(z)=(-1)^n\binom zn$ for the coefficients of $(1-y)^z=\sum_n\beta_n(z)y^n$, and for a real array $a$ put
\[
 \cU a=\Re\sum_{n\ge2,\,l\ge0}\beta_n(\kappa)\,\beta_l(\rho)\,a_{nl}.
\]
For an array of the form $z=c^d$ coming from a calibrated law, put
\[
 u_z=2\la\big(\Re\E V^\kappa P^\rho-1\big).
\]
For the two extreme laws this reads $u_{(c^\circ)^d}=2\la(\Re\E P^{\kappa+\rho}-1)$ and $u_{(c^\bullet)^d}=2\la(\Re\E P^{1+\rho}-1)$. We use $0^\kappa=0$. All these exponents are nonpositive. For $j=0$ this follows from $|V^\kappa|=V^{1/2}$ and conditional Jensen, and for $j\ge1$ from $|V^\kappa|\le V$ and $\E[V\mid p]=P$. We abbreviate the summed integral against $\sigma\otimes\tau$ by $\int$.

\begin{lemma}[Spectral identity]\label{lem:spectral}
The transforms satisfy the isometries
\begin{equation}\label{eq:isometric}
\begin{gathered}
 \int\Big|\sum_{n\ge2}\beta_n(\kappa)a_n\Big|^2\dd\sigma=\sum_nw_n|a_n|^2,\qquad
 \int\Big|\sum_{l\ge0}\beta_l(\rho)a_l\Big|^2\dd\tau=\sum_l|a_l|^2,\\
 2\int(\cU a)^2=\norm a^2,
\end{gathered}
\end{equation}
first on finite arrays and then by completion, the last for real arrays. Let $Q_*$ be a calibrated law with moment array $c^*$, let $\hat c$ be the moment array of $\cT Q_*$, and put $u_*=u_{(c^*)^d}$ and
\[
 \cB_k(v,t)=v^k-kvt^{k-1}+(k-1)t^k .
\]
Then for every calibrated $Q$ with moment array $c$ and $z=c^d$, we have $u_z-u_*=2\la\,\cU(z-(c^*)^d)$ and
\begin{equation}\label{eq:common-tangent}
 \cF(Q)-\cF(Q_*)=\int e^{u_*}\big(e^{u_z-u_*}-1-(u_z-u_*)\big)
 +\alpha\sum_{n,l}w_n\big[\cB_k(\hat c_{nl},c^*_{nl})-\cB_k(\hat c_{nl},c_{nl})\big].
\end{equation}
\end{lemma}

Two special cases explain the design. Taking $Q=\cT Q_*$ cancels the second polynomial in the brackets, giving \eqref{eq:squares}. Taking a stationary $Q_*$ cancels the first. In both cases we interpolate between the laws of whole clause messages $(p,Y)$.

Note that $\cB_k(v,t)\ge0$, being the gap between $v^k$ and its tangent at $t$. For $k=3$, $\cB_3(v,t)=(v-t)^2(v+2t)$.

\subsection{Two insertions and the spectral identity}
We use two exponents in the transform of our earlier paper~\cite[Lemma~7]{AV}. One treats the planted numerator and the other treats the denominator.

\emph{The denominator.} For $0<A,B\le1$ let $Z=A+B-AB$. Then
\begin{equation}\label{eq:mellin}
 Z^{-1}=\int A^\rho B^{\bar\rho}\,\dd\tau .
\end{equation}
Indeed, for $h>0$ the inverse Fourier transform of $|\GE(h+\ii t)|^2$ at $\log(A/B)$, with the factor $1/(2\pi)$, equals $\GE(2h)(AB)^h/(A+B)^{2h}$ by the beta integral. With $h=(m+1)/2$, mode $m$ therefore contributes $(AB)^m/(A+B)^{m+1}$, and the geometric series over $m$ sums to $1/(A+B-AB)$.

\emph{The numerator.} Put $y=AB/(A+B)$, so that $Z=(A+B)(1-y)$. Expanding $\Lambda(1-y)=-y+\sum_{j\ge2}y^j/(j(j-1))$ gives the absolutely convergent expansion
\[
 \Lambda(Z)=\Lambda(A+B)-AB\big(1+\log(A+B)\big)+\sum_{j\ge2}\frac{(AB)^j}{j(j-1)(A+B)^{j-1}}.
\]
The term with index $j\ge2$ is mode $j$ of $\int A^\kappa B^{\bar\kappa}\,\dd\sigma$, by the same Fourier formula with $h=(j-1)/2$ and $\GE(j-1)/j!=w_j$. Mode $0$ gives $\Lambda(A+B)-\Lambda(A)-\Lambda(B)$: differentiate once in each variable, use the beta integral with $h=1/2$, and then the boundary values at zero. In mode $1$ integrate $A^\kappa B^{\bar\kappa}-AB$ symmetrically in $s$. This gives $-AB\log\cosh(\frac12\log(A/B))$, by differentiating twice in $\log(A/B)$ after factoring out $AB$ and using $s^2|\GE(\ii s)|^2=|\GE(1+\ii s)|^2$. Since $\log\cosh(\frac12\log(A/B))=\log(A+B)-\log2-\frac12\log(AB)$, the terms omitted in this representation of $\Lambda(Z)$ are linear combinations of
\[
 \Lambda(A),\quad\Lambda(B),\quad AB,\quad B\Lambda(A),\quad A\Lambda(B).
\]
Call an \emph{insertion} the multiplication of $A$ or of $B$ by a factor $1-y$, followed by removal of the terms affine in $y$. Explicitly the operation on the first side is $f(A,B)\mapsto f(A(1-y),B)-f(A,B)+Ay\,\partial_A f(A,B)$ for positive products, with boundary values by continuity. Two insertions annihilate all five omitted terms. For two insertions on the same side this follows from $\Lambda(vw)=v\Lambda(w)+w\Lambda(v)$, and the mode-$1$ subtraction vanishes as well.

\emph{The isometries.} Apply this at $A=B=1$ with insertions $1-y$ and $1-y'$ on opposite sides. Then $Z=1-yy'$, and $\Lambda(1-yy')$ with its affine parts removed is $\sum_{n\ge2}w_n(yy')^n$. Hence
\[
 \int\big((1-y)^\kappa-1+\kappa y\big)\overline{\big((1-y')^\kappa-1+\kappa y'\big)}\,\dd\sigma=\sum_{n\ge2}w_n(yy')^n .
\]
In the numerator, for two insertions on the same side at $A=B=1$, the opposite product remains one and $Z=1$, so the analogous integral \emph{without} conjugation vanishes. For the denominator in \eqref{eq:mellin} use ordinary insertions, multiplying $A$ by $1-y$ and $B$ by $1-y'$ without subtracting affine terms. These opposite insertions give $1/(1-yy')=\sum_l(yy')^l$. These identities prove the two complex isometries and $\int\beta_n(\kappa)\beta_{n'}(\kappa)\,\dd\sigma=0$ for $n,n'\ge2$. Indeed, the geometric vectors $(y^n)_n$, $0\le y<1$, span a dense subspace by uniqueness of power series, and the identities define the isometries on this span. To identify the coefficients, expand the geometric vectors in norm about zero and test their images on compact sets of frequencies away from the pole, in finitely many modes. Ordinary binomial expansion on these sets identifies each coefficient. Taking real parts proves the third identity, since $(\Re w)^2=\frac12(|w|^2+\Re w^2)$ and the integral of the square vanishes.

\emph{The transform of $u_z$.} By the binomial expansion,
\[
 \E V^\kappa P^\rho=\sum_{n,l}\beta_n(\kappa)\beta_l(\rho)\,\E Y^np^l .
\]
The terms with $n=0,1$ do not depend on $Q$, because $\E[Y\mid p]=p$. So $u_z-u_*=2\la\cU(z-(c^*)^d)$, after taking expectations of the geometric vectors in both coordinates. Their tensor norm is at most $(1-p^2)^{-1/2}$, which is integrable. The identity includes $Y=1$ by continuity in the Hilbert space and pointwise convergence of the powers, and it also holds pointwise on the meshes used in the appendices. At fixed frequencies $|\beta_n(\kappa)|=O(n^{-1-\Re\kappa})$ and $\beta_l(\rho)=O(1)$ as $l\to\infty$, by the binomial recurrence or a ratio of gamma functions. So the double series converges absolutely, using $\sum_lb_{l+1}^2<\infty$.

\emph{The variable term along an interpolation.} Write $\Phi_{\rm v}(Q)$ for the variable term of \eqref{eq:info}, that is, $\Phi_{\rm v}(Q)=\E[\Lambda(\Zv(X))/\Zv(x)-\log\Zv(x)]$. Consider a clause report $(p,Y)$ generated by either of two calibrated input laws. The resulting joint laws have the same $p$-marginal and the same conditional mean $\E[Y\mid p]=p$. Write $\delta$ for their signed difference. Interpolate between them by mixture with parameter $\theta\in[0,1]$. Let $A,B$ be the two products of the $V$'s generated by this mixture, and $A_0,B_0$ the corresponding products of the $P$'s. Put $Z=A+B-AB$ and $Z_0=A_0+B_0-A_0B_0$. Then $\Phi_{\rm v}(\theta)=\E[\Lambda(Z)/Z_0-\log Z_0]$, and the second term does not depend on $\theta$.

The second derivative in $\theta$ inserts two clause reports, each integrated against $\delta$, with both choices of sign and a factor $\la^2$. To justify the differentiation, condition on the two list sizes and expand the product of the mixture laws. For each assignment of endpoint laws to the reports, calibration and Jensen give
\[
  \E\big[\,|\Lambda(Z)/Z_0-\log Z_0|\mid\text{priors}\,\big]\le -2\log Z_0.
\]
Only \emph{after} averaging over the priors do we use a linear bound in the total count $m$. In fact $-\log Z_0\le-\log B_0$, so the mean is at most $2m\,\E L(p)$. Differentiating twice selects at most $m(m-1)$ ordered pairs and expands each pair into four endpoint choices. The resulting polynomial majorant is Poisson integrable, uniformly in $\theta$. Use the numerator representation on $A,B$ and \eqref{eq:mellin} on $A_0,B_0$. An insertion on one side contributes the factor $g=\int V^\kappa P^\rho\,\dd\delta$, or its conjugate on the other side, because affine terms in $Y$ integrate to zero against $\delta$ even after fixing $p$. Summing over the two signs gives $2\Re g$ per insertion. Two insertions on the same sign are included. Each insertion kills its own affine term because the signed difference has mass and first moment zero conditionally on the prior, while the other clauses remain in the two products. Averaging over their Poisson counts therefore sums the contributions of arbitrarily many clauses at once. The expected background factor is
\[
 \E\,A^\kappa B^{\bar\kappa}A_0^\rho B_0^{\bar\rho}=\exp\big(2\la(\Re\E_\theta V^\kappa P^\rho-1)\big)=e^{u_\theta},
\]
where $u_\theta=(1-\theta)u_0+\theta u_1$ is affine in $\theta$ with slope $2\la\Re g$. Hence
\[
 \Phi_{\rm v}''(\theta)=\int e^{(1-\theta)u_0+\theta u_1}(u_1-u_0)^2 ,
\]
and Taylor's formula gives $\Phi_{\rm v}(1)-\Phi_{\rm v}(0)-\Phi_{\rm v}'(0)=\int e^{u_0}(e^{u_1-u_0}-1-(u_1-u_0))$.

These steps may first be carried out at fixed positive baseline products, with the two inserted signed measures conditional on $p,p'$ in a compact subset of $[0,1)$, and with the mode-$1$ integral symmetrized. In that mode each insertion factor is $O(|s|)$ near zero, because it vanishes at zero and $v|\log v|\le1/e$. After the affine cancellations, Cauchy--Schwarz and the isometries bound the absolute integral of the product of the insertion factors by $4(1-p^2)^{-1/2}(1-p'^2)^{-1/2}$. The absolute background factor has expectation at most one, by the same Jensen bound as for $u_z$. These bounds justify the integrations and the removal of the cutoffs. The numerator identities at a zero product hold by continuity, or directly since the two-insertion expression then vanishes.

\emph{The first derivative and the clause term.} Interpolate from the warning law of $Q_*$ to that of $Q$. An inserted clause on the conflicting sign multiplies $Z$ by $1-u'Y$ and $Z_0$ by $1-up$, where $(u,u')$ are the prior and posterior forced-false probabilities of the background variable. Calibration cancels the term with $\log Z$, leaving $\Lambda(1-u'Y)/(1-up)$ under the weight $Z/Z_0$. By sign symmetry, the background pair then has law $\cT Q_*$. Expand $\Lambda(1-v)=-v+\sum_{n\ge2}w_nv^n$ and the denominator geometrically. The linear part cancels against $\delta$, and the remaining coefficient of $w_n\E[Y^np^l]$ is $\E_{\cT Q_*}[u'^nu^l]=\hat c_{nl}$. This gives
\[
 \Phi_{\rm v}'(0)=2\la\,\big\langle\hat c,\ c^d-(c^*)^d\big\rangle .
\]
The same expansions in the clause term, with $k$ inputs, give $\sum_{n,l}w_n\big(c_{nl}^k-(c^\circ_{nl})^k\big)$ before multiplication by $d\alpha$. These series converge because $\sum_ib_i<\infty$. Combining, with $2\la=k\alpha$,
\[
 \cF(Q)-\cF(Q_*)=\int e^{u_*}\big(e^{u_z-u_*}-1-(u_z-u_*)\big)
 +\alpha\sum_{n,l}w_n\Big[k\,\hat c_{nl}\big(c_{nl}^d-(c^*_{nl})^d\big)-d\big(c_{nl}^k-(c^*_{nl})^k\big)\Big].
\]
The bracket equals $\cB_k(\hat c_{nl},c^*_{nl})-\cB_k(\hat c_{nl},c_{nl})$, which proves \eqref{eq:common-tangent}.\qed

\section{Verifying the two conditions}\label{sec:verify}
It remains to check \cref{cond:stability,cond:info} at $\asp(k)$ for every $k\ge3$. By \cref{lem:max}, \cref{cond:info} needs to be checked only on stationary laws. This section states what is checked, explains where the computer enters, and finishes the proof of \cref{thm:central}. The proofs of the numerical statements are in the appendices.

\Cref{app:reading} explains how the computer-assisted proofs are organized and which program checks each statement. The proofs for $k=3$ are in \cref{app:three-law,app:three-ends,app:three-middle}, and those for $k\ge4$ in \cref{app:four-law,app:four-ranges,app:four-details}.

\subsection{Three literals}
For $k=3$, the selected law is pinned down by a dyadic trial law $\xi$ with $64$ atoms. Put $r_0=4.26678429402444381061$.

\begin{lemma}[Locating the crossing for $k=3$]\label{lem:rho}
$|\asp(3)-r_0|<4\cdot10^{-21}$. Moreover the moments $b_i$ of the selected law and the moments $c_i$ of the trial satisfy
\[
 \sum_{i\ge1}\frac{(b_i+2c_i)(b_i-c_i)^2}{i}<10^{-20},\qquad
 \Big(\sum_{i\ge1}(b_i^2-c_i^2)^2\Big)^{1/2}\le2\cdot10^{-10}.
\]
\end{lemma}

The proof combines two certified residuals of the trial, $|\Gamma_{r_0}(\xi)|<2.5\cdot10^{-22}$ and a moment residual of $T_{r_0}\xi$ against $\xi$ below $6\cdot10^{-13}$, with the quantitative comparison and monotonicity results of our earlier paper~\cite[Propositions~10 and~13, Theorem~9, Lemmas~8 and~12]{AV}. The quotient of the eighteen-atom intensity in \cref{sec:unseeded} is about $7.36\cdot10^{-12}$ above $r_0$. This gives the upper bound $R_3<4.266784294032$. Locating the zero from both sides uses the selected law. The lemma locates the zero of the selected score. That this zero is the satisfiability threshold is \cref{thm:main}, whose proof uses \cref{thm:central} and \cref{sec:crossing,sec:below,sec:above,sec:proof-main}.

\begin{lemma}[Stability for $k=3$]\label{lem:stable}
\Cref{cond:stability} holds at $\asp(3)$ with $q=.99$ and $h(t)=\big((1-t)(1-.28t)\big)^{-1}$. Moreover $.428<b<.430$, so $z_0\le\exp(-6.3\cdot.428^2)<.32<b$.
\end{lemma}

\begin{theorem}[Information bound for $k=3$]\label{thm:gap}
At $k=3$, \cref{cond:info} holds, with equality precisely for $X=x$ and for complete revelation.
\end{theorem}

The proof uses a single coordinate $H\in[0,H_a]$ for the uncertainty in a \emph{clause} request, with $H=0$ for complete revelation and $H=H_a\approx.19909$ for no information. Near each end, an analytic argument applies. In between, the range $.005\le H\le.19625$ is covered by $19$ intervals. On each interval, a scalar bound and a matrix inequality are certified in interval arithmetic, using the spectral identity.

\subsection{Four or more literals}
For the operator $\cI$, the moment bounds for the selected laws and the response estimates of \cref{app:response-weight} give $\cI h\le.89h$, with $h=1+.58/(1-t)$ for $k=4,5$ and $h=1/(1-t)$ for $k\ge6$.

For \eqref{eq:J}, let $a=.4$, $s=d-1$, $f=1-2b$ and $\beta=d\la$. The integrand $\beta vF(1-at)/(1-au-(w+aF)tv)$ of $\cJ g/g$ is convex in $t/(1-at)$, so it suffices to check the endpoints. At $t=0$ use $\E[Fg(u)]\le f+\frac23\E[Fu]\le4f/3$, by sign symmetry. At $t=1$ bound $F/(1-au-(w+aF)v)$ by its chord in $v$ and use $\E[F/(1-w)]=z_0$. Thus
\[
 \frac{\cJ g}{g}\le\beta\max\Big\{\tfrac43fb^s,\ .8f(b^s-b_2^s)+z_0b_2^s\Big\}.
\]
The following upper bounds suffice. The last row uses $\varrho=2^{-k}$.
\[
\begin{array}{c|ccccc|c}
 k&\beta& b & b_2 & f & z_0 &\sup\cJ g/g\\\hline
 4&60&.475&.281&.0504&.120&.924\\
 5&212&.5&.30&.022&.0625&.778\\
 \ge6&k(k-1)2^{k-1}\log2&.5&.30&\varrho&2\varrho&.868
\end{array}
\]
Here $z_0\ge f$, and the expression is increasing in $b,b_2,f,z_0$. The bounds decrease from $k=6$ on, as one sees by multiplying out the two powers. For $z_0$ use $\la b^d$ with $b=(1-f)/2$ and the lower density bounds for the selected laws. For $k\ge6$, $\la b^d\ge k(\log2-1.1\varrho)(1-d\varrho)>(k-1)\log2$, since $k\varrho(1.1+d\log2)<\log2$ at $k=6$ and decreases afterwards. The lower bounds on the mean used here are $.4748$, $.489$ and $(1-\varrho)/2$ in the three rows. They give $z_0\le.32$ and $(d-1)z_0\le b$.

For the information condition we use two coordinates of a calibrated law,
\[
 h=\E(X-x)^2,\qquad g=\E[X(1-X)],\qquad h+g=b_1-b_2 .
\]
So $h=0$ means that the observation reveals nothing, and $g=0$ means that it reveals the bit.

\begin{proposition}[Stationary information bound for $k\ge4$]\label{prop:retained-overlap}
For $k\ge4$, every stationary calibrated law at $\asp(k)$ has $\cF(Q)\le0$, with equality only if $X=x$ almost surely or $X\in\{0,1\}$ almost surely.
\end{proposition}

\Cref{tab:ranges} shows how the range of $(h,g)$ is divided. \Cref{app:four-ranges} gives the proof.

\begin{table}[ht]
\centering\small
\renewcommand{\arraystretch}{1.12}
\begin{tabular}{@{}c >{\raggedright\arraybackslash}p{2.6cm} >{\raggedright\arraybackslash}p{2.6cm} >{\raggedright\arraybackslash}p{6.0cm}@{}}\toprule
$k$&Near no information&Near full information&In between\\\midrule
3&$H_a-H\le.00285$&$H\le.005$&19 intervals in $H$\\
4&$0<h\le.004$&$0<g\le.0158$&signed comparisons on 19,353 rectangles, a separate test on 5,203\\
5&$0<h\le.013$&$0<g\le.027$&720 rectangles in $h$ and the tenth posterior moment\\
6--16&$0<h\le.075$&$0<g\le G_k$&moment inequalities for $h>.075$\\
$\ge17$&$0<h\le.075$&$0<g\le G_k$&a scalar entropy estimate for $h>.075$\\\bottomrule
\end{tabular}
\caption{How the information condition is checked. Here $G_6=.030$ and $G_k=\min(.020,.35/k)$ for $k\ge7$. For exclusion it suffices to consider stationary calibrated laws of nonnegative score. The endpoint and interior tests may use the resulting joint law of both signs. The programs verify the finite inequalities. The deductions from those inequalities to statements about random formulas are in the text.}\label{tab:ranges}
\end{table}

At the crossing both $X=x$ and complete revelation have score zero, so complete revelation cannot be excluded by a strict sign argument. In the appendices it appears as the case $g=0$: the report is binary, so are the consistency indicators, and the posterior score vanishes.

\begin{proof}[Proof of \cref{thm:central}]
For $k=3$, \cref{lem:stable,thm:gap} give the two conditions. For $k\ge4$, the estimates above give \cref{cond:stability}. \Cref{prop:retained-overlap,lem:max} give \cref{cond:info}: a maximizer of $\cF$ exists and is stationary, so the maximum is at most zero. \Cref{thm:reduction} completes the proof.
\end{proof}

\section{Sublinear violations at the crossing}\label{sec:crossing}
\Cref{thm:central} is one estimate: along a sequence with $m/n\to\asp$ the formula $\widehat\PHI_k(n,m)$ is nearly satisfiable with probability at least $e^{-o(n)}$. This section and the next three turn it into the three statements of \cref{thm:main}. We work mostly with a Poisson number of clauses, which makes the density a continuous time parameter.

\smallskip\noindent\textbf{The Poisson model.} Clauses arrive at the times of a rate-one Poisson process, independently of each other. Each clause consists of $k$ independent uniform signed positions on $[n]$, so variables may repeat. The \emph{Poisson formula} at time $t$ consists of the clauses that have arrived by then. At time $\alpha n$ it is distributed as $\widehat\PHI_k(n,N)$ with $N\sim\Poi(\alpha n)$, and we write
\[
 \widehat V_n(\alpha)=V(\text{Poisson formula at time }\alpha n),\qquad e_n(\alpha)=\frac{\E \widehat V_n(\alpha)}n .
\]
In \cref{sec:proof-main} we return to formulas with exactly $\lfloor\alpha n\rfloor$ proper clauses.

\begin{lemma}[The energy]\label{lem:energy}
For each $\alpha\ge0$ the limit $e(\alpha)=\lim_ne_n(\alpha)$ exists and equals $\inf_ne_n(\alpha)$. It is nondecreasing in $\alpha$, and $0\le e(\beta)-e(\alpha)\le\beta-\alpha$ for $\beta\ge\alpha$. Moreover $\Var \widehat V_n(\alpha)\le2\alpha n$.
\end{lemma}

The existence of the limit is due to Bayati, Gamarnik and Tetali~\cite{BGT}. Here is a short proof by interpolation.

\begin{proof}
\emph{Subadditivity.} Split $n=n_1+n_2$ and put $p_i=n_i/n$. For $s\in[0,1]$ let $\varphi_s$ consist of $\Poi(s\alpha n)$ clauses on all $n$ variables, together with $\Poi((1-s)\alpha n_i)$ clauses within block $i$, for $i=1,2$. At $s=0$ the two blocks are independent formulas, and at $s=1$ we have the full formula. Adding a clause raises the minimum number of violations by one exactly when all its literals are false on every current minimizer, and leaves it unchanged otherwise. Let $a_i$ be the fraction of the $2n_i$ signed literals of block $i$ that are false on every minimizer. A clause on all variables picks block $i$ with probability $p_i$ at each position, so it raises the minimum with probability $(\sum_ip_ia_i)^k$. A clause within block $i$ does so with probability $a_i^k$. Differentiating the Poisson means,
\[
 \frac{\dd}{\dd s}\E V(\varphi_s)=\alpha n\,\E\Big[\Big(\sum_ip_ia_i\Big)^k-\sum_ip_ia_i^k\Big]\le0,
\]
by convexity of $t\mapsto t^k$. Hence $ne_n\le n_1e_{n_1}+n_2e_{n_2}$, and Fekete's lemma gives $\lim e_n=\inf e_n$.

\emph{Monotonicity} holds because adding clauses cannot decrease $V$. Coupling the two densities by $\Poi((\beta-\alpha)n)$ additional clauses, each of which raises $V$ by at most one, gives $0\le e_n(\beta)-e_n(\alpha)\le\beta-\alpha$, and the same for the limits. \emph{Variance.} Given the number $m$ of clauses, $\widehat V_n(\alpha)$ is a function of $m$ independent clauses that changes by at most one when one clause is replaced, so its conditional variance is at most $m$. The conditional mean is $1$-Lipschitz in $m$, so its variance is at most $\Var m=\alpha n$. Together, $\Var \widehat V_n(\alpha)\le\E m+\alpha n=2\alpha n$.
\end{proof}

\begin{proposition}\label{prop:zero-energy}
$e(\alpha)=0$ for every $\alpha\le\asp$. In particular $\widehat V_n(\alpha)/n\to0$ in probability and in mean for every $\alpha\le\asp$.
\end{proposition}

\begin{proof}
Take the sequence of \cref{thm:central}, with $m/n\to\asp$, and write $\widehat V_{n,m}=V(\widehat\PHI_k(n,m))$. Changing one clause changes $\widehat V_{n,m}$ by at most one, so by McDiarmid's inequality $\Pp(\widehat V_{n,m}\le\E \widehat V_{n,m}-t)\le\exp(-2t^2/m)$ for $t>0$. Comparing with $\Pp(\widehat V_{n,m}\le\eps_nn)\ge\exp(-\eps_nn)$ at $t=\E \widehat V_{n,m}-\eps_nn$ when this is positive (the other case is immediate) gives $\E \widehat V_{n,m}\le\eps_nn+\sqrt{m\eps_nn/2}=o(n)$. Passing to $\Poi(\asp n)$ clauses changes the mean by at most $\E|\Poi(\asp n)-m|\le|\asp n-m|+\sqrt{\asp n}$, which is $o(n)$. So $e_n(\asp)\to0$ along the sequence, and $e(\asp)=\inf_ne_n(\asp)=0$. Monotonicity gives $e(\alpha)=0$ for $\alpha\le\asp$, and Markov's inequality gives convergence in probability.
\end{proof}

\section{Exact satisfiability below the crossing}\label{sec:below}
A vanishing fraction of violations does not yet mean satisfiability. The following argument closes the gap at every strictly smaller density. It is a short version of the proof of Panchenko~\cite[Sections~5--6]{P}, which adapts a deletion estimate of OpenAI~\cite[Lemma~4.1 and Proposition~4.6]{OAI3} for $3$-SAT. The split of the incident clauses by sign in the proof of \cref{lem:deletion-tail} is that of OpenAI~\cite[proof of Lemma~4.1]{OAI3}. The comparison of short and full clauses is the replacement principle of Carenini~\cite[Theorem~4.3 and Lemma~6.1]{Carenini145}, in the form given by Panchenko~\cite[Lemma~6.3]{P}. With independent positions a new clause eliminates the surviving candidates with probability exactly $\beta^{k-1}$ or $\beta^k$, so no finite-size correction appears in that comparison.

\begin{proposition}\label{prop:robust}
Let $0\le a<b$. If $e(b)=0$, then $\Pp(\widehat V_n(a)=0)\to1$.
\end{proposition}

\subsection{The idea}
Run the clause process up to time $bn$. Suppose the formula is already unsatisfiable at time $an$, yet at time $bn$ some assignment violates at most $j$ clauses. Deleting one variable from each violated clause, together with all clauses containing it, leaves a satisfiable formula at time $bn$. So the freedom to delete $j$ variables buys more than $(b-a)n$ units of time. We show that each additional deletion buys, on average, only a little time, and that $j=\eps n$ deletions buy $O(\eps^{c}n)$ time for some $c>0$.

For $0\le j\le n$, let $F_j$ be the first time at which no deletion of at most $j$ variables leaves a satisfiable formula, capped at $bn$. Deleting a variable removes all clauses containing it. For a variable $v$, let $F_j^{+v}$ be defined in the same way, except that $v$ may be deleted in addition to the $j$ other variables. Put
\[
 \Delta=F_j^{+v}-F_j\ge0,\qquad \pi=\frac{2(k-1)}k>1 .
\]

\begin{lemma}[A prescribed deletion buys little]\label{lem:deletion-tail}
There is $C_0=C_0(k,b)$ such that for all $n\ge2$, $0\le j\le n$, $v\in[n]$ and $u\ge0$,
\[
 \Pp(\Delta>u)\le C_0(1+u)^{-\pi}.
\]
\end{lemma}

The exponent exceeds one because both values of $v$ must be blocked. Independence is used for disjoint Poisson lists after conditioning on the base, before the stopping-time argument.

\subsection{Tail estimate for one prescribed deletion}
Constants may depend on $k$ and $b$. The clauses avoiding $v$ form the \emph{base}. Its \emph{candidates} at time $t$ are the pairs $(D,\sigma)$, where $D$ is a set of at most $j$ variables other than $v$, and $\sigma$ is an assignment of the remaining variables other than $v$ that satisfies every base clause present at time $t$ and avoiding $D$. Call this family $U_t$. It decreases in $t$. A new clause \emph{rejects} a candidate if it avoids its deletions and all its literals are false under its assignment.

On the event $\Delta>0$, the family $U_{F_j}$ is nonempty: deleting $v$ together with some $D$ still leaves a satisfiable formula at time $F_j$. On the other hand, no candidate in $U_{F_j}$ extends to $v$. For both values of $v$, the extended assignment is rejected by some clause containing $v$, since otherwise deleting $D$ alone would suffice at time $F_j$.

\emph{Short clauses.} For a nonempty family $U$ of candidates, let $q(U)$ be the probability that a $\Poi(L_0)$ number of independent $(k-1)$-clauses on the variables other than $v$ rejects every member of $U$, where $L_0=kb$. On $\{\Delta>0\}$ put $Q=q(U_{F_j})$, and $Q=0$ otherwise.

\emph{Two signs.} For every $z\ge0$,
\[
 \Pp(\Delta>0,\ Q\le z)\le(z+C_1/n)^2 .
\]
Indeed, condition on the whole base up to time $bn$, and let $U^*$ be the smallest nonempty family among the $U_t$ with $q(U_t)\le z$, if there is one. On the event in question, $U^*\subseteq U_{F_j}$, so both extensions to $v$ of every member of $U^*$ have been rejected. Fix a value of $v$. The clauses up to time $bn$ in which $v$ occurs exactly once, with a literal false under this value, form a Poisson list, independent of the base. Their other $k-1$ positions are uniform on the other variables, and their mean number is at most $L_0$. So these short clauses reject every member of $U^*$ with probability at most $q(U^*)\le z$. For each value also include the clauses with multiple occurrences of $v$ all false under this value. The probability of any such additional clause for a given value is at most $b\binom{k}{2}/n$ by the union bound on pairs of positions. Clauses with both signs of $v$ cannot reject an extension. Thus the enlarged lists for the two values are disjoint Poisson thinnings, independent of each other and of the base. Each rejects all of $U^*$ with probability at most $z+C_1/n$, which proves the square.

\emph{Future clauses.} For a fixed family $U$, let $p_k(y)$ be the probability that a $\Poi(y)$ number of full $k$-clauses on the other variables rejects all of $U$. For $y>0$ we claim
\[
 p_k(y)\ge q(U)-L_0(L_0/y)^{k-1}.
\]
For $0\le s\le1$ take independent counts $\Poi((1-s)L_0)$ of short clauses and $\Poi(sy)$ of full clauses. The elimination probabilities at the two endpoints are $q(U)$ and $p_k(y)$. A clause eliminates all surviving candidates exactly when each of its literals is false on, and avoids the deletions of, every survivor. If $\beta$ is the fraction of signed literals with this property, a new full clause eliminates all survivors with probability $\beta^k$ and a short one with probability $\beta^{k-1}$. So the derivative of the elimination probability is $\E[(y\beta^k-L_0\beta^{k-1})\ind\{\text{survivors exist}\}]$, and $y\beta^k-L_0\beta^{k-1}\ge-L_0(L_0/y)^{k-1}$ for $\beta\in[0,1]$. This proves the claim.

For $q=q(U)>0$, use batches of mean $y_0=L_0(2L_0/q)^{1/(k-1)}$. Each batch eliminates $U$ with probability at least $q/2$ by the claim. So the probability that some member of $U$ survives full clauses of total mean $y$ is at most $2\exp[-y(q/(2L_0))^{\kappa}]$, with $\kappa=k/(k-1)$. This bound also holds at $q=0$.

\emph{Combining.} The time $F_j$ is a stopping time for the clause process. Return now to the filtration of the full process. The event $\Delta>0$ is measurable at $F_j$, since it is $\{F_j<bn,\ U_{F_j}\ne\varnothing\}$, and $Q$ is measurable there too. After $F_j$, base clauses keep arriving at rate $(1-1/n)^k\ge2^{-k}$, independently of the past. For $\Delta>u$ some member of $U_{F_j}$ must survive $u$ further units of time. So with $c=2^{-k}(2L_0)^{-\kappa}$ and $1\le u\le bn$,
\begin{align*}
 \Pp(\Delta>u)&\le2\E\big[\ind_{\{\Delta>0\}}e^{-cuQ^\kappa}\big]
 =2\int_0^\infty e^{-w}\,\Pp\big(\Delta>0,\ cuQ^\kappa\le w\big)\,\dd w\\
 &\le2\int_0^\infty e^{-w}\Big[\Big(\frac w{cu}\Big)^{1/\kappa}+\frac{C_1}n\Big]^2\dd w .
\end{align*}
Here we wrote $e^{-x}=\int_x^\infty e^{-w}\dd w$ and used the two-sign estimate. Since $2/\kappa=\pi$ and $n^{-2}\le b^2u^{-2}\le b^2u^{-\pi}$ for $1\le u\le bn$, the right side is at most $C_2u^{-\pi}$. Since $\Delta\le bn$ always, this proves the lemma.\qed

\subsection{From one deletion to many}
\begin{lemma}\label{lem:many-deletions}
There is $C_3=C_3(k,b)$ such that $\E(F_j-F_0)\le C_3n(j/n)^{1-1/\pi}$ for $0\le j\le n$.
\end{lemma}

\begin{proof}
For $1\le i\le j$, at least $i$ variables $v$ satisfy $F^{+v}_{i-1}=F_i$. Indeed, we always have $F^{+v}_{i-1}\le F_i$. Just before time $F_i$, some set of at most $i$ deletions leaves a satisfiable formula. Enlarge it to exactly $i$ variables, which still works. For each $v$ in this set, $v$ together with the other $i-1$ deletions works up to time $F_i$, so $F^{+v}_{i-1}\ge F_i$. By Markov's inequality and \cref{lem:deletion-tail},
\[
 \Pp(F_i-F_{i-1}>u)\le\frac1i\sum_v\Pp(F^{+v}_{i-1}-F_{i-1}>u)\le\min\Big(1,\frac{C_0n}{i}(1+u)^{-\pi}\Big).
\]
Integrating in $u$ gives $\E(F_i-F_{i-1})\le C(n/i)^{1/\pi}$, because $\pi>1$, and summing over $i\le j$ gives the claim.
\end{proof}

\begin{proof}[Proof of \cref{prop:robust}]
If $\widehat V_n(b)\le j$, then deleting one variable from each violated clause of a minimizing assignment leaves a satisfiable formula at time $bn$, so $F_j=bn$. The Poisson formula at time $an$ is unsatisfiable exactly when $F_0\le an$. Hence, by Markov's inequality and \cref{lem:many-deletions},
\[
 \Pp(\widehat V_n(a)>0)\le\Pp(\widehat V_n(b)>j)+\Pp\big(F_j-F_0\ge(b-a)n\big)
 \le\Pp(\widehat V_n(b)>j)+\frac{C_3}{b-a}\Big(\frac jn\Big)^{1-1/\pi}.
\]
Take $j=\lfloor\eps n\rfloor$. Since $e(b)=0$, the first term tends to zero by Markov's inequality. Let $n\to\infty$ and then $\eps\downarrow0$.
\end{proof}

\section{Linear violations above the crossing}\label{sec:above}
Above $\asp$ we need a lower bound on the number of violations. We obtain it from an interpolation inequality that compares the random formula with a family of independent ``auxiliary'' constraints. The method goes back to Franz and Leone~\cite{FL} and Panchenko and Talagrand~\cite{PT}. It was used for upper bounds on the threshold by Ding, Sly and Sun~\cite{DSS} and in our earlier paper~\cite{AV}. We present it for the one-level trials needed here, with an exact remainder. \Cref{app:interp} extends it to general hierarchies.

\subsection{One-level trials}
An \emph{auxiliary input} imitates a literal whose status is partly known. It carries a \emph{public} parameter, drawn from some law, and a \emph{private} strength in $[0,1]$, drawn from a conditional law given the public parameter. A \emph{one-level trial} $\trial$ consists of these two laws and a mark $y>0$. For a random payoff $X$ we put
\[
 \cR_y(X)=\frac1y\log\E_{\rm priv}e^{yX},
\]
where $\E_{\rm priv}$ integrates the private strengths only, with all public data fixed. Two local energies are defined from fresh auxiliary inputs.
\begin{itemize}[leftmargin=*]
\item \emph{Site energy.} A variable receives $\Poi(k\alpha)$ \emph{charges}, each from a factor with a fair sign and $d$ auxiliary inputs. A factor charges the minimum of its $d$ strengths if the variable's value falsifies its sign, and zero otherwise. Let $E_{\rm v}$ be the smaller of the two total charges, over the two values of the variable. Put $\cS_\alpha(\trial)=-\E\cR_y(-E_{\rm v})$.
\item \emph{Clause energy.} For $k$ auxiliary inputs let $E_{\rm c}=\min_{i\le k}x_i$, and put $\cL(\trial)=-\E\cR_y(-E_{\rm c})$.
\end{itemize}
The outer expectations average the public data. Define
\[
 \Phi_\alpha(\trial)=d\alpha\,\cL(\trial)-\cS_\alpha(\trial).
\]

\begin{proposition}[Interpolation with an exact remainder]\label{prop:interp}
For every $n$, every $\alpha\ge0$ and every one-level trial $\trial$, there are random variables $\pr=\pr(s),\qa=\qa(s)$ in $[0,1]$, defined below, such that
\begin{equation}\label{eq:interp}
 e_n(\alpha)+\Phi_\alpha(\trial)=\alpha\int_0^1\E\big[\pr^k-k\,\pr\,\qa^{k-1}+(k-1)\qa^k\big]\,\dd s\ \ge\ 0 .
\end{equation}
In particular $-e(\alpha)\le\Phi_\alpha(\trial)$, and $e(\alpha)>0$ whenever some one-level trial has $\Phi_\alpha(\trial)<0$.
\end{proposition}

The integrand is the gap between $\pr^k$ and its tangent at $\qa$, so it is nonnegative for every $k$, odd or even.

\begin{proof}
\emph{Three kinds of factors.} For $s\in[0,1]$ take independent Poisson numbers of the following factors. A \emph{real occurrence} is a uniform signed literal on $[n]$, and its strength under an assignment is its falsity bit. Every factor costs the minimum of the strengths of its $k$ inputs.
\[
\begin{array}{c|c|c|l}
\text{mean number}&\text{real occurrences}&\text{auxiliary inputs}&\text{cost}\\\hline
 s\alpha n&k&0&\text{violation indicator}\\
 (1-s)k\alpha n&1&d&\text{falsity bit times minimum input}\\
 sd\alpha n&0&k&\text{minimum input}
\end{array}
\]
For the total cost $H_s(\sigma)$, put $P_n(s)=n^{-1}\E\cR_y(-\min_\sigma H_s(\sigma))$. At $s=0$ the variables separate. Each variable receives $\Poi(k\alpha)$ factors of the second kind, so $P_n(0)=-\cS_\alpha(\trial)$, because the payoff is additive over independent private inputs. At $s=1$ the auxiliary factors are independent of the assignment, and the minimum is $\widehat V_n(\alpha)$ plus a sum of $\Poi(d\alpha n)$ independent clause energies. So $P_n(1)=-e_n(\alpha)-d\alpha\cL(\trial)$. Thus $e_n(\alpha)+\Phi_\alpha(\trial)=P_n(0)-P_n(1)$.

\emph{One addition as a test.} Fix the old public data, and the public data of one added factor. Let $X=-\min H$ and $X'=-\min(H+c)$, where $c(\sigma)\in[0,1]$ is the cost of the new factor. Then $D=X-X'\in[0,1]$. Write $\widehat\E$ for the private expectation tilted by $e^{yX}/\E_{\rm priv}e^{yX}$. This tilt leaves the private strengths of the new inputs untilted, since $X$ does not depend on them. With $q=1-e^{-y}$,
\[
 \cR_y(X)-\cR_y(X')=-\frac1y\log\widehat\E e^{-yD}=G\big(\widehat\E\,\Pp(T\le D\mid D)\big),\qquad
 G(z)=-\frac{\log(1-qz)}{y},
\]
where $T$ is a threshold with density $ye^{-yt}/q$ on $(0,1)$, because $e^{-yD}=1-q\,\Pp(T\le D\mid D)$. The function $G$ is the probability generating function of a positive integer $M$ with $\Pp(M=m)=q^m/(my)$. Hence
\begin{quote}
$\cR_y(X)-\cR_y(X')$ is the probability that all of $M$ independent \emph{leaves} pass. Each leaf draws the old private strengths from the tilted law, fresh private strengths for the new inputs, and a threshold $T$, and it passes if $T\le D$.
\end{quote}
Now $D\ge T$ exactly when every input of the new factor passes the following test at that leaf. Keep the assignments with old cost strictly below $\min H+T$. A real literal passes if it is false on every kept assignment. An auxiliary input passes if its strength is at least $T$. Indeed, if a real literal fails the test, a kept assignment satisfying that literal pays zero extra. If an auxiliary input fails, choose an old minimizer. Its added cost is at most that strength, strictly below $T$. In either case $D<T$. Conversely, if all inputs pass, every kept assignment pays at least $T$ more, and the others already cost at least $\min H+T$.

\emph{The derivative.} Given the old public data, the number of leaves, the old tilted samples and the thresholds, let $\pr$ be the fraction of the $2n$ signed literals that pass at every leaf, and $\qa$ the probability that a fresh auxiliary input passes at every leaf, drawing its public parameter once for the whole tree and averaging the independent private draws at the leaves conditional on that parameter. Fresh inputs are independent, so the three kinds of additions succeed with probabilities $\pr^k$, $\pr\qa^{d}$ and $\qa^k$. The $k$ real positions are independent even though their labels may coincide. Differentiating the Poisson means,
\[
 P_n'(s)=-\alpha\,\E\pr^k+k\alpha\,\E\pr\qa^{d}-d\alpha\,\E\qa^k .
\]
The differentiation is justified because each addition changes the payoff by at most one. Integrating over $s\in[0,1]$ gives \eqref{eq:interp}. Finally $e=\inf_ne_n$ by \cref{lem:energy}.
\end{proof}

\subsection{The thinned survey}
We now build a negative one-level trial above $\asp$ from the selected survey. Recall the selected tree of \cref{sec:selected-tree} at $\asp$, with $\la_{\rm SP}=k\asp/2$. Draw $(u,w,F)$ as in \eqref{eq:sp}, and form the random field
\[
 \nu=u\,\delta_{+1}+w\,\delta_{-1}+F\,\delta_0 .
\]
An auxiliary input with sign $J$ samples a field $h$ from $\nu$ and has strength $(Jh)_+$. So its strength is one with probability $u$ if $J=+1$ and $w$ if $J=-1$, and in either case this probability has law $\mu$. It is convenient to draw the triple $(u,w,F)$ before the sign, because the field then has the form required by the trials of \cref{sec:mp}.

Fix $\alpha>\asp$ and put $t=(\asp/\alpha)^{1/d}<1$. The \emph{thinned survey} keeps each auxiliary input with probability $t$ and otherwise sets its strength to zero. The choice is public. Denote the resulting one-level trial with mark $y$ by $\trial_t(y)$.

\begin{proposition}\label{prop:thinned}
Let $a=-\E\log\Zv$ and $C=-\E\log\Zc$ for the selected tree at $\asp$, so that $a=d\asp C>0$, and let $D_0=\E(\Zv^{-1}-1)$. Then $D_0<\infty$ and
\begin{equation}\label{eq:thinned}
 y\,\Phi_\alpha(\trial_t(y))\le-a(1-t)+D_0e^{-y}.
\end{equation}
In particular, for every $\alpha>\asp$ there is a one-level trial with $\Phi_\alpha<0$, and $e(\alpha)>0$.
\end{proposition}

\begin{proof}
A site factor can charge only if all $d$ inputs are kept. The number of kept factors of each sign is $\Poi(\la t^d)$, with $\la t^d=k\alpha t^d/2=\la_{\rm SP}$. So the kept factors form exactly the selected tree. Thinning has reduced the density back to $\asp$ on the variable side. A correction clause needs all $k$ inputs kept, which leaves the coefficient $d\alpha t^k=d\asp t$.

Conditionally on the public data, the charges are independent Bernoulli variables. The probability of zero total cost is $\Zv$ at a site and $\Zc$ for a kept correction clause, and any positive cost is at least one. Hence $\cR_y(-E_{\rm v})\le y^{-1}\log(\Zv+(1-\Zv)e^{-y})$ and $\cR_y(-E_{\rm c})\ge y^{-1}\log\Zc$ on the kept event. Therefore
\[
 y\Phi_\alpha(\trial_t(y))\le\E\log\big(\Zv+(1-\Zv)e^{-y}\big)-d\asp t\,\E\log\Zc
 \le-a+D_0e^{-y}+at ,
\]
using $\log(\Zv+(1-\Zv)e^{-y})\le\log\Zv+(\Zv^{-1}-1)e^{-y}$ and $-d\asp t\,\E\log\Zc=d\asp tC=at$. This is \eqref{eq:thinned}. The identity $a=d\asp C$ is the zero-complexity identity \eqref{eq:spzero}, and $a>0$ because $\mu\ne\delta_0$. Finally $\Zv\ge B$ and $\E B^{-1}=\exp(\la_{\rm SP}(\E(1-p)^{-1}-1))<\infty$, because $\E(1-p)^{-1}\le\E(1-x)^{-1}<\infty$.

For large finite $y$ the right side of \eqref{eq:thinned} is negative, and \cref{prop:interp} gives $e(\alpha)\ge-\Phi_\alpha(\trial_t(y))>0$.
\end{proof}

Choosing $y$ well gives a rate. At $\alpha=\asp+h$ we have $a(1-t)=Ch+O(h^2)$, and $y=\log(1/h)+\log\log(1/h)$ in \eqref{eq:thinned} gives
\[
 \liminf_{h\downarrow0}\frac{\log(1/h)}{h}\,e(\asp+h)\ \ge\ C .
\]
Indeed $e^{-y}=h/\log(1/h)$ at this $y$, so the right side of \eqref{eq:thinned} is $-Ch+D_0h/\log(1/h)+O(h^2)$. After division by $y\sim\log(1/h)$ the second term is negligible against the first. No differentiability of $e$ is used.

\subsection{An upper bound from any intensity}
\begin{proof}[Proof of \cref{cor:upper}]
Let $\alpha>R_k(\omega)$ and $\xi=a(\omega)$, an admissible nonzero survey law by \cref{lem:SB-finite}. Then $G_\alpha(\omega)>0$, so $\Gamma_\alpha(\xi)\ge G_\alpha(\omega)>0$ by \eqref{eq:improve}. Take the one-level trial in which each auxiliary input has a public probability $x\sim\xi$ and a private Bernoulli strength of mean $x$. Total costs are then integers, so as $y\to\infty$,
\[
 y\cS_\alpha\uparrow-\E\log\Zv,\qquad y\,d\alpha\cL\uparrow-d\alpha\,\E\log\Zc,
\]
by monotone convergence, with the two lists of intensity $\Omega_\alpha(\xi)$ and $k$ inputs of law $\xi$ in $\Zc$. Both limits are finite, because $-\log\Zv$ is at most the sum of $-\log(1-p)$ over one sign, and $-\log\Zc\le L(x_1)$. Hence $y\Phi_\alpha\to-\Gamma_\alpha(\xi)<0$, so $\Phi_\alpha<0$ for large $y$ and $e(\alpha)>0$ by \cref{prop:interp}. Linear violations with high probability follow from the variance bound in \cref{lem:energy}, as in \cref{sec:proof-main}.
\end{proof}

\section{Proof of the main theorem}\label{sec:proof-main}
\begin{proof}[Proof of \cref{prop:identify}]
The selected law gives $R_k(\Omega_{\asp}(\mu))=\asp$, so $\avar\le\asp$. Suppose $R_k(\omega)<\asp$ for some $\omega$. Choose $\alpha$ with $R_k(\omega)<\alpha<\asp$. By the proof of \cref{cor:upper}, $e(\alpha)>0$, contradicting \cref{prop:zero-energy}. So $\avar=\asp$, and $\Omega_{\asp}(\mu)$ attains the infimum. The statements about minimizing intensities follow from \cref{prop:var} and $G_\alpha(\Omega_\alpha(\xi))=\Gamma_\alpha(\xi)$.
\end{proof}

\begin{proof}[Proof of \cref{thm:main}]
By \cref{prop:identify}, the infimum in \eqref{eq:threshold} is attained and equals $\asp$. We prove the remaining statements with $\asp$ in place of $\avar(k)$.

Realize $\widehat\PHI_k(n,\lfloor\alpha n\rfloor)$ as the first $\lfloor\alpha n\rfloor$ clauses of the Poisson model.

\emph{Below the crossing.} Let $\alpha<\asp$ and choose $\alpha<\alpha'<\asp$. By \cref{prop:zero-energy,prop:robust}, the Poisson formula at time $\alpha'n$ is satisfiable with high probability. With high probability it contains the first $\lfloor\alpha n\rfloor$ clauses, so $\widehat\PHI_k(n,\lfloor\alpha n\rfloor)$ is satisfiable with high probability.

\emph{Above the crossing.} Let $\alpha>\asp$ and choose $\asp<\alpha'<\alpha$. By \cref{prop:thinned}, $e(\alpha')>0$. Since $e_n\ge e$ and $\Var \widehat V_n(\alpha')\le2\alpha'n$, Chebyshev's inequality gives $\widehat V_n(\alpha')\ge e(\alpha')n/2$ with high probability. With high probability the Poisson formula at time $\alpha'n$ has at most $\lfloor\alpha n\rfloor$ clauses, so it is part of $\widehat\PHI_k(n,\lfloor\alpha n\rfloor)$. Adding clauses cannot decrease $V$, so $V(\widehat\PHI_k(n,\lfloor\alpha n\rfloor))\ge e(\alpha')n/2$ with high probability.

\emph{At the crossing.} By \cref{prop:zero-energy}, $\widehat V_n(\asp)/n\to0$ in probability. The formula $\widehat\PHI_k(n,\lfloor\asp n\rfloor)$ differs from the Poisson formula at time $\asp n$ by $O_{\Pp}(\sqrt n)$ clauses, and each clause changes $V$ by at most one. So $V(\widehat\PHI_k(n,\lfloor\asp n\rfloor))/n\to0$ in probability, and also in mean, since this ratio is at most $\asp$.

\emph{Proper clauses.} So far clauses had independent positions. Conditioning every clause of $\widehat\PHI_k(n,m)$ on $k$ distinct variables gives $\PHI_k(n,m)$. For $m=\lfloor\alpha n\rfloor$ this costs a bounded factor of probability, since $((n)_k/n^k)^{m}\to e^{-\alpha k(k-1)/2}>0$. So events of probability tending to one keep this property. Among the $m$ independent proper clauses of $\PHI_k(n,m)$, the probability of a duplicate is at most $\binom{m}{2}/(2^k\binom nk)=O(n^{2-k})$. Conditioning on no duplicates gives the law without replacement. At the crossing $V_n(\asp)/n\le\asp$ still gives convergence of the means in both proper models.

\emph{The value for $k=3$} is \cref{lem:rho}.
\end{proof}

\section{One level suffices to locate the threshold}\label{sec:mp}
Physicists describe the minimum number of violations above the threshold through a variational formula over hierarchies of random fields, due to M\'ezard and Parisi~\cite{MP1,MPzero}. The survey propagation prediction concerns the threshold obtained from one-step trials. Panchenko~\cite[Theorem~2.2]{P} proved that the full formula gives the energy, and in~\cite[Section~3]{P} he asked whether its first level already locates the threshold for every $k\ge3$. For all sufficiently large $k$ this follows from the work of Ding, Sly and Sun~\cite{DSS}. We now answer the question for every $k$. Given \cref{prop:zero-energy,prop:thinned}, little remains to be done: the zero field is optimal up to $\asp$, and the thinned survey of \cref{sec:above} is a negative one-level trial above it.

\subsection{Hierarchies of fields}
Imagine adding a clause to a large formula. For a literal $\ell$ of the clause, let $t\ge0$ be the number of extra violations that the old formula would have to accept to make $\ell$ true, capped at one. The clause raises the minimum by the smallest of these capped costs over its literals. The M\'ezard--Parisi description replaces these unknown costs by random \emph{fields} with a hierarchical correlation structure. This is the structure of \cref{sec:above} with more than one level.

\begin{definition}[Trials and the M\'ezard--Parisi functional]\label{def:mp}
A \emph{trial} $\trial$ consists of a depth $\ell\ge1$, marks $0<y_1<\dots<y_\ell<\infty$, and a measurable field $h:[0,1]^\ell\to[-1,1]$. Each input has independent uniform coordinates $Z_1,\dots,Z_\ell$ and an independent fair sign $J$, and its strength is $x=(Jh(Z_1,\dots,Z_\ell))_+\in[0,1]$. For a payoff $X$ put
\[
 X_{\ell+1}=X,\qquad X_j=\frac1{y_j}\log\E_je^{y_jX_{j+1}}\quad(j=\ell,\dots,1),\qquad \cR(X)=X_1,
\]
where $\E_j$ integrates the coordinate $Z_j$ at all inputs, keeping earlier coordinates, counts and signs fixed. With the site and clause costs $E_{\rm v}$ and $E_{\rm c}$ of \cref{sec:above}, computed from these strengths, put
\[
 \cS_\alpha(\trial)=-\E\cR(-E_{\rm v}),\qquad \cL(\trial)=-\E\cR(-E_{\rm c}),\qquad
 \Phi_\alpha(\trial)=d\alpha\,\cL(\trial)-\cS_\alpha(\trial),
\]
and $M_k(\alpha)=\inf_\trial\Phi_\alpha(\trial)$, over all finite trials.
\end{definition}

This is the zero-temperature functional of Panchenko~\cite[Section~2]{P}. His correction term uses a $\Poi(d\alpha)$ number of independent full clauses, whose costs add under the recursion, which gives the factor $d\alpha$ in front of $\cL$.

In a \emph{one-step} trial, every input draws a random law $\nu$ on $[-1,1]$ independently, its \emph{survey}, and then samples its field from $\nu$ at a single mark $y$. The survey is held fixed inside the logarithm. This is a one-level trial in the sense of \cref{sec:above}, whose public parameter is the pair $(J,\nu)$. To recover this convention in the full hierarchy, use two levels. Draw the survey at the first level and the field at the second. Let the first mark decrease to zero while holding the second at $y$. As Panchenko~\cite[Section~3]{P} notes, dominated convergence applies with the clause count as a bound. Write $M_k^1(\alpha)$ for the infimum over one-step trials. The zero field gives the value zero, so
\[
 M_k(\alpha)\le M_k^1(\alpha)\le0 .
\]
The two \emph{variational thresholds} are the lower endpoints of the sets of densities where the corresponding infima are negative, namely
\[
 \alpha_{\rm MP}(k)=\inf\{\alpha:M_k(\alpha)<0\},\qquad \alpha_{\rm 1RSB}(k)=\inf\{\alpha:M^1_k(\alpha)<0\}.
\]

\subsection{The interpolation inequality}
\begin{theorem}[Interpolation bound]\label{thm:interp-general}
For every $n$, every $\alpha\ge0$ and every trial $\trial$, $-e_n(\alpha)\le\Phi_\alpha(\trial)$. Consequently $-e(\alpha)\le M_k(\alpha)$.
\end{theorem}

This is the zero-temperature form of the interpolation bound of Franz and Leone~\cite{FL} and Panchenko and Talagrand~\cite{PT}. Panchenko~\cite[Section~4]{P} derives it from the positive-temperature bound. \Cref{app:interp} gives a direct proof with an exact remainder, which extends \cref{prop:interp} from one level to any number of levels. It also allows an arbitrary independent public parameter at each input.

\subsection{Equality of the threshold locations}
\begin{proof}[Proof of \cref{thm:mp}]
\emph{Up to the crossing.} For $\alpha\le\asp$, \cref{prop:zero-energy} gives $e(\alpha)=0$. \Cref{thm:interp-general} then gives $0=-e(\alpha)\le M_k(\alpha)\le M_k^1(\alpha)\le0$.

\emph{Above the crossing.} For $\alpha>\asp$, the thinned survey $\trial_t(y)$ of \cref{prop:thinned} is a one-step trial. Its survey at an input is $u\delta_{+1}+w\delta_{-1}+F\delta_0$ with probability $t$, with $(u,w,F)$ drawn from the selected tree, and $\delta_0$ otherwise, independently of the sign. By \eqref{eq:thinned}, $M_k^1(\alpha)\le\Phi_\alpha(\trial_t(y))<0$ for large $y$. Together with \cref{thm:interp-general}, $-e(\alpha)\le M_k(\alpha)\le M_k^1(\alpha)<0$.
\end{proof}

In particular $\{M_k<0\}=\{M^1_k<0\}=(\asp,\infty)$, so $\alpha_{\rm MP}=\alpha_{\rm 1RSB}=\asp$, which is the satisfiability threshold by \cref{thm:main}.

\subsection{Two complements}
Below the threshold the zero field is not only optimal but strictly so.

\begin{proposition}[Strict loss below the threshold]\label{prop:strict}
Let $0<\alpha<\asp$ and $t=(\alpha/\asp)^{1/d}$. For every trial $\trial$,
\[
 \Phi_\alpha(\trial)\ \ge\ d\alpha\,(1-t)\,\cL(\trial).
\]
In particular $\Phi_\alpha(\trial)>0$ whenever the field is nonzero on a set of positive measure.
\end{proposition}

\begin{proof}
Thin $\trial$ publicly, keeping each input with probability $t$, and run the thinned trial $\trial'$ at density $\asp$. A site factor contributes only if all its $d$ inputs are kept, and the kept factors at a variable number $\Poi(k\asp t^d)=\Poi(k\alpha)$. So $\cS_{\asp}(\trial')=\cS_\alpha(\trial)$. A correction clause contributes only if all $k$ inputs are kept, so $d\asp\,\cL(\trial')=d\asp t^k\cL(\trial)=d\alpha t\,\cL(\trial)$. The thinned trial has a public parameter at each input, so \cref{thm:interp-app} applies to it. With \cref{prop:zero-energy} at $\asp$ this gives
\[
 0=-e(\asp)\le\Phi_{\asp}(\trial')=d\alpha t\,\cL(\trial)-\cS_\alpha(\trial)=\Phi_\alpha(\trial)-d\alpha(1-t)\cL(\trial).
\]
If the field is nonzero on a set of positive measure, then with positive probability all $k$ fields of a fresh clause are nonzero with the signs that make the strengths positive, so $E_{\rm c}>0$ with positive probability. Each level of the recursion preserves a strict loss on averaging, so $\cL(\trial)>0$.
\end{proof}

Above the threshold, the theorem of Panchenko~\cite[Theorem~2.2]{P} gives $-e=M_k$ at every density, so the full functional computes the energy. Our argument neither uses nor proves this. The exact remainder of \cref{app:interp} turns it into a criterion (\cref{cor:criterion}), and \cref{prop:thinned} gives the explicit lower bound $e(\asp+h)\gtrsim Ch/\log(1/h)$ on the energy just above the threshold. The positive-temperature formula is also due to Panchenko~\cite[Theorem~2.1]{P}. For $k=3$, in the model with independently sampled variable positions, OpenAI~\cite[Theorem~8.4]{OAI3} proved a positive-temperature formula over finite hierarchical trials as part of their computability argument. Like \cref{thm:interp-general}, the upper bound of OpenAI~\cite[Proposition~5.3]{OAI3} rests on the convexity defect $(x-y)^2(x+2y)$.

\appendix

\section{Interpolation for arbitrary hierarchies}\label{app:interp}
This appendix proves \cref{thm:interp-general} with an exact remainder. It is the proof of \cref{prop:interp} with one level replaced by $\ell$ levels. The single tilted leaf becomes a random tree of tests.

\subsection{The enlarged class}
We allow a slightly larger class than \cref{def:mp}. Each input has a public parameter, drawn independently from some law, and private coordinates $Z_1,\dots,Z_\ell$, independent and uniform. Its strength is a measurable function of these, with values in $[0,1]$. The marks and the recursion $\cR$ are as in \cref{def:mp}, with $\E_j$ integrating the private coordinate $Z_j$ at all inputs. The site and clause energies $\cS_\alpha$, $\cL$ and $\Phi_\alpha=d\alpha\cL-\cS_\alpha$ are defined as before. This class contains the trials of \cref{def:mp} (the public parameter is the sign $J$), the one-step trials and the one-level trials of \cref{sec:above} (where $\ell=1$), and publicly thinned versions of all of these.

The recursion is additive over independent inputs: if $X=X'+X''$, where $X'$ and $X''$ depend on disjoint sets of inputs, then $\cR(X)=\cR(X')+\cR(X'')$, because each $\E_je^{y_jX_{j+1}}$ factorizes. Public quantities pass through $\cR$ unchanged.

\begin{theorem}[Exact remainder]\label{thm:interp-app}
For every $n$, every $\alpha\ge0$ and every trial $\trial$ in the enlarged class, there are random variables $\pr=\pr(s),\qa=\qa(s)$ in $[0,1]$, defined in the proof, such that
\[
 e_n(\alpha)+\Phi_\alpha(\trial)=\alpha\int_0^1\E\big[\pr^k-k\,\pr\,\qa^{k-1}+(k-1)\qa^k\big]\,\dd s\ \ge\ 0 .
\]
\end{theorem}

\subsection{The hierarchical interpolation identity}
\emph{Interpolation.} Use the three kinds of factors of the proof of \cref{prop:interp}: real clauses with mean number $s\alpha n$, mixed factors (one real occurrence and $d$ inputs) with mean number $(1-s)k\alpha n$, and auxiliary factors ($k$ inputs) with mean number $sd\alpha n$. Each costs the minimum of the strengths of its $k$ inputs. With $P_n(s)=n^{-1}\E\cR(-\min_\sigma H_s(\sigma))$, additivity gives $P_n(0)=-\cS_\alpha(\trial)$ and $P_n(1)=-e_n(\alpha)-d\alpha\cL(\trial)$, exactly as before. Changing one count by one changes the unscaled payoff by at most one. So differentiating the Poisson means uses the three single additions to the \emph{same} old experiment, and it remains to compute the effect of one addition.

\emph{The effect of one addition.} Fix the old public data and the public data of an added factor. Let $X$ and $X'$ be the old and new payoffs, and $X_j,X'_j$ their recursions. The old payoff ignores the private coordinates of the new inputs. Put, for $1\le j\le\ell$,
\[
 D_j=X_j-X'_j\in[0,1],\qquad q_j=1-e^{-y_j},\qquad b_j=\frac{1-e^{-y_jD_j}}{q_j}\in[0,1],
\]
and $D_{\ell+1}=X-X'$. At level $j$, tilt the conditional law of the coordinates by $\exp(y_j(X_{j+1}-X_j))$. This is a probability density, and it leaves the coordinates of the new inputs untilted. Write $\widehat\E_j$ for the tilted conditional expectation. Dividing $e^{y_jX'_j}=\E_j[e^{y_jX_{j+1}}e^{-y_jD_{j+1}}]$ by $e^{y_jX_j}$ gives $e^{-y_jD_j}=\widehat\E_je^{-y_jD_{j+1}}$. Since $e^{-y_jD_{j+1}}=(1-q_{j+1}b_{j+1})^{y_j/y_{j+1}}$ for $j<\ell$, we obtain
\begin{equation}\label{eq:tree-of-tests}
\begin{aligned}
 D_1&=G_0(b_1),&G_0(z)&=-\frac{\log(1-q_1z)}{y_1},\\
 b_j&=\widehat\E_jG_j(b_{j+1})\quad(j<\ell),&G_j(z)&=\frac{1-(1-q_{j+1}z)^{y_j/y_{j+1}}}{q_j},\\
 b_\ell&=\widehat\E_\ell\,\Pp(T\le D_{\ell+1}\mid D_{\ell+1}),&\Pp(T\in\dd t)&=\frac{y_\ell e^{-y_\ell t}}{q_\ell}\,\dd t\quad(0<t<1).
\end{aligned}
\end{equation}
Each $G_j$ is the probability generating function of a law on the positive integers. Its power series has nonnegative coefficients, by the logarithmic series for $j=0$ and the binomial series with exponent $y_j/y_{j+1}\in(0,1)$ for $j\ge1$, and $G_j(1)=1$.

\emph{The tree of tests.} Grow a random tree as follows. The root has a number of children with generating function $G_0$, and each child draws level $1$ of the coordinates under the tilted law. After level $j<\ell$ has been drawn, each node has a number of children with generating function $G_j$, and each child independently draws level $j+1$ from the tilted conditional law given its prefix. At each leaf, draw a fresh threshold $T$. By \eqref{eq:tree-of-tests} and multiplication of conditional probabilities, $D_1$ is the probability that \emph{every} leaf passes the test $T\le D_{\ell+1}$. Public data are shared throughout. The coordinates of a new input are shared up to each split and drawn afresh afterwards. The tree is finite almost surely. Its law depends only on the old experiment and the marks, because the tilts use the old payoff. So the same tree of old histories and thresholds tests each of the three kinds of addition, and no infinite-depth limit is exchanged with a Poisson derivative.

\emph{The test at a leaf.} At a leaf with threshold $T$, keep every assignment whose old cost is strictly below $\min H+T$. A real literal \emph{passes} if it is false on every kept assignment. An input \emph{passes} if its strength is at least $T$. As in the proof of \cref{prop:interp}, the minimum cost rises by at least $T$ exactly when every input of the new factor passes.

\emph{The derivative.} Condition on the branching, the old histories and the thresholds, leaving the new inputs unsampled. Then let $\pr$ be the fraction of the $2n$ signed literals that pass at every leaf. Let $\qa$ be the probability that a fresh input passes at every leaf, averaging its public parameter and its whole tree of private coordinates. It matters that this is the joint probability across the leaves. Fresh inputs are independent given the tree, so the three kinds of addition succeed with probabilities $\pr^k$, $\pr\qa^{d}$ and $\qa^k$. Hence
\[
 P_n'(s)=-\alpha\E\pr^k+k\alpha\E\pr\qa^{d}-d\alpha\E\qa^k ,
\]
and integrating over $s\in[0,1]$ proves the theorem.\qed

\subsection{An exact criterion for the energy formula}
\begin{corollary}\label{cor:criterion}
For $0\le A,B\le1$,
\[
 |A-B|^k\ \le\ A^k-kAB^{k-1}+(k-1)B^k\ \le\ \binom k2(A-B)^2 .
\]
Consequently, at a fixed density $\alpha>0$, the equality $-e(\alpha)=M_k(\alpha)$ holds if and only if
\[
 \inf_\trial\ \limsup_{n\to\infty}\int_0^1\E(\pr-\qa)^2\,\dd s=0,
\]
where the infimum runs over the trials of \cref{def:mp}, each fixed before $n\to\infty$.
\end{corollary}

\begin{proof}
The upper bound follows from the second derivative $k(k-1)v^{k-2}\le k(k-1)$ of $v\mapsto v^k$. For the lower bound, if $A\ge B$ expand $A^k=\sum_i\binom ki B^{k-i}(A-B)^i$: the bracket is $\sum_{i\ge2}\binom kiB^{k-i}(A-B)^i\ge(A-B)^k$. If $A<B$, the integral remainder is $k(k-1)\int_A^B(v-A)v^{k-2}\,\dd v\ge k(k-1)\int_A^B(v-A)^{k-1}\dd v=(k-1)(B-A)^k$. For the criterion, put $v_n=\int_0^1\E(\pr-\qa)^2\dd s$. Jensen's inequality and \cref{thm:interp-app} give
\[
 \alpha v_n^{k/2}\le e_n(\alpha)+\Phi_\alpha(\trial)\le\alpha\binom k2v_n .
\]
If $-e=M_k$, choose trials with $\Phi_\alpha$ within $\eps$ of $-e$. Then $\limsup_nv_n\le(\eps/\alpha)^{2/k}$. Conversely, if $\limsup_nv_n\le\eps$ for some trial, then $\Phi_\alpha(\trial)\le-e(\alpha)+\alpha\binom k2\eps$. Together with \cref{thm:interp-general} this gives $M_k=-e$.
\end{proof}

For $0<\alpha\le\asp$ the zero field satisfies the criterion. Every input then has strength zero and never passes, so $\qa=0$, the remainder equals $\alpha\int_0^1\E\pr^k\,\dd s=e_n(\alpha)$, and $e_n(\alpha)\to0$ by \cref{prop:zero-energy}. For $\alpha>\asp$ the negative trial of \cref{prop:thinned} gives no vanishing bound. Verifying the criterion there would need more than the methods of this paper, and Panchenko's theorem implies that it holds.

\section{How to read the computer-assisted proofs}\label{app:reading}
The remaining appendices prove the statements of \cref{sec:verify}. They are computer-assisted, and they follow one design principle, which this appendix explains first. Then it records the arithmetic rules once and for all, lists the programs that check each statement, and translates our notation into that of the programs.
The program paths below refer to the companion release of this article, identified by the SHA-256 digest of its \texttt{SHA256SUMS} file,
\begin{center}\footnotesize\ttfamily
53dfe19cad30f53bfe7e97632394787249fcede2d2305ef089a84baa34b840d4.
\end{center}
The release is deposited at \url{https://doi.org/10.5281/zenodo.25139681}. It contains the programs and their inputs, the logs of three recorded runs (\cref{sec:release-changes}), and a certificate map, \texttt{CERTIFICATES.md}. For each numerical claim of this article, the map gives the program that checks it and the log line where the result is recorded. The quick check (\texttt{check\_index.py}, run by \texttt{sh replay.sh quick}) tests each log line listed in \texttt{certificates.tsv} for its expected text, and checks that every numbered locator of the map has such an entry. For the precise inputs, arithmetic and supporting inequalities, use the manifest, drivers and logs together. In particular the trial score is on line 24 of \texttt{runs/three.log} and on line 25 of \texttt{three.log} in both reruns.

\subsection{Proposals and checks}
Every computer-assisted step has the same shape. A finite collection of numbers, such as a trial law, a mesh, a centre, a multiplier or a factorization, is \emph{proposed} by any method whatsoever: a search, an optimizer, an eigensolver. A separate program then \emph{checks} an explicit inequality that involves these numbers and whose validity implies the mathematical statement. Only the check is part of the proof. No property of the proposing method is used: if an optimizer returned poor numbers, the check would fail, and nothing would follow. For example, the $19$ intervals of \cref{app:three-middle} use centres generated by an untrusted fixed-point iteration, and positive-definiteness is shown with a factor proposed by a floating-point Cholesky routine. In both cases the proof checks a residual inequality directly.

Every check is an inequality between finite expressions, after the analytic arguments in these appendices have bounded the omitted tails, the quadrature errors and the interpolation errors. These analytic bounds are part of the text. The programs evaluate the finite expressions with outward rounding.

\subsection{The arithmetic model}\label{app:arith}
We use Arb real and complex ball arithmetic, called through \texttt{python-flint}, and IEEE~754 binary64 arithmetic with gradual underflow. Unless directed rounding is specified, binary64 operations round to nearest, with unit roundoff $2^{-53}$. We require correctly rounded addition, subtraction, multiplication, division and square root, without reassociation and without fused multiply-add contraction. The checks also use integer and rational arithmetic and, for the selection panels, MPFR. The three-literal verification evaluates transcendental functions in Arb or by the enclosed exponential described below. Python assertions must be enabled.

\emph{Directed rounding.} The C++ kernels \texttt{moments.cpp}, \texttt{stability.cpp} and \texttt{mesh.cpp} round every operation towards $+\infty$, and negate one operand and the result where a lower bound is needed. Each program checks its rounding mode at run time. In the first two, every operation that uses a one-sided bound on an unsigned quantity is monotone in the direction in which it is used. For instance, the inverse normalizer in the stability sums uses a lower bound on $a+(1-a)b$, computed from the lower endpoints of $a,b\in[0,1]$. In \texttt{mesh.cpp} the exponential is enclosed as follows: for $-32\le x\le0$, evaluate the degree-$14$ Taylor polynomial of $\exp(x/128)$ in nested form with interval operations, add an interval of radius $10^{-20}$ (which exceeds the initial remainder, since $(1/4)^{15}/15!<10^{-20}$), and square seven times.

\emph{Intervals from decimal radii.} In \texttt{box.py} a binary64 operation on endpoints, rounded to nearest, is followed by a step of one representable number outwards. For a decimal radius $r_0$ let $r_+$ be the next binary64 number above the nearest representation of $r_0$. A stored centre $a$ then gives the interval $[\mathrm{down}(a-r_+),\mathrm{up}(a+r_+)]$. Rounding the radius first matters when $a$ nearly cancels it, because the spacing of binary64 numbers near the result can be much smaller than the initial error in $r_0$. Lower and upper bounds are combined by ordinary interval rules. Point data are chosen using upper endpoints.

\emph{Sums and matrix products.} The kernel \texttt{arith.cpp} rounds every addition in a sum, and every multiplication and addition in a dot product, towards $+\infty$. This bounds the exact result from above, including in underflow, and negation gives lower bounds. Each worker thread sets and checks its own rounding mode. For interval matrices $X,Y$ with entrywise lower endpoints $A,B$ and widths $P,S$,
\[
 |XY-AB|\le|A|S+P\max\{|\inf Y|,|\sup Y|\}
\]
entrywise, because $XY-AB=A(Y-B)+(X-A)Y$. The program \texttt{box.py} encloses $AB$ by two calls to the kernel and adds this error on both sides.

\emph{Two rules for matrices.} Neither rule needs any error guarantee from a spectral or factorization routine.
\begin{enumerate}[leftmargin=*]
\item For an interval enclosure of a symmetric matrix of order $m$, any symmetric point matrix in the enclosure, plus $m\delta I$, where $\delta$ is the largest width over \emph{all} entries, is an upper bound in the order of quadratic forms. This follows from the row-sum bound on the operator norm.
\item To show that a symmetric matrix $Z$ is positive definite, take any point matrix $P$ of compatible size, enclose $Z-PP^{\mathsf T}$, and check that in every row the lower bound on the diagonal entry strictly exceeds the sum of the upper bounds on the absolute values of the other entries. By Gershgorin's theorem $Z-PP^{\mathsf T}$ is then positive definite, and so is $Z$. The smallest excess is the \emph{diagonal margin}.
\end{enumerate}

\raggedbottom
\subsection{Which program checks what}
\Cref{tab:programs} lists the commands that check each numerical statement. All paths are relative to the companion release, which records the software versions, the hashes of all inputs, and the logs of the runs reported here. The command \texttt{sh replay.sh all} runs the quick, three-literal and longer-clause stages. Trial reconstruction and the independent panel provenance check are separate. The last of these requires the external v2 source archive specified in \texttt{three/check\_panel.py}. Some logs also record intermediate diagnostics. For example, the four-literal log of the signed comparisons counts the high-variance rectangles that this test leaves open, before the Hellinger test of \cref{sec:hell-four} closes all of them. Diagnostics of this kind are not used in the proof. The certificate map also locates final records for which the table names no separate program. For instance, the small-$h$ coefficients are in \texttt{runs/spin.log}, lines 3--4 and 20--21, and the zero brackets for $k=4,5$ are in \texttt{runs/selection.log}, lines 12--16.

\begin{table}[ht]
\centering\small
\renewcommand{\arraystretch}{1.15}
\begin{tabular}{@{}>{\raggedright\arraybackslash}p{5.6cm}>{\raggedright\arraybackslash}p{7.4cm}@{}}
\toprule
Statement & Program (companion release)\\\midrule
\multicolumn{2}{@{}l}{\emph{Discovering the threshold}}\\
eighteen-atom bound \eqref{eq:trialdiscovery}, one-atom bound & \texttt{variational/check\_lattice.py}, \texttt{variational/example.py}\\
untrusted search for the eighteen atoms & \texttt{variational/search.py}\\\midrule
\multicolumn{2}{@{}l}{\emph{Three literals} (driver \texttt{three/verify.py}, programs in \texttt{three/cert/})}\\
quadrature of the reference law & \texttt{field.py}\\
\cref{lem:rho}, trial score, moments, panel membership & \texttt{field.py}, \texttt{moments.cpp}, \texttt{residual.py}\\
\cref{lem:stable}, \cref{prop:pol}, bounds \eqref{eq:HHbounds} & \texttt{stability.cpp}, \texttt{stability.py}\\
\cref{prop:uninf}: the logarithmic estimate & \texttt{check-log.py}\\
quadrature, interpolation and tail allowances & \texttt{allowances.py}\\
Gauss blocks, transform matrices, reference moments & \texttt{blocks.py}, \texttt{inputs.py}, \texttt{core.py}\\
\cref{lem:cover}: the 19 intervals & \texttt{prove.py}, with \texttt{bounds.py}, \texttt{score.py}, \texttt{matrix.py}, \texttt{mesh.cpp}, \texttt{box.py}, \texttt{arith.cpp}\\
untrusted centres and meshes & \texttt{trials.py}, \texttt{grid.py}\\\midrule
\multicolumn{2}{@{}l}{\emph{Four or more literals} (in \texttt{longer/}; $W$ stands for \texttt{work/all\_k\_gt3})}\\
selected laws at four and five literals & \texttt{$W$/trial\_chords/\allowbreak build/\allowbreak checks/\allowbreak local/\allowbreak replay.py selection}\\
response weights, six-literal panel & \texttt{consolidation\_check.py} and \texttt{W/spin45/local\_five.py}\\
low-variance site test, $k\ge6$ & \texttt{$W$/trial\_chords/\allowbreak build/\allowbreak checks/\allowbreak local/\allowbreak replay.py site}\\
four literals: baseline slabs and signed comparisons & \texttt{replay.py full --bits 192 256}\\
four literals: the 5,203 high-variance cells and the five-literal tests & \texttt{$W$/spin45/replay.py 192 256}; the five-literal endpoint ranges call \texttt{$W$/spin45/five\_cut.py}\\
interior $6$--$16$, endpoints $6$--$63$, scalar tests through $63$ and tail $k\ge64$ & \texttt{$W$/entropy6/final\_checks.py 192 256}\\
selected consistency checks & \texttt{audit/} scripts called by \texttt{replay.sh}\\
\bottomrule
\end{tabular}
\caption{Programs of the companion release and the statements they check. Intermediate diagnostics printed by these programs are not used in the proof. Consult the cited final records and the checks that produce them.}\label{tab:programs}
\end{table}

\subsection{Notation in the programs}
The programs for three literals use the notation of this paper, except that the density is written $r$. The programs for four or more literals use a different notation, which \cref{tab:code-notation} translates.

\begin{table}[ht]
\centering\small
\renewcommand{\arraystretch}{1.12}
\begin{tabular}{@{}lll@{}}
\toprule
Quantity & This paper & Programs for $k\ge4$\\\midrule
density, selected zero & $\alpha$, $\asp(k)$ & $\alpha$, $\alpha_*(k)$\\
other literals in a clause & $d=k-1$ & $m=k-1$\\
prior and posterior survey of a literal & $x$, $X$ & $r$, $X$\\
moments of the selected law & $b_j=\E x^j$ & $m_j=\E r^j$\\
prior and posterior at a clause & $p=\prod_{i\le d}x_i$, $Y=\prod_{i\le d}X_i$ & $p=\prod_{i\le m}r_i$, $P=\prod_{i\le m}X_i$\\
prior products on the two signs & $A$, $B$ & $U$, $V$\\
posterior products on the two signs & $A'$, $B'$ & $A$, $B$\\
mixed moments & $c_{nl}=\E X^nx^l$ & $b_{ij}=\E r^iX^j$\\
\bottomrule
\end{tabular}
\caption{Notation of this paper and of the programs for four or more literals. In the mixed moments the roles of the two indices are exchanged: $b_{ij}=c_{ji}$.}\label{tab:code-notation}
\end{table}

\subsection{The recorded runs}\label{sec:release-changes}
The release contains the logs of three runs. The folder \texttt{runs} holds the first run of every check, made on macOS. The folders \texttt{runs-rev1} and \texttt{runs-rev2} hold two reruns on Linux of the three-literal verifier and of the four- and five-literal replay. The second rerun was made with \texttt{rerun.py}.
\begin{enumerate}[leftmargin=*]
\item In the first run, two checks were in an earlier form. The program \texttt{three/cert/score.py} computed the omission allowance $E_{\rm omit}$ of each interval of \cref{lem:cover} without returning it. It now returns it, and \texttt{prove.py} prints it. The five-literal endpoint check \texttt{$W$/spin45/five\_cut.py} obtained its parameters by text substitution in the source of \texttt{common/hellinger\_five.py}. It now calls a parameterized function of that module with the mean free mass in place of $z_0(1+z_0)/2$, the free-posterior credit of \cref{sec:hell-four} and the cap $.999$. At $192$ and $256$ bits the two forms print identical output, including the ratios quoted in \cref{app:cutoff-details}. The default path of the module, used by the other checks, is unchanged.
\item The reruns reproduce the first run. The four- and five-literal replay prints the same lines as \texttt{runs/spin.log}. The three-literal verifier passes on all $19$ intervals. Its score, margin and norm bounds differ from those of the first run by relative amounts of at most $6.01\cdot10^{-12}$, $3.51\cdot10^{-12}$ and $3.4\cdot10^{-13}$, and the values in \cref{tab:result} hold in all three runs.
\item The program \texttt{rerun.py} copies only the files listed in the manifest, after checking each digest, into a new directory. It stops with a nonzero status unless every stage exits normally and prints its success markers, and it writes \texttt{SUCCESS} only at the end. Injected failures of a stage, a missing marker, an altered file and an existing output directory each stop it, as recorded in \texttt{runs-rev2/runner-tests.log}.
\end{enumerate}
\section{Three literals: the selected law and stability}\label{app:three-law}
Throughout \cref{app:three-law,app:three-ends,app:three-middle} we take $k=3$, so $d=2$, and $\alpha=\asp(3)$ with $\la=3\alpha/2$. This appendix proves \cref{lem:rho,lem:stable}.

The selected law $\mu$ is the limit of an iteration and is not known in closed form. We replace it by an explicit trial law $\xi$ with $64$ atoms and control the difference in two ways. First, two certified \emph{residuals} of $\xi$, combined with the comparison theorems of our earlier paper~\cite{AV}, locate $\asp(3)$ and bound the distance from $\xi$ to $\mu$ in a moment metric (\cref{lem:rho}). Second, every expectation under the true tree is computed by quadrature from the trial, plus an explicit error that this distance controls (the error rule in the proof of \cref{lem:stable}). A decimal number in a bound denotes the exact rational it represents. The arithmetic conventions are those of \cref{app:arith}.

\subsection{The trial law}
The trial law $\xi$ is given by the $64$ integer pairs in \texttt{three/\allowbreak cert/\allowbreak trial.json}. Dividing both columns by $2^{65}$ gives its sites and masses. Put
\[
 c_i=\int t^i\,\dd\xi(t),\qquad \alpha_0=4.26678429402444381061,\qquad \la_0=3\alpha_0/2 .
\]
For reproducibility, \texttt{check\_trial.py} regenerates the trial by the following untrusted procedure, based on the Gaussian projection idea of our earlier paper~\cite{AV}. Start at $\delta_{1/2}$. Approximate the law of $A^{1/6}$ by a Gaussian quadrature rule built from the moments $\exp(\la_0(\E(1-xy)^{j/6}-1))$, where $x,y$ are independent samples from the current law. Apply \eqref{eq:sp} to two independent such approximations, project $(1-u)^{1/6}$ onto a fixed number of nodes, transform back, and round sites and masses to dyadic rationals, adjusting the largest mass to keep the total equal to one. The procedure uses $35$ updates with $40$ projection nodes and $56$ quadrature nodes, followed by $161$ updates with $64$ and $72$. Only the final list enters the proof, and we check it directly.

\raggedbottom
\subsection{Locating the crossing}
For a law $\nu$ with moments $z_i$ write
\[
 C(\nu)=\sum_{i\ge1}\frac{z_i^3}i,\qquad
 \cB(\nu,\xi)=\sum_{i\ge1}\frac{\cB_3(z_i,c_i)}i=\sum_{i\ge1}\frac{(z_i+2c_i)(z_i-c_i)^2}i .
\]
At density $s$, let $T_s$ be the update of \cref{sec:discover} and $\Gamma_s(\nu)=-\E\log\Zv-2sC(\nu)$ the trial score, where $\Zv$ is computed from the intensity $\Omega_s(\nu)$. Thus $g_3(s)=\Gamma_s(\eta_s)$ for the selected fixed law $\eta_s$. Set $\xi^+=T_{\alpha_0}\xi$. The two finite checks are
\begin{equation}\label{eq:resid}
 |\Gamma_{\alpha_0}(\xi)|<2.5\cdot10^{-22},\qquad \sqrt{\cB(\xi^+,\xi)}<6\cdot10^{-13}.
\end{equation}
The first says that the trial nearly has zero score, and the second that one update barely moves it.

\begin{proof}[Proof of \cref{lem:rho}]
\emph{The panel.} Use the density panel $[234341/54925,\,1173071/274625]$ of our earlier paper~\cite[Lemma~12]{AV}, which contains $[\alpha_0-10^{-20},\alpha_0+10^{-20}]$. The file \texttt{panel.txt} consists of the identifiers $3,11$ followed by the lower and upper faces of this panel in billionths, in the order specified there. It is the output, for this panel, of the ancillary panel checker of that paper. The comparisons in \texttt{residual.py} place $\xi$ in the invariant class of the panel, including the inverse moment bound. Hence this class contains $\xi^+$ as well as all $\eta_s$ with $s$ in the panel, and every law in it has $1/12<C<1/8$.

\emph{The zero.} By our earlier paper~\cite[Propositions~10 and~13]{AV}, throughout the panel,
\[
 .02\,s\,\cB(\eta_s,\xi)\le g_3(s)-\Gamma_s(\xi)\le\frac{s\,\cB(T_s\xi,\xi)}{.02}.
\]
At $s=\alpha_0$, together with \eqref{eq:resid}, this gives
\[
 |g_3(\alpha_0)|<2.5\cdot10^{-22}+\frac{\alpha_0(6\cdot10^{-13})^2}{.02}<\frac{4\cdot10^{-21}}{12}.
\]
The middle expression is about $3.27\cdot10^{-22}$, and the right side about $3.33\cdot10^{-22}$. Since $g_3'(s)=C(\eta_s)>1/12$ by our earlier paper~\cite[Theorem~9]{AV}, the score changes sign within $4\cdot10^{-21}$ of $\alpha_0$. This locates the unique zero $\alpha=\asp(3)$ in the panel.

\emph{The distance to the selected law.} Apply the comparison identity of our earlier paper~\cite[Lemma~8]{AV} with input $\xi$ on both sides, base density $\alpha_0$ and target density $\alpha$. Dropping its nonnegative remainder gives
\[
 \Gamma_\alpha(\xi)\ge\Gamma_{\alpha_0}(\xi)+(\alpha-\alpha_0)\big(C(\xi^+)-\cB(\xi^+,\xi)\big).
\]
The coefficient of $\alpha-\alpha_0$ lies between $0$ and $1/8$. Since $g_3(\alpha)=0$, the lower comparison above gives
\[
 .02\,\alpha\,\rho_{\rm tr}^2\le-\Gamma_\alpha(\xi)<2.5\cdot10^{-22}+\frac{4\cdot10^{-21}}8,\qquad \rho_{\rm tr}^2:=\cB(\mu,\xi),
\]
so $\rho_{\rm tr}^2<10^{-20}$. This is the first inequality of the lemma. The subscript distinguishes this radius from the spectral parameter $\rho$ used below.

\emph{The second inequality.} Since $it^i(1-t)\le1/e$ for $t\in[0,1]$, the inverse moment bounds $\E(1-x)^{-1}\le14/3$ for both laws give $i(b_i+c_i)\le28/(3e)<4$. Hence $(b_i^2-c_i^2)^2=(b_i-c_i)^2(b_i+c_i)^2\le4(b_i-c_i)^2(b_i+2c_i)/i$, and summing gives $(\sum_i(b_i^2-c_i^2)^2)^{1/2}\le2\rho_{\rm tr}<2\cdot10^{-10}$.
\end{proof}

It remains to explain how the two residuals in \eqref{eq:resid} are computed.

\subsection{A common quadrature}\label{app:quadrature}
Let $S$ be the sum of a $\Poi(\la_0)$ number of independent copies of $-\log(1-xy)$, with $x,y$ independent of law $\xi$, and let $T$ be an independent copy of $S$. Then $S$ and $T$ are the two logarithmic fields $-\log B$ and $-\log A$, respectively at a variable, and
\[
 D=e^S+e^T-1,\qquad u=\frac{e^S-1}D,\quad w=\frac{e^T-1}D,\quad F=\frac1D .
\]
The moments of $\xi^+$ are $y_i=\E u^i$. Every expectation we need is an integral of a function of $(S,T)$ against the law of two independent compound Poisson variables, so we compute that law once, on a grid.

The program \texttt{field.py} divides $[0,38]$ into $76$ equal cells, with $34$ Chebyshev--Lobatto nodes per cell (merging shared endpoints). It starts at zero, and after adding each jump it replaces the result by its interpolation weights in the new cell, dropping all mass at positions $38$ or beyond. The full transfer rule is computed once, for starts in the first cell, and then translated. The $76\cdot33=2508$ nodes below $38$ include the origin. For a single jump from the first cell the indices certify that the jump plus the offset stays below $38$. Translated rows can lose mass at the cutoff. The script uses Arb enclosures throughout.

\emph{Interpolation error.} For a function analytic and bounded by one on the discs of radius $.66$ about the nonnegative axis, the absolute interpolation error per step is at most $4(1/(8\cdot.66))^{34}$. Indeed, the monic node polynomial has supremum at most $4/8^{34}$, by the formula for the Chebyshev polynomial of the second kind, and the divided-difference bound and Cauchy's estimate give the rest. This bound applies also when the function is averaged over any number of further exact jumps, by translation. So one may telescope, using approximate steps first and exact steps last. Multiply the bound at each step by the current absolute mass, adding the discarded absolute mass, after first combining the entries in each transfer column. Average the accumulated bounds over the Poisson weights through $72$ jumps, and add the probability of more jumps.

The resulting error $\eps_0$ is below $10^{-23}$, and the final absolute mass is below $1.15$. The final weights are nonnegative, and remain so after conversion to binary64 intervals. In two independent coordinates the corresponding error is below $2.2\cdot10^{-23}$, for a function bounded by one on these discs in each coordinate separately with the other argument real and nonnegative. For example, $|u|,|w|\le1$ there, since $\Re e^z>1/2$ on the discs. For the last claim use $\cos y\ge e^{-y^2}$ for $|y|\le.66$ and $\min_{x^2+y^2\le.66^2}(x-y^2)\ge-.25-.66^2>-\log2$.

\emph{The score residual.} Compute $C(\xi)=-\E_\xi\log(1-xyz)$ directly, as a triple sum. For the site term apply the quadrature to
\[
 V(S,T)=-\log\big(e^{-T}+(1-e^{-T})e^{-S}\big).
\]
For $S$ on the discs and $T$ real and nonnegative, the argument of the logarithm has real part at least $e^{-T}$ and modulus at most $e^{.66}$, so the principal logarithm has modulus at most $T+3$. By symmetry the same holds with the variables exchanged. Writing the quadrature sites and weights as $(s_j,q_j)$, replacing the two integrals successively costs at most
\[
 \eps_0\Big(\E T+\sum_j|q_j|s_j+3\Big(1+\sum_j|q_j|\Big)\Big).
\]
The program \texttt{field.py} computes $\E T=-\la_0\E_\xi\log(1-xy)$ and the double sum for $V$ in Arb. Including this error gives the first inequality of \eqref{eq:resid}.

\emph{The moment residual.} The program \texttt{moments.cpp} evaluates the moments $y_i$ for $1\le i\le96$ and for $i=(96+j)2^e$ with $0\le j\le96$ and $0\le e<15$. It uses binary64 addition, multiplication and division rounded upwards, with sign reversals for lower bounds. It forms $u=A(1-B)/(A(1-B)+B)$ with $A=e^{-T}$, $B=e^{-S}$ by monotonicity. A power below $10^{-90}$ can be discarded together with all higher powers at the same pair, at a cost below $10^{-80}$ in any moment, and discarding lower bounds is harmless. The total allowance, including quadrature, is $5\cdot10^{-15}$.

Between the computed orders we interpolate. On each of the eight equal subintervals of $[m,2m]$, $m=96\cdot2^e$, interpolate the \emph{difference} $y_i-c_i$ at the thirteen indicated nodes. Its absolute value is bounded by $128$ times the largest absolute nodal value plus $2(13/(96\mathrm e))^{13}$. The script bounds the Lebesgue constant by bounding every factor of the Lagrange polynomials on intervals of $1/64$ of a step. For the remainder use $t^m|\log t|^{13}\le(13/(\mathrm e m))^{13}$ and the product bound $12!$ in grid units. When $e=0$ every integer in the subinterval is already a node. Bound $y_i+2c_i$ on each subinterval by its value at the left endpoint, and $\sum1/i$ over the integers in the subinterval, excluding the left endpoint, by $1/8$. Above $H=96\cdot2^{15}$ use
\[
 \sum_{i>H}\frac{(y_i+2c_i)(y_i-c_i)^2}i\le\frac{12(y_H+2c_H)^2}H,
\]
since $\sum_{i>H}(y_i+2c_i)\le3(14/3-1)=11<12$ and both moment sequences decrease. These operations give the second inequality of \eqref{eq:resid}.

\subsection{Stability}
\begin{proof}[Proof of \cref{lem:stable}]
\emph{An error rule.} We need expectations under the true background $(u,w,F)$ at density $\alpha$, but the quadrature computes them under the trial at $\alpha_0$. Suppose a test is bounded in absolute value by $M$ on the discs used in the quadrature, and also after inserting a warning of any complex strength $z$ with $|z|<1$ into either list with any real background. Suppose moreover that each of these tests is analytic. Then the total error in its expectation is less than $6\cdot10^{-9}M$.

To see this, interpolate linearly between the two Poisson intensity measures $\la\Law(x_1x_2)$ and $\la_0\Law(\hat x_1\hat x_2)$, with $\hat x_i\sim\xi$. The derivative of the expectation is the sum over the two signs of the expected change on inserting one point, integrated against the difference of the intensities, by differentiating the Poisson series for bounded tests. For the change in the normalized law the constant term cancels, and by Parseval the Taylor coefficients of the test after insertion have squared sum at most $M^2$. So the derivative is at most $2(2\la\rho_{\rm tr}+2|\la-\la_0|)M$, using \cref{lem:rho}. This also applies to radial limits by dominated convergence. Finally add the quadrature error.

\emph{The two operators as power series.} Write $a=.4$, $\gamma=.28$, and
\[
 \hat u=\frac{u+\gamma F}{1-\gamma w},\qquad \check u=\frac{(1-\gamma)u}{1-\gamma u},\qquad \tilde u=\frac{w+aF}{1-au}.
\]
After an insertion, one of $e^S,e^T$ is divided by $1-z$, so it still has real part greater than $1/2$, while the other is real and at least one. As on the discs, $|u|,|w|\le1$, $|F|\le2$ and $|\hat u|,|\check u|,|\tilde u|\le1$. For instance $\hat u=(e^S-1+\gamma)/(e^S+(1-\gamma)(e^T-1))$.

To compute the two ratios write $z=tv$, where $v=x$ is the single other survey in the clause. By symmetry, interchange $u$ and $w$ in the contribution of $f_+$ to \eqref{eq:I}. Divided by $v^2$, the two squared derivatives times $h$ at the outputs become
\[
 \frac{(1-u)^2(1-w)}{(1-\gamma w)(1-uz)^2(1-z)(1-\hat uz)}
 \qquad\text{and}\qquad
 \frac{u^2(1-u)}{(1-\gamma u)(1-uz)^2(1-\check uz)},
\]
understood by continuity at $v=0$. In \eqref{eq:J} the summand divided by $v$ is $F/((1-au)(1-\tilde uz))$. Expanding in $z$ and using the independence of $v$,
\begin{align*}
 \frac{\cI h(t)}{h(t)}&=2\la(1-t)(1-\gamma t)\sum_{j\ge0}t^jb_{j+2}\,\E\mathsf I_j,\\
 \mathsf I_j&=\frac{(1-u)^2(1-w)}{1-\gamma w}\sum_{l=0}^j(l+1)u^l\sum_{i=0}^{j-l}\hat u^i
 +\frac{u^2(1-u)}{1-\gamma u}\sum_{l=0}^j(l+1)u^l\check u^{\,j-l},\\
 \frac{\cJ g(t)}{g(t)}&=2\la(1-at)\sum_{j\ge0}t^jb_{j+1}\,\E\mathsf J_j,\qquad \mathsf J_j=\frac F{1-au}\tilde u^{\,j}.
\end{align*}
The error rule applies with $M=(8\binom{j+3}3+2\binom{j+2}2)/(1-\gamma)$ for $\mathsf I_j$ and $M=2/(1-a)$ for $\mathsf J_j$.

\emph{Tails.} For real arguments,
\[
 \mathsf I_j\le\frac{1-w}{(1-\gamma)(1-u)}+\frac{u^2}{(1-\gamma u)(1-u)},\qquad \sum_{j\ge0}\mathsf J_j\le\frac1{1-a},
\]
the first by summing the first geometric series and using $\check u\le1$ in the second term. For the first ratio, the contribution of $j\ge J=256$ is therefore at most $2\la(1-\gamma t)t^Jb_{J+2}(28/3)/(1-\gamma)$. For the second ratio the maximum occurs at an endpoint, since each integrand $(1-at)/(1-\tilde uvt)$ is convex as a function of $t/(1-at)$. At $t=1$ the tail contributes at most $2\la b_{J+1}$.

\emph{The checks.} The programs \texttt{stability.cpp} and \texttt{stability.py} evaluate the first $256$ coefficients by the quadrature, with the errors above, using $b_i\le c_i+10^{-10}\sqrt{i/(2c_i)}$, which follows from \cref{lem:rho}. In the first ratio they bound the decreasing factors on each of $1024$ equal subintervals of $[0,1]$ at the left endpoint, and every power of $t$ at the right endpoint. The resulting upper bounds for the two ratios are $.940$ and $.945$, so \cref{cond:stability} holds with $q=.99$. The panel gives $.428<b_1<.430$, hence $z_0=\exp(-\la b^2)\le\exp(-6.3\cdot.428^2)<.32<b_1$, and $(d-1)z_0=z_0\le b$.
\end{proof}
\section{Three literals: the two ends of the information range}\label{app:three-ends}
This appendix and the next prove \cref{thm:gap}. By \cref{lem:max} it suffices to show $\cF<0$ for every stationary calibrated law other than the two extremes. We organize the calibrated laws by a single coordinate $H$, which measures how uncertain a clause request remains after the observation: $H=0$ for complete revelation and $H=H_a\approx.19909$ for no information. Near each end an analytic argument works, and this appendix gives both. The middle range $.005\le H\le.19625$ is covered by $19$ certified intervals in \cref{app:three-middle}.

\subsection{The spectral identity at the two extremes}
Both extreme laws are fixed by the posterior update $\cT$. In the uninformative law the reports equal the priors. In the fully informative law all reports are bits, the weight discards conflicts, and calibration determines the output bit law. Both have $\cF=0$. So \cref{lem:spectral} with $Q_*$ either extreme, and $\hat c=c^*$, reads for $k=3$
\begin{equation}\label{eq:tangent}
 \cF(Q)=\int\big(e^{u_z}-e^{u_*}-(u_z-u_*)e^{u_*}\big)-\frac{2\la}3\sum_{n,l}w_n\,(c^*_{nl}-c_{nl})^2(c^*_{nl}+2c_{nl}),
 \qquad c^*\in\{c^\circ,c^\bullet\},
\end{equation}
using $\cB_3(v,t)=(v-t)^2(v+2t)$ and $\alpha=2\la/3$. The first term is a convex remainder, which can be positive. The second is a strict loss unless $c=c^*$. One can see its sign directly: for one coordinate, write $a_0=c^*_{nl}$ and $c_0=c_{nl}$. Combining the linear change of the variable term with the full change of the clause term gives
\[
 2\la\Big[a_0(c_0^2-a_0^2)-\tfrac23(c_0^3-a_0^3)\Big]=-\frac{2\la}3(a_0-c_0)^2(a_0+2c_0).
\]
It remains to show that this loss, summed with the weights $w_n$, pays for the convex remainder of the variable term.

\subsection{One coordinate for the channel}\label{sec:coordinate}
Put $\zeta=2/3$, and with the notation of \cref{sec:spectral} define
\begin{align}
 W&=\E\frac p{\sqrt P},\qquad H=3\,\E\frac{V^{2/3}-V}{\sqrt P},\qquad H_a=3\,\E\big(P^{1/6}-\sqrt P\big),\label{eq:H}\\
 H&=\sum_{n,l}w_nf_nh_l\big((c^\bullet_{nl})^2-z_{nl}\big),\qquad
 f_n=\frac{\zeta\,\GE(n-\zeta)}{\GE(2-\zeta)\GE(n-1)},\qquad h_l=\frac{\binom{2l}l}{4^l}.\label{eq:Hseries}
\end{align}
The expansion follows from the binomial series, using $\E[Y\mid p]=p$. Conditional Jensen gives $0\le H\le H_a$.

Here $V$ is the probability, given the reports, that the two other literals do not both require the remaining literal to satisfy the clause. The difference $V^{2/3}-V$ vanishes exactly when this question is settled either way. The weight $P^{-1/2}$ gives extra weight to clauses likely to need help before the reports arrive.

The two ends have a direct meaning. At $H=0$ we have $V\in\{0,1\}$ almost surely, and by independence and $\E X>0$ this forces $X\in\{0,1\}$ almost surely. At $H=H_a$ strict concavity gives $Y=p$ almost surely, and taking the conditional expectation given $(X_1,x_1)$ and using $b_1>0$ gives $X_1=x_1$. We use the bounds
\begin{equation}\label{eq:HHbounds}
 .25454<W<.25458,\qquad .19908506<H_a<.19908508,\qquad \E\frac pP<.385 .
\end{equation}
For $H_a$, the sum of the absolute nonconstant coefficients in $p$ is at most six, so the trial calculation costs at most $12\rho_{\rm tr}$ by \cref{lem:rho}. For $W=\sum_{i\ge1}h_{i-1}b_i^2$ and $\E(p/P)=\sum_{i\ge1}b_i^2$, use Cauchy--Schwarz through $1024$ terms and then monotonicity together with the inverse moment bound. In particular both the true and the trial moment sequences have $\sum_{i\ge1}b_i^2<.385$. These checks are in \texttt{stability.py}.

\emph{An envelope for the exponent.} For $0\le z\le1$ let
\[
 f(z)=\frac{3z^4}{1+z^2+z^4},\qquad g(z)=\frac{z^3}{1+z^3},\qquad G=g\circ f^{-1}.
\]
Then $G$ is increasing and concave on $[0,1]$, by continuity at zero and the following computation on $0<z\le1$. The derivative of $g'/f'$ equals
\[
 -\frac{(z^2-z+1)(z^2+z+1)(z^3+3z^2+6z+2)}{2z^2(z+1)^3(z^2+2)^2}<0 .
\]
Under the bias $Y/\sqrt P$, the mean of $f(V^{1/6})$ is $H/W$. Since $Y\,g(V^{1/6})=\sqrt V-V$, Jensen's inequality gives
\[
 \E\frac{\sqrt V-V}{\sqrt P}\le W\,G(H/W).
\]
Write $\bar u_m=2\la(\E P^{(m+1)/2}-1)$, the exponent at the fully informative anchor at zero frequency. In the notation of \cref{sec:spectral}, with modes $j$ for $\kappa$ and $m$ for $\rho$,
\begin{equation}\label{eq:gcap}
 u_z\le\begin{cases}
 \bar u_m&j\ge1,\\
 \min\big\{2\la(\E P^{m/2}-1),\ \bar u_m+2\la\,W\,G(H/W)\big\}&j=0.
 \end{cases}
\end{equation}
For $j\ge1$ this is $|V^\kappa|\le V$ and $\E[V\mid p]=P$. For $j=0$ write $V^{1/2}=V+(\sqrt V-V)$ and use $P^{(m-1)/2}\le P^{-1/2}$ on the difference. The first bound for $j=0$ is conditional Jensen. Since $G(0)=0$, the product $WG(H/W)$ is increasing in $W$.

\emph{Why a fractional power.} For $j\ge1$ the modulus of $V^\kappa$ is at most $V$, so only the mode $j=0$ can exceed this envelope, and its excess involves $\sqrt V-V$. The concavity estimate controls exactly this quantity. There is also a reason to use an exponent slightly larger than $1/2$ in $H$. Replacing $2/3$ by $s\in(0,1)$ and the multiplier $3$ by $1/(1-s)$, the same binomial expansion gives coefficients $f_n(s)$ with
\[
 w_nf_n(s)^2\sim\frac{s^2}{\GE(2-s)^2}\,n^{-2s}.
\]
At $s=1/2$ the squared length in this index diverges harmonically, while at $s=2/3$ it is summable. In the other index, $\sum_lb_{1+l}h_l^2<\infty$ by \eqref{eq:spzero}. This explains the choice, without claiming that it is optimal.

\subsection{Near complete revelation}\label{sec:pol}
For a nonnegative bounded function $\Phi$ on the continuous spectral space define $K_\Phi[a]=2\int\Phi\,(\cU a)^2$. By \eqref{eq:isometric} it lies between zero and $\norm{\Phi}_\infty\norm a^2$.

\begin{proposition}\label{prop:pol}
Inequality \eqref{eq:info} holds, strictly unless $X\in\{0,1\}$, whenever $H\le.005$.
\end{proposition}

\begin{proof}
\emph{Reduction to a quadratic form.} Use \eqref{eq:tangent} with the fully informative anchor $c^*=c^\bullet$. Integrating the Taylor remainder and bounding the exponential by its chord, the exponential remainder divided by half the squared increment is at most $(2e^{u_*}+e^{u_z})/3$. By \eqref{eq:gcap}, $e^{u_z}\le1.083\,e^{\bar u_m}$, using $W<.255$ and $H\le.005$. (For example, round $f^{-1}(.005/.255)$ up to a multiple of $10^{-4}$.) Set $\Phi=(2e^{u_*}+1.083e^{\bar u_m})/3$. For nonnegative $v,x$ put
\[
 D(v,x)=\frac{3(v+x)^2}{4(x+2v)} .
\]
This is nondecreasing in both arguments, by differentiation, and $D(x,x)=x$, with $D(0,0)=0$. The loss in \eqref{eq:tangent} equals $\frac\la2\sum w_n(z-(c^\bullet)^2)_{nl}^2/D(c_{nl},c^\bullet_{nl})$, and $D(c,c^\bullet)\le c^\bullet$. With $\Delta=u_z-u_*=2\la\cU(z-(c^\bullet)^2)$, the remainder is at most $\la^2K_\Phi[z-(c^\bullet)^2]$. So it suffices to show, for all real arrays $a$,
\begin{equation}\label{eq:poltest}
 2\la K_\Phi[a]\le\sum_{n,l}w_n\frac{a_{nl}^2}{b_{1+l}},
\end{equation}
with strict inequality for $a\ne0$.

\emph{The matrix of the form.} The multiplier $\Phi$ does not depend on $\kappa$. By \eqref{eq:isometric} and $\int\beta_n\beta_{n'}\dd\sigma=0$, the form is diagonal in $n$, and on each row with weight $w_n$ its matrix is $\mathsf M_{ll'}=\int\Phi\,\beta_l(\rho)\overline{\beta_{l'}(\rho)}\,\dd\tau$. For $e^{u_*}$ alone its generating function is
\begin{equation}\label{eq:Bgen}
 \sum_{l,l'}\mathsf M_{ll'}x^ly^{l'}=\E\frac F{1-ux-wy-Fxy}.
\end{equation}
Indeed, use the two independent products $A_0,B_0$ of the $P$'s from \eqref{eq:sp}. The multiplier is $\E A_0^{\rho+1}B_0^{\bar\rho+1}$. Apply \eqref{eq:mellin} at $A_0(1-x)$, $B_0(1-y)$ and multiply by $A_0B_0$. For $e^{\bar u_m}$ the same formula holds with both products replaced by $\sqrt{A_0B_0}$, as one sees by integrating the resulting powers. We call this background \emph{balanced}, and mark it with a subscript $\circ$. Both matrices have nonnegative entries.

\emph{An eigenvalue bound from the tree.} Let $\mathsf D$ be the diagonal matrix with entries $b_{l+1}$. The operator $2\la\mathsf D^{1/2}\mathsf M\mathsf D^{1/2}$ is compact and positive semidefinite, because $\mathsf M$ is bounded and $b_{l+1}\to0$, and by entrywise positivity its top eigenvector can be taken nonnegative. Suppose its norm is $\vartheta>0$. Multiply such an eigenvector by $\mathsf D^{1/2}$ and let $\mathcal G(t)$ be the ordinary generating function of the resulting vector, whose coefficients are summable because $\sum_lb_{l+1}<\infty$. Summing \eqref{eq:Bgen} first over the column index and then over the row index gives
\[
 \vartheta\,\mathcal G(t)=\frac{2\,\cJ\mathcal G(t)+1.083\,\cJ_\circ\mathcal G(t)}3,
\]
where $\cJ$ is the operator of \eqref{eq:J} and $\cJ_\circ$ uses the balanced background with the original $v$. We use the same $g(t)=(1-.4t)^{-1}$ as for peeling, and claim
\[
 (2\cJ+1.083\,\cJ_\circ)g<3g .
\]
Taking a maximizer of $\mathcal G/g$ on $[0,1]$ then gives $\vartheta<1$, which is \eqref{eq:poltest} with strict inequality.

\emph{Checking the claim.} Use the expansion in $\mathsf J_j$ from the proof of \cref{lem:stable} for both terms. In the balanced case $F=1/(2\varpi-1)$ and $u=w=(\varpi-1)/(2\varpi-1)$ with $\varpi=e^{(S+T)/2}$. The same error rule holds with $M=3/(1-a)$, since $\Re\varpi>2/3$ under either complex perturbation. For an insertion use $\Re(1-z)^{-1/2}\ge1/\sqrt2$, and for the discs use the cosine bound. This ensures $|F|\le3$, $|u|,|w|\le1$ and $|\tilde u|=|(\varpi-1+a)/((2-a)\varpi-(1-a))|\le1$. The endpoint test with the same tail bound gives ratios below $.995$ at $t=0$ and $.996$ at $t=1$, as checked by \texttt{stability.py}.
\end{proof}

\subsection{Sampling the two isometries}\label{sec:sampling}
For the finite calculations we replace the integrals over $s$ and $t$ by sums over a midpoint mesh, and we need to know that the isometries survive this. Use the whole-line midpoint rule with spacing $1/12$. For a function analytic on the strip of half-width $\delta$, with integrable exponential decay, the error is at most the sum of the $L^1$ norms on the two boundary lines divided by $e^{24\pi\delta}-1$. This follows by shifting the nonconstant Fourier coefficients of the periodized function and summing a geometric series. Write $e_\delta=2/(e^{24\pi\delta}-1)$. In analytic continuations a conjugated frequency variable takes the opposite sign, also when real parts are expanded.

\begin{lemma}\label{lem:sample}
In either complex isometry of \eqref{eq:isometric}, use the midpoint mesh, optionally keeping only a subset of its rows. On inputs supported on indices below $N_0$, the squared operator norm for the stated input weights is at most $1+8\cdot10^{-14}\sqrt{N_0}$.
\end{lemma}

\begin{proof}
Normalize the columns of the first isometry by dividing by $\sqrt{w_n}$, and absorb $\kappa(\kappa-1)$ into the gamma factor. The resulting polynomials in the two coordinates are
\[
 \sqrt{w_n}\,(-1)^{n-2}\binom{\kappa-2}{n-2},\qquad (-1)^l\binom\rho l,
\]
with gamma factors $\GE(\kappa+1)$ and $\GE(\rho+1)$ respectively. This also removes the pole at $j=1$.

Shifting the real part of the argument of these polynomials by $h=\pm\delta$ convolves their coefficients in the index with those of $(1-x)^h$, by the binomial identity. In the first family, a shift from index $n$ down to $n-i$ also carries the factor $\sqrt{w_n/w_{n-i}}\le1$. Each individual shift is a contraction. By the triangle inequality and the unshifted isometry, the $L^2$ norm of the shifted combination, in the \emph{unshifted} weight, is at most the absolute coefficient sum through degree $N_0-1$ for a unit input. For $0<\delta<1/2$ the two bounds are
\[
 2\quad(h=\delta),\qquad \prod_{i=1}^{N_0-1}(1+\delta/i)\le(eN_0)^\delta\quad(h=-\delta).
\]
For the gamma factors, with $v\ge1/2$, Euler's product gives
\[
 \frac{|\GE(v+\delta+\ii s)\GE(v-\delta+\ii s)|}{|\GE(v+\ii s)|^2}
 =\prod_{i\ge0}\Big|1-\frac{\delta^2}{(v+i+\ii s)^2}\Big|^{-1}
 \le\frac{\GE(\frac12+\delta)\GE(\frac12-\delta)}{\GE(\frac12)^2}=\sec(\pi\delta).
\]
Apply Cauchy--Schwarz. In a squared complex norm the two shifts are opposite, so the mesh error is at most $2e_\delta(eN_0)^\delta\sec(\pi\delta)\le8\cdot10^{-14}\sqrt{N_0}$ at $\delta=.45$. The argument applies first to any finite set of modes, with exponential decay from the gamma factors. The bounds do not depend on this set, and discarding rows decreases a squared norm.
\end{proof}

\subsection{Near no information}\label{sec:uninf}
For any $H$ we can bound the moments using $h=H_a-H$. The following bounds hold also for real $n\ge2$, $l\ge0$. Define
\[
 R_n=\frac{n(n-1)}\zeta\Big(\frac{n-2}{n-\zeta}\Big)^{n-2}\Big(\frac{2-\zeta}{n-\zeta}\Big)^{2-\zeta},\qquad
 L_l=\frac{(2l/(2l+1))^l}{\sqrt{2l+1}},
\]
with $0^0=1$. Then
\begin{equation}\label{eq:curvcap}
 z_{nl}\le\min\Big\{b_{1+l}^2,\ \inf_{2\le n'\le n}\big(b_{n'+l}^2+R_{n'}L_lh\big)\Big\}.
\end{equation}
Indeed, $R_{n'}$ bounds the ratio of the second derivatives of $y^{n'}$ and $-3(1-y)^{2/3}$ on $[0,1)$, and $L_l$ is the maximum of $p^l\sqrt P$. Compare Jensen gaps given $p$, and use $Y^n\le Y^{n'}$.

\begin{proposition}\label{prop:uninf}
For a stationary calibrated law with $H_a-H\le.00285$, $\cF<0$ unless $X=x$ almost surely.
\end{proposition}

\begin{proof}
\emph{A convexity estimate.} Write $a=c^\circ$, $e=c-a$ and $D=c^2-a^2$ for the arrays, and $\Phi_{\rm v}$ for the variable term as a function of the warning moments. Interpolate the warning laws from the uninformative one to the given one. By the proof of \cref{lem:spectral}, $\mathcal V(t)=\Phi_{\rm v}''(a^2+tD)[D,D]$ is convex in $t$, being an integral of nonnegative multiples of exponentials. Stationarity gives $\int_0^1\mathcal V=2\la\langle e,D\rangle$, by one insertion at each end. For a convex function, $\int_0^1(1-t)\mathcal V\le\mathcal V(0)/6+\int_0^1\mathcal V/3$, as one sees by subtracting the line through the values at $0$ and $2/3$. Since $eD-e^2(a+2c)=-ce^2$ coordinatewise, \eqref{eq:tangent} gives
\[
 6\cF\le\mathcal V(0)-4\la\sum_{n,l}w_nc_{nl}e_{nl}^2 .
\]

\emph{Reusing the tree estimate.} Let $K=\Phi_{\rm v}''(a^2)/\la$, as an operator on the weighted space, and $A=\operatorname{diag}(a)$. By \eqref{eq:isometric}, $0\le K\le2\la I$. We claim $\norm{A^{1/2}KA^{1/2}}\le.94$, the bound on $\cI h/h$ in \cref{lem:stable}.

To see this, start a single marked input at a fixed prior $t\in(0,1)$ with a finitely supported calibrated report $y\in(0,1)$. The starting prior need not belong to the support of the fixed law. Its moment change is $m_{nl}=\E[t^l(y^n-t^n)]$. Use either sign in the maps $f_\pm$ of \cref{cond:stability}, and send the pair $(t,y)$ to $(f(t),f(y))$ with weight $D_f(y)/D_f(t)$, where $D_f$ is the affine denominator of $f$. Sum over both signs, with factor $2\la$ each, using the ordinary independent background and sibling. This preserves calibration for finite measures, and the output change is $KAm$, since changing one of the two inputs changes the warning moments by $2Am$. To identify it, test against an independent signed warning insertion $m'$ made from a two-point report minus its silent version, inserted last in the two-insertion formula of \cref{lem:spectral}. The old logarithmic term cancels by calibration, leaving $\Phi_{\rm v}''(a^2)[2Am,m']=2\la\langle m_{\rm out},m'\rangle$, where $m_{\rm out}$ is exactly the change just described, since Poisson insertion counts both choices of the marked child. Each signed insertion cancels the affine terms at its own prior, and the marked warning prior is bounded by the ordinary sibling. So the same integrability bound applies even for a synthetic input prior $t$. All finite iterates have integrable inverse prior survival, since $f_-(t)\le u$ and $1-f_+(t)\ge(1-u)(1-v)$, and the weight averages to one. Hence their moment arrays are square summable with the stated weights. The test vectors are total, by the power series argument below with $A=I$.

For $\mathsf P(t,y)=(y-t)^2h(t)^{3/4}h(y)^{1/4}$, the integral of $\mathsf P$ decreases by a factor at most $.94$ per step. Indeed the weighted squared displacement is $(y-t)^2|f'(t)|^{3/2}|f'(y)|^{1/2}$ by the fractional linear form of $f$, and H\"older's inequality and \eqref{eq:I} apply. The $i$th output change is then at most $\binom n2(.94)^i\E\mathsf P$ in each coordinate, by Taylor's formula and $h\ge1$. Consequently the quadratic form of $(A^{1/2}KA^{1/2})^i$ on $A^{1/2}m$ is $\langle m,A(KA)^im\rangle=O((.94)^i)$, since $w_n\binom n2=1/2$, $m_{nl}\le t^l$ and $\sum_{n,l}t^lb_{n+l}\le(1-t)^{-1}\sum b_i<\infty$. These vectors span a dense subspace. Indeed, a vector orthogonal to all of them defines a power series in $t,y$ with coefficients $w_n\sqrt{a_{nl}}$ times its entries. Its expectation under every two-point report of mean $t$ equals its value at $y=t$, so it is affine in $y$. It starts at degree two in $y$, and hence vanishes. For any $s>.94$ the spectral mass of each such vector on $[s,\infty)$ is $O((.94/s)^i)$ for every $i$, hence zero. The corresponding projection vanishes on their span and therefore everywhere.

Set $\delta=.06/(2\la)$. Applying the two bounds to $K^{1/2}(A+\delta I)K^{1/2}$ gives $K\preceq(A+\delta I)^{-1}$. Since $(c+a)^2=4ca+e^2$ coordinatewise, $\mathcal V(0)=\la\langle D,KD\rangle\le\la\sum_{n,l}w_ne_{nl}^2(4c_{nl}a_{nl}+e_{nl}^2)/(a_{nl}+\delta)$. So it suffices to prove $e_{nl}^2<4\delta c_{nl}$ for all $n,l$.

\emph{A logarithmic estimate.} Let $U_n$ be the smallest upper bound on $c_{n0}$ obtained from $b_1$ and from the square roots of the bounds in \eqref{eq:budget} below, using $n_2=n$ and all $2\le n_1\le n$ and $H_a-H\le.00285$. Use $L(t)=-\log(1-t)$, $b_0=1$, $N=128$ and $\la<6.4002$. Then $U_N<.111<1/\la$, and hence $\varpi_1:=\Pp(X=1)=0$. Indeed, the output can equal one only when an opposite request is certain. On $B'=0$ the likelihood is $A'/Z$ in the notation of \cref{sec:fixed}. Given the priors and opposite row, its mean is $A/Z\le1$, so $\varpi_1\le\la\varpi_1^2$.

The quantity $J=\E[L(X)-L(x)]=\sum_{n\ge2}e_{n0}/n$ is finite. Put $M_R=\E\min(R,L(X))$. On each realization with $Z'>0$,
\[
 \min(R,L(u'))\le\sum_{i\text{ opposite}}\min(R,L(X_{i1}),L(X_{i2})).
\] Averaging over the other sign in the likelihood gives a factor at most $1/A$, since $\Zv\ge A$ and the posterior normalizer is at most one. This reciprocal has finite expectation by \eqref{eq:spzero} and independence. Splitting at $L(X_{i1})=b_*$, independence gives $M_R\le C(b_*+\Pp(L(X)>b_*)M_R)$ uniformly in $R$ under stationarity. Choose $b_*$ large and then let $R\to\infty$.

Since $1-u=B/\Zv$ in \eqref{eq:sp}, insert one clause into the opposite row logarithm. Its contribution is $\la$ times the difference between $\E[(1-xY)L(Y)/(1-xp)]$ and $\E L(p)$, with an independent background $x$. Stationarity and calibration average the background report to $x$. Expanding, and using $\Phi_{\rm v}(c^2)\le2\la\langle c,D\rangle$ by convexity, gives
\[
 J=\Phi_{\rm v}(c^2)+\la\sum w_n\big[(n-1)b_l-nb_{l+1}\big]D_{nl}\le\la\sum w_n\big[2c_{nl}+(n-1)b_l-nb_{l+1}\big]D_{nl}.
\]
The two parts $(n-1)(b_l-b_{l+1})$ and $-b_{l+1}$ are summable, by finiteness of $J$ and of $\sum b_i$.

Subtract $6.5(H_a-H)$, using \eqref{eq:Hseries}. Given $J\le Y_0$, use $C_{nl}=\min(U_n,b_{l+1},a_{nl}+\gamma_nY_0)$ to bound $c_{nl}$, omitting the last entry at first. Comparing second derivatives gives $e_{nl}\le e_{n0}\le\gamma_nJ$, where $\gamma_n=4(1-1/n)(1-2/n)^{n-2}$ decreases, by logarithmic differentiation. We obtain $J\le6.5\cdot.00285+R_*J$, where $R_*$ is the maximum over $n\ge2$ of
\[
 \sum_l\frac{C_{nl}+a_{nl}}{n-1}\Big[\la\big(2C_{nl}+(n-1)b_l-nb_{l+1}\big)-6.5f_nh_l\Big]_+ .
\]
For $n>N$ bound this by $\la(C_{N0}+b_N)(1+11/(3N))$, by summing the two bounds $b_{l+1}$ and $(n-1)(b_l-b_{l+1})$. For $n\le N$ the bracket vanishes for $l\ge N$, since $b_{l+1}\le(14/3)/(2l)$ and $b_l-b_{l+1}\le(14/3)/l^2$ by maximizing against $(1-x)^{-1}$, $h_l\ge1/(2\sqrt l)$ and $(n-1)/f_n<50$. Using \cref{lem:rho}, the program \texttt{check-log.py} gives the successive upper bounds $.071$, $.038$ and $.0331$ on $J$.

For $n\ge3$, log-convexity gives $a_{nl}/c_{nl}\ge b_{n+l}/b_{l+1}\ge b_n/b_1$, so $e_{nl}^2/c_{nl}\le\gamma_nJ(1-b_n/b_1)\le.546J$, checking through $N$ and using $\gamma_N<.546$ beyond. For $n=2$ use $e_{2l}^2/c_{2l}\le e_{2l}\le e_{20}\le3\cdot.00285/(2b_2)$. Both bounds are below $.0182<4\delta$.
\end{proof}

\subsection{Powers used in the middle range}
The calculation of \cref{app:three-middle} uses common enclosures for powers of $P$. For $v=q+\ii t$ with $q\ge0$, the program \texttt{core.py} computes $2\la_0(\Re\E_\xi P^v-1)$ at the trial law. The difference from the true exponent is at most
\begin{equation}\label{eq:powererr}
 12.800353\cdot2\rho_{\rm tr}\cdot2^qe^{\pi|t|/2}+2\cdot10^{-13}.
\end{equation}
Indeed, the sum of the squares of the Taylor coefficients of $(1-p)^v$ is at most $(2^qe^{\pi|t|/2})^2$ by Parseval. Use \cref{lem:rho} and $|\la-\la_0|<6\cdot10^{-21}$. The final allowance includes $10^{-13}$ for converting the trial result. This bounds $u_*$ and the zero-frequency envelopes in \eqref{eq:gcap}.
\section{Three literals: the middle of the information range}\label{app:three-middle}
This appendix covers $.005\le H\le.19625$ and completes the proof of \cref{thm:gap}. We use \eqref{eq:tangent} with a fixed anchor: the fully informative array $c^\bullet$ on the first nine intervals, and the uninformative array $c^\circ$ afterwards. The task is to show that the convex remainder (the integral) is smaller than the explicit loss (the sum), for \emph{every} calibrated law with $H$ in a given interval.

\emph{The idea.} The whole unknown channel enters the remainder through the linear transform $\cU$ of the array $z=c^2$, by \cref{lem:spectral}. So we bound the remainder above by a quadratic function of the displacement $z-(c^*)^2$, and the loss below by another quadratic in the same displacement. The difference is a quadratic form, and we certify it with a matrix inequality. One direction is special: the coordinate $H$ of \eqref{eq:Hseries} is nearly the direction of positive curvature. We give the matrix inequality an allowance in that direction, and pay for the allowance with the width of the interval for $H$. Many channels share the same $H$, and the test covers all of them at once.

The calculation has four parts: discretizing the integral over $(s,t)$ (\cref{sec:quad}), discretizing the two moment indices $(n,l)$ (\cref{sec:packets}), the scalar and matrix comparisons on one interval (\cref{sec:finite,sec:matrix}), and the cover (\cref{sec:conclusion}).

\subsection{Quadrature of the integral}\label{sec:quad}
Use the whole midpoint mesh of \cref{sec:sampling} in both frequencies $s$ and $t$. Both signs of $t$ are used, and $s>0$ has double weight. Write $\eta$ for the square root of the product mesh weight. Before truncation, the error in the remainder term of \eqref{eq:tangent} is at most $10^{-10}$, uniformly in the conditional law and in the choice of anchor. The scalar comparisons in this derivation are implemented in \texttt{allowances.py}.

Write $\mathcal R=e^{u_z}-e^{u_*}-(u_z-u_*)e^{u_*}$. For a shift of one frequency by $\pm.45\ii$, the expectations in the exponents have modulus at most $1.385^{.45}$ by conditional Jensen. The two exponentials then have modulus at most $8$, and $|\mathcal R|\le260$. At real $s$ and $j=1$, including a possible shift in $t$, we have $|u_z-u_*|\le14|s|$, because the two expectations agree at $s=0$ and $v|\log v|\le1/e$ on $[0,1]$. Thus $|\mathcal R|\le8\cdot98s^2$, and the apparent singularity at $s=0$ is removable. For finite sets of modes the strip estimate of \cref{sec:sampling} applies to these integrands.

Let $I(v)=\GE(2v)2^{-2v}$ for $v>0$, and $I(v)=I(v+1)/v^2$ for $-1<v<0$. This is an upper bound on the integral of $|\GE(v+\ii s)|^2$ against $\dd s/(2\pi)$. Sum the averages of $I(v+.45)$ and $I(v-.45)$ divided by the mode factorial, first with $v=(j-1)/2$, which gives $K_1<61$, and then with $v=(m+1)/2$, which gives $K_2<6$. The terms from index $16$ on are bounded by twice the terms at $16$ and $17$, by the ratio of consecutive terms two apart. For a real midpoint mesh the sum for $v>0$ is at most $I(v)$, by the alternating Poisson summation series with decreasing terms and the beta integral. For $j=0$ use $4I(1/2)=2$, and for $j=1$ the regularized weight including $s^2$ gives $I(1)=1/4$. So the real mesh mass on the first side, excluding mode $1$, is at most $2.31$, and the real integral on the second side has mass $1$. The sum of both discretization errors is at most
\[
 \frac{2\big(260K_1+(260\cdot2.31+8\cdot98/4)K_2\big)}{e^{2\pi\cdot.45\cdot12}-1}.
\]

\emph{Truncating the modes and frequencies.} On the real mesh,
\begin{equation}\label{eq:discard}
 0\le\mathcal R\le\mathsf r_j(s)\,w(m),\qquad
 \mathsf r_j(s)=\begin{cases}27(1+4s^2)&j=0,\\98s^2&j=1,\\27&j\ge2,\end{cases}
 \qquad w(m)\ge\exp\big(2\la(\E P^{m/2}-1)\big).
\end{equation}
Use the integral form of the second-order remainder for $j=1$, and otherwise $|u_z-u_*|\le4\la$ and \eqref{eq:gcap}. The extra factor in mode zero replaces $|\GE(-1/2+\ii s)|^2$ by $4|\GE(1/2+\ii s)|^2$. So the whole mesh mass of this majorant is at most
\[
 \big(27(3-\log2)+98/4\big)\sum_{m\ge0}2^{-m-1}w(m),
\]
where we used $\sum_{j\ge2}2^{1-j}/(j(j-1))=1-\log2$. Take $w(m)=w(28)$ beyond $28$, which is allowed by monotonicity of the exact bound. This proves summability and allows arbitrary truncation: subtract the retained mass of the \emph{same} majorant to bound the omitted contribution. The program uses a product subset of
\begin{equation}\label{eq:mesh}
 j\le26,\qquad m\le28,\qquad |s|,|t|\le14,
\end{equation}
symmetric in $t$.

Three approximations are kept apart. The continuous integral is replaced by the whole midpoint mesh, with the error bound above. The mesh is then cut to a retained subset chosen from the data. The difference of the two majorant sums, $E_{\rm omit}$ in \cref{sec:finite}, charges the omitted points for any such choice, which a uniform discretization bound alone would not cover. Finally the two moment indices are compressed in \cref{sec:packets}.

\subsection{Representing the two moment indices}\label{sec:packets}
The arrays live on $n\ge2$, $l\ge0$. We replace them by their values at a moderate number of nodes. Put $N=2^{42}$ and $L_0=2^{14}$. On $2\le n<N$ and $0\le l<L_0$ use the product of the following positive quadratures. Keep indices below $16$ as singletons. On each remaining dyadic block $[m_0,2m_0)$ use Gauss quadrature with ten nodes, for the discrete measure with weights $w_n$ in the first index and for counting measure in the second. The resulting product has $394$ rows and $116$ columns. Call the product node weights $w'_{il}$, using the second subscript as a node index when there is no ambiguity. From now on an array evaluated at these nodes uses the \emph{real} powers in its definition, with $0^0=1$.

The interpolation map from values at the Gauss nodes to polynomials on the integer blocks is an isometry for the respective weighted norms, because Gauss quadrature integrates the squared moduli of these polynomials exactly. The program \texttt{blocks.py} constructs the nodes and weights. It forms the monic orthogonal polynomial from the moments in the coordinate $(2n-3m_0+1)/m_0$ (and likewise for $l$), encloses each root by opposite signs at the two ends of a disjoint interval, and solves the moment equations for the weights. Polynomial division proves exactness through degree $19$. For the weighted moments, the initial sums on a block are
\[
 \sum w_n=\frac1{m_0-1}-\frac1{2m_0-1},\qquad \sum nw_n=\psi(2m_0-1)-\psi(m_0-1),
\]
with $\psi$ the digamma function, and $\sum n^iw_n-\sum n^{i-1}w_n=\sum n^{i-2}$ for $i\ge2$.

Let $\mathsf T_\kappa,\mathsf T_\rho$ be the matrices that take the two interpolants to their respective complex spectral sums, in Euclidean coordinates. So the columns include division by the square root of the node weight, and the rows include multiplication by the square root of the mesh weight. These entries are computed without iterating over long blocks: for the falling factorial $(n)_q$,
\[
 \sum_{n=m_0}^{2m_0-1}\beta_n(\kappa)(n)_q=\frac{(2m_0)_{q+1}\beta_{2m_0}(\kappa)-(m_0)_{q+1}\beta_{m_0}(\kappa)}{q-\kappa},
\]
by first differences, with $\beta_m(\kappa)=\GE(m-\kappa)/(\GE(-\kappa)\GE(m+1))$, and similarly for $\rho$. The stored matrices have componentwise errors below $2\cdot10^{-15}$. We use the stored binary64 values as exact entries in
\[
 \cU v=\Re\big(\mathsf T_\kappa v\mathsf T_\rho^{\mathsf T}\big).
\]
Here and below, ordinary Euclidean or Frobenius norms are used for finite matrices viewed as vectors.

\emph{Mesh norms and tails.} \Cref{lem:sample} implies that the squared norms of $\mathsf T_\kappa$ on real inputs, $\mathsf T_\rho$ on complex inputs and $\cU$ on real inputs are at most $\varsigma=1.000001$, since $8\cdot10^{-14}\sqrt N<2\cdot10^{-7}$. Apply the bounds before restricting the first mesh to one half, using the joint conjugation of the two variables for $\cU$. This uses the isometry of interpolation. The Frobenius errors from conversion are below $5\cdot10^{-12}$ (even the larger matrix has only $4536\cdot394$ complex entries, with error at most $2\cdot10^{-15}$ per real component), and the complex norm on the doubled half mesh is at most twice that on the full mesh.

The difference $z-(c^*)^2$ is bounded entrywise by $b_{l+1}^2$. Write $\hat b_i$ for the trial moments $c_i$ of \cref{app:three-law}, and $B_2=.430\sqrt{.385}\ge(\sum_{i\ge1}b_i^4)^{1/2}$. The error in mesh norm from omitting indices beyond the two cutoffs $N,L_0$ is at most
\begin{equation}\label{eq:tail}
 1.01\Big(\frac{B_2}{\sqrt{N-1}}+2\rho_{\rm tr}+\sqrt{(11/3)\hat b_{L_0}^3}\Big)+2\cdot10^{-8}.
\end{equation}
Indeed, up to $M_0=2^{64}$ in both indices the product of the mesh norm bounds is below $1.01$. For the tail in $l$ in this range use \cref{lem:rho} and $\sum_{i\ge1}\hat b_i\le11/3$. Beyond $M_0$ use dyadic blocks $[2^qM_0,2^{q+1}M_0)$ in either coordinate. On each block the mesh norm bound for that coordinate is at most $2\cdot2^{q/4}$, by \cref{lem:sample}. The two factors of the input majorant in Euclidean coordinates are $\sqrt{w_n}$ and $b_{l+1}^2$, and each has norm at most $2/\sqrt{2^qM_0}$ on such a block, using $b_i\le2/i$. In either coordinate, the sum over all blocks of the products of these input and mesh bounds is below $7\cdot10^{-9}$, while the corresponding products below $M_0$ are at most $1.01$. Multiplying out gives the last term of \eqref{eq:tail}.

\emph{Smoothness on blocks.} Use the Bernstein ellipse of parameter $5.5$ on $[m_0,2m_0-1]$, whose minimum real part exceeds $.079m_0+.90$. A function analytic and bounded by $C$ there has a polynomial approximant of degree less than $q$ with uniform error $C\epsilon_q$, where $\epsilon_q=2(5.5)^{1-q}/(5.5-1)$, by the Chebyshev expansion and the bound on its coefficients. Consequently interpolation has weighted norm error at most $2C\epsilon_q$ times the square root of the block mass, by exactness on polynomials and the isometry. The analogous bound for the quadrature error is $2C\epsilon_{2q}$ times the block mass.

Apply these bounds to $z$ and to the square of the trial anchor. In the first coordinate one may take $C=b_{l+1}^2$ for $z$, because $\Re n\ge1$. In the second one may take $C=b_{1+\lfloor.079m_0\rfloor}^2$, even with a real first index. Use the same bounds with trial moments for the trial anchor. Replacing the two interpolants successively thus costs, per array and in norm, at most
\[
 2\Big(\epsilon_{10}B_2/\sqrt{15}+\epsilon_{10}\Big(\sum_{q=4}^{13}2^q\,\overline b_{1+\lfloor.079\cdot2^q\rfloor}^4\Big)^{1/2}\Big)<8.4\cdot10^{-8},
\]
where $\overline b_i$ is the common upper bound from \cref{lem:rho}. On integer indices, replacing the squared anchor by its trial version costs at most $2\rho_{\rm tr}$ in norm, by the same lemma, since the sum of the weights over any given value of $n+l$ is at most one.

\emph{Summary.} Let $C$ now denote the unknown channel moment array at the nodes, $R$ the true anchor there and $R'$ the trial anchor. The weighted site displacement on the retained mesh satisfies
\begin{equation}\label{eq:delta}
 \Big\|\eta(u_z-u_*)-2\la\,\cU\big(\sqrt{w'}(C^2-(R')^2)\big)\Big\|<5\cdot10^{-6},
\end{equation}
which follows by combining \eqref{eq:tail}, the interpolation errors and the finite mesh bounds, as in the program \texttt{allowances.py}. Products with arrays of weights are componentwise. The positive loss subtracted in \eqref{eq:tangent} may be truncated from below by dropping its tails. For the remaining sum, Gauss quadrature of the integrand $(R-C)^2(R+2C)$ costs at most $4L_0\epsilon_{20}<2.5\cdot10^{-10}$ before the prefactor. Indeed $12\cdot.430^3<1$ on either ellipse and each of the two positive quadratures costs at most $2\epsilon_{20}$ times the total product mass, which is at most $L_0$.

Finally, for any real array $\mathsf x$ on the nodes (a \emph{centre}) put
\[
 F_{il}=\sqrt{w'_{il}}\,f_{n_i}h_{l'},\qquad
 H_{\mathsf x}=\sum w'_{il}f_{n_i}h_{l'}\big(\hat b_{1+l'}^2-\mathsf x_{il}^2\big),\qquad
 \mathsf d=\sqrt{w'}\,(C^2-\mathsf x^2),
\]
where $l'$ is the value of the second node indexed by $l$. Then
\begin{equation}\label{eq:angle}
 \big|\langle F,\mathsf d\rangle-H_{\mathsf x}+H\big|\le3\cdot10^{-7}.
\end{equation}
Use \eqref{eq:Hseries}. The tail in the first index has total coefficient $\GE(N-\zeta)/(\GE(2-\zeta)\GE(N))$ by telescoping, multiplying $W$. The tail in the second index costs at most $(11/3)b_{L_0}/\sqrt{\pi L_0}$ by the central binomial bound, with $b_{L_0}\le\hat b_{L_0}+(\rho_{\rm tr}^2L_0)^{1/3}$. On the integer rectangle, the trial replacement costs at most $2\rho_{\rm tr}\sqrt{1+\log L_0}$ by Cauchy--Schwarz. On a first-index ellipse $|f_n|\le3m_0$, by the beta integral for $f_n/(n-1)$ and $\Re n\ge2$, and on the second ellipse $|h_{l'}|\le1$, also by the beta integral. One can first interpolate in $l$ with $n$ still integral, using $\sum w_nf_n=1$, and then in $n$ at the second-coordinate nodes, using $\sum_{n=m_0}^{2m_0-1}w_n\le2/m_0$. So the two quadratures, for the channel and for the trial terms, each cost at most $2L_0(6\cdot42+44)\epsilon_{20}$. This proves \eqref{eq:angle}.

\subsection{The comparisons on one interval}\label{sec:finite}
Take an interval $[H_-,H_+]$ for $H$. Arrays on the moment nodes are in Euclidean coordinates unless the weights are shown. We may choose a nonnegative centre $\mathsf x$ and a scalar $\mathsf m$ freely. The values used are generated by an approximate fixed-point iteration with a multiplier for the constraint $H_{\mathsf x}=\frac12(H_-+H_+)$, but the iteration plays no role in the validity of the comparison.

\emph{Caps on the moments.} The check uses $C\le\mathsf v$ from \eqref{eq:curvcap}, with $H_a-H\le.19908508-H_-$ and the integer orders $2$ through $\min(40,\lfloor n\rfloor)$ in the first $16$ columns. In every column, $\mathsf v\le b_{1+l'}$ before numerical allowances. One further bound uses only monotonicity. For $2\le n_1\le n_2\le\lfloor n\rfloor$, the $l=0$ terms of \eqref{eq:Hseries} give
\begin{equation}\label{eq:budget}
 C_{n,l'}^2\le\frac{H_a-H+\sum_{i=n_1}^{n_2}w_if_ib_i^2}{\sum_{i=n_1}^{n_2}w_if_i},
\end{equation}
because $C_{n,l'}\le C_{i,0}$ and every summand of $H_a-H$ is nonnegative. We use $n_1\le33$ and $n_2\le512$.

\emph{The loss as a quadratic.} Put $D_{il}\ge D(\mathsf v_{il},\mathsf x_{il})$, with $D(\cdot,\cdot)$ as in \cref{prop:pol}, using strictly positive entries, and use $D$ also for the diagonal matrix with these entries. As a function of $C^2$, the exact loss with anchor $R$ expands as
\begin{align*}
 -\frac{2\la}3\sum w'(R-C)^2(R+2C)
 &=-\frac{2\la}3\sum w'(R-\mathsf x)^2(R+2\mathsf x)\\
 &\qquad+2\la\big\langle\sqrt{w'}(R-\mathsf x),\mathsf d\big\rangle-\frac{\la}2\sum\frac{\mathsf d_{il}^2}{D(C_{il},\mathsf x_{il})},
\end{align*}
with zero for the last term at entries where $C=\mathsf x=0$. Replacing the denominator by $D_{il}$ gives an upper bound.

\emph{The remainder as a quadratic.} Let $G$ bound $u_z$ above by \eqref{eq:gcap} with $H=H_+$. Take an upper bound $\bar u\le0$ on $u_*$ and an error $e_*$ with $\bar u-u_*\le2e_*$, using \eqref{eq:powererr}. The zero-frequency bound for $u_*$ is taken for the anchor itself. Choose a real step $\varpi$ at each mesh point with $\bar u+\varpi\le0$. Use a multiplier $\mathsf Q\le1$ with
\[
 \mathsf Q\ \ge\ 2\int_0^1(1-\tau)\exp\big((1-\tau)(\bar u+\varpi)+\tau G\big)\,\dd\tau .
\]
Define the following mesh arrays and scalars, with products and exponentials taken componentwise:
\begin{align*}
 \mathsf e_0&=2\la\,\cU\big(\sqrt{w'}(\mathsf x^2-(R')^2)\big)-\eta\varpi,\qquad
 \mathsf A_1=\eta\big(e^{\bar u+\varpi}-e^{\bar u}\big),\\
 \mathsf A_0&=\eta^2\big(e^{\bar u+\varpi}-(1+\varpi)e^{\bar u}\big),\qquad \mathsf A=\mathsf A_1+\mathsf Q\mathsf e_0,\\
 \mathsf B&=\big\|\mathsf A_1\min(1,2e_*)\big\|,\qquad
 \mathsf V=\sum\mathsf A_0+\langle\mathsf A_1,\mathsf e_0\rangle+\tfrac12\big\|\sqrt{\mathsf Q}\,\mathsf e_0\big\|^2 .
\end{align*}
Then the mesh terms of the remainder in \eqref{eq:tangent} are at most
\begin{equation}\label{eq:sitequad}
 \mathsf V+2\la\langle\cU^*\mathsf A,\mathsf d\rangle+2\la^2\big\|\sqrt{\mathsf Q}\,\cU\mathsf d\big\|^2
 +E(\|\mathsf A\|+E/2)+\mathsf B(\|\mathsf e_0\|+E)+2\la(E+\mathsf B)\|\cU\mathsf d\|,
\end{equation}
where $E$ bounds the norm of the error in $\eta(u_z-u_*-\varpi)=\mathsf e_0+2\la\cU\mathsf d+\text{error}$. We use $E=5\cdot10^{-6}$, by \eqref{eq:delta}, and the program encloses $\mathsf e_0$ itself by interval arithmetic. To verify \eqref{eq:sitequad}, expand $e^{u_*}(e^\tau-1-\tau)$ in $\tau$ about $\varpi$ and evaluate at $\tau=u_z-u_*$. The constant term is nonnegative, so after weighting by $\eta^2$ we can use $\mathsf A_0$. The linear coefficient, after weighting by $\eta$, differs from $\mathsf A_1$ by a vector of norm at most $\mathsf B$, and the second-order remainder is bounded using $\mathsf Q$. Expanding the quadratic and applying Cauchy--Schwarz gives the result.

\emph{The matrix requirement.} With positive constants $\eps,\theta$ given in \cref{tab:result}, the test on the retained grid is
\begin{equation}\label{eq:psd}
 4\la\big\|\sqrt{\mathsf Q}\,\cU\mathsf d\big\|^2\le(1-\eps)\big\|D^{-1/2}\mathsf d\big\|^2+\theta\langle F,\mathsf d\rangle^2\qquad\text{for all real }\mathsf d .
\end{equation}
The rank-one term is the reason why dividing only the range of $H$ into intervals suffices. For displacements perpendicular to $F$, the matrix inequality controls the entire quadratic form with a strict margin. For the remaining displacements, \eqref{eq:angle} controls their component along $F$ by the endpoints of the interval and the approximation error.

\emph{The scalar comparison.} Suppose $|R-R'|\le e_r$. Put
\begin{align*}
 W_0&=\mathsf V-\frac{2\la}3\sum w'(R'-\mathsf x)^2(R'+2\mathsf x),\\
 E_c&=2\la\sum w'e_r\big(|(R')^2-\mathsf x^2|+e_r(2R'+e_r)\big),\\
 \mathsf y&=\sqrt{w'}(R'-\mathsf x)+\cU^*\mathsf A+\mathsf mF .
\end{align*}
Here $E_c$ covers the change in the constant term of the loss, by differentiation in $R'$. Split $\mathsf y=\mathsf y_1+\mathsf y_2$ arbitrarily, and take $C_{\rm lin}\ge\langle\mathsf y_2,\mathsf d\rangle$ from entrywise lower and upper bounds on $C$. Set
\[
 g_0=\big\|D^{1/2}\mathsf y_1\big\|+\big\|D^{1/2}\sqrt{w'}e_r\big\|+.66(E+\mathsf B).
\]
Since $\max D_{il}\le.430$, we may use $\|\cU\mathsf d\|\le.66\|D^{-1/2}\mathsf d\|$. Completing the square with the slack $\eps$ in \eqref{eq:psd}, the upper bound for $\cF$ is
\begin{equation}\label{eq:scalarcert}
\begin{split}
 W_0+E_c+2\la C_{\rm lin}+E(\|\mathsf A\|+E/2)+\mathsf B(\|\mathsf e_0\|+E)+\frac{2\la}\eps g_0^2&\\
 +2\la\max_{s\in\{H_-,H_+\}}\Big(\mathsf m(s-H_{\mathsf x})+|\mathsf m|\delta_H+\frac\theta4\big(|s-H_{\mathsf x}|+\delta_H\big)^2\Big)+E_{\rm add}&.
\end{split}
\end{equation}
We used \eqref{eq:angle} with $\delta_H=3\cdot10^{-7}$ and convexity in $s$. Separate the absolute quadrature allowance from the cost of discarding mesh points. For the retained set $\mathcal G$, take
\[
\begin{aligned}
 E_{\rm add}&=2\cdot10^{-9}+E_{\rm omit},\\
 E_{\rm omit}&\ge
 \big[27(3-\log2)+98/4\big]\sum_{m\ge0}2^{-m-1}w(m)
 -\sum_{r\in\mathcal G}\eta_r^2\,\mathsf r_{j_r}(s_r)w(m_r).
\end{aligned}
\]
Here $r$ specifies the modes and frequencies $(j_r,m_r,s_r,t_r)$, and $\eta_r$ includes the symmetry factor. Use the same upper values of $w$ in both sums, constant after $m=28$. By \eqref{eq:discard} this difference bounds all omitted contributions. The function \texttt{discard} in \texttt{bounds.py} subtracts a lower bound for the retained mass from an upper bound for the whole majorant. The program \texttt{score.py} adds this allowance separately and moves the entries of $\mathsf y$ for which the one-sided bound is inexpensive to $\mathsf y_2$. The retained sets differ only between the groups of intervals $0$--$8$, $9$--$17$ and $18$, and the allowances are $E_{\rm omit}<5.1918\cdot10^{-7}$, $3.9931\cdot10^{-7}$ and $9.774\cdot10^{-9}$ respectively. They are included in \cref{tab:result}.
The values printed in the logs of the reruns are rounded diagnostics. The calculation uses the enclosed allowance, added once in \texttt{score.py}. No further addition to the reported upper bounds is required.

\subsection{Verifying the matrix requirement}\label{sec:matrix}
The test \eqref{eq:psd} is a statement about a matrix of order $394\cdot116=45{,}704$, which we reduce to one of order $1970$. In \texttt{matrix.py} write $\beta_0=12.800353\ge2\la$. Denote the first five columns of a moment array by the subscript $1$ and the remaining columns by the subscript $2$. Put $\eps_2=3/16$ and take
\[
 0<\theta_1\le\Big(\frac1\theta+\frac{\|D_2^{1/2}F_2\|^2}{\eps_2-\eps}\Big)^{-1}.
\]
It suffices to check
\begin{equation}\label{eq:lowhigh}
 2\beta_0\big\|\sqrt{\mathsf Q}\,\cU\mathsf d\big\|^2\le(1-\eps)\big\|D_1^{-1/2}\mathsf d_1\big\|^2+(1-\eps_2)\big\|D_2^{-1/2}\mathsf d_2\big\|^2+\theta_1\langle F_1,\mathsf d_1\rangle^2,
\end{equation}
because by Cauchy--Schwarz $\theta_1\langle F_1,\mathsf d_1\rangle^2\le\theta\langle F,\mathsf d\rangle^2+(\eps_2-\eps)\|D_2^{-1/2}\mathsf d_2\|^2$.

Put $Z=\mathsf T_\kappa\mathsf d$ and regard its complex entries as pairs of real numbers. For each column $l$ of the second group choose
\[
 \varrho_l\ge\sqrt{\beta_0\varsigma\max_iD_{il}/(1-\eps_2)}.
\]
Then $\beta_0\sum|Z_{il}/\varrho_l|^2\le(1-\eps_2)\|D_2^{-1/2}\mathsf d_2\|^2$, the sum running over all rows $i$ and the columns $l$ of the second group, by the norm bound on $\mathsf T_\kappa$. So the second term on the right of \eqref{eq:lowhigh} can be used one row at a time.

Split the real matrix of column pairs $(\Re\mathsf T_{\rho,l},-\Im\mathsf T_{\rho,l})$ into $\mathsf P$ for the first group and $\mathsf R$ for the second, multiplying each pair in $\mathsf R$ by its $\varrho_l$. If $\mathsf a$ is the first part of a row of $Z$ and $\mathsf b$ the second part divided by its $\varrho_l$, the corresponding row of $\cU\mathsf d$ is $\mathsf P\mathsf a+\mathsf R\mathsf b$ in column notation. Let $\mathsf Q_i$ be the diagonal matrix of multipliers for row $i$, and $\mathsf Q_{\max}$ its entrywise maximum over the rows. Put
\[
 H_0=2\mathsf R^{\mathsf T}\mathsf Q_{\max}\mathsf R,\quad
 V_i=2\mathsf P^{\mathsf T}\mathsf Q_i\mathsf P,\quad
 T_i=2\mathsf R^{\mathsf T}\mathsf Q_i\mathsf P,\quad
 f\ge\sqrt{\|H_0^2\|_{\rm Frob}}\ge\|H_0\|_{\rm op}.
\]
We check $f<1$. Since $2\mathsf R^{\mathsf T}\mathsf Q_i\mathsf R\preceq H_0$, completing the square gives
\[
 2\big\|\sqrt{\mathsf Q_i}(\mathsf P\mathsf a+\mathsf R\mathsf b)\big\|^2-\|\mathsf b\|^2\le\mathsf a^{\mathsf T}S_i\mathsf a,\qquad S_i=V_i+\frac{T_i^{\mathsf T}T_i}{1-f}.
\]
The code in \texttt{matrix.py} stores the off-diagonal block as $T_i^{\mathsf T}$. The remaining matrix $J_0$, of order $1970$, is obtained by summing these ten-dimensional forms over the rows of $\mathsf T_\kappa\mathsf d_1$. Thus \eqref{eq:lowhigh} follows from
\begin{equation}\label{eq:lastpsd}
 (1-\eps)I-\beta_0D_1^{1/2}J_0D_1^{1/2}+\theta_1\mathsf w\mathsf w^{\mathsf T}\succeq0,\qquad \mathsf w=D_1^{1/2}F_1 .
\end{equation}

\subsection{Numerical conventions specific to three literals}\label{sec:round}
The general arithmetic rules are in \cref{app:arith}. The mesh subset, the centres, the multipliers and the factorization proposals may be chosen by any method. Only the resulting inequalities need to be verified.

\emph{Reference moments.} The reference values in \texttt{inputs.py} are computed by powering the $64$ trial atoms and multiplying the resulting matrices in Arb. Powers below $e^{-100}$ can be discarded. The absolute conversion allowance is $2\cdot10^{-16}$ per entry. The subsequent enclosures of the trial arrays in \texttt{bounds.py} use radius $3\cdot10^{-16}$ including discarded powers. The relative conversion allowances for positive node weights, mesh square roots and coordinate factors are $5\cdot10^{-16}$. For an integer $i$ we use $|b_i-\hat b_i|\le10^{-10}\sqrt{i/(2\hat b_i)}$, by \cref{lem:rho}. For real $u\ge16$ put $q=\lfloor u\rfloor$, and use
\[
 |b_u-\hat b_u|\le1.6\big(\rho_{\rm tr}^2(q+4)\big)^{1/3}+\frac2{70}\Big(\frac8{e(q-3)}\Big)^8\le5\cdot10^{-7}u^{1/3}.
\]
To prove this, interpolate the difference at the eight consecutive integers starting at $q-3$, where \cref{lem:rho} gives $|b_i-\hat b_i|^3\le i\rho_{\rm tr}^2$. The Lebesgue bound $1.6$ on the central interval is checked by subdivision as in \cref{app:quadrature}, and the product in the remainder is at most $(4!)^2$ in grid units. After division by $q^{1/3}$ the bound decreases in $q$, so checking $q=16$ suffices. A $10^{-14}$ absolute allowance covers the conversion of reference values.

The program \texttt{bounds.py} performs the comparisons with outward rounding. In \eqref{eq:budget} replace $b_i$ by upper bounds and use intervals of radius $10^{-14}$ for $w_if_i$. The caps \eqref{eq:curvcap} use upper enclosures from Arb.

\emph{Exponents.} We enclose the trial evaluation of the exponents by \eqref{eq:powererr}. Clip the upper endpoint to the zero-frequency upper bound at the same real power, and to zero. If $[l_0,u_0]$ is the resulting interval, one may replace $\min(1,2e_*)$ in the definition of $\mathsf B$ by $\min(1,u_0-l_0)$, using $1-e^{u_*-u_0}\le\min(1,u_0-u_*)$. For the cap \eqref{eq:gcap} take $W=.25458$, and bound $f^{-1}(H_+/W)$ from above by bisection. The upper endpoint of the bisection is moved only after the inequality has been verified in Arb.

\emph{The scalar comparison.} For each retained grid point, \texttt{score.py} chooses a point $v\in[-32,G]$ and uses $\varpi=v-\bar u$ as the step. With $\tau=G-v$ and $\tau\ge.01$ the multiplier is bounded using $2(e^G-e^v-\tau e^v)/\tau^2$. At smaller $\tau$ it takes $(2e^v+e^G)/3$, a chord bound. In either case \texttt{mesh.cpp} takes the minimum of the upper endpoint and one as the point value of $\mathsf Q$, and the same $\mathsf Q$ is used in the matrix test. The mesh code returns upper bounds on $\mathsf V$ and on $\|\mathsf A\|^2$, $\mathsf B^2$, $\|\mathsf e_0\|^2$, together with an interval for each component of $\mathsf A$. For both $\cU$ and its adjoint, the computation uses real products with the two-component columns $(\Re\mathsf T_\kappa,\Im\mathsf T_\kappa)$ and $(\Re\mathsf T_\rho,-\Im\mathsf T_\rho)$. These two matrices are taken as exact binary64 matrices, because \eqref{eq:delta} already includes their conversion errors.

To choose the split of $\mathsf y$ in \eqref{eq:scalarcert}, the program keeps a mask of the entries assigned to $\mathsf y_2$. For these entries take the positive part of the upper endpoint of
\[
 \mathsf y_{il}\sqrt{w'_{il}}\big([\underline a_{il}^2,\mathsf v_{il}^2]-\mathsf x_{il}^2\big),
\]
where $\underline a_{il}$ is a nonnegative lower bound on the uninformative moment and $\mathsf v_{il}$ is the upper cap. Their sum bounds $C_{\rm lin}$. The remaining operations in \eqref{eq:scalarcert} use the interval rules, with $2\la$ enclosed by $[12.8003528818,12.8003528822]$.

\emph{The matrix comparison.} In \texttt{matrix.py}, round $\beta_0,\varsigma,\varrho_l$ upwards and $\theta_1$ downwards. Bound $H_0$, $H_0^2$ and $f$ by interval arithmetic, using the upper endpoint for $f$. Apply the first matrix rule of \cref{app:arith} to each $S_i$ and then to $J_0$, and the second rule to \eqref{eq:lastpsd}, including both diagonal scalings and the vector $\mathsf w$ in interval arithmetic. The proposal for the factor $P$ in the second rule is a Cholesky factorization after subtracting $.001I$. The checker compares the computed bounds, converted to exact binary rationals, with $-1.40\cdot10^{-7}$ for the upper bound on $\cF$, $.000999$ for the lower bound on the diagonal margin, and $.694$ for the upper bound on $f$.

\subsection{The cover}\label{sec:conclusion}
\begin{lemma}\label{lem:cover}
For $.005\le H\le.19625$ we have $\cF(X)<0$.
\end{lemma}

\begin{proof}
Use the closed intervals with consecutive endpoints
\[
\begin{gathered}
 .005,\ .008,\ .013,\ .021,\ .032,\ .047,\ .065,\ .085,\ .105,\ .122,\ .136,\ .147,\\
 .157,\ .167,\ .176,\ .183,\ .188,\ .192,\ .1945,\ .19625 ,
\end{gathered}
\]
numbered from $0$. Use the anchor $c^\bullet$ through interval $8$ and the anchor $c^\circ$ afterwards. The code widens the endpoints by $10^{-12}$, which also absorbs their conversion error. The checks are specified by \texttt{verify.py} and the files listed there. The generation of the centres in \texttt{trials.py} is included for reproducibility. It iterates on a smaller grid, clipping between trial moments and adjusting a multiplier to centre the proposed value of $H$, and no accuracy or convergence of this iteration is used. For each interval, \texttt{prove.py} evaluates the scalar comparison \eqref{eq:scalarcert} and verifies \eqref{eq:psd} with the \emph{same} arrays $\mathsf Q$ and $D$. All tests passed, with the bounds in \cref{tab:result}. The $19$ intervals cover the whole range between the two endpoint regions, and the same scalar and matrix bounds hold for all laws in each interval.
\end{proof}

\begin{table}[htbp]
\centering
\begin{tabular}{@{}rrrrr@{}}
\toprule
Intervals & $\eps$ & $\theta$ & Upper bound on $\cF$ & Bound on $f$\\ \midrule
$0$--$2$ & $1/64$ & $1/2$ & $-4.08\cdot10^{-6}$ & $.195$\\
$3$--$5$ & $1/64$ & $1$ & $-4.93\cdot10^{-5}$ & $.257$\\
$6$--$7$ & $1/128$ & $3/2$ & $-5.97\cdot10^{-4}$ & $.327$\\
$8$--$9$ & $1/128$ & $4$ & $-8.69\cdot10^{-4}$ & $.398$\\
$10$--$12$ & $1/128$ & $6$ & $-3.90\cdot10^{-4}$ & $.487$\\
$13$--$14$ & $1/32$ & $4$ & $-1.39\cdot10^{-4}$ & $.553$\\
$15$--$16$ & $1/32$ & $5/2$ & $-3.22\cdot10^{-5}$ & $.614$\\
$17$--$18$ & $1/16$ & $2$ & $-6.13\cdot10^{-6}$ & $.665$\\
\bottomrule
\end{tabular}
\caption{Parameters and results of the interval calculation, from the three runs recorded in the companion release, in the files \texttt{three.log} of the folders \texttt{runs}, \texttt{runs-rev1} and \texttt{runs-rev2}. The last two columns are the largest values over each group, rounded upwards. Every matrix in \eqref{eq:lastpsd} had diagonal margin greater than $.000999$.}\label{tab:result}
\end{table}

\begin{proof}[Proof of \cref{thm:gap}]
By \cref{lem:max} every maximizer of $\cF$ is stationary, and a maximizer has nonnegative score because $X=x$ gives zero. \Cref{lem:cover} excludes $.005\le H\le.19625$. Above this range $H_a-H<.00285$ by \eqref{eq:HHbounds}, since $H_a<.19908508$ and $.19908508-.19625=.00283508<.00285$, so \cref{prop:uninf} forces $X=x$. Below it, the strict inequality in \cref{prop:pol} forces $c=c^\bullet$, since the loss in \eqref{eq:tangent} is positive otherwise. Then $\E X^2=\E X$, and the reports are bits. Both cases give $\cF=0$, which proves the theorem.
\end{proof}

\noindent\emph{Reproduction.} Run \texttt{python -u verify.py} in \texttt{three/}. The verifier checks the hashes of both numerical input files and evaluates all bounds with the conventions above.
\section{Four or more literals: the selected laws and stability}\label{app:four-law}
In \cref{app:four-law,app:four-ranges,app:four-details} we take $k\ge4$, $d=k-1$, $\varrho=2^{-k}$, $\la=k\alpha/2$ and $\alpha=\asp(k)$. We use the notation of the main text. \Cref{tab:code-notation} translates it into that of the programs. Every estimate in these appendices needs bounds on the moments $b_j=\E x^j$ of the selected law, and these are the subject of this appendix. They come from three sources:
\begin{itemize}[leftmargin=*]
\item for $k\ge7$, an explicit invariant class of survey laws that the update maps into itself;
\item for $k=6$, the same class with other constants, together with a four-atom trial law;
\item for $k=4,5$, moment boxes entered by finitely many updates from $\delta_{1/2}$, and for $k=5$ an eight-atom trial law.
\end{itemize}
Contraction identifies the selected law in the stated class. At five and six literals we also bound the distance to a trial law. The last section derives the stability estimate $\cI h\le.89h$ of \cref{sec:verify}.

\emph{The densities.} We use the panels
\[
 J_4=[9.93238,\,9.93239],\qquad J_5=[21.1172620,\,21.11726270],
\]
and $J_6=43.3717715+[-2,2]\cdot10^{-6}$.
By our earlier paper~\cite[Table~1]{AV}, $\asp(k)$ lies in the interior of $J_k$ for $k=4,5,6$. For $k\ge7$, the same paper~\cite[Proposition~3]{AV} gives $\asp>\log2/\varrho-(1+\log2)/2-.4k^2\varrho>\log2/\varrho-1.1$.

\subsection{An invariant class for six or more literals}
Take $(c,M,\epsilon)=(.81,\,2.30,\,1.21k\varrho)$ at $k=6$ and $(.66,\,17/8,\,k\varrho)$ for $k\ge7$. Put $\mu_0=(1-c\varrho)/2$ and $\bar b_j=2^{-j}+(1/2-2^{-j})\epsilon$. The class of survey laws with
\[
 b_1\ge\mu_0,\qquad b_j\le\bar b_j\quad(j\ge1),\qquad \E(1-x)^{-1}\le M
\]
is compact and convex, and contains $\delta_{1/2}$. In it, $\sum_{j\ge1}b_j\le M-1$ and, by maximizing $x^{j-1}(1-x)$, $b_j\le(M-1)/(2j)$ for $j\ge2$.

\emph{Invariance.} Let $p=\prod_{i=1}^dx_i$ and $J=\sum_{j\ge2}b_j^d$. Write the two sign products at a variable through the field $\Xi=(\log A-\log B)/2$ and $\Upsilon=\sqrt{AB}$, and put $\mathsf L=(1+\tanh\Xi)/2=A/(A+B)$. Then the output $(u,w,F)$ of \eqref{eq:sp} satisfies
\[
 u=\mathsf L-F(1-\mathsf L),\qquad F=\frac{\omega}{1-\omega},\qquad \omega=\frac{\Upsilon}{2\cosh\Xi}=\frac{AB}{A+B}.
\]
Put $z_0=e^{-\la b_1^d}=\E A$. Bernoulli's inequality gives $z_0/\varrho\le e^{k\varrho(2+cd\log2)}$, which is below $1.58$ at $k=6$ and below $1.30$ for $k>6$. Since $\E\Upsilon=(\E\sqrt A)^2\le z_0$, $\E\Upsilon^2=z_0^2$ and $F\le\Upsilon/(2-\Upsilon)\le(\Upsilon+\Upsilon^2)/2$, we get $\E F\le(z_0+z_0^2)/2<c\varrho$, and so $\E u=(1-\E F)/2\ge\mu_0$. Recall $L(p)=-\log(1-p)$. The coefficients of the power series of $L(p)^2$ are at most one, so $v=\E\Xi^2\le\la J/2$. The series of $\sinh^2$ gives $(1-y^2/3)\sinh^2y\le y^2$, so $\tanh^2y\le y^2/(1+2y^2/3)$. Thus $\tau_2=\E\tanh^2\Xi\le v/(1+2v/3)<\epsilon$, and by symmetry
\[
 \E u^j\le\E\mathsf L^j\le2^{-j}+(1/2-2^{-j})\tau_2\le\bar b_j .
\]
Independence of the two signs gives $\E(1-u)^{-1}=1+e^{\la J}-z_0<M$. For these inequalities use
\[
 J\le\sum_{j=2}^5\bar b_j^{\,d}+\bar b_6^{\,d-1}\Big(M-1-\sum_{j=1}^5\mu_0^j\Big).
\]
For $k=6$ this gives $v<1.302k\varrho$ and $1+e^{\la J}<2.277$. Above six, $v<.991k\varrho$ and $1+e^{\la J}<2.115$. These latter bounds hold at $k=7$ after replacing $(4\bar b_2)^d$ by $e^{d\epsilon}$, and all terms of the resulting bound on $4^dJ$ decrease afterwards. The inverse moment bound gives a uniform exponential tail for $-\log(1-x)$.

\subsection{Contraction}
\emph{The insertion matrix.} A request of strength $p$ inserted on one of the two signs changes the output survey by one of the two maps of \cref{cond:stability},
\[
 f_-(p)=\frac{(1-p)u}{1-pu},\qquad f_+(p)=\frac{u+pF}{1-pw},
\]
now viewed as functions of $p$. The maps in \cref{cond:stability} are the compositions $x\mapsto f_\pm(xv)$ with the partner product $v$ held fixed. Let $B_{jh}$ be the expected coefficient of $p^h$ in $f_-(p)^j+f_+(p)^j$, and $K_{jh}=\sqrt{h/j}\,B_{jh}$. Both maps preserve the unit disc: the second by the triangle inequality, and the first because $|1-up|^2-u^2|1-p|^2=(1-u)(1+u-2u\Re p)$. Hence $|B_{jh}|\le2$.

Write $I=\E(1-x)^{-1}$, $S_0=-\log A$, $S_1=-\log B$, $\Delta_S=S_1-S_0$ and $\Upsilon=e^{-(S_0+S_1)/2}$. For $z=n/2+\ii t$ let $\beta_h(z)=(-1)^h\binom zh$ as in \cref{sec:spectral}, and put
\[
 \phi_h=\sqrt h\,\Re\beta_h(z),\qquad \gamma_n(t)=\frac{2|\GE(z)|^2}{\pi\,n!},\qquad \psi_n(t)=\exp\big[2\la\big(\Re\E(1-p)^z-1\big)\big].
\]
The moment update and its insertion matrix are given by the two-field transform of our earlier paper~\cite[Lemma~7]{AV}:
\[
 c_h(T_\alpha\xi)=\frac12+\frac h2\sum_{n\ge0}\int_0^\infty\gamma_n\psi_n\Re\beta_h\,\dd t,\qquad
 K=\sum_{n\ge0}\int_0^\infty\gamma_n\psi_n\,\phi\phi^{\mathsf T}\,\dd t ,
\]
where $c_h(\xi)$ denotes the $h$th moment of a law $\xi$. Indeed, expand the site cost in the logarithmic fields as $(S_0+S_1)/2-\log(2\cosh(\Delta_S/2))+\sum_{n\ge1}(e^{S_0}+e^{S_1})^{-n}/n$. The cosine transform of $\gamma_n$ is $2/[n(2\cosh(y/2))^n]$ for $n>0$, by the beta integral. For $n=0$, integrate $t^2\gamma_0=2\gamma_2$ twice in $y$, subtracting the constant mode. An insertion on the two signs multiplies a mode by $2\Re[(1-p)^z-1]$. One and two insertions followed by coefficient extraction give the identities, including the constant $1/2$ from the affine term. Each derivative of fixed order grows polynomially in $n,t$ for $0\le p\le1/2$. The even moments of $\gamma_n$ are polynomial in $n$ times $2^{-n}/n$, by its transform, and at $n=0$ each real insertion vanishes quadratically at $t=0$. At zero intensity $(u,w,F)=(0,0,1)$ and hence $f_+(p)=p$, $f_-(p)=0$, so $K=\mathrm{Id}$. Since $0\le\psi_n\le1$, the same representation gives $0\preceq K\preceq\mathrm{Id}$.

\emph{A contracting metric.} On a mixture segment of input laws with moment difference $\Delta_j$, one Poisson insertion gives
\[
 \dot c_j(T_\alpha\xi)=d\la\sum_{h\ge1}B_{jh}\,c_h^{d-1}\Delta_h ,
\]
by the product rule over the $d$ marks and the Poisson series. The geometric expansion is dominated by $(1-x_1)^{-1}$. Use the moment metric
\[
 \mathsf D(\xi,\xi')^2=\sum_{h\ge1}\varpi_h\frac{\Delta_h^2}h,\qquad \varpi_h=\min\big(\bar b_h,(M-1)/(2h)\big)^{d-1}\ (h\ge2),\quad \varpi_1=2^{1-d}.
\]
Because the moments have a common tail in the class, this metric induces weak convergence. Write $\mathsf a_h=\frac{kd\log2}{2\varrho}\varpi_h$, an upper bound for $d\la\varpi_h$. The norm of the derivative, conjugated by the metric, is at most $\norm{K^{1/2}\operatorname{diag}(\mathsf a_h)K^{1/2}}$, since $c_h^{d-1}/\varpi_h\le1$. Using $K\preceq\mathrm{Id}$, this is at most $\mathsf a_4$ plus the norm on the first three weighted coordinates.

Sign exchange gives $B_{1h}=\E[Fu^{h-1}(1-u)]$, so $B_{11}=\E[F(1-u)]\le(f+z_0^2)/2$ with $f=\E F$. The two remaining diagonal entries obey $B_{22}\le1/8+2f$ and $B_{33}\le3/16+33f/8$. For an explicit polynomial check, put $a_1=(1-F)\vartheta$ and $a_2=(1-F)(1-\vartheta)$ with $\vartheta\in[0,1]$. For $j=2,3$ average over $\vartheta$ and $1-\vartheta$ the polynomial
\[
 \mathcal P_j=\sum_{l=1}^j\binom jl\binom{j-1}{l-1}a_1^{j-l}\Big\{\big[(1-a_1)(1-a_2)\big]^la_2^{j-l}+\big[-a_1(1-a_1)\big]^la_1^{j-l}\Big\}.
\]
At $F=0$ the averages are $\mathcal T$ and $3\mathcal T/2$ with $\mathcal T=\vartheta(1-\vartheta)[6\vartheta(1-\vartheta)-1]\le1/8$. Subtract the respective value at $F=0$ and divide by $F$. Use bidegrees $(3,4)$ and $(5,4)$ in $(F,\vartheta)$, respectively. In the second average the terms of degree greater than four in $\vartheta$ cancel. The largest Bernstein coefficients on the unit square are $2$ and $33/8$, respectively. For degrees $(e_1,e_2)$, the Bernstein coefficients of $\sum a_{ij}F^i\vartheta^j$ are $\sum_{i\le i',j\le j'}a_{ij}\binom{i'}i\binom{j'}j/[\binom{e_1}i\binom{e_2}j]$.

Using the trace of the positive $2\times2$ block on coordinates $2,3$ and the norm of its cross row with coordinate $1$, the contraction factor is at most
\[
 \mathsf a_4+\max\Big\{\mathsf a_1\frac{f+z_0^2}2,\ \mathsf a_2\Big(\frac18+2f\Big)+\mathsf a_3\Big(\frac3{16}+\frac{33f}8\Big)\Big\}+f\sqrt{\mathsf a_1\Big(\frac{\mathsf a_2}8+\frac{16\mathsf a_3}{243}\Big)}<.91 .
\]
Here we used $u(1-u)\le1/4$ and $u^2(1-u)\le4/27$. The bound is below $.892$ at $k=6$ and below $.378$ at $k=7$, using $f\le c\varrho$. Afterwards $\mathsf a_j$ for $j=2,3,4$ decrease with ratio at most $2(8/6)\bar b_2<.71$, and $\mathsf a_1\varrho=2kd\varrho\log2$ decreases. Banach's fixed-point theorem therefore selects $\eta_\alpha$ in the class, and the common logarithmic tail gives Wasserstein-$2$ convergence after the change of variables $x\mapsto-\log(1-x)$.

\emph{Distance from a trial.} Write $s_j=c_j(\mathsf t)$ for a trial law $\mathsf t$. On a segment from $\mathsf t$ to $\eta_\alpha$ along which the contraction factor $q$ has been verified,
\[
 \mathsf D(\eta_\alpha,\mathsf t)\le\frac{\mathsf D(T_{\alpha_0}\mathsf t,\mathsf t)+|\alpha-\alpha_0|\,(k/2)\sqrt{\varpi_1\sum_js_j^{2d}/j}}{1-q}.
\]
Indeed, one density insertion gives $(k/2)\sum_hB_{jh}s_h^d$ in coordinate $j$, and the insertion norm and $\varpi_j\le\varpi_1$ bound its metric norm uniformly in $\alpha$.

\emph{Six literals.} On the panel $J_6$ the selected law satisfies the componentwise bounds
\[
 (b_1,b_2,b_3)>(.49515,.26470,.15026),\qquad
 (b_1,\dots,b_5)<(.4952,.265,.151,.091,.058).
\]
\Cref{app:six-panel} gives the trial law and its error analysis.

\subsection{Local selection at four and five literals}\label{sec:finite-panels}
For $k=4,5$ the constants above do not give an invariant class. Instead we iterate from $\delta_{1/2}$ until the orbit enters a closed convex box of moment bounds, and verify that the box is mapped into itself and that the update contracts on it. The boxes use the panel $J_4$ at $k=4$, and the slightly larger interval $[21.11723,21.11727]$ at $k=5$.

\emph{Entering the box.} The box has $I\le5$, and rational bounds on the moments of orders $1$ through $24$, then at spacings $2,4,8,16$ through orders $48,96,192,256$. For $c_h$ or $c_h^d$ between stored orders $i<i'$, the excess of the chord is between zero and $(h-i)(i'-h)c_{i_0}^{\nu}/[2(i-i_0)^2]$, for $\nu=1$ or $d$ and any stored $i_0\le i/2$. This follows by bounding the second derivative of $e^{-hy}$ by $e^{-i_0y}/(i-i_0)^2$. At any cutoff $H_c$, Cauchy--Schwarz gives $2c_{H_c+j}^2\le c_{H_c}(c_{H_c+2j-1}+c_{H_c+2j})$. Thus
\[
 \sum_{h>H_c}c_h^d\le\tfrac12c_{H_c}^{d-1}\Big(I-1-\sum_{h\le H_c}c_h\Big),\qquad
 I(T_\alpha\xi)=1+\exp\Big(\la\sum_{h\ge2}c_h^d\Big)-e^{-\la c_1^d},
\]
where sums over positive moment orders start at one. The second identity is the one used for the invariant class above.

Use modes $n=0,\ldots,18$ inclusive, as in \texttt{panel5.cpp}, and the mesh $1/8$ in $t$ through $T_{\max}=64$, with the limiting value $\gamma_0\Re\beta_h=-2\sum_{1\le j<h}(1/j)/(\pi h)$ at zero. For $t\le8$, sum $\Re\beta_j\,c_j^d$ to order $256$ and charge the tail bound times $|\beta_{256}|$, since $|\beta_{j+1}/\beta_j|\le1$ beyond. Above $t=8$ use $0\le\psi_n(t)\le\psi_n(0)$. For accurate images of the boxes, expand the exponent about the midpoint in $k\alpha$ and the bounded powers $c_j^d$, and collect the linear coefficients of the density and of the first $24$ powers over the nodes before bounding their errors. An exponent displacement of size $\delta<.4$ from $v\le0$ costs at most $\delta^2e^{\min(0,v+\delta)}/2$ beyond the linear term. Otherwise use direct intervals.

For completeness: at $y=\Delta_S$ put $s=(1+e^{-y})^{-1}$, $\mathsf b=(2\cosh(y/2))^{-1}$ and $f_s(x)=(s-x)/(1-x)$. The sign-averaged observable is $[f_s(\Upsilon\mathsf b)^h+f_{1-s}(\Upsilon\mathsf b)^h-1]/2$ after subtracting $1/2$. On $|x|=(1+s)/2$ we have $|f_s(x)|\le1$ and $2\mathsf b/(1+s)\le1/\sqrt2$, so Cauchy's estimate bounds the omitted modes by $4\cdot2^{-18/2}\psi_{18}(0)$. The constant mode is bounded by $(h/2)e^{-|y|}$, and the positive modes together, in absolute value, by $2\mathsf b/(1-1/\sqrt2)$. On the mesh $1/8$ the nonzero translates at $y+16\pi l$ therefore cost at most $20(h+14)/(e^{8\pi}-1)$, using $\E\cosh\Delta_S=\exp(\la\sum_{h\ge2}c_h^d)<5$ at every step. For $t\ge T_{\max}$, Cauchy's bound $|\beta_h|\le2^{n/2}e^{\pi t/2}$ and $\gamma_{n+2}/\gamma_n=(n^2/4+t^2)/[(n+1)(n+2)]$ bound the discarded tail of the mesh by $9h\cdot19\,(3T_{\max}/2)^{18}e^{-\pi T_{\max}/2}/(T_{\max}\,18!)<10^{-13}$. These bounds apply to each iterate of the orbit and to the image of the whole box.

\begin{center}\small
\begin{tabular}{@{}crrrr@{}}\toprule
$k$ & Entry step & Entry slack & Image slack & Upper bound on $I$\\\midrule
4 & 21 & 1599911 & 1967165 & 2.810039\\
5 & 12 & 113947 & 1967985 & 2.364152\\\bottomrule
\end{tabular}
\end{center}
Slacks are in units of $10^{-12}$ on the upper faces and on the positive lower faces. Zero lower faces follow from nonnegativity. The boxes give $b_1\in[.474863840,.474871856]$ at $k=4$ and $b_1\in[.489274858,.489280784]$ at $k=5$. For $k=4$, moreover, $b_2\in[.280640120,.280655889]$, $b_3<.186654$ and $b_4<.133538$.

\emph{A finite contraction test.} For $k=4$ put $u_j=\min(u^{\rm box}_{\min(j,7)},2/j)$, where $u^{\rm box}_j$ is the upper moment bound of the box. For $k=5$ take $u_1=.5$, $u_2=.275$, $u_3=.17$ and $u_j=\min(.1125,1/j)$ afterwards, and intersect with $I\le3$ after entry. These caps bound the moments as in the invariant class. In the metric above use $\varpi_j=u_j^{d-1}$, $\mathsf a_j=d\la_+\varpi_j$, where $\la_+$ is the value of $\la$ at the right end of the panel, and $\mathsf d_j=\mathsf a_j-\mathsf a_7$ for $1\le j\le6$. Since $K\preceq\mathrm{Id}$, it suffices that
\[
 (q-\mathsf a_7)\mathrm{Id}_6-\operatorname{diag}(\sqrt{\mathsf d})\,K_{[6]}\operatorname{diag}(\sqrt{\mathsf d})\succ0 ,
\]
where $K_{[6]}$ is the leading $6\times6$ block. Let $s_n$ bound $\psi_n(0)$ for $0\le n\le4$, so that $s_4$ bounds all later modes. With $\mathsf p_j=\Re\beta_j(z)$ and $\omega_n=\gamma_n$, divide $\mathsf p_j$ by $t$ and take $\omega_0=2\gamma_2$ at mode zero. Write $G_n=\int\omega_n\mathsf p\mathsf p^{\mathsf T}$. Then $K_{[6]}$ is bounded above by $s_4\mathrm{Id}_6$ plus the conjugate by $\operatorname{diag}(\sqrt j)$ of
\[
 \sum_{n=0}^3\Big[(s_n-s_4)G_n-\sum_{\mathcal C}|\mathcal C|\inf_{\mathcal C}\{(s_n-\psi_n)\omega_n\}\,\bar{\mathsf p}_{\mathcal C}\bar{\mathsf p}_{\mathcal C}^{\mathsf T}\Big].
\]
Here the cells $\mathcal C$ partition $[0,5]$ in steps of $1/16$, $\bar{\mathsf p}_{\mathcal C}$ is the mean over the cell, and any smaller nonnegative lower bound may replace the infimum. This follows from the zero-intensity identity and Cauchy--Schwarz on each cell. The polynomials $\mathsf p_j$ are rational, and their Gram integrals use $\int t^{2i}\gamma_n=2E_{n,i}/(n2^{n+2i})$ with $E_{n,0}=1$ and $E_{n,i+1}=n(n+1)E_{n+2,i}-n^2E_{n,i}$, by differentiating the cosine transform. At the ends of the cells sum the transform through order $32$ with the preceding tail. Add $|\mathcal C|^2\E L(p)^2/8$ to the larger real-transform upper bound before exponentiating, since its second derivative is bounded by $\E L(p)^2=\sum_{h\ge2}2(\sum_{j<h}1/j)c_h^d/h$. Bound $\omega_n$ below by the recursion starting from $\gamma_1=2/\cosh(\pi t)$ and $\gamma_2=t/\sinh(\pi t)$. Symmetric elimination at $q=.95$ and $q=.805$ has least pivot above $.326$ and $.124$ respectively. The test applies to every convex segment satisfying these first $32$ moment enclosures, the weight caps and $I\le5$. The induced metric metrizes weak convergence on the compact invariant class, so Banach's theorem selects the orbit from $\delta_{1/2}$ throughout each panel.

\emph{Refining the moments at five literals.} Use the sign-product formula for $c_j(T_\alpha\mathsf t)$ of \cref{app:six-panel}, with Poisson mean $5\alpha/2$. The eight sites and masses in \texttt{anchor5.json} beside \texttt{calibration.py} (divide both integer lists by $10^{13}$) define a trial law $x_*$. Its first $32$ moments satisfy the enclosures used in the contraction test, and $I(x_*)<2.365$, so the whole segment from $x_*$ to $\eta_\alpha$ passes the test. For the metric residual use $3200$ sign-product terms and $120$ moments at the midpoint. With $M_e=\E A^{-e}$, a further tail bound for moment $j$ of the image after $N_t$ terms is $M_{t'}M_e(e/\mathrm e)^e(j+t')!/[(e+t')(j-1)!(N_t+j)^{e+t'}]$, by $\binom{h+j+t'}h\E A^j(1-A)^h\le M_{t'}$. Use $1\le e\le10$ and $0\le t'\le10$, with squared metric tail at most $\max(c_{120},c'_{120})^2/(3\cdot120^3)$. Uniformly on $J_5$ the residual is below $4.548\cdot10^{-8}$, hence $\mathsf D(\eta_\alpha,x_*)<4.548\cdot10^{-8}/(1-.805)<2.333\cdot10^{-7}$. The first four moments and the inverse bound place the image within the weight caps. The coordinate errors $\sqrt{j/\varpi_j}\,\mathsf D$ give
\begin{gather*}
 .48927713<b_1<.48927854,\qquad .27331547<b_2<.27332032,\\
 (b_3,b_4,b_5,b_6)<(.16709972,\ .10900820,\ .07466121,\ .053116).
\end{gather*}
The unrounded intervals give $b_1-b_2<.215963063$. The five-literal Hellinger calculation may use the larger radius $2.470\cdot10^{-7}$.

\emph{Second inverse moments.} Write $s_1=\sum_{j\ge1}b_j^d$ and $s_2=\sum_{j\ge1}(j+1)b_j^d$. Independence in $(1-x)^{-1}=1+A(B^{-1}-1)$ gives $\E(1-x)^{-2}\le1+2e^{\la(s_1-b_1^d)}+e^{\la(s_2-2b_1^d+b_2^d)}$. Through order $255$ use upper moment chords, and beyond use $b_j\le\mathsf c/j$ with $\mathsf c=2$ and $7/8$ at $k=4$ and $5$. The resulting bounds are $\E(1-x)^{-2}<36$ and $<8$ respectively. Maximizing $x^j(1-x)^2$ then gives $b_j\le4\E(1-x)^{-2}/(j+2)^2$.

\subsection{Stability}\label{app:response-weight}
\emph{One changed descendant.} A changed input survey $x$ sends the request $p=xv$ into an independent off-path star with output $(u,w,F)$, where $v$ is the product of the $d-1$ partner surveys. Here $f_\pm'$ denotes differentiation with respect to the request $p$, so the derivative with respect to $x$ includes a factor $v$. Poisson insertion over the first clause, the sign and the continuing position gives the factor $d\la$ and the operator $\cI$ of \eqref{eq:I}:
\[
 \cI h(x)=d\la\sum_\pm\E\big[v^2f_\pm'(xv)^2\,h(f_\pm(xv))\big].
\]

\emph{The weight $(1-x)^{-1}$.} For $h_0(x)=(1-x)^{-1}$, use $F+uw=(1-u)(u+F)$ and sign exchange after differentiating, to obtain $\cI h_0=\sum_{j\ge0}C_jx^j$ with
\[
 C_j=d\la\,b_{j+2}^{\,d-1}\Big[\binom{j+2}2\E u^{j+2}(1-u)+\sum_{i=0}^j\binom{i+2}2\E(u+F)(1-u)^2u^i\Big].
\]
Write $I=\E(1-u)^{-1}$. The bracket at $j=0$ is $b_1-b_2+\E[F(1-u)^2]$. It is at most $1/4+f$, and also at most $b_1-b_2+(f+z_0^2)/2$, since $\E[F(1-u)]=(f+\E F^2)/2$ and $F^2\le AB$. At $j=1$ the bracket is at most $81/256+4/27+3/16+4f$, by maximizing the three pure powers. For $j=2$ one may use $u^4(1-u)\le27/256$, $u+F\le1$ and $\max u^i(1-u)^2=1,4/27,1/16$ for $i=0,1,2$. At every $j$, summing the series and using $\binom{j+2}2u^{j+2}(1-u)^2\le1$ bounds the bracket by $2I$.

For $k=6$ use the sharper six-literal bounds of \cref{app:six-panel}. In particular $f<.0097$ and $d\la<15\cdot43.373$. Applying the respective bracket estimates at $j=0,1,2$ and then $2I$ for $j\ge3$ gives upper bounds $.834,.234,.110,.034$. In particular $C_0<.889$, $C_1<.262$ and $\sup_{j\ge2}C_j<.256$. At $k=7$, $C_0<.611$ and $\sup_{j\ge1}C_j<.527$, using $b_2<.264$ and $b_3<.146$. These majorants decrease afterwards, since $d\la\le kd2^{k-1}\log2$ and $(8/3)(.264)<1$. So $\cI h_0\le.889\,h_0$ for $k\ge6$.

\emph{The weight for four and five literals.} For $k=4,5$ use $h_*=1+.58h_0$. The coefficient of $x^j$ in $\cI h_*$ is
\[
 .58\,C_j+d\la\binom{j+3}3b_{j+2}^{\,d-1}\E\big[u^j(1-u)^2(2u^2+2uF+F^2)\big].
\]
Bound the pure terms by moment differences, and the mixed terms by the smaller available moment bound together with $\E F^e\max_xx^i(1-x)^2$. For $k=4$ use the mixed moments of \cref{sec:four-mixed} through $j=127$, and $b_j\le144/(j+2)^2$ beyond. For $k=5$ use $j<48$, $\E F^2\le z_0^2$ and $b_j\le32/(j+2)^2$. The two tails use $\max x^j(1-x)^2\le4/(j+2)^2$ and the bound $2I$ above. Evaluating $\cI h_*/h_*=(1-x)\cI h_*/(1-x+.58)$ by Horner's rule on $2048$ and $512$ intervals gives the upper bounds $.788$ and $.668$.

In all cases $\cI h\le.89h$, with $h=h_*$ for $k=4,5$ and $h=h_0$ for $k\ge6$. This is the stability estimate used in \cref{sec:verify}.
\section{Four or more literals: the information condition}\label{app:four-ranges}
This appendix proves \cref{prop:retained-overlap}. Throughout, $k\ge4$, $\alpha=\asp(k)$, and $\mu$ is the selected law with moments $b_j$. By \cref{lem:max} it suffices to consider \emph{stationary} calibrated laws, $\cT Q=Q$. The proof follows the plan of \cref{tab:ranges}. A calibrated law has two natural coordinates,
\[
 h=\E(X-x)^2,\qquad g=\E[X(1-X)],\qquad h+g=b_1-b_2 .
\]
Near $g=0$ the observation almost reveals the bit. We exclude small positive $g$ by a strict decrease under the posterior update. Near $h=0$ the observation reveals little. For $k=4,5$ we bound the score by a strictly negative quantity when $h$ is small and positive. For $k\ge6$ a site estimate rules out such stationary laws. In between, score bounds and further tests of stationarity cover the remaining ranges. See \cref{tab:ranges-four}.

\begin{table}[ht]
\centering\small
\renewcommand{\arraystretch}{1.12}
\begin{tabular}{@{}lll>{\raggedright\arraybackslash}p{5.4cm}@{}}\toprule
$k$&Near no information&Near full information&In between\\\midrule
4&$0<h\le .004$&$0<g\le .0158$&signed and Hellinger comparisons through $h=.1785$\\
5&$0<h\le .013$&$0<g\le .027$&spin or perfect tangent through $h=.189$\\
6&$0<h\le .075$&$0<g\le .030$&spin or perfect tangent through $g=.1555$\\
$7$--$16$&$0<h\le .075$&$0<g\le G_k$&spin or perfect tangent through $g=.175$\\
$\ge17$&$0<h\le .075$&$0<g\le G_k$&scalar entropy bound through $g=.175$\\\bottomrule
\end{tabular}
\caption{The ranges in the proof of \cref{prop:retained-overlap}. Here $G_5=.027$, $G_6=.030$ and $G_k=\min(.020,.35/k)$ for $k\ge7$. The proof considers stationary laws with nonnegative score. A \emph{spin} bound uses the probabilities of the three values of a variable, and a \emph{tangent} uses the score and its curvature at one of the two extreme laws.}\label{tab:ranges-four}
\end{table}

\subsection{The setting}
\emph{Stationary laws.} Realize a stationary law $Q$ as the output of the weighted star of \cref{sec:fixed}. Thus a variable has two Poisson lists of clauses. Clause $i$ has prior request probability $p_i$ and posterior request probability $Y_i$, with $\E[Y_i\mid p_i]=p_i$. The prior products $A,B$ give the prior output $(u,w,F)$ and $Z=\Zv(x)=A+B-AB$, the posterior products $A',B'$ give $(u',w',F')$ and $Z'=\Zv(X)$, and the star is weighted by $Z'/Z$. Under this weight $(u,u')$ has law $Q$. All moments that involve both signs at a variable refer to this coupling. Write $\E_0$ for the input expectation, under which, given the counts, signs and input priors, the posterior inputs are independent and each uses only its own prior. Write $\E_*D=\E_0[(Z'/Z)D]$ for the output expectation. This weighting preserves the prior law and can create dependence between the inputs. Expressions with the explicit likelihood $Z'/Z$ are integrated under the input law. Joint moments of the two posterior signs without an explicit likelihood use the output law. An independent inserted clause always uses its input law. Since $(w,w')$ has the same law as $(u,u')$ and $u\le1-w$, $u'\le1-w'$, the law of $(x,X)$ is dominated by the law of $(1-x,1-X)$ in the coordinatewise stochastic order.

We write
\[
 c_{nl}=\E X^nx^l,\qquad w_n=\frac1{n(n-1)},\qquad f=\E F,\qquad f_l=\E[Fu^l],\qquad z_0=\E A=e^{-\la b_1^d}.
\]
In $f_l$ the expectation is over the unweighted prior star. Since $F/(1-u)=A$, we have $\sum_{l\ge0}f_l=z_0$. Also $c^\circ_{nl}=b_{n+l}$ and $c^\bullet_{nl}=b_{l+1}$ are the arrays of the uninformative and of the fully informative law, as in \cref{sec:spectral}.

\emph{The information functional at the crossing.} By \eqref{eq:spzero} the complexity vanishes at $\asp$. Subtracting it from \eqref{eq:info} leaves
\begin{equation}\label{eq:posterior-score}
 \cF(Q)=\E_0\Big[\frac{Z'}{Z}\log Z'\Big]-d\alpha\,\E\Big[\frac{\Zc(X)}{\Zc(x)}\log\Zc(X)\Big],
\end{equation}
where $\Zc(x)=1-\prod_{i\le k}x_i$ for $k$ independent pairs. When $g=0$ every posterior is a bit, so $Z'\in\{0,1\}$, $\Zc(X)\in\{0,1\}$, and both terms vanish.

\emph{Poisson modes.} The following elementary formula is used throughout these appendices.

\begin{lemma}[Poisson modes and meshes]\label{lem:poisson-modes}
Let the two signs carry independent $\Poi(\la)$ lists of clauses with a common law of $(p,Y)$, and let $(A,A')$ and $(B,B')$ be the products of $(1-p,1-Y)$ on the two signs. For complex $z,w$ such that the absolute single-clause factors are integrable,
\begin{equation}\label{eq:poisson-modes}
 \E\big[A^zA'^{w}B^{\bar z}B'^{\bar w}\big]=\exp\Big\{2\la\big(\Re\E[(1-p)^z(1-Y)^w]-1\big)\Big\}.
\end{equation}
At $w=0$ omit the posterior factor, and put $0^w=0$ for $\Re w>0$. If a function is recovered from its Fourier transform with the normalization $(2\pi)^{-1}$, sampling the transform at the points $(j+\theta)/D$, $j\in\mathbb Z$, replaces the function $K(y)$ by its twisted periodization $\sum_{l\in\mathbb Z}e^{-2\pi\ii l\theta}K(y+2\pi Dl)$, whenever Poisson summation applies.
\end{lemma}

\begin{proof}
The Poisson generating functions of the two signs are complex conjugates of each other. The mesh formula is the Fourier expansion of the periodization of $K(y)e^{-\ii\theta y/D}$. The estimates where the lemma is applied give absolute convergence, after compensation at frequency zero.
\end{proof}

\subsection{Near full information: a Hellinger coordinate}\label{sec:decoder}
Near $g=0$ the posteriors are nearly bits. We track a quantity that one update would have to preserve and show that it strictly decreases. Put
\[
 \vartheta(x)=\sqrt{1-x}-(1-x),\qquad \mathsf e=\E\vartheta(X),\qquad
 W=\E_*\Big[\sqrt{(1-u')(1-w')}-F'\Big],
\]
where the last expectation is over the weighted star. Since $F'=1-u'-w'$, sign exchange gives
\[
 W-2\mathsf e=\E_*\Big[\big(1-\sqrt{1-u'}\big)\big(1-\sqrt{1-w'}\big)\Big]\ \ge0 .
\]
The statistic $W$ uses the joint coupling of the two signs just specified. To compute $W'$ use a fresh weighted star with independent input pairs of law $Q$ before weighting. Its output marginal is $\cT Q$. At stationarity we use precisely this star construction for the current coupling as well, so $W'=W$. Upper bounds for $f$ are written $f^+$. We use $f^+=.0100$ at $k=6$ and $f^+=.66\varrho$ for $k\ge7$, by \cref{app:four-law}.

\begin{lemma}[Agreement after one update]\label{lem:agreement}
Put $\mathsf e_l=\E[p^l\vartheta(Y)]$, $\zeta_l=4^{-l}\binom{2l}l$ and $\Psi(y)=e^y-1-y$, and let
\[
 \mathsf T=2\la\sum_{l\ge0}f_l\,\mathsf e_l,\qquad \mathsf M=2\la\sum_{l\ge0}\zeta_l\,\mathsf e_l .
\]
Then $W'\le\mathsf T+f\,\Psi(\mathsf M)\le f(e^{\mathsf M}-1)$.
\end{lemma}

\begin{proof}
At the output of the weighted star, $\sqrt{(1-u')(1-w')}$ equals $\sqrt{A'B'}/Z'$, and calibration gives $\E_0[(Z'/Z)F']=\E_0[A'B'/Z]=f$. Hence $W'=\E_0[\sqrt{A'B'}/Z]-f$. At each clause $\E[\sqrt{1-Y}\mid p]=1-p+\delta$ with $\delta=\E[\vartheta(Y)\mid p]$. Expand
\[
 Z^{-1}=\sum_{j\ge0}(AB)^{(j-1)/2}\big[2\cosh\big(\tfrac12\log(A/B)\big)\big]^{-j-1},
\]
which follows from $Z=(A+B)(1-y)$ with $y=AB/(A+B)$. By the beta integral the last factor has the Fourier density $|\GE((j+1)/2+\ii s)|^2/[2\pi\,\GE(j+1)]$. By \cref{lem:poisson-modes} the two independent signs therefore give positive exponential modes. If $\delta$ were zero, their total would be $\E[AB/Z]=f$. Replace $\delta$ by $t\delta$ for $0\le t\le1$. This adds $ty$ to the exponent of a mode, where
\[
 y=2\la\Re\E\big[(1-p)^{(j-1)/2+\ii s}\delta\big],\qquad |y|\le2\la\E\big[\delta(1-p)^{-1/2}\big]=\mathsf M .
\]
The last identity is the binomial series $(1-p)^{-1/2}=\sum_l\zeta_lp^l$. Replacing the complex powers by their moduli and summing $AB/(2\sqrt{AB}-AB)\le1$ shows that the modes are absolutely integrable at $t=0$, and along the path the absolute integrals grow by at most a factor $e^{\mathsf M}$. The derivative at $t=0$ inserts a clause on either sign. On a fixed sign the free mass $F$ is multiplied by $\delta/(1-up)$; expanding the denominator gives $\mathsf T$. On each mode the remainder after the linear term is at most $\Psi(\mathsf M)$ times the mode, and the modes at $t=0$ have total mass $f$. This proves the first inequality. For the second, $|y|\le\mathsf M$ on modes of total mass $f$ gives $\mathsf T\le f\mathsf M$. Finiteness follows from $\E(1-x)^{-1}<\infty$ and the bound $\mathsf e_l\le d\,b_{l+1}^{d-1}\mathsf e$ proved below.
\end{proof}

\emph{Reducing to one parameter.} Suppose $0<g\le G$. The terms $\mathsf e_l$ depend on the posterior through the moments $\mathsf d_{nl}=\E[x^l(X-X^n)]=b_{l+1}-c_{nl}$. We bound them using $g$ alone. Expand
\[
 \vartheta(x)=\sum_{n\ge2}\vartheta_n(x-x^n),\qquad \vartheta_2=\tfrac18,\quad \frac{\vartheta_{n+1}}{\vartheta_n}=\frac{2n-1}{2n+2},\quad \sum_n\vartheta_n=\tfrac12,
\]
and put $\mathsf d_n=\mathsf d_{n0}=\E(X-X^n)$. Sign exchange gives
\[
 2\E[X(1-X)(2X-1)]=\E\big[F'\{(1-F')(1-2F')-6u'w'\}\big]\le f^+ ,
\]
with $f^+=.02144574$ at $k=5$. Since $X-X^n=\sum_{1\le j<n}X^j(1-X)$ and $\E X^j(1-X)\le\E X^2(1-X)\le G/2+f^+/4$ for $j\ge2$,
\[
 \mathsf d_n\le\bar d_n=\min\big(\tfrac12,\ G+(n-2)\min(G,\,G/2+f^+/4)\big).
\]
With $D_v(y)=v^d-(v-y)_+^d$, calibration and the independence of the $d$ inputs give
\[
 \mathsf e_l=\sum_n\vartheta_n\big(b_{l+1}^d-c_{nl}^d\big)=\sum_n\vartheta_n\,D_{b_{l+1}}(\mathsf d_{nl}) .
\]
Since $\mathsf d_{nl}\le\mathsf d_n$ and $D_v$ is increasing, this is at most $\sum_n\vartheta_nD_{b_{l+1}}(\mathsf d_n)$. Since $D_v(y)\le dv^{d-1}y$ and $\sum_n\vartheta_n\mathsf d_{nl}=\E[x^l\vartheta(X)]\le\mathsf e$, it is also at most $d\,b_{l+1}^{d-1}\mathsf e$. Now choose $t\in[0,\frac12]$ with $\mathsf e(t)=\sum_n\vartheta_n\min(t,\bar d_n)=\mathsf e$. For every $v$, replacing each $\mathsf d_n$ by $\min(t,\bar d_n)$ does not decrease $\sum_n\vartheta_nD_v(\mathsf d_n)$. Indeed, after subtracting its tangent at $t$, the concave function $D_v$ is largest on $[0,\bar d_n]$ at $\min(t,\bar d_n)$, and the linear parts of the two sums agree.

For nonnegative decreasing weights $q_l$ and decreasing caps $\bar u_l\ge b_l$, the two bounds give
\[
 \sum_lq_l\mathsf e_l\le\sum_n\vartheta_n\sum_{l<L_0}q_l\,D_{\bar u_{l+1}}\big(\min(t,\bar d_n)\big)+d\,\mathsf e\,q_{L_0}\bar u_{L_0+1}^{\,d-2}\sum_{j>L_0}b_j ,
\]
using $\mathsf e_l\le d\,b_{l+1}^{d-1}\mathsf e$ on the tail $l\ge L_0$. The right side is concave in $\mathsf e=\mathsf e(t)$, because its slope is $\sum_{l<L_0}q_lD'_{\bar u_{l+1}}(t)$ plus the tail coefficient. For $\mathsf T$ one may instead aggregate the remaining $f_l$ at $L_0$, since $\mathsf e_l$ decreases in $l$.

\emph{The endpoint cutoffs.} For $k=5$ and $k=6$, \cref{lem:agreement} and these bounds give $W'/W<.999$ for $0<g\le.027$ and for $0<g\le.030$, respectively. For $7\le k\le63$ the same bound holds for $0<g\le G_k$, and for $k\ge64$ the ratio is below $.074$. The tangents, the tail bounds and the estimate for large $k$ are in \cref{app:cutoff-details}. A stationary law has $W'=W$, so a positive $g$ in any of these ranges is impossible. The case $k=4$, where the range is $0<g\le.0158$, is in \cref{sec:hell-four}.

\subsection{A spin entropy bound}\label{sec:spin}
Away from the endpoints we bound $\cF$ by counting the three possible values of a variable and subtracting the clause term. Put
\[
 y_{nl}=\frac{c_{nl}}{b_{l+1}},\qquad \mathsf D_k(v)=1-(1+dv)(1-v)^d,\qquad \mathsf J=\E_*\Big[F'\log\Big(1+\frac{u'w'}{F'}\Big)\Big],
\]
with boundary values defined by continuity, and recall $\Lambda(t)=t\log t$. Then
\begin{equation}\label{eq:spin-exact}
 \cF(Q)=-2\E\Lambda(1-X)+\mathsf J-\alpha\sum_{n\ge2,\,l\ge0}w_n\,b_{l+1}^k\Big[\mathsf D_k(1-y_{nl})+\frac{kf_l}{b_{l+1}}\big(1-y_{nl}^d\big)\Big].
\end{equation}

\begin{proof}
At positive products, $1-u'=B'/Z'$, $1-w'=A'/Z'$ and $(1-u')(1-w')/F'=1/Z'$. Adding $Z'\big[\Lambda(1-u')+\Lambda(1-w')-\Lambda(F')\big]$ to $Z'\log Z'$ gives $A'(1-B')\log A'+(1-A')B'\log B'$. Divide by $Z$ and take expectations. Poisson insertion of one clause on either sign computes this as $k\alpha\,\E[X\Lambda(1-Y)/(1-xp)]$, where $(x,X)\sim Q$ is the background pair, independent of the inserted $(p,Y)$. Indeed an inserted clause multiplies $Z$ by $1-up$ and the numerator by $1-Y$, and by stationarity the weighted background pair has law $Q$. In such an insertion on the sign of $u$ the likelihood $Z'/Z$ is multiplied by $(1-u'Y)/(1-up)$. For example, writing a subscript $+$ for the new site yields $(Z'_+/Z_+)F'_+=(Z'/Z)F'(1-Y)/(1-up)$ by cancellation of $1-u'Y$, with the product interpreted by continuity at zero likelihood. The inserted clause is drawn from its input law, independently of the weighted background, and the ratio is counted once wherever it does not cancel against the output expression. In the same way $\E_0[(Z'/Z)F'\log(A'B')]=k\alpha\,\E[F'\Lambda(1-Y)/(1-xp)]$, now with the posterior free probability under the weighted background and an independent fresh insertion. Since $\Lambda(F')=F'\log(A'B')-F'\log Z'$, it remains to expand $\Lambda(1-t)=-t+\sum_{n\ge2}w_nt^n$ and $(1-xp)^{-1}$ in these insertions and in \eqref{eq:posterior-score}. Calibration and the independence of the clause inputs give \eqref{eq:spin-exact}. The expansions are dominated by $\sum_lb_{l+1}^d<\infty$. Zero products follow by continuity of the weighted expressions.
For clarity, put $s=b_{l+1}$ and $c=c_{nl}$ in a given row. After extracting $\alpha w_n$ the contribution beyond the first two entropy terms is
\[
 k(s+f_l)(c^d-s^d)-d(c^k-s^k)
 =-s^k\left[\mathsf D_k(1-c/s)+\frac{kf_l}{s}\{1-(c/s)^d\}\right].
\]
\end{proof}

Since $\E_*[u'w']\le\E[X(1-X)]=g$ and $\E_0[(Z'/Z)F']=f$, concavity of the logarithm gives $\mathsf J\le f\log(1+g/f)$. Alternatively, $-2\E\Lambda(1-X)+\mathsf J$ is the expected entropy of the three values $(u',w',F')$ plus the two nonpositive terms $\E[u'\log(u'/(u'+F'))]$ and its sign exchange. The chain rule for entropy, concavity, and retaining only the row $l=0$ give, with $y_n=y_{n0}$,
\begin{equation}\label{eq:spin-entropy}
 \cF(Q)\le\E\binent(X)+\binent(f)+\alpha b_1^k\sum_{n\ge2}w_n\Big[-\mathsf D_k(1-y_n)-\frac{kf}{b_1}\big(1-y_n^d\big)\Big].
\end{equation}
Here $y_n\le y_2=1-g/b_1\le1-2g$. The function $H_*(g)=\binent\big((1-\sqrt{1-4g})/2\big)$ is concave, because its derivative $2\operatorname{atanh}(v)/v$, with $v=\sqrt{1-4g}$, increases with $v$ by its power series. So $\E\binent(X)\le H_*(g)$. Using $\alpha\varrho\ge\log2-1.1\varrho$, $b_1\ge(1-.66\varrho)/2$, $f\le.66\varrho$ and $\sum_nw_n=1$, for $k\ge7$ the right side of \eqref{eq:spin-entropy} is at most
\[
 H_*(g)+\binent(.66\varrho)-(\log2-1.1\varrho)(1-.66\varrho)^k\,\mathsf D_k(2g).
\]
For $17\le k\le63$ this is negative on $[G_k,.175]$, by bisection, evaluating the entropy at the right end and the increasing function $\mathsf D_k$ at the left end of each interval. For $k\ge64$ put $t=kg\ge.35$. The penalty is at least $.69\big[1-(1+2t)e^{-126t/64}\big]$, which increases for $t\ge.35$. On the five intervals of $t$ cut at $.35,.5,1,2,3,\infty$, use the left end for the penalty and $g\le\min(.175,t_{\rm right}/64)$ in $H_*$. The resulting upper bounds are below $-.055$, $-.092$, $-.258$, $-.426$ and $-.142$.

\subsection{Finite comparisons for five through sixteen literals}
For $5\le k\le16$ the spin bound \eqref{eq:spin-exact} and the tangent at the fully informative law \eqref{eq:native-secant} are evaluated on closed rectangles of two moments: $(h,c_{10,0})$ at $k=5$ and $(g,c_{10,0})$ for $k\ge6$. For $k=5$ the $720$ rectangles split into $247$ that are inconsistent with the moment constraints, $358$ covered by spin bounds and $115$ covered by perfect tangents. Every upper bound on a feasible rectangle is below $-.00035$. At $k=6$ the counts are $(35,2,93)$ and all bounds are below $-.000778$. At $k=7$ they are $(43,6,111)$, and for $8\le k\le16$ they are $(43,0,117)$ at each $k$. All upper bounds on feasible rectangles are strictly negative. \Cref{app:finite-polys} gives the bounds on the rows, the grid and the finite sums.

\subsection{Completion of the information bound}\label{proof:state-entropy}
If $g=0$, then $\cF(Q)=0$ by \eqref{eq:posterior-score}. Suppose now that $g>0$ and $\cF(Q)\ge0$. We show that $h=0$, that is, $X=x$, and then $\cF(Q)=0$ as computed in \cref{sec:criterion}. Recall $h=b_1-b_2-g$.

For $k=4$, \cref{sec:hell-four} gives $g>.0158$. By \cref{app:four-law}, $b_1-b_2\le.194231736$, so $h<.1785$, and \cref{prop:bridge} gives $h=0$.

For $k=5$, the endpoint cutoff gives $g>.027$, so $h<.215963063-.027<.189$. The finite comparison excludes $.013\le h\le.189$, and the curvature bound at the uninformative law in \cref{sec:signed} excludes $0<h\le.013$.

For $k\ge6$, suppose $h>.075$. Then the endpoint cutoff and the moment bounds of \cref{app:four-law} give $G_k<g<.4952-.26470-.075=.1555$ at $k=6$, and $G_k<g<.175$ for $k\ge7$. This contradicts the spin or perfect bounds. Finally, \cref{app:drift} excludes $0<h\le.075$.\qed
\section{Four or more literals: the detailed estimates}\label{app:four-details}
This appendix contains the estimates behind \cref{app:four-law,app:four-ranges}. Two kinds of bounds are needed. For the selected law we need integrability and moment bounds on a whole interval of densities. For posterior laws we need bounds uniform over the laws satisfying the hypotheses of each comparison. In particular we use stationarity or specified necessary consequences of stationarity where indicated. The former are inputs to the latter. \Cref{sec:potential,sec:signed,sec:bridge} compare candidate posterior laws with reference laws and certify these comparisons over closed sets of moments. The notation is that of \cref{app:four-ranges}.

\subsection{Inverse moments}\label{app:pole-bound}
The bound $\E(1-x)^{-1}<\infty$ gives $b_j=O(1/j)$, by maximizing $x^j(1-x)$. Since $1-u=B/Z\ge B$, the Poisson formula gives
\[
 \E(1-x)^{-q}\le\E B^{-q}=\exp\Big(\la\sum_{j\ge1}\binom{j+q-1}{q-1}b_j^d\Big).
\]
For $d\ge3$, first take $q=2$ to obtain $b_j=O(j^{-2})$, and then $q=3$ to obtain $b_j=O(j^{-3})$. The same bounds hold for $A$ in place of $B$.

\subsection{The six-literal panel}\label{app:six-panel}
Take $\alpha_0=43.3717715$ and $J_6=\alpha_0+[-2,2]\cdot10^{-6}$. The trial law $\mathsf t$ has the four sites
\[
 (2209731922,\ 4003431217,\ 5932915851,\ 7737431469)\cdot10^{-10}
\]
with the respective masses $(786084859,\ 4266535795,\ 4200816207,\ 746563139)\cdot10^{-10}$. Substitution through order $32$, and moment ratios below $.8$ beyond, place $\mathsf t$ in the invariant class of \cref{app:four-law}. Write $s_j=c_j(\mathsf t)$ and $\mathsf B_h=\E(1-B)^h$ for one sign product at $\alpha_0$. Expanding $Z=1-(1-A)(1-B)$ gives
\[
 -\E\log Z=\sum_{h\ge1}\frac{\mathsf B_h^2}h,\qquad
 c_j(T_{\alpha_0}\mathsf t)=\sum_{h\ge0}\binom{h+j-1}{j-1}\E\big[A^j(1-A)^h\big]\,\mathsf B_{h+j}.
\]
Both factors are binomial differences of $\E A^i=\exp\{3\alpha_0[\E(1-p)^i-1]\}$, and the clause cost is enumerated over the four sites. Sum through $N_{\mathsf t}=2400$. With $\mathsf A=\E A^{-6}(6/\mathrm e)^6$, use $\mathsf B_h\le\mathsf A/h^6$ and $A^j(1-A)^h\le(j/(\mathrm eh))^j$. The two tails then cost at most $\mathsf A^2/(12N_{\mathsf t}^{12})$ and $\mathsf A(j/\mathrm e)^je^{j(j-1)/N_{\mathsf t}}/[6(j-1)!\,N_{\mathsf t}^6]$. Through $j=34$, with the squared metric tail bounded by $\max(c_{34}(T_{\alpha_0}\mathsf t),s_{34})^2(.65/34)^4/4$, the certified residual is below $4.20287\cdot10^{-7}$. This is a residual at the single density $\alpha_0$. To extend the estimate to the panel, use the density derivative. Using $s_{h+1}/s_h<.8$, the derivative in the density is at most $.022339$. With these digits, the distance estimate of \cref{app:four-law} gives, throughout $J_6$,
\[
 \mathsf D(\eta_\alpha,\mathsf t)\le\frac{4.20287\cdot10^{-7}+2\cdot10^{-6}\cdot.022339}{1-.892}<4.306\cdot10^{-6}.
\]
The coordinate errors $\sqrt{j/\varpi_j}\,\mathsf D$ give $(b_1,b_2,b_3)>(.49515,.26470,.15026)$ and $(b_1,\dots,b_5)<(.4952,.265,.151,.091,.058)$ componentwise.

\subsection{Endpoint cutoffs for the Hellinger comparison}\label{app:cutoff-details}
Here $f=1-2b_1$ and $z_0=\E A$. Superscripts $-$ and $+$ indicate lower and upper enclosures, in particular $f^-=1-2b_1^+$. Take $G_5=.027$, $G_6=.030$ and $G_k=\min(.020,.35/k)$ for $k\ge7$. For $5\le k\le63$ use the concave bounds of \cref{sec:decoder} with $G=G_k$ for $k\ge6$. For $k=5$ split at $g=.023$ and $g=.025$, using the right endpoint of each range as $G$ in its moment caps. In $\mathsf M$ keep the rows $l\le5$ at $k=5$ and $l\le6$ for $k\ge6$. In $\mathsf T$ aggregate the rows at $l=2$. The three coefficients $f_0$, $f_1$ and $\sum_{l\ge2}f_l$ are at most
\[
 f^+,\qquad \frac{f^+-(f^-)^2}2,\qquad z_0^+-f^--\frac{f^--(z_0^+)^2}2,
\]
since $f_1=(f-\E F^2)/2$ by sign symmetry, $f^2\le\E F^2\le\E[AB]=z_0^2$, and $\sum_lf_l=z_0$. For $k\ge7$ one may use $f^+$, $f^+/2$ and $z_0^+$. Take the moment caps from \cref{app:four-law}, $b_j\ge(b_1^-)^j$ for $k\ge6$, and $z_0^+=\exp[-\la^-(b_1^-)^d]$. For $k=5$ use the local moment and inverse caps and the three coefficients $.021445724$, $.010492963$ and $.017546854$. For the credit in the denominator use $f^+=1-2b_1^-$ with the unrounded lower enclosure from the Hellinger radius. For $t\le.001$ use the slopes at zero and $\Psi(y)\le y^2e^y/2$. Beyond, take midpoint tangents in the coordinate $\mathsf e$ on the intervals of $t$ with ends $.001$ and $i/32$ for $i=1,2,3,4,5,6,8,16$, bisecting as needed. The resulting upper bound for $\mathsf T+f\Psi(\mathsf M)$ is convex in $\mathsf e$, so its ratio to $2\mathsf e$ is largest at an end of each interval. For $k=5$, on each of the $g$-intervals $[.023,.025]$ and $[.025,.027]$, add to the denominator the lower bound $\max(0,\,.312g_{\min}-.16224f^+)$ for $W-2\mathsf e$ from \cref{sec:hell-four}. The ratio is still largest at an end, because the denominator stays positive and affine. Indeed the largest endpoint ratio times this denominator is an affine majorant of the convex numerator. The checks give $W'/W<.999$ throughout. At $k=5$ the three ranges of $g$, namely $(0,.023]$, $[.023,.025]$ and $[.025,.027]$, are checked separately. Within them the tangent parameter $t\in[.001,1/2]$ is subdivided into $16$, $8$ and $9$ intervals, and the largest ratios are below $.998960940$, $.983337752$ and $.998818468$ at both $192$ and $256$ bits. These ranges of $g$ should not be confused with the subdivisions of $t$.

For $k\ge64$ put $\bar b_2=.264\ge b_2$ and $\mathsf j(y)=\sqrt y/(1+\sqrt y)$, so that $\vartheta(x)=x\,\mathsf j(1-x)$. Tilting the $d$ inputs of a clause by $X/b_1$ and applying Jensen's inequality gives $\E\vartheta(Y)\le b_1^d\,\mathsf j\big(1-(1-g/b_1)^d\big)$. This increases in $b_1$, by concavity of $x\mapsto\mathsf j(1-(1-x)^d)$ and its value zero at zero. For $l\ge1$, tilting by $x^lX/b_{l+1}$ gives $\mathsf e_l\le b_{l+1}^d/2$. For $g\le.35/k$, $(1-.7/k)^{k-1}\ge e^{-.7}$, since $\log(1-x)\ge-x/(1-x)$. Using $\sum_jb_j\le9/8$ and the linear bound on $\mathsf e_l$,
\[
 \mathsf M\le2k\log2\Big[\mathsf j(1-e^{-.7})+\tfrac98(2\bar b_2)^{d-1}\Big]<.58k,\qquad
 \frac{\mathsf M}{\mathsf e}\le4kd\log2\Big[1+\tfrac94(2\bar b_2)^{d-2}\Big]<2.8kd .
\]
Hence
\[
 \frac{W'}{2\mathsf e}\le\frac{f\mathsf M}{2\mathsf e}\int_0^1e^{t\mathsf M}\,\dd t<1.6k\,e^{-(\log2-.58)k}<.074,
\]
and the bound decreases for $k\ge64$. Stationarity excludes $0<g\le G_k$.

\subsection{Finite comparisons for five through sixteen literals}\label{app:finite-polys}
For the tangent at the fully informative law, \eqref{eq:native-secant}, take $y_\star=2$ at $k=5$ and $y_\star=k/2$ otherwise. In \eqref{eq:perfect-gram} use the weights $\pi_l=\tau_lb_{l+1}^{d-1}$, with $\tau_0=1$, and $\tau_l=.4$ for $l>0$ at $k=5$ and $\tau_l=1$ otherwise. The inequality $2D_{nl}D_{nl'}\le D_{nl}^2\pi_{l'}/\pi_l+D_{nl'}^2\pi_l/\pi_{l'}$ gives \eqref{eq:native-secant} with
\[
 \mathsf q_{nl}=\frac{b_{l+1}^{d-1}}{R_l},\qquad R_l=\frac{d\la\,(\mathsf M\pi)_l}{\tau_l}.
\]
Since $\mathsf V(c^\bullet)=0$, the resulting upper bound for $\cF$ is $\alpha\sum_{n,l}w_nb_{l+1}^kP_l(y_{nl})$, where
\[
 P_l(y)=kL_\star(1-y)(1-y^d)-\mathsf D_k(1-y)+\frac{kB_\star}dR_l(1-y^d)^2 ,
\]
and $L_\star,B_\star$ are the constants of \eqref{eq:native-secant}. Each row of $\mathsf M$ has sum $z_0$ and begins with $f_l$, and $f_1\le f/2$. For $k\ge6$, $\pi_l$ is a positive mixture of $y^l$ under the product of the first-moment tilts. The generating coefficient $\E[F(u+Fy)^l/(1-wy)^{l+1}]$ decreases in $l$, so row zero gives the common upper bound $R=d\la[fb_1^{d-1}+(f/2)b_2^{d-1}+z_0b_3^{d-1}]$. For $k=5$, row zero gives $R_0\le4\la[fb_1^3+.4(f/2)(b_2^3-b_3^3)+.4(z_0-f)b_3^3]$, and the other rows give $R_l\le4\la[(f/2)b_1^3/.4+(z_0-f/2)b_2^3]$. In \eqref{eq:spin-exact} use $f_l\ge f[(f-z_0^2)/(2f)]^l$, by Jensen's inequality under the tilt by $F$, and $2f_1=f-\E F^2$.

Bound either the perfect polynomial or the spin expression on closed rectangles in $(h,c_{10,0})$ at $k=5$ and in $(g,c_{10,0})$ for $k\ge6$. The second coordinate ranges over $[0,\frac12]$. The first spans $[.013,.189]$ at $k=5$, and $[G_k,g_1]$ otherwise, with $g_1=.1555$ at $k=6$ and $g_1=.175$ for $k\ge7$. For $c_{n0}$ use monotonicity and log-convexity in $n$ through the orders $1,2,10$. Conditional Jensen and $x^l\le1$ give
\[
 \max\big(b_{n+l},\ c_{n0}-b_1+b_{l+1}\big)\le c_{nl}\le\min\big(b_{l+1},\ c_{n0},\ b_{n+l}+c_{n0}-b_n\big).
\]
For $k=5$ keep eight rows, expand $-2\E\Lambda(1-X)=2b_1-2\sum_nw_nc_{n0}$, and use $\mathsf J\le f\log(1+g/f)$. The spin tail is nonpositive, and the perfect tail contributes at most $\alpha\big(5L_\star+5B_\star\sup_{l\ge8}R_l/4\big)b_9^4\sum_jb_j$. For $k\ge6$ keep row zero of \eqref{eq:spin-entropy}, with the term $kf^-/b_1^+$ at $k=6$ and zero for $k\ge7$. The other perfect rows cost at most $\alpha\max P_+\big[b_2^k+b_3^{k-1}(\sum_jb_j-b_1)\big]$, using the common $R$.

On each block $n_1\le n\le n_2\le50000$ of posterior orders, take the largest value over a line on a mesh in $y_{nl}$, adding $\sup|P''|$ (or the corresponding bound for the spin polynomial) times the squared step divided by eight. Use step $1/1024$ at $k=5$ and $1/2048$ otherwise. Sum with weight $\sum_{n=n_1}^{n_2}w_n=1/(n_1-1)-1/n_2$, using the lower order for positive slopes and the higher order for negative ones. Charge the remaining weight $1/50000$ at the global upper bound. Apply \cref{lem:grid} to $(x,X)$ on $16\times64$ cells at $k=5$, and to $X$ on $128$ cells otherwise, refining the posterior grid twelve times dyadically at both ends. Use multipliers for the posterior moments of orders $1,2,10$ and for $X\preceq1-X$, adding calibration and the prior orders $1$--$16$ at $k=5$. Midpoint tangents bound the binary entropy. For $k=5$ the $720$ rectangles split into $247$ moment exclusions, $358$ spin bounds and $115$ perfect tangents, with $\cF<-.00035$ whenever the rectangle is feasible. The corresponding counts are $(35,2,93)$ at $k=6$, with upper bound $-.000778$, and $(43,6,111)$ at $k=7$. For $8\le k\le16$ they are $(43,0,117)$ at each $k$, and all feasible upper bounds are strictly negative.

\subsection{Four-literal mixed moments}\label{sec:four-mixed}
\emph{Free and mixed moments.} Put $\mathsf y=AB/(A+B)$, $\mathsf v=A/(A+B)$ and $\Delta=\log(A/B)$. Then $F=\mathsf y/(1-\mathsf y)$ and $u=(\mathsf v-\mathsf y)/(1-\mathsf y)$. For $e=1,2$ and $0\le j\le12$ expand
\[
 \E[F^eu^j]=\sum_{m\ge0}\sum_{i=0}^{\min(j,m)}(-1)^i\binom ji\binom{e+j+m-i-1}{m-i}\E\big[\mathsf y^{e+m}\mathsf v^{j-i}\big].
\]
Since $\mathsf y\le\sqrt{AB}/2$, the tail after $m=54$ costs at most
\[
 2^j\binom{e+j+54}{e+j-1}2^{-e-55}\,\E\big[(AB)^{(e+54)/2}\big]\Big/\Big[1-\frac{e+j+55}{112}\Big].
\]
For $\mathsf y^a\mathsf v^j$ the kernel in the logarithmic field is $(AB)^{a/2}e^{j\Delta/2}(2\cosh(\Delta/2))^{-a-j}$. By the beta integral its Fourier weight on the half-line is $\phi_a(t)\Re[(a/2+\ii t)_j/(a)_j]$, where $\phi_a(t)=|\GE(a/2+\ii t)|^2/(\pi\,\GE(a))$ and $(\cdot)_j$ is the rising factorial. Use \eqref{eq:poisson-modes} with no posterior factor. The trapezoid rule with spacing $1/10$ translates the kernel by $20\pi n$, by \cref{lem:poisson-modes}. Each nonzero translate, including the factor $(AB)^{a/2}$, costs at most $e^{-10\pi a|n|}$, by the triangle inequality for $|\Delta|+|\Delta+20\pi n|$. Above frequency $28$ the positive gamma majorant has logarithmic derivative at most $(a+j-1)/28-\pi\tanh(28\pi)<0$. Put
\[
 R_H(z)=\Big|\binom zH\Big|\exp\Big[\frac{(\Im z)^2}{2(H-\Re z-1)}\Big].
\]
At $H=192$ the ratio of consecutive coefficients bounds the tail of the binomial series by $R_H(z)\sum_{i>H}b_i^3$. The $26$ enclosures are stored in \texttt{free-joint.json}. In particular,
\[
 .0035782584<\E F^2<.0035792449,\qquad .3417218404<4b_1-1-2b_2+\E F^2<.3417864289 .
\]
For the coefficients $f_l=\E[Fu^l]$ put $\bar f_l=f_l^+$ for $l<8$ and $\bar f_8=z_0-\sum_{l<8}f_l^-$. Since $\sum_lf_l=z_0$, every decreasing nonnegative sequence $t_l$ satisfies $\sum_lf_lt_l\le\sum_{l=0}^8\bar f_lt_l$. Thus $3\la\sum_lf_lb_{l+1}^2<.82727$.

\subsection{The low-variance site test for six or more literals}\label{app:drift}
This subsection excludes $0<h\le.075$ for $k\ge6$. We compare the prior star $(u,w,F)$ with the posterior star $(u',w',F')$ through the observable $[\phi(u')+\phi(w')]/2$, where
\[
 \phi(x)=\frac{x^2}2+\mathsf c\,\Lambda(1-x),\qquad \mathsf c>0 .
\]
Recall that $c_{nl}^d=\E[p^lY^n]$ by independence of the inputs, and $c^\circ_{nl}=b_{n+l}$.

\emph{The site inequality.} At a fresh prior star $(u,w,F)$ put
\begin{equation}\label{eq:drift-C}
\begin{aligned}
 C_{nl}&=\tfrac12\E\big[u^{n+l-2}(1-u)^2\{u^2+(u+F)^2\}\big]+\mathsf c\,\E\Big[u^l\Big\{\frac{(1-u)u^n}n+(u+F)\mathsf L_n(u)\Big\}\Big],\\
 \mathsf L_n(s)&=\int_s^1t^{n-2}(1-t)\,\dd t .
\end{aligned}
\end{equation}
Interpolate the incoming clause law from $Y=p$ to its actual posterior, at fixed priors. If $\mathsf Q_+$ bounds the nonlinear remainder, stationarity and sign symmetry give
\begin{equation}\label{eq:site-drift}
 0\le\la\sum_{n,l}C_{nl}\big(c_{nl}^d-b_{n+l}^d\big)-\E[\phi(X)-\phi(x)]+\mathsf Q_+ .
\end{equation}
Indeed, after inserting a clause with posterior $Y$ on the sign of $u$, the numerators of the three outputs are $u(1-Y)$, $w+FY$ and $F(1-Y)$, over $1-uY$, and the evidence is $(1-uY)/(1-up)$. Calibration cancels the affine powers. For $n\ge2$ the coefficient of $Y^n$ in $(1-Y)^2/(1-uY)$ is $(1-u)^2u^{n-2}$. The complements of the two occupied outputs have numerators $1-u$ and $(u+F)(1-Y)$, which give the entropy term through $\mathsf L_n(u)=w_n+u^n/n-u^{n-1}/(n-1)$.

\emph{The nonlinear remainder.} Use the posterior products and the weight $Z'/Z$ of \eqref{eq:posterior-score}. Put $C'=A'+B'$ and $y'=A'B'/C'$ (zero if $C'=0$), so that $F'=A'B'/Z'=\sum_{n\ge1}y'^n$. Direct expansion gives
\begin{gather*}
 \frac{Z'}2\big(u'^2+w'^2\big)=\frac{Z'}2-F'\Big(1-\frac{A'B'}2\Big),\\
 Z'\big[\Lambda(1-u')+\Lambda(1-w')\big]=A'\log A'+B'\log B'-C'\log Z' .
\end{gather*}
The binary entropy enters the last term negatively, and $-C'\log(1-y')=\sum_{j\ge1}C'y'^j/j$ has a first term $A'B'$ with constant expectation. The modes in \cref{sec:potential} have nonnegative exponential remainders. Dropping those that enter with a minus sign, only the terms $A'B'y'^\nu$ remain for an upper bound, with multipliers $\tau_\nu=\frac14+\mathsf c/[2(\nu+1)]$. Zero products are allowed by continuity, since $y'\le\frac12$, the binary term is bounded and $\E Z^{-1}<\infty$.

For the mode $(\sigma,\nu)$ put $L_\sigma=(\sigma-1)/2$, $a_\nu=1+\nu/2$, $z=L_\sigma+\ii s$ and $w=a_\nu\pm\ii t$. Its change of exponent is
\[
 \delta=2\la\Re\E\big[(1-p)^z\big((1-Y)^w-(1-p)^w\big)\big].
\]
Recall that $\beta_i(z)$ are the coefficients of $(1-y)^z$. Put $\beta_*=\max(0,-L_\sigma-\min(a_\nu-2,0))\le1$ and
\[
 h\mathsf K=\frac{2\la}{\min(a_\nu,2)}\sum_{l\ge0}\beta_l(-\beta_*)\big(c_{2l}^d-b_{l+2}^d\big).
\]
The conditional linear term vanishes. Integrating Taylor's remainder, with $1-p-v(Y-p)\ge(1-v)(1-p)$, gives $|\delta|\le h\mathsf K|w(w-1)|$. At zero frequency this bounds the absolute mode along the interpolation. The alternative bound uses $(1-Y)^{a_\nu}\le1-Y$, calibration, and Jensen's inequality when $L_\sigma+1<1$. So the remainder after the tangent is at most $\mathsf F_{\sigma\nu}|\delta|^2/2$, where
\[
 \mathsf F_{\sigma\nu}=\min\Big\{\exp\big[2\la(\E(1-p)^{a_\nu+L_\sigma}-1)+h\mathsf Ka_\nu(a_\nu-1)\big],\ \exp\big[2\la\big((1-b_1^d)^{\min(1,L_\sigma+1)}-1\big)\big]\Big\}.
\]
The structural mode $\sigma$ has mass $2^{-\sigma-1}$, and the normalized soft density $2^\nu\phi_\nu$ has second and fourth moments $\nu/4$ and $\nu(3\nu+2)/16$, by differentiating its cosine transform. Hence
\begin{equation}\label{eq:drift-remainder}
 \frac{\mathsf Q_+}{h^2}\le\sum_{\sigma\ge0,\,\nu\ge1}2^{-\sigma-1-\nu}\tau_\nu\mathsf F_{\sigma\nu}\frac{\mathsf K^2\mathsf M_\nu}2,\qquad
 \mathsf M_\nu=a_\nu^2(a_\nu-1)^2+\big[a_\nu^2+(a_\nu-1)^2\big]\frac\nu4+\frac{\nu(3\nu+2)}{16}.
\end{equation}

\emph{Reduction to a polynomial.} Put $S_d(a,b)=\sum_{v<d}a^vb^{d-1-v}$, so that $a^d-b^d=(a-b)S_d(a,b)$, and
\[
 \Delta_n(x,X)=\sum_{v=0}^{n-2}(v+1)x^vX^{n-2-v}=n(n-1)\int_0^1(1-t)\big((1-t)x+tX\big)^{n-2}\dd t .
\]
By Taylor's formula and calibration, $c_{nl}-b_{n+l}=\E[x^l(X-x)^2\Delta_n(x,X)]\ge0$. For caps $c_{nl}\le\bar c_{nl}\le\bar b_{l+1}$ and $b_j\le\bar b_j$, the power increment satisfies $c_{nl}^d-b_{n+l}^d\le S_d(\bar b_{n+l},\bar c_{nl})(c_{nl}-b_{n+l})$. In the bound on $\mathsf K$ use $c_{2l}-b_{l+2}\le h$.

Keep the rows $l<L_0$ and the orders $2\le n\le N_0$, and put $\beta_0=\lfloor N_0/3\rfloor$. In \eqref{eq:drift-C}, $n(n-1)u^{n-2}(1-u)^2\le4$ and $(n-1)u^n(1-u)\le1$. Removing $u^{\beta_0}$ for $n>N_0$ gives $9$ and $2$ instead. With $\mathsf L_n\le w_n$ this yields
\[
 \frac{C_{nl}}{w_n}\le(4+2\mathsf c)b_l,\qquad
 \frac{C_{nl}}{w_n}\le(9+2\mathsf c)b_{l+\beta_0}+\mathsf c(b_{l+1}+f_l)\quad(n>N_0).
\]
Since $x^l\Delta_n\le\Delta_n$, the rows $l\ge L_0$ may be charged to row zero by adding $w_n\mathsf T_{L_0}$, where $\mathsf T_{L_0}=\la d(4+2\mathsf c)\sum_{l\ge L_0}\bar b_l^d$. For $n>N_0$ multiply the second bound by $\la S_d(\bar b_{l+N_0},\bar c_{N_0l})$, using $c_{nl}\le c_{N_0l}$. In the tests below its sum over $l<L_0$, plus $\mathsf T_{L_0}$, is less than $\mathsf c$. So the term $-\mathsf c\sum_{n\ge2}w_n\Delta_n$ coming from $\E\phi(X)$ absorbs this tail, after the affine part is removed and everything is divided by $(X-x)^2$.

With the resulting upper coefficients $\mathsf A_{nl}$ (including the charge to row zero) and $q_0\ge\mathsf Q_+/h$, sign symmetry bounds the right side of \eqref{eq:site-drift} by $\E[(X-x)^2\mathsf K_0(x,X)]$, where
\[
 \mathsf K_0=q_0-\frac12+\sum_{n=2}^{N_0}\Big(\sum_{l<L_0}\mathsf A_{nl}x^l-\mathsf cw_n\Big)\Delta_n(x,X).
\]

\emph{The constants.} Use $h_0=3/40$ and $\mathsf c=1/4$. The conditional variance $v=\E[(X-x)^2\mid x]$ satisfies $v\le x(1-x)\le1/4$. If $h\le h_0$, Cauchy--Schwarz gives
\begin{equation}\label{eq:weighted-variance}
 \E[x^lv]\le V_l=\min\Big\{h_0,\ b_{l+1}-b_{l+2},\ b_lh_0+\sqrt{(b_{2l}-b_l^2)\,h_0(1/4-h_0)}\Big\}.
\end{equation}
Sign dominance makes the odd moments of $2X-1$ nonpositive, and each positive even power is at most $(2X-1)^2$. Expanding $X^n$ gives
\begin{equation}\label{eq:drift-opposite}
 c_{n0}\le2^{-n}\Big\{1+n(2b_1-1)+(2^{n-1}-1)\big[1+4(b_2+h_0-b_1)\big]\Big\}.
\end{equation}
Take $(\bar b_0,\bar b_1)=(1,\frac12)$ and $\bar b_i=\min\big(.65/i,\max(\bar b_i^{(6)},\bar b_i^{(7)})\big)$ for $i\ge2$. Here $\bar b_i^{(6)}$ is the smallest upper bound at $k=6$ from the trial law through order $\min(i,24)$, including the radius and the coarse caps, and $\bar b_i^{(7)}=\min\big((1-7/128)2^{-i}+7/256,\ 9/(16i)\big)$ comes from the invariant class for $k\ge7$. By \cref{app:four-law}, $b_1\ge.495$, $f\le.01$, $\bar b_2<.267$ and $\la b_1^d>3.8$ (for $k\ge7$, $\la^-(b_1^-)^d>(k-1)\log2$). Use $.495^j\le b_j\le\bar b_j$, $V_0=h_0$, and cap $c_{nl}$ by the minimum of $\bar b_{l+1}$, $\bar b_{l+2}+V_l$, $\bar b_{n+l}+\binom n2h_0$ and \eqref{eq:drift-opposite}.

Every secant endpoint is at most $\bar b_2+h_0<.342$. Since $S_d(x,y)=d\int_0^1(tx+(1-t)y)^{d-1}\dd t$,
\begin{equation}\label{eq:drift-anchor}
 \la S_d(x,y)\le131\,S_5(x,y)\qquad(0\le x,y\le.342).
\end{equation}
The factors at $k=6$ and $k=7$ are $3\cdot43.373$ and $7\cdot64\log2\cdot(6/5)\cdot.342$, both below $131$, and subsequent ratios are at most $2(k+1)(.342)/(k-1)<1$. In particular $\la b_2^d\le131\bar b_2^5<.19$.

Use $(L_0,N_0)=(36,100)$. The identity $(1-u)u^n/n+u\mathsf L_n(u)=w_n(u-u^n)$ bounds the entropy coefficient in \eqref{eq:drift-C} by $\mathsf c\big[w_n(\bar b_{l+1}-.495^{n+l})+\E Fu^l\mathsf L_n(u)\big]$, where $\mathsf L_n\le\min(w_n,(1-u)^2/2)$. For the other mixed powers use $\E u^a(1-u)^e\le\min_{v\le a}\bar b_v\max_x x^{a-v}(1-x)^e$, $f\le.01$ and $\E F^2\le e^{-7.6}$. For $\mathsf K$ use \eqref{eq:drift-anchor} at $y=\min(\bar b_{l+1},\bar b_{l+2}+V_l)$, summing the tails in $l$ through $599$ and then integrating the power bounds $7/(8l)$. For $t=a_\nu+L_\sigma\ge1$, concavity of $(1-p)^{t-1}$ up to $t=2$ and Taylor's formula beyond give $(1-p)^t\le1-tp+(t-1)\max(1,t/2)p^2$. Hence the two exponents in $\mathsf F_{\sigma\nu}$ are at most $-7.6t+.38(t-1)\max(1,t/2)+h_0\mathsf Ka_\nu(a_\nu-1)$ and $-7.6\min(1,L_\sigma+1)$. Group $\sigma\ge20$ at $\sigma=20$ by monotonicity of the exact survival power $(1-p)^t$ in $t$, before applying the polynomial upper bound. For $\nu>60$ use $\mathsf F_{\sigma\nu}\le1$, $\mathsf M_\nu\le(\nu+2)^4/2$ and a geometric ratio below $.54$. This gives $q_0<.000315$, and the charge for the tail in $n$ is below $.402\mathsf c$.

Round positive coefficients up in units of $2^{-50}$ and round $\mathsf c$ down. Evaluate the polynomial in $x$ by Horner's rule and $\Delta_n$ by the recursion $\Delta_{n+1}=X\Delta_n+nx^{n-1}$ from $\Delta_2=1$, choosing the ends of each cell according to the signs of the coefficients. On $600^2$ closed cells $\mathsf K_0<-.0248172$. So $0<h\le3/40$ would make the right side of \eqref{eq:site-drift} negative, which is impossible.

\subsection{Hellinger exclusion at four literals}\label{sec:hell-four}
For $k=4$ write $D_l=D_{b_{l+1}}$ and $\mathsf C=W-2\mathsf e$. We prove that a stationary law has $g=0$ or $g>.0158$, using \cref{lem:agreement}.

\emph{The range $0<g\le.008$.} Take $\bar d_n=\min(b_1^+,(n-1)\cdot.008)$ in the common tangent of \cref{sec:decoder}. Aggregate the $f_l$ at $l=8$. Keep the rows $l\le19$ in $\mathsf M$, using the common tail with $L_0=20$ and $\zeta_{L_0}\le\zeta_{19}$. For $t\le.01$ use $\mathsf e\le t/2$ and $\Psi(\mathsf M)\le\mathsf M^2e^{\mathsf M}/2$. Beyond, on intervals of width $10^{-4}$, evaluate the numerator at the right end and the denominator at the left end. This gives $W'/\mathsf e<1.97071$, which contradicts $W\ge2\mathsf e$ at stationarity.

\begin{lemma}[Finite grid certificates]\label{lem:grid}
Round $x$ and $X$ independently conditional on $(x,X)$ to adjacent nodes $\hat x,\hat X$ of a grid, with conditional means $x$ and $X$. Assume $\E[X\mid x]=x$.
\begin{enumerate}[leftmargin=*]
\item On a cell of width $\delta$, the linear interpolant of a function $\psi$ plus $\delta^2\sup(-\psi'')_+/8$ is an upper bound for $\psi$, by Taylor's formula. Thus $\E[\hat x^j-\epsilon_j(\hat x)]\le b_j\le\E\hat x^j$, with $\epsilon_1=0$ and $\epsilon_j(y)=\delta^2j(j-1)\min(1,y+\delta)^{j-2}/8$. At a shared node use the larger error from its incident cells. Nonnegative conditional bounds multiply by conditional independence.
\item Let the nodes be $z_i$ with widths $\delta_i=z_{i+1}-z_i$, and let $\eta_z$ be multipliers indexed by nodes. At $x=z_i+v\delta_i$, calibration gives $\E[\eta_{\hat x}(\hat X-\hat x)\mid x]=\delta_iv(1-v)(\eta_{z_i}-\eta_{z_{i+1}})$. So the net calibration residual at node $i$ is $\delta_i\omega_i-\delta_{i-1}\omega_{i-1}$, where $\omega_i=\E[\ind_{x\in[z_i,z_{i+1})}v(1-v)]$, $\sum_i\omega_i\le1/4$, and the flux through the boundary is zero.
\item Suppose a vector $\mathsf v\ge0$ satisfies $\mathsf A\mathsf v\le\mathsf c$ and $\mathsf E\mathsf v=\mathsf d$, and consists of blocks $\mathsf v_\flat$ of total mass at most $M_\flat$. Then for multipliers $\mathsf y\ge0$ and $\mathsf t$,
\[
 \mathsf a\cdot\mathsf v\le\mathsf y\cdot\mathsf c+\mathsf t\cdot\mathsf d+\sum_\flat M_\flat\max_{i\in\flat}\big(\mathsf a-\mathsf A^{\mathsf T}\mathsf y-\mathsf E^{\mathsf T}\mathsf t\big)_{i,+},
\]
by bounding each residual coordinate. For a block that is a probability vector, the signed maximum may be used.
\end{enumerate}
\end{lemma}

\emph{The free posterior.} Let $\mathsf v_F=\E_*[F'(1-F')]$, so that $\E_*[u'w']=g-\mathsf v_F/2$. Then
\[
 \mathsf C\ge.312g-(.156+.00624)\mathsf v_F=.312g-.16224\mathsf v_F .
\]
Indeed, at a point $(X,\bar X,F')$ with sum one the integrand of $\mathsf C$ is $X\bar X/[(1+\sqrt{1-X})(1+\sqrt{1-\bar X})]$. By concavity its denominator is at most $(1+s)^2$ with $s=\sqrt{(1+F')/2}$, and $X\bar X\le(1-F')^2/4$. With $(a,b)=(.312,.00624)$ it therefore suffices that $2b(2s^2-1)(1+s)-(a(1+s)^2-1)(1-s)\ge0$ for $s\in[1/\sqrt2,1]$. Its four Bernstein coefficients on each of the $293$ intervals of length $.001$ from $.707$ to $1$ are positive. The smallest is $30960391/4687500000000>6.6\cdot10^{-6}$, the third coefficient (index $2$) on $[.858,.859]$. For $k=5$ use $\mathsf v_F\le f$. For $k=4$ the following estimate at the output is sharper.

At the output of the update, $\E_*[(F')^2]=\E_0[(A'B')^2/(ZZ')]\ge\E_0[(A'B')^2/Z]$, since $Z'\le1$. With $\Delta_Y=\E[Y(1-Y)\mid p]$, the squared survival of one clause has conditional mean $\E[(1-Y)^2\mid p]=1-p-\Delta_Y$. Apply the positive expansion in the proof of \cref{lem:agreement} at the fully informative endpoint, whose modes have mass $f$. The change of exponent has modulus at most $2\la$, since $\Delta_Y\le1-p$. By insertion, and since $\E[p^l\Delta_Y]=D_l(\mathsf d_{2l})$, its integrated value is $-2\la\sum_lf_lD_l(\mathsf d_{2l})$. Jensen's inequality yields $\mathsf v_F\le f\big(1-e^{-2\la\sum_lf_lD_l(\mathsf d_{2l})/f}\big)$. Keep the cubic $D_0$ at $l=0$, where $f_0=f$ and $\mathsf d_{20}=g$, and the tangent at zero elsewhere. Since $\mathsf d_{2l}\le g$,
\[
 \la\sum_lf_lD_l(\mathsf d_{2l})\le\kappa_Fg-\la f(3b_1-g)g^2,\qquad \kappa_F=3\la\sum_lf_lb_{l+1}^2<.828 .
\]
\Cref{sec:four-mixed} bounds $\kappa_F$ and gives $\la^-f^-(3b_1^--.025)>1.39$. With $f_+=1-2b_1^-$, on $0<g_0\le g\le.025$,
\begin{equation}\label{eq:hell-credit}
 \frac{\mathsf C}g\ge\mathsf c(g_0)=.312-.16224\frac{f_+}{g_0}\Big(1-e^{-2g_0(.828-1.39g_0)/f_+}\Big).
\end{equation}
Indeed $f(1-e^{-a/f})$ increases in $f$, and $(1-e^{-t})/t$ decreases in $t$.

\emph{The range $.008\le g\le.0158$.} For $0\le\tau\le1$ bound $\mathsf T+\tau\mathsf M-2\mathsf e$ by an affine function of $g$. Keep the rows $l\le15$, use the same tail rule with $L_0=16$, $\zeta_{L_0}\le\zeta_{15}$, $b_{17}\le b_{16}$ and the inverse cap $2.810039$, and bound each $D_l(y)$ by its tangent $(3\bar b-2v)v^2+3(\bar b-v)^2y$ using $\bar b=b_{l+1}^+$. The gap between this line and the cubic $\bar b^3-(\bar b-y)^3$ is $(y-v)^2(3\bar b-2v-y)$, nonnegative for $0\le y,v\le\bar b$. The program clips $v$ to $[0,\bar b]$ and takes running maxima. Thus the points of tangency $v$ are nondecreasing with $n$ through $n=200$ and are constant beyond. Sum the common tail slope using $\sum_n\vartheta_n\mathsf d_{nl}=\E[x^l\vartheta(X)]$. For $\mathcal N=\varnothing$ or $\mathcal N=\{10,36,120\}$ subtract $\gamma_0X(1-X)+\sum_{n\in\mathcal N}\delta_n(X-X^n)$. The resulting cost is convex in $x$, since its nonconstant powers of $x$ have nonnegative coefficients. At $x=i/340$ bound it by a line $N_i+s_iX$. With $X=1-t^2$, the second derivatives in $t$ of $\vartheta(X)$, $X(1-X)$, $X-X^n$ and $X$ are at most $2$, $10$, $6n+2$ and $2$ in absolute value, since $(n-1)t^2(1-t^2)^{n-2}\le1$. Part~(1) of \cref{lem:grid} certifies the residual on $1050$ cells. Part~(2) bounds the calibrated mean by interpolating $N_i+s_i\,i/340$, with the correction $[s_i-s_{i+1}]_+/(4\cdot340)$, using the larger correction at shared nodes. Integrate with the dual for the selected moments in parts~(1) and~(3).

Restore $(\gamma_0-\mathsf c(g_0))g+\sum_{n\in\mathcal N}\delta_n(b_1-c_{n0})$ at the maximizing ends of the cells, and take the smaller available upper bound at each slope. Use $f_+\Psi(\mathsf M)=\sup_{\tau\ge0}[\tau\mathsf M-\mathsf K(\tau)]$ for $\mathsf K(\tau)=(f_++\tau)\log(1+\tau/f_+)-\tau$. The bounds $\mathsf e_l\le b_{l+1}^3/2$, $\mathsf e\le b_1/2$ and the tail bound put the maximizing $\tau$ below $.524$. On $30$ slopes spanning $[0,1]$, interpolate the upper bound by convexity, subtract the tangent to $\mathsf K$ at the midpoint, and check both ends. The resulting $W'-W$ is below $-2\cdot10^{-5}$ on both $[.008,.0152]$ and $[.0152,.0158]$. This excludes $0<g\le.0158$ at stationarity.
\subsection{The stationary entropy comparison}\label{sec:potential}
For a calibrated law with moment array $c$ write
\[
 \mathsf V(c)=\E\Big[\frac{Z'}Z\log\frac{Z'}Z\Big]-d\alpha\sum_{n\ge2,\,l\ge0}w_n\big(c_{nl}^k-b_{n+l}^k\big).
\]
Both evidence ratios have conditional mean one by calibration, and expanding the clause term as in \cref{sec:spectral} shows $\mathsf V(c)=\cF(Q)$ at the crossing. The arrays $c^\circ_{nl}=b_{n+l}$ and $c^\bullet_{nl}=b_{l+1}$ of the two extreme laws have $\mathsf V(c^\circ)=0$ and $\mathsf V(c^\bullet)=0$, the latter because the complexity vanishes. We use $0\log0=0$ throughout.

Apply \cref{lem:spectral} with a stationary law of moments $c$ as the initial law $Q_*$, so that $\hat c=c$, and any calibrated trial of moments $v$ as the final law. In particular, the derivative of the site term along the mixture of the two clause laws is
\begin{equation}\label{eq:sitevariation}
 \mathsf S'_{c^d}[v^d-c^d]=k\alpha\sum_{n,l}w_n\,c_{nl}\big(v_{nl}^d-c_{nl}^d\big).
\end{equation}
For the programs we record the measures on positive frequencies. Write $\phi_j(s)=|\GE(j/2+\ii s)|^2/(\pi\GE(j))$, which has mass $2^{-j}$ on the half-line. In \eqref{eq:poisson-modes} take $z=(\sigma-1)/2+\ii s$ and $w=w_0\pm\ii t$, averaging the two signs. The structural weight is $\phi_{\sigma+1}(s)$ for $\sigma\ge0$. For $\nu=0$, $\nu=1$ and $\nu\ge2$ the respective $w_0$ and soft weights are
\[
 \Big(\tfrac12,\ \big[(\tfrac14+t^2)\cosh(\pi t)\big]^{-1}\Big),\qquad
 \Big(1,\ \big[t\sinh(\pi t)\big]^{-1}\Big),\qquad
 \Big(\tfrac{\nu+1}2,\ \frac{\phi_{\nu-1}(t)}{\nu(\nu-1)}\Big).
\]
Call the resulting measure $\dd\mathfrak m$ and the positive Poisson modes $\mathcal E_v$. Their logarithms are affine in the clause law. For $\delta=\log(\mathcal E_v/\mathcal E_c)$ put $\mathsf T(v;c)=\int\mathcal E_c(e^\delta-1-\delta)\,\dd\mathfrak m$. At the two extreme laws,
\[
 \delta=2\la\Re\E\big[(1-p)^z\big((1-Y)^w-H_c\big)\big],\qquad H_{c^\circ}=(1-p)^w,\quad H_{c^\bullet}=1-p .
\]
For the compensated mode, $\mathcal E_c\le1$ and $|\delta|\le\min(4\la,8\la|t|/\mathrm e)$, by calibration and $y|\log y|\le(2/\mathrm e)\sqrt y$. With $\cB_k(v,t)=v^k-kvt^{k-1}+(k-1)t^k$ as in \cref{lem:spectral}, \eqref{eq:common-tangent} reads
\begin{equation}\label{eq:trial-potential}
 \mathsf C_c(v):=\mathsf V(v)+\alpha\sum_{n,l}w_n\,\cB_k(c_{nl},v_{nl})=\mathsf V(c)+\mathsf T(v;c).
\end{equation}

\emph{Affine comparisons of clause laws.} Let $\theta_a$ be real numbers with $\sum_a\theta_a=1$, let $v_a$ be the arrays of calibrated trials, and put
\begin{gather*}
 \mathcal A=\sum_a\theta_a\log\mathcal E_{v_a},\qquad \bar v_{nl}=\sum_a\theta_av_{a,nl}^d,\\
 \mathsf R(\mathcal A;c)=\int\mathcal E_c\big(e^{\mathcal A-\log\mathcal E_c}-1-\mathcal A+\log\mathcal E_c\big)\,\dd\mathfrak m\ \ge0 .
\end{gather*}
Sum \eqref{eq:trial-potential} with the coefficients $\theta_a$, at $c$ and at a stationary extreme array $\tilde c$, and subtract. The common term $\int(\sum_a\theta_a\mathcal E_{v_a}-e^{\mathcal A})\,\dd\mathfrak m$ cancels, and
\begin{equation}\label{eq:affine-warning}
 \mathsf V(c)+\mathsf R(\mathcal A;c)=\mathsf V(\tilde c)+\mathsf R(\mathcal A;\tilde c)+\alpha\sum_{n,l}w_n\big[c_{nl}^k-\tilde c_{nl}^k-k(c_{nl}-\tilde c_{nl})\bar v_{nl}\big].
\end{equation}
For $\theta_a\ge0$ the same calculation gives $\mathsf V(c)+\mathsf R(\mathcal A;c)=\sum_a\theta_a\mathsf C_c(v_a)-\int(\sum_a\theta_a\mathcal E_{v_a}-e^{\mathcal A})\,\dd\mathfrak m$. Keep the cancellation inside the integrand at the compensated frequency. The individual masses there need not be integrable at zero. For any group of finite masses, in particular on the retained midpoint mesh, H\"older's inequality bounds the group's contribution to this last integral below by the difference between the weighted arithmetic and geometric means of those masses. For the two-source mixtures used here this difference is minimized at the nearest ends of disjoint mass intervals, and is zero for overlapping intervals.

\emph{A common quadrature.} We use one more calibrated trial,
\[
 \mathsf s:\qquad X=x+\sqrt{.165/(b_1-b_2)}\,(\mathsf B_x-x),\qquad \mathsf B_x\mid x\sim\mathrm{Bernoulli}(x),
\]
which has $h=.165$. For the signed comparison anchored at the uninformative law, take $\tilde c=c^\circ$ and weights $(1-t+\chi,\,t,\,-\chi)$ on $(c^\circ,\mathsf s,c^\bullet)$, $0\le t\le1$, $0\le\chi\le3/32$. For $k=4$, calibration and conditional Jensen give $-80\le\log\mathcal E_{v_a}\le0$ on the real axes. So the integrand of $\mathsf R$ is at most $\mathsf M_0=e^{80\chi}+80(t+\chi)$, and in the compensated term also at most $\mathsf N_0\xi^2$ at frequency $\xi$, where $\mathsf N_0=e^{80\chi}[60(t+\chi)]^2/2$ by the calibrated bound on logarithmic increments. Truncating at $\sigma=24$ and $\nu=16$ costs at most
\[
 2^{-25}\big[(2\log2+1)\mathsf M_0+2\sqrt{\mathsf M_0\mathsf N_0}/\pi\big]+2\mathsf M_0/(2^{16}\cdot16\cdot17),
\]
by integrating $\min(\mathsf M_0,\mathsf N_0\xi^2)/(\pi\xi^2)$.

Shift either frequency by $\pm\ii/3$ in the reflected exponents. For $k=4$ we have $\E(1-p)^{-1}=1+\sum_{j\ge1}b_j^3<1.16$. Use the first seven moment bounds from the panel, and bound the remaining sum by $b_7^2(I-1-\sum_{j=1}^7 b_j)$. Under a single shift the smallest pairs of real parts are $(-5/6,1/2)$ and $(-1/2,1/6)$. Conditional Jensen using $\E[1-Y\mid p]=1-p$ bounds the absolute first moment of the product of powers by $m_*:=1.16^{1/3}$ in both cases. Hence $e^{2\la(m_*-1)}<8$ bounds the modes, $4\la m_*<85$ bounds differences of log-modes, and the signed remainder is bounded by $K_*=8e^{85\chi}+8[1+85(t+\chi)]$. The singularity of the compensated mode is removable, by calibration and the quadratic zero of $e^x-1-x$.
For the positive half-line, Cauchy--Schwarz bounds the shifted gamma mass by
\[
 2^{-j}r_j,\qquad
 r_j=\frac{\sqrt{\GE(j-2/3)\GE(j+2/3)}}{\GE(j)}
 \le r_1<1.56 .
\]
Indeed the two squared gamma factors after the shift have real parameters $j/2\pm1/3$, and $r_{j+1}/r_j=\sqrt{1-4/(9j^2)}$. At $\xi=x\pm\ii/3$ we have $|\xi^2+1/4|\ge5/36$, $|\cosh\pi\xi|\ge\cosh(\pi x)/2$ and $|\sinh\pi\xi|\ge\sqrt3\cosh(\pi x)/2$. Since $\int_0^\infty\dd x/\cosh(\pi x)=1/2$, the binary and compensated masses are at most $36/5$ and $\sqrt3$. The remaining soft mass is bounded by $1.56(1-\log2)$. On the real midpoint mesh the regular gamma masses are bounded by their integrals by the alternating translates of the beta kernel. The binary mass is at most $2$ by comparison with four times the hyperbolic secant on that mesh. The compensated weight has mesh mass at most $6\pi$ by $\sinh(\pi x)\ge\pi x$ and $\sum_{i\ge0}(i+1/2)^{-2}=\pi^2/2$. Thus the real soft midpoint mass is below $40$.

Sum the Fourier translates (\cref{lem:poisson-modes}) first on the soft axis against structural mass one, then on the structural axis against the real soft midpoint mass. The two boundary lines give the coefficient
\[
 2\big[36/5+\sqrt3+1.56(1-\log2)+40\cdot1.56\big]<240 .
\]
The midpoint error at spacing $1/12$ is therefore at most $240K_*/(e^{8\pi}-1)$.
Beyond frequency $14$ the geometric tails of the gamma factors, with logarithmic derivative at most $(j-1)/\xi-\pi\tanh(\pi\xi)$, have weighted mass below $9\cdot10^{-12}$. Discarding product weights below $10^{-12}$ costs at most $1.57\cdot10^{-7}\mathsf M_0$. At the retained points use the convexity of $e^x-1-x$ on the interval for $\mathcal A-\log\mathcal E_{\tilde c}$.

For the nonnegative Jensen differences at $k=4$, the strip bound $16$ gives a midpoint error below $5\cdot10^{-8}$, and all omitted real terms are nonnegative. Group the terms by sign and by $(\min(\sigma,4),\min(\nu,4),\min(\lfloor i_1/3\rfloor,10),\min(\lfloor i_2/3\rfloor,14))$, where $i_1,i_2$ are the midpoint indices. In the binomial expansions use the bounds $R_H$ of \cref{sec:four-mixed}. The structural tail costs $2R_{128}(z)\sum_{i>128}b_i^3$, and the posterior tail $R_{256}(w)(256-\Re w)/\Re w$, using $\sum_{j\ge2}(-1)^j\binom wj=w-1$ for the limiting moments. The identity at the uninformative endpoint gives $\mathsf V(\mathsf s)\le-.01074408$.

\subsection{Curvature at the two extreme laws}\label{sec:signed}
Near either extreme law we need the second-order behaviour of $\mathsf V$. Let $\tilde c\in\{c^\circ,c^\bullet\}$ and let $c$ be stationary. Along the segment of clause laws from $\tilde c$ to $c$, put
\[
 D=c^d-\tilde c^d,\qquad \mathsf s=\log(\mathcal E_c/\mathcal E_{\tilde c}),\qquad \mathsf f(t)=\int\mathcal E_{\tilde c}\,\mathsf s^2e^{t\mathsf s}\,\dd\mathfrak m,\qquad H_{\tilde c}(D)=\mathsf f(0).
\]
Equation \eqref{eq:sitevariation} at both ends gives $\int_0^1\mathsf f=k\alpha\sum_{n,l}w_n(c-\tilde c)D$. Let $I_0(y)=\int_0^1e^{yt}\dd t$ and $I_1(y)=\int_0^1(1-t)e^{yt}\dd t$, and at a point $y_\star$ put $L_\star=I_1'/I_0'$ and $B_\star=I_1-L_\star I_0$. Under the density proportional to $te^{y t}$ on $[0,1]$, $L_\star$ is one minus the mean, and its derivative is minus the variance. So $I_1\circ I_0^{-1}$ is concave, and its tangent gives $\int_0^1(1-t)\mathsf f\le L_\star\int_0^1\mathsf f+B_\star H_{\tilde c}(D)$, with $B_\star>0$ since $L_\star<I_1/I_0$. Now suppose that
\[
 H_{\tilde c}(D)\le\frac{k\alpha}d\sum_{n,l}w_n\frac{D_{nl}^2}{\mathsf q_{nl}}
\]
for some positive array $\mathsf q$. Since $\mathsf T(c;\tilde c)=\int_0^1(1-t)\mathsf f$ and $\cB_k(\tilde c,c)=(c-\tilde c)^2\sum_{r<d}(d-r)c^{d-1-r}\tilde c^r$, subtracting the clause penalty in \eqref{eq:trial-potential} gives
\begin{equation}\label{eq:native-secant}
 \mathsf V(c)-\mathsf V(\tilde c)\le\alpha\sum_{n,l}w_n(c-\tilde c)^2\Big[\sum_{r<d}(kL_\star-d+r)A_r+\frac{kB_\star}{d\,\mathsf q_{nl}}\Big(\sum_{r<d}A_r\Big)^2\Big],\qquad A_r=c^{d-1-r}\tilde c^{\,r}.
\end{equation}
Inside the sum, $c$ and $\tilde c$ stand for their entries $c_{nl}$ and $\tilde c_{nl}$.

\emph{Two insertions.} Signed changes of the clause law preserve the priors and the conditional means. At the fully informative star, equal signs or an old occupied mark give an affine function, or a product times its logarithm, with zero mixed signed difference. Opposite signs on an old free site, which has probability $AB$, leave $(1-Y_1Y_2)\log(1-Y_1Y_2)$ over $Z(1-up_1-wp_2-Fp_1p_2)$. Expanding,
\begin{equation}\label{eq:perfect-gram}
 H_{c^\bullet}(D)=2\la^2\sum_nw_n\sum_{l,l'}D_{nl}\mathsf M_{ll'}D_{nl'},\qquad
 \sum_{l,l'}\mathsf M_{ll'}y^ly'^{l'}=\E\frac F{1-uy-wy'-Fyy'} .
\end{equation}
This symmetric nonnegative matrix has row sums $z_0$, as one sees by setting $y'=1$ and using sign symmetry. The bound $|D_{nl}|\le b_{l+1}^d$ gives absolute convergence along the chord. At the uninformative endpoint $\mathcal E_{c^\circ}\le1$. Replacing it by one evaluates the same two insertions at an empty site, that is, at $(u,w,F)=(0,0,1)$. The generating function is then $(1-yy')^{-1}$, and $H_{c^\circ}(E)\le2\la^2\sum_{n,l}w_nE_{nl}^2$ for every signed difference $E$ of clause laws.

\emph{Curvature at the uninformative law.} The empty-site estimate controls the unweighted sum of squared moment changes. Near the uninformative law we need the stronger, moment-dependent denominator of \eqref{eq:ordinary-weighted} below. We first prove a better bound for changes produced by one calibrated input, and then justify its use in the coordinatewise optimization over moment arrays.

For a calibrated law $Q$ let $\xi$ be the finite measure $(X-x)^2\dd Q(x,X)$. Put $f_{nl}(x,X)=x^l\Delta_n(x,X)$ and
\[
 [\xi,\zeta]=\sum_{n,l}w_n\,b_{n+l}^{d-1}\,\xi(f_{nl})\,\zeta(f_{nl}).
\]
By \cref{app:pole-bound}, $b_j=O(j^{-3})$, and $|f_{nl}|\le\binom n2$, so this is a bounded continuous kernel. A changed input maps $(x,X)$ to $(G(xv),G(Xv))$, where $v$ is the off-path partner product and $G(y)=(g_0+g_1y)/(1-g_2y)$ is one of the two insertion maps of \cref{app:response-weight}, with $(g_0,g_1,g_2)=(u,-u,u)$ or $(u,F,w)$. The squared secant times the evidence ratio is $v^2(g_1+g_0g_2)^2/[(1-g_2xv)^3(1-g_2Xv)]$. Summing over both signs at intensity $d\la$ defines a positive transfer operator $\widetilde\cI$ on measures on $(x,X)$, by weighted pushforward. Its adjoint acts on functions. H\"older's inequality with exponents $4/3$ and $4$ lifts $\cI h\le\kappa h$ to $\widetilde\cI^*\tilde h\le\kappa\tilde h$, where $\tilde h(x,X)=h(x)^{3/4}h(X)^{1/4}$. For the following estimate take $k=4,5$. Use the weight $h_*$ of \cref{app:response-weight}. Put $h_a(x)=1+.58/(1-ax)$, $0<a<1$. Then $0\le1/h_a-1/h_*\le(1-a)/.58$. By positivity, $\cI h_a\le\cI h_*$, whose nonnegative series is bounded by its value at one. This value is finite by the coefficient estimates in \cref{app:response-weight} and $b_j=O(j^{-3})$. Consequently the response ratio increases by at most $(1-a)(\cI h_*)(1)/.58$, tending to zero. Thus the lifted weight can be chosen bounded, with $\tilde h\ge1$ and $\kappa=.790$.

\emph{From calibrated inputs to a closed space of perturbations.} The numerical test uses arbitrary directions of moments, so we extend the bound. A calibrated input is any law of $(x,X)$ with first marginal $\mu$ and $\E[X\mid x]=x$; it is realized on an input by sampling $X$ from its conditional law given $x$. Let $\mathcal V$ be the closed linear span, in total variation on $[0,1]^2$, of the measures $\xi$ of calibrated inputs. The kernel of $[\cdot,\cdot]$ is bounded, since its absolute majorant is a constant times $\sum_{n,l}n^2(n+l)^{-3(d-1)}<\infty$. Hence the form is continuous in total variation. We use its seminorm, identifying directions of norm zero.

First, $\widetilde\cI\mathcal V\subseteq\mathcal V$. For a generator $\xi$, independently replace each uninformative input by its calibrated channel with probability $t$. At the output, form the measure $\xi_t$ by weighting with the site evidence and with $(X_{\rm out}-x_{\rm out})^2$. The selected marginal persists, since the evidence has conditional mean one, and the output is calibrated, so $\xi_t\in\mathcal V$. Given the star, let $N=d(D_++D_-)$ be the number of candidate input positions, where $D_\pm$ are the two Poisson counts. No replacement contributes zero. Exactly one replacement gives the squared secant and the evidence factor that define $\widetilde\cI$, with probability $(1-t)^{N-1}$ of no further replacement. Two or more replacements cost at most $\binom N2t^2/Z$ in mass, since the evidence is at most $1/Z$. Thus
\[
 \big\|t^{-1}\xi_t-\widetilde\cI\xi\big\|_{\TV}\le2t\,\E[N^2/Z]\longrightarrow0 .
\]
The expectation is finite by Cauchy--Schwarz, the Poisson degree moments, and $Z\ge A$ with $\E A^{-2}<\infty$. The positive kernel satisfies $\widetilde\cI^*\tilde h\le\kappa\tilde h$ with $1\le\tilde h\le C$, so it acts boundedly on finite signed measures, and the invariance extends to the closed span.

Next, by calibration and the independence of the $d$ inputs of a clause, the first-order change of the clause moments produced by $\xi$ is $\mathsf y_{\xi,nl}=d\,b_{n+l}^{d-1}\xi(f_{nl})$. Before imposing stationarity, in the site insertion formula \eqref{eq:sitevariation}, the moment multiplying the inserted clause is a moment of the old tilted output. By the one-replacement computation above, differentiating it in the direction $\zeta$ gives $(\widetilde\cI\zeta)(f_{nl})$. So the mixed Hessian in the directions of clause laws is
\[
 H_{c^\circ}(\mathsf y_\xi,\mathsf y_\zeta)=k\alpha d\,[\xi,\widetilde\cI\zeta].
\]
One may first retain finitely many orders in the pairing; the uniform bound on its kernel and the total-variation remainder above justify passing to all orders. Equivalently, the mixed Fourier derivative integrates the product of the two real changes of exponent against $\mathcal E_{c^\circ}\,\dd\mathfrak m$, and Cauchy--Schwarz with the empty-site estimate bounds this integral. Symmetry and continuity in total variation now give $[\xi,\widetilde\cI\zeta]=[\widetilde\cI\xi,\zeta]$ on all of $\mathcal V$.

Write $\|\xi\|^2=[\xi,\xi]$. Positivity and the bounded kernel give $\|\widetilde\cI^m\xi\|\le C\kappa^m\int\tilde h\,\dd|\xi|$. Symmetry and Cauchy--Schwarz give $\|\widetilde\cI^m\xi\|^2\le\|\xi\|\,\|\widetilde\cI^{2m}\xi\|$. Iterating at $m=1,2,4,\dots$ and taking $2^j$-th roots gives $\|\widetilde\cI\xi\|\le\kappa\|\xi\|$, also for inputs of norm zero. It follows that
\[
 H_{c^\circ}(\mathsf y)\le\frac{k\alpha}d\,\kappa\sum_{n,l}w_n\frac{\mathsf y_{nl}^2}{b_{n+l}^{d-1}}
\]
for the realized directions $\mathsf y=\mathsf y_\xi$.

Finally, the \emph{linear span} of the realized directions is dense. Take an array $a$ orthogonal to every $(\xi(f_{nl}))$ in $\ell^2(w_nb_{n+l}^{d-1})$, and put $\Pi_x(X)=\sum_{n,l}w_nb_{n+l}^{d-1}a_{nl}x^lX^n$. The uniform bound on the kernel and Cauchy--Schwarz justify the summation and one derivative in $X$. Since $(X-x)^2\Delta_n(x,X)=X^n-x^n-nx^{n-1}(X-x)$, orthogonality says $\E[\Pi_x(X)-\Pi_x(x)-\Pi_x'(x)(X-x)]=0$ for every calibrated law. For each rational pair $y_1<y_2$, use the law with mean $x$ on $\{y_1,y_2\}$ on an arbitrary measurable subset of $\{y_1<x<y_2\}$, and $X=x$ elsewhere. Orthogonality says that the chord of $\Pi_x$ through $y_1,y_2$ passes through $(x,\Pi_x(x))$ for almost every such $x$. There are countably many rational pairs. So for almost every interior $x$ the slopes of the chords from all rational points on its left and on its right agree, and by continuity $\Pi_x$ is affine on $[0,1]$. Its power series in $X$ starts at order two, so each coefficient vanishes. For fixed $n$ that coefficient is analytic in $|x|<1$. The interior support of the selected law accumulates at zero: if $p$ is an interior point of the support of the request probability, the support of the sign products contains $((1-p)^m,1-p)$ for every $m$, and \eqref{eq:sp} turns these into distinct positive forced-false probabilities tending to zero. By continuity the coefficients vanish on this support, and analytic uniqueness gives $a_{nl}=0$ for all $n,l$.

Split $D=\mathsf y+(D-\mathsf y)$, and weight the two squared bounds by $1/(1-\theta)$ and $1/\theta$, $0<\theta<1$, using the empty-site bound for the second. Minimizing coordinatewise over $\mathsf y$ gives
\begin{equation}\label{eq:ordinary-weighted}
 H_{c^\circ}(D)\le\frac{k\alpha}d\sum_{n,l}\frac{w_nD_{nl}^2}{(1-\theta)b_{n+l}^{d-1}/\kappa+\theta/(d\la)} .
\end{equation}
More explicitly, let $\mathsf a_{nl}=(1-\theta)b_{n+l}^{d-1}/\kappa$ and $\mathsf b_0=\theta/(d\la)$. The minimizing coordinate is $\mathsf y^*_{nl}=\mathsf a_{nl}D_{nl}/(\mathsf a_{nl}+\mathsf b_0)$. Since $\mathsf b_0>0$ and the $\mathsf a_{nl}$ are bounded, $\sum w_n(\mathsf y^*_{nl})^2/b_{n+l}^{d-1}\le C_\theta\sum w_nD_{nl}^2<\infty$. Density approximates $\mathsf y^*$ by realized linear combinations in this weighted norm, hence also in $\ell^2(w_n)$. Apply the two bounds to those combinations and to their differences from the actual chord $D$, and pass to the limit using the empty-site bound.

At $y_\star=0$ we have $(L_\star,B_\star)=(1/3,1/6)$. Use \eqref{eq:ordinary-weighted} in \eqref{eq:native-secant}, and divide the bracket by $c^{d-1}$, so that $A_r/c^{d-1}=(c^\circ/c)^r$. Take $\theta=.18$ and $h_{\max}=.004$ at $k=4$ and $h_{\max}=.013$ at $k=5$. For $l<20$ and $2\le n<32$ cap $c_{nl}$ by
\[
 \bar c_{nl}=\min\Big(b_{l+1},\ \min_{2\le j\le n}\big(b^+_{l+j}+\tbinom j2h_{\max}\big)\Big),
\]
and on the two tails by $\max(b^+_{21},\bar c_{32,0})$. On $768$ equal cells of the ratio $c^\circ/c$ also use $c\le b^+_{n+l}/(c^\circ/c)_{\min}$ when this minimum is positive. The normalized bracket is below $-.061$ at both $k=4$ and $k=5$. Since the summand $(n,l)=(2,0)$ has $c-c^\circ=h$, this gives $\mathsf V(c)<0$ whenever $0<h\le h_{\max}$.

\emph{Curvature at the fully informative law.} For $k=4$ put $\tau_0=1$, $\tau_l=1/2$ for $l\ge1$, and $\pi_l=\tau_lb_{l+1}^2$. In \eqref{eq:perfect-gram} use $2|D_{nl}D_{nl'}|\le D_{nl}^2\pi_{l'}/\pi_l+D_{nl'}^2\pi_l/\pi_{l'}$. This gives \eqref{eq:native-secant} with $\mathsf q_{nl}=b_{l+1}^2/R_l$ and $R_l=3\la(\mathsf M\pi)_l/\tau_l$. Use $y_\star=1.35$. The weights $\pi_l$ are positive mixtures of $y^l$, including the atom of row zero, so $(\mathsf M\pi)_l$ is a positive mixture of $\E[F(w+Fy)^l/(1-uy)^{l+1}]$, which decreases in $l$. For the rows $0$ through $7$ use partial summation with the row mass and $l'<\min(12-l,10)$, taking $l'<12$ at $l=0$. A term with $e$ diagonal steps in $(l,l')$ is
\[
 \frac{(l+l'-e)!}{(l-e)!\,(l'-e)!\,e!}\,\E\big[F^{e+1}u^{l-e}w^{l'-e}\big].
\]
At index zero or one use $w=1-u-F$ and sign symmetry. For $l,l'\ge2$, majorize the integrand with $e=0$ by $u^l[F(1-u)^{l'}-F^2(1-u)^{l'-1}]$, and the others by $F^2u^{l-e}(1-u)^{l'-1}\max_yy^{e-1}(1-y)^{l'-e}$. The mixed moments of \cref{sec:four-mixed} give $R_0<.752$, $R_1<.783$ and $R_l<.270$ for $l\ge7$.

\subsection{The intermediate posterior variances at four literals}\label{sec:bridge}

\begin{proposition}\label{prop:bridge}
At $k=4$, no stationary calibrated law with $\cF(Q)\ge0$ has $0<h\le.1785$.
\end{proposition}

The proof is a finite covering of a four-dimensional box of moments, with one of the comparisons above certified on each piece.

\emph{Moment enclosures.} A finite list of moments indexes the boxes, but the score involves moments of every order. Each box therefore needs bounds on all the other moments and on the omitted tail of the score. A box can be discarded when its moment constraints are inconsistent, when an upper bound for $\cF$ is strictly negative, or when stationarity would force an impossible change of moments. The following enclosures justify these tests for every law in the box.

On the symmetric dyadic grid with $N$ cells of \cref{lem:grid}, the rounding kernel is stochastically increasing and commutes with reflection. Use a common uniform variable for the two values being compared in each coordinate, with independent uniforms across coordinates. Thus $(x,X)\preceq(1-x,1-X)$ gives the rounded law $\mathsf p$ a flow along unit edges to its reflection, of divergence $\mathsf p-\mathsf p^{\rm refl}$ and mass at most $2N$, the maximal length of a path. Bound powers by upper chords and lower tangents. A dyadic point of tangency at most $jz_\flat/(j-1)$ on a cell starting at $z_\flat$ keeps the tangent nonnegative. Take the smaller lower value at shared nodes, and multiply for mixed moments. Impose the prior orders $1$--$16$, $\E X^2=b_2+h$, $c_{10,0}$ and, where used, $c_{36,0}$. Multiply the law, calibration and flow residuals by $1$, $1/4$ and $2N$, as in the lemma. The $25$ dyadic duals bound $c_{nl}$ for
\[
 l\in\{0,1,2,3,4,6,9,15,30\},\qquad n\in\{2,3,4,5,6,7,8,10,12,16,23,36,60,120,350,10000\}.
\]
By the Taylor representation of $\Delta_n$ in \cref{app:drift}, $(c_{nl}-b_{n+l})/\binom n2$ is a mixed moment with exponents $l$ and $n-2$. So is $(b_{l+1}-c_{nl})/(n-1)$, since $X-X^n=(n-1)X(1-X)\int_0^1((1-t)X+t)^{n-2}\dd t$. Both arrays decrease, and are convex and log-convex in each exponent. From $n$ to $n'\ge n$ the unnormalized loss $b_{l+1}-c_{nl}$ grows by at most $c_{n0}-c_{n'0}$. Bound $\pm X^n$ by the powers $0,1,2,10$ and either or both of $36$ and $120$, with the residuals enclosed on $1200$ cells before integration against $x^l$. Use \eqref{eq:drift-opposite} for $c_{10,0}$.

\emph{The tangents.} For rows $l<30$, group the orders $2\le n\le10000$ into blocks $[n_1,n_2]$ of length $\max(1,\lfloor n_1/45\rfloor)$, clipped at $10000$, with weight $1/(n_1-1)-1/n_2$. Use monotonicity in $n$ and upper chords in $l$. In the tangent \eqref{eq:native-secant} at the uninformative law use \eqref{eq:ordinary-weighted} with $y_\star\in\{-1,0\}$ and $\theta\in\{1/20,1/6,1/3\}$. For $l\ge18$, convexity in $c^\circ/c$ bounds the bracket by $c^2\big[\max(4L_\star-3,\,12L_\star-6)+36B_\star\la b_{19}^2/\theta\big]\le0$. On the earlier rows merge blocks while $n_2\le n_1+n_1/13$, use $b^-_{l+n_2}\le c^\circ\le b^+_{l+n_1}$ and $1024$ cells on $[0,b^+_{l+1}]$ for $c$, with lower ends zero on the infinite block. Integer cross multiplication checks each ceiling in units of $2^{-44}$. For the tangent at the fully informative law use $1024$ cells of $c/b_{l+1}$, $30$ rows and $n_2\le n_1+n_1/15$. Dropping the clause penalty above row $29$ costs $(4L_\star+4B_\star R_7/3)\sum_{l\ge30}b_{l+1}^4$. Rational Bernstein expansion checks all $30{,}720$ entries.

\emph{The mixtures.} For nonnegative mixtures, use all interior sixteenths on pairs from $\{c^\circ,\mathsf s,c^\bullet\}$. Maximize both quartic losses at the same end of the interval for $c$, then at the two ends of each source interval, since $\partial_v\cB_4(c,v)=12v^2(v-c)$. For signed weights use \eqref{eq:affine-warning} with $t=i/32$, $4\le i\le32$, and $64\chi\in\{0,2,3,4,5,6\}$. Since $c^\circ\le c$, use the lower bound on $\bar v$ at $\tilde c=c^\circ$. Explicitly, write $w$ for this lower bound, $[l,h]$ for the interval of $c$ and $[a_-,a_+]$ for that of $\tilde c$. The summand without its weight is at most
\[
  \max_{x\in\{l,h\}}(x^4-4xw)+4\max(a_-w,a_+w)-a_-^4 .
\]
This uses convexity in $c$ and bounds the two terms in $\tilde c$ separately. The omitted rows and orders cost at most $(1+4\chi)b_{l+1}^4$ per coordinate, by convexity on $[0,b_{l+1}]$. Above $n=10000$ at $c^\circ$ one may use $(c^+_{10000,l})^4+4\chi c^+_{10000,l}b_{l+1}^3$. Sum the tail of the rows through $511$, and then use $b_j\le144/(j+2)^2$. Multiply a negative summed upper bound by the lower end of the density panel.

\emph{The covering.} Subdivide $(h,c_{10,0},c_{36,0},c_{120,0})$ in the box $[.004,.1785]\times[0,\frac12]^3$. In units of $10^{-5}$ the four steps are $(25,125,375,750)$ up to $h=.010$, $(50,150,450,900)$ up to $.030$, $(100,250,750,1500)$ up to $.170$, $(50,250,750,1500)$ up to $.175$, and $(25,125,500,1000)$ beyond. The quadratic bound at the uninformative law covers $0<h\le.004$. On the $228$ closed slabs through $h=.1785$, the endpoint and nonnegative comparisons leave $24{,}556$ rectangles. The signed comparison \eqref{eq:affine-warning} covers all $2{,}180$ rectangles up to $h=.096$ and all $17{,}393$ rectangles in $[.095,.157]$. Since $220$ rectangles lie in both lists, the signed comparison, with the tabulated coefficients for each rectangle, covers $19{,}353$ distinct rectangles. The initial endpoint and nonnegative comparisons cover $[.157,.170]$. The Hellinger bounds of \cref{sec:hell-four}, with the credit \eqref{eq:hell-credit}, exclude the remaining $5{,}203$ rectangles. (An intermediate signed test, recorded in the logs, leaves $1{,}709$ of these open. It is a diagnostic and is not used.) The exclusion holds, with $W'-W<-3.9\cdot10^{-6}$. This accounts for all $24{,}556$ rectangles and proves \cref{prop:bridge}.\qed

\emph{One box from the final comparison.} Among the $5{,}203$ boxes of the last Hellinger test, the least negative upper bound occurs on the box
\[
 \begin{array}{c|cccc}
   &h&c_{10,0}&c_{36,0}&c_{120,0}\\ \hline
   \text{lower}&.17800&.41375&.29500&.09000\\
   \text{upper}&.17825&.41500&.30000&.10000
 \end{array}
\]
The interval $b_1-b_2\in[.194207951,.194231736]$ gives $g\in[.015957951,.016231736]$. At each of the $30$ slopes of \cref{sec:hell-four}, bound the affine expression by the upper end of each variable with a positive coefficient and the lower end of each variable with a negative coefficient, in $(g,\,b_1-c_{10,0},\,b_1-c_{36,0},\,b_1-c_{120,0})$. Keep the smaller available upper bound at each slope, and take the largest over the slopes. With denominator $2^{45}\cdot10^{16}$, the resulting integer numerator is $-1396802862459170756362240$. For instance, set $D=2^{45}$, $P=10^9$ and $L=10^7$. At $\tau=2/25$ the active one-coordinate plane gives the numerator
\[
  (1127210690759-1548746467909)PL+D(8451892-1073262)\,16231736,
\]
where the two subtractions account for the conjugate and the free-mass credit, respectively. Thus any candidate in this box satisfying the necessary coupling and moment conditions used in the test must have $W'-W<-3.96\cdot10^{-6}$, while stationarity requires $W'-W=0$. The largest bound is attained by two adjacent boxes, with lower corners $(.178,.41375,.295,.090)$ and $(.178,.41375,.295,.100)$, at the slope $\tau=2/25$. The program \texttt{$W$/spin45/replay.py} prints this box and its numerator at both precisions, using \texttt{four\_credit.py}. The consistency check in \texttt{audit/certificate\_examples.py} verifies the union of the box lists, including the $220$ rectangles common to the two signed lists, at both precisions. It checks membership of the box ending in $9000$ explicitly, and it compares the stated rational bound with the claimed ceiling, taking the integer numerator as given. The full calculation in \texttt{four\_credit.py} evaluates all $5{,}203$ final boxes from the stored planes and reports one maximizing box at each precision.

\emph{Checking the finite inequalities.} The programs and their input data are in \texttt{longer/} in the companion archive (\cref{tab:programs}). From that directory, with $W$ denoting \texttt{work/all\_k\_gt3} as in the table, \texttt{python -B replay.py full --bits 192 256} reconstructs the slabs and the signed comparisons at four literals. The endpoint test in \texttt{$W$/spin45/replay.py} checks all $5{,}203$ rectangles of high posterior variance and the range at five literals, and \texttt{$W$/entropy6/final\_checks.py} checks the finite comparisons for $6\le k\le16$, the endpoint tests through $k=63$ and the constants of the argument for large $k$. Each supplied multiplier is tested against a bound over its entire cell, with outward enclosures or directed integer bounds. The solver that proposed the multipliers is not part of the verification.

\section*{Acknowledgments}
This work was carried out with AI systems. Astra~6.2 and~6.3 (OpenAI) produced a first write-up of this work, including the mathematical arguments, apart from those of \cref{sec:crossing,sec:below,sec:above,sec:proof-main,sec:mp}, and the programs of the computer-assisted verification. Claude (Anthropic) rewrote the exposition, including the proofs, contributed the self-contained arguments of \cref{sec:crossing,sec:below,sec:above,sec:proof-main,sec:mp}, and reran and cross-checked the computer-assisted verification. Astra~6.3 (OpenAI), working in Codex, produced the \href{https://doi.org/10.5281/zenodo.25168570}{Lean formalization for $k\ge5$}, and Claude checked its statements against the paper. Drafts were reviewed in several rounds with AI systems, among them Astra~6.2 and~6.3. The authors have checked the paper and take full responsibility for its contents.

\end{document}